\documentclass[11pt]{article}

\usepackage[a4paper,margin=1in]{geometry}
\usepackage{amsmath,amssymb,amsthm}
\usepackage{graphicx}
\usepackage{booktabs}
\usepackage[font=small,labelfont=bf]{caption}
\usepackage[numbers,sort&compress]{natbib}
\usepackage{xcolor}
\usepackage[colorlinks=true,linkcolor=blue!55!black,
citecolor=blue!55!black,urlcolor=blue!55!black]{hyperref}
\usepackage{microtype}
\UseMicrotypeSet[expansion]{basictext}
\usepackage{authblk}

\newtheorem{theorem}{Theorem}[section]
\newtheorem{lemma}[theorem]{Lemma}
\newtheorem{corollary}[theorem]{Corollary}
\newtheorem{proposition}[theorem]{Proposition}
\theoremstyle{definition}
\newtheorem{definition}[theorem]{Definition}
\newtheorem{remark}[theorem]{Remark}
\numberwithin{equation}{section}

\newcommand{\op}{\mathrm{op}}
\newcommand{\Var}{\operatorname{Var}}

\title{An $n^{3/5}$ localization-delocalization transition at the upper spectral edge of band random graphs}
\author[1]{Shantanav Chakraborty
\thanks{\texttt{%
\href{mailto:shchakra@iiit.ac.in}{shchakra@iiit.ac.in}}}}
\author[2]{Kyle Luh
\thanks{\texttt{%
\href{mailto:kyle.luh@colorado.edu}{kyle.luh@colorado.edu}}}}
\affil[1]{%
CQST and CSTAR, IIIT Hyderabad, India
}

\affil[2]{%
Department of Mathematics, University of Colorado Boulder, USA
}
\date{}

\begin{document}
\maketitle

\begin{abstract}
We study the graph obtained by retaining each edge of the $m$th power of the $n$-cycle independently with fixed probability $p\in(0,1)$. Its adjacency matrix is a noncentered random band matrix with a circulant mean. We prove a localization--delocalization transition at $m\asymp n^{3/5}$ for any fixed number of leading eigenvectors. At this scale, gaps between distinct eigenvalues of the mean at fixed Fourier frequencies are comparable to random matrix elements between these modes. For $\log^5 n\ll m\ll n^{3/5}$, the centered and rescaled leading eigenvalues have Poisson statistics, and the eigenvectors, including the Perron eigenvector, localize. We determine the localization length to leading order, the limiting $1/\cosh$ shape of their moduli, and the profile of normalized sums of centered degrees. For $n^{3/5}\ll m\ll n$, the leading eigenvectors delocalize, and the Perron eigenvector converges to the unit constant vector. In this regime, for each fixed $k\ge1$, the doubly degenerate eigenvalue of the mean adjacency matrix at Fourier frequencies $\pm k$ splits into a pair of eigenvalues. The largest eigenvalue and the average of each pair share the limiting Gaussian fluctuation of the average degree, while the rescaled gaps within pairs converge jointly to independent Rayleigh variables. When $m/n^{3/5}\to\rho>0$, the centered and rescaled leading eigenvalues and their Fourier-interpolated eigenvectors, taken up to sign, converge jointly in distribution to the leading eigenpairs of the periodic Schr\"odinger operator $\mathcal H_{\gamma_\rho}=\gamma_\rho\, d^2/dt^2+\sqrt{2}\xi$ on the unit circle, where $\xi$ is standard real white noise. This potential arises from edge randomness alone through degree fluctuations. The normalized leading eigenvalues of this family recover the Poisson limit as $\gamma_\rho\to0$ and the Gaussian and Rayleigh limits as $\gamma_\rho\to\infty$.
\end{abstract}

\setcounter{tocdepth}{2}
\tableofcontents

\section{Introduction}
\label{sec:introduction}

The localization--delocalization problem asks when the eigenfunctions of a disordered system concentrate in small spatial regions and when they extend across the system. In Anderson's tight-binding model, a particle hops between neighboring lattice sites with random site energies \cite{Anderson1958}. Random band matrices allow the range of the interactions to vary with the system size. In one dimension, the random hopping amplitudes between $n$ sites vanish beyond a distance $W$, called the bandwidth. As $W$ grows from a constant to order $n$, the number of possible neighbors of each site grows from a bounded number to order $n$. The question is how fast $W$ must grow for the eigenvectors to delocalize, and how the local eigenvalue statistics change at that scale.

For one-dimensional band matrices with mean-zero entries, the predicted localization length in the bulk is of order $W^2$, suggesting a transition at $W\asymp\sqrt n$ \cite{CasatiMolinariIzrailev1990,FyodorovMirlin1991}. In the regime $W^2\ll n$, Drogin proved exponential decay of bulk eigenfunction correlators on the scale $W^2$ for real symmetric block bands, under regularity assumptions on the entry distributions \cite{Drogin2025}. Fan and Zou proved bulk Poisson statistics for real Gaussian periodic block bands when $W^2\log n\ll n$ \cite{FanZou2026PoissonBand}. For $W\ge n^{1/2+\epsilon}$ with fixed $\epsilon>0$, Yau and Yin proved bulk delocalization and local eigenvalue universality for complex Gaussian block bands \cite{YauYin2025Delocalization}. Under the same bandwidth condition, Erd\H{o}s and Riabov proved these conclusions for real symmetric and complex Hermitian bands with more general variance profiles and entry distributions \cite{ErdosRiabov2025}. At the spectral edge, Sodin identified the larger scale $n^{5/6}$ for centered periodic band matrices with random signs or phases. For $W\gg n^{5/6}$, the rescaled edge eigenvalues converge to the Airy point process while for $1\ll W\ll n^{5/6}$, the rescaled edge counting measures have a deterministic limit \cite{Sodin2010}. Yang and Yin proved eigenvector delocalization up to the edge for centered one-dimensional complex Gaussian block bands at bandwidth $W=n^\alpha$ with $\alpha>5/6$ \cite{YangYin2025Edge}.

Band random matrices with a nonzero mean arise naturally as adjacency matrices of random graphs whose edges join nearby sites. They also describe quantum hopping along randomly retained bonds in models of quantum percolation \cite{shapir1982localization,Bordenave2015QuantumPercolation}. The question is whether random edge deletion can localize the leading eigenvectors even when the eigenvectors of the mean adjacency matrix extend across the system, and how the answer depends on the range of the edges. We study this question for a band random graph.

\begin{figure}[!htbp]
\centering
\includegraphics[width=\linewidth]{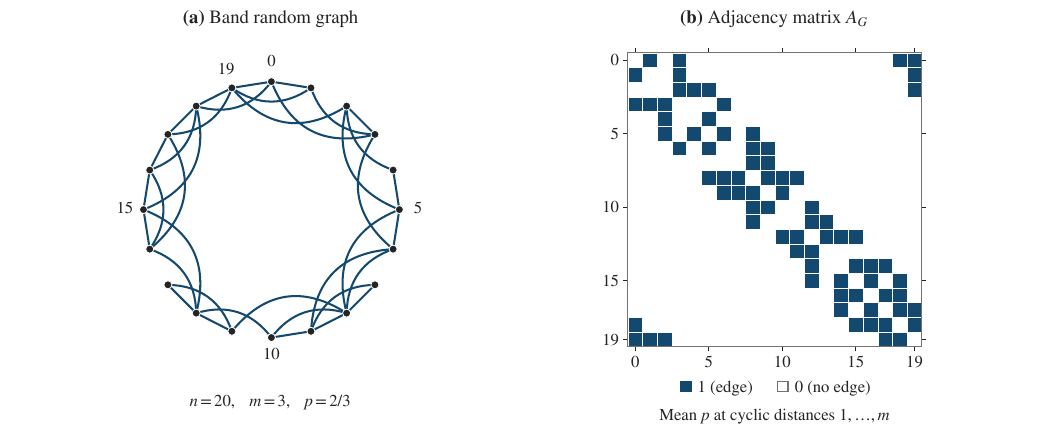}
\caption[A band random graph and its adjacency matrix]{A band random graph and its adjacency matrix. (a) The $n=20$ vertices are numbered clockwise from $0$. Each pair at cyclic distance $1$, $2$, or $3$ is joined independently with probability $p=2/3$, so the bandwidth is $m=3$. (b) A filled square at $(x,y)$ means that vertices $x$ and $y$ are joined in (a). The mean entry is $p$ wherever an edge is allowed and zero elsewhere. The band continues into the upper right and lower left corners because distance is measured around the cycle.}
\label{fig:cycle-and-matrix}
\end{figure}

Let $H=C_n^m$ be the graph on the $n$-cycle joining vertices whose cyclic distance lies between $1$ and $m$, where $1\le m<n/2$. We obtain a random subgraph $G=G(n,p,m)$ by retaining each edge of $H$ independently with fixed probability $p\in(0,1)$. Its adjacency matrix $A_G$ is a noncentered random band matrix of bandwidth $m$, with zero diagonal and mean $\mathbb E A_G=pA_H$, where $A_H$ is the adjacency matrix of $H$. Figure~\ref{fig:cycle-and-matrix} shows one such graph and the corresponding adjacency matrix. Throughout, $m\to\infty$ and $m=o(n)$.

We prove a localization--delocalization transition at $m\asymp n^{3/5}$ for the eigenvectors associated with any fixed number of the largest adjacency eigenvalues. For $\log^5 n\ll m\ll n^{3/5}$, the centered and rescaled leading eigenvalues have Poisson statistics, and the corresponding unit eigenvectors concentrate their squared mass on arcs containing $o(n)$ vertices. We determine the localization length to leading order and the limiting eigenvector and degree profiles. When $m/n^{3/5}\to\rho\in(0,\infty)$, the centered and rescaled leading eigenvalues, together with their Fourier-interpolated unit eigenvectors taken up to sign, converge jointly in distribution to the leading eigenpairs of a periodic Schr\"odinger operator with white-noise potential. For $n^{3/5}\ll m\ll n$, the leading eigenvectors delocalize, and the leading unit eigenvector, chosen positive on connected graphs, converges in probability in Euclidean norm to the unit constant vector.

The scale $n^{3/5}$ is suggested by the gaps between eigenvalues of $pA_H$. This matrix is invariant under cyclic shifts and has an orthonormal eigenbasis consisting of the Fourier vectors $f_k(x)=n^{-1/2}e^{2\pi ikx/n}$, where $x=0,\ldots,n-1$ labels the vertices and $k=0,\ldots,n-1$ labels the frequencies. The constant vector $f_0$ has the largest eigenvalue $2mp$. For each fixed positive frequency $k$ and all sufficiently large $n$, the real and imaginary parts of $f_k$ span a two-dimensional eigenspace of $pA_H$. The gap from its eigenvalue to $2mp$ is asymptotic to $(2\pi k)^2pm^3/(3n^2)$. Hence the eigenvalues at distinct fixed nonnegative frequencies are separated by gaps of order $m^3/n^2$. On the other hand, matrix elements $\langle f_k,Bf_q\rangle$ of $B=A_G-pA_H$ describe the random coupling between these Fourier eigenvectors. For fixed $k$ and $q$, they have mean zero and standard deviation of order $\sqrt{m/n}$. Comparing this fluctuation with the gaps between distinct eigenvalues of the mean adjacency matrix at fixed frequencies gives
$$
 \frac{m^3}{n^2}\asymp\sqrt{\frac mn},\qquad\text{or equivalently}\qquad m\asymp n^{3/5}.
$$
When $m\gg n^{3/5}$, these gaps are asymptotically larger than the standard deviation of the random coupling between fixed eigenspaces.

The same competition also predicts how far a localized eigenvector extends along the cycle. The largest eigenvalue of $A_G$ is the maximum of the Rayleigh quotient $\langle u,A_Gu\rangle$ over real unit vectors $u$. Writing $d_x=\deg_G(x)-2mp$ for the centered degree at vertex $x$ and $E(G)$ for the edge set of $G$, we have
$$
 \langle u,A_Gu\rangle
 =2mp+\sum_xd_xu(x)^2-\sum_{\{x,y\}\in E(G)}(u(x)-u(y))^2.
$$
If $d_x>d_y$, moving squared mass $\delta$ from $y$ to $x$ increases the degree term by $\delta(d_x-d_y)$, while the last term penalizes differences in $u$ across edges.

To compare the two effects, take $1\ll m\ll\ell\le n$ and fix a smooth real profile $\varphi$, supported in $(0,1)$, with $\int_0^1\varphi^2=1$. We sample it on an arc of $\ell$ vertices and normalize the resulting vector $u$, setting $u=0$ outside the arc. With $x$ measured from the start of the arc, we have $u(x)\approx\ell^{-1/2}\varphi(x/\ell)$. For an edge of length $h\le m$, the difference satisfies $u(x+h)-u(x) \approx \ell^{-1/2}(h/\ell)\varphi'(x/\ell)$, with vertex indices read modulo $n$. Summing its square over the vertices gives $(h^2/\ell^2)\int_0^1\varphi'(s)^2\,ds$ to leading order. Since $\sum_{h=1}^m h^2\sim m^3/3$, we obtain
$$
 2mp-\langle u,pA_Hu\rangle
 =p\sum_{h=1}^m\sum_x\bigl(u(x+h)-u(x)\bigr)^2
 \sim\frac{pm^3}{3\ell^2}\int_0^1\varphi'(s)^2\,ds .
$$
Each allowed edge $\{x,y\}$ enters the degree term through its centered indicator $A_G(x,y)-p$, with weight $u(x)^2+u(y)^2$. These indicators are independent for distinct edges and have variance $p(1-p)$. Since every vertex is incident to $2m$ allowed edges and $u(x)^4\approx\ell^{-2}\varphi(x/\ell)^4$ on the $\ell$ vertices of the arc,
$$
 \Var\left(\sum_x d_xu(x)^2\right)
 =p(1-p)\sum_{\{x,y\}\in E(H)}
       \bigl(u(x)^2+u(y)^2\bigr)^2
 \asymp m\sum_x u(x)^4
 \asymp\frac m\ell.
$$
The squared-difference term has smaller fluctuations: its weights $\bigl(u(x)-u(y)\bigr)^2$ are $O(m^2/\ell^3)$ on $O(m\ell)$ edges, so its standard deviation is $O((m/\ell)^{5/2})$. Balancing the degree fluctuation $\sqrt{m/\ell}$ with the expected loss $m^3/\ell^2$ gives $\ell\asymp m^{5/3}$, which reaches the circumference when $m\asymp n^{3/5}$.

This balance concerns a profile on a fixed arc. To maximize the Rayleigh quotient, we can also choose where to place it. When $\ell\ll n$, we can place copies of the profile on about $n/\ell$ arcs separated by more than $m$ vertices. No allowed edge meets two of these arcs, so their degree terms depend on disjoint sets of edge indicators and are independent. A Gaussian approximation for their upper tails predicts that the largest degree term has order $\sqrt{(m/\ell)\log(n/\ell)}$. Balancing this value with the expected loss gives $\ell^3\log(n/\ell)\asymp m^5$. This predicts the logarithmic factor $[\log(n/m^{5/3})]^{-1/3}$ in the localization length~\eqref{eq:subcritical-localization-length}.

The gaps from $2mp$ to the eigenvalues of $pA_H$ at fixed frequencies $k$ are asymptotically proportional to $k^2$, which explains why a second derivative appears in the limiting operator. Indeed, on the unit circle, $d^2/dt^2$ has eigenfunctions $e^{2\pi ikt}$ with eigenvalues $-(2\pi k)^2$. Multiplying these eigenvalues by $pm^3/(3n^2)$ gives the leading asymptotics of the eigenvalues of $pA_H-2mpI$ at fixed frequencies. The degree term in the Rayleigh quotient multiplies $u(x)^2$ by $d_x$, as a potential does in the quadratic form of a Schr\"odinger operator. Its limit is determined by the sums of centered degrees over arcs.

To see why this potential becomes white noise, place vertex $x$ at $x/n$ on the unit circle and fix finitely many disjoint arcs. In the sum of the degrees on one arc, an edge with both endpoints inside is counted twice, and an edge crossing the boundary is counted once. For an arc of fixed positive length, there are order $nm$ possible internal edges and only $O(m^2)$ boundary edges. The latter contribute a negligible fraction of the variance because $m/n\to0$, while the internal edges in different arcs are chosen independently. Standard real white noise is characterized by the following property: its integrals over disjoint arcs are independent centered Gaussian variables, and each integral has variance equal to the length of its arc. By the central limit theorem, the sums of $d_x$ over these arcs, divided by $2\sqrt{nmp(1-p)}$, converge jointly in distribution to these white-noise integrals. The potential is therefore produced entirely by the random choices of which edges are retained.

When $m/n^{3/5}\to\rho\in(0,\infty)$, we prove that the limiting operator is
$$
 \mathcal H_{\gamma_\rho}=\gamma_\rho\,\frac{d^2}{dt^2}+\sqrt2\,\xi,\qquad
 \gamma_\rho=\frac{p\rho^{5/2}}{3\sqrt{2p(1-p)}},
$$
with periodic boundary conditions on the unit circle, where $\xi$ is standard real white noise. We center the adjacency eigenvalues at $\nu_n=2mp+1-p$ and divide by $\alpha_n=\sqrt{2mp(1-p)/n}$. Any fixed number of the largest normalized eigenvalues converge jointly in distribution to the leading eigenvalues of $\mathcal H_{\gamma_\rho}$. For each associated unit eigenvector $u$, we extend the values $\sqrt n\,u(x)$ at the points $x/n$ to the unit circle by Fourier interpolation. Up to sign, the resulting functions converge jointly in distribution with the normalized eigenvalues to the corresponding unit eigenfunctions in $L^2$ of the circle (Theorem~\ref{thm:critical-stochastic-Hill-limit}).

The main difficulty is to justify this approximation at the scale of the leading eigenvalue spacings. The random part couples the leading eigenvectors of $pA_H$ to many Fourier eigenvectors with eigenvalues of $pA_H$ far below $2mp$. These weak couplings together shift the leading adjacency eigenvalues by $1-p$ to leading order. Most eigenvalues of $pA_H$ are small compared with $2mp$, so the corresponding gaps are approximately $2mp$. Each vertex has $2m$ possible incident edges, whose independent retention indicators have variance $p(1-p)$. Dividing their total variance by this approximate gap predicts the correction $2m\cdot p(1-p)/(2mp)=1-p$. For fixed $p$, this shift remains of order one while the critical fluctuation scale $\alpha_n$ tends to zero.

Eliminating the Fourier modes above a cutoff gives an exact correction matrix through the Schur complement. For $\log^5 n\ll m$ and $m=O(n^{3/5})$, we show that this matrix differs from $1-p$ times the identity on the remaining modes by an error negligible on the scale of the leading adjacency eigenvalue spacings. This requires control of its fluctuations and of the contribution from the eliminated modes just above the cutoff, whose gaps from $2mp$ are much smaller than $2mp$. Bounding these contributions through the norm of $B$ alone gives an error larger than the spacings. The same accuracy is needed to compare the leading adjacency eigenvectors with the corresponding continuum eigenfunctions (Section~\ref{subsec:ideas-schur}).

Below critical bandwidth, we measure distance in units of $m^{5/3}$ and compare the leading adjacency eigenpairs with those of a periodic white-noise Schr\"odinger operator on a circle whose circumference tends to infinity. For~\mbox{$\log^5 n\ll m\ll n^{3/5}$}, we prove Poisson statistics for any fixed number of the largest eigenvalues and show that each corresponding unit eigenvector concentrates its squared mass on an arc containing $o(n)$ vertices. We determine the localization length $\ell_n^{\mathrm{loc}}$ to leading order, including the constant in \eqref{eq:subcritical-localization-length}. Let $t$ denote displacement from a vertex maximizing the eigenvector modulus, measured in units of $\ell_n^{\mathrm{loc}}$. The modulus divided by its maximum then converges locally uniformly in probability to $1/\cosh t$ (Theorem~\ref{thm:subcritical-graph-Anderson-localization}).

We also determine the degree fluctuations near each localization center. Corollary~\ref{cor:subcritical-degree-profile} shows that, on the localization scale, the normalized signed sums of centered degrees along arcs from that center converge locally uniformly in probability to $2\tanh t$. The derivative of this limiting profile is $2/\cosh^2 t$, the potential for which $1/\cosh t$ is an eigenfunction of $d^2/dt^2+2/\cosh^2 t$ on $\mathbb R$, with eigenvalue one.

At critical bandwidth and for $n^{3/5}\ll m\ll n$, any fixed number of leading unit eigenvectors are delocalized: their squared mass on sets of $o(n)$ vertices tends to zero in probability, uniformly over such sets (Corollary~\ref{cor:critical-no-mass-small-sets} and Theorem~\ref{thm:supercritical-fixed-K-joint-limit}). Above the transition, the doubly degenerate eigenvalue of $pA_H$ at each fixed positive Fourier frequency $k$ splits into a pair of adjacency eigenvalues. After subtracting the corresponding eigenvalues of $pA_H$ and the shift $1-p$, the largest eigenvalue and the averages of these pairs have the same leading fluctuation, given by the average degree minus $2mp$. After rescaling, this common fluctuation has a Gaussian limit, while the rescaled gaps within different pairs converge jointly to independent Rayleigh variables. The gap in the pair at frequency $k$ is determined to leading order by the modulus of the Fourier coefficient of the centered degrees at frequency $2k$. After normalization, the real and imaginary parts of this coefficient converge to independent standard Gaussian variables, whose Euclidean norm has the Rayleigh distribution.

\begin{figure}[!htbp]
\centering
\includegraphics[width=\linewidth]{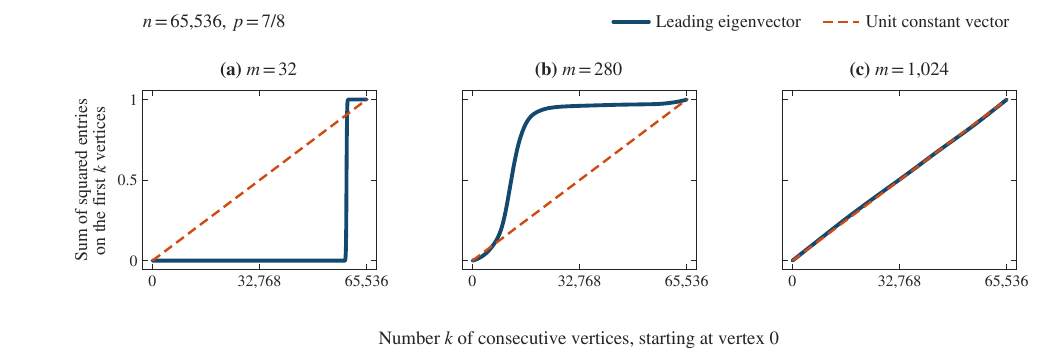}
\caption[The leading eigenvector on consecutive vertices of the cycle]{The leading eigenvector on consecutive vertices of a band random graph. Here $n=65{,}536$, so $n^{3/5}\simeq776$. Each pair of vertices at cyclic distance from $1$ to $m$ is joined independently with probability $p=7/8$. For the positive unit eigenvector $u_1$ of the largest adjacency eigenvalue, the solid curve gives $\sum_{x=0}^{k-1}|u_1(x)|^2$ on the arc from vertex $0$ through vertex $k-1$. The dashed line gives $k/n$, the same sum for the unit constant vector. In (a), at $m=32$, almost the entire rise occurs on a short arc near the end of the cycle ordering, illustrating the localized regime. In (b), at critical bandwidth ($m=280$), the rise extends over a wider arc. In (c), at $m=1{,}024$, the curve stays close to the diagonal, as predicted for the delocalized regime.}
\label{fig:cumulative-perron}
\end{figure}

In each of these bandwidth regimes, $G$ is connected with probability tending to one \cite{chakraborty2026bandrandom}. On this event, its leading unit eigenvector (Perron eigenvector) can be chosen to be positive. We show that its inner product with the unit constant vector tends in probability to zero below the critical bandwidth and to one above it. When $m/n^{3/5}\to\rho\in(0,\infty)$, this inner product converges in distribution to the integral of the positive unit eigenfunction of $\mathcal H_{\gamma_\rho}$, and this integral lies strictly between zero and one almost surely (Corollary~\ref{cor:perron-overlap-transition}). Figure~\ref{fig:cumulative-perron} shows how the squared entries of the leading eigenvector accumulate along the cycle. In (a), which illustrates the localized regime $m\ll n^{3/5}$, the sum rises abruptly over a short arc. At critical bandwidth ($m\asymp n^{3/5}$), the rise in (b) extends over a wider arc, but the curve still departs markedly from the diagonal. In (c), the curve closely follows the diagonal for the unit constant vector, as predicted for the delocalized regime $n^{3/5}\ll m\ll n$. The largest bandwidth used here is about $1.32\,n^{3/5}$.

The periodic Schr\"odinger operators $\mathcal H_\gamma=\gamma\,d^2/dt^2+\sqrt2\,\xi$, $\gamma>0$, also connect the eigenvalue statistics on either side of the localization--delocalization transition. As $\gamma\to0$, their centered and rescaled leading eigenvalues converge to the same Poisson process as the graph eigenvalues below critical bandwidth. As $\gamma\to\infty$, their eigenvalue fluctuations recover the Gaussian and Rayleigh limits proved above critical bandwidth.

\subsection{Notation}

Unless specified otherwise, limits are taken as $n\to\infty$. For positive sequences, $x_n\ll y_n$ means $x_n/y_n\to0$, $x_n\asymp y_n$ means that the ratio is bounded above and away from zero, and $x_n\sim y_n$ means $x_n/y_n\to1$. We write $\Longrightarrow$ for convergence in distribution and $\xrightarrow{\mathbb P}$ for convergence in probability. For a random element $X_n$ of a normed space and a deterministic sequence $y_n>0$, $X_n=O_{\mathbb P}(y_n)$ means that $\|X_n\|/y_n$ is tight, and $X_n=o_{\mathbb P}(y_n)$ means that $\|X_n\|/y_n\to0$ in probability.

We use the Euclidean norm for vectors on the graph and the $L^2$ norm with respect to Lebesgue measure for functions on a circle. Both are denoted by $\|\cdot\|_2$. Inner products are linear in the second argument, and distributional pairings are linear in the test function. For a sesquilinear form $\mathfrak a$ we write $\mathfrak a[u]=\mathfrak a[u,u]$. The operator norm is $\|\cdot\|_{\op}$ and the Hilbert--Schmidt norm is $\|\cdot\|_{\mathrm{HS}}$. In finite dimensions we also write $\|\cdot\|$ for the Euclidean norm of a vector or the operator norm of a matrix. For a Hermitian matrix $M$, we denote its eigenvalues in decreasing order, counting multiplicity, by $\lambda_j(M)$. The indicator $\mathbf1_S$ of a set $S$ also acts by multiplication on vectors and functions.

Table~\ref{tab:comparison-notation} in Appendix~\ref{app:scales} lists the notation for the three bandwidth regimes, including the centers and scales of the leading eigenvalues and the localization length.

\subsection{Model and main results}
\label{sec:main-results}

We fix $p\in(0,1)$ and an integer $1\le m=m(n)<n/2$. The vertices are labeled by $\mathbb Z_n=\mathbb Z/n\mathbb Z$, with cyclic distance $d_n(x,y)=\min\{|x-y|,n-|x-y|\}$ for representatives $0\le x,y<n$. The graph $H=C_n^m$ joins each pair of vertices at distance between $1$ and $m$, and we obtain $G=G(n,p,m)$ by retaining each edge of $H$ independently with probability $p$. The adjacency matrices $A_H$ and $A_G$ are real symmetric with zero diagonal, and $\mathbb E A_G=pA_H$. We denote the centered adjacency matrix by $B=A_G-pA_H$ and the centered degree at $x$ by $d_x=\deg_G(x)-2mp$.

The mean matrix $pA_H$ is diagonal in the orthonormal Fourier basis $f_k(x)=n^{-1/2}e^{2\pi ikx/n}$, $k\in\mathbb Z_n$. For $k\in\mathbb Z_n$ we write $|k|=d_n(k,0)$ for the cyclic distance from zero, and for $k\in\mathbb Z$ we use $|k|$ in its usual sense. Since $pA_H$ has nonnegative entries and each row sums to $2mp$, its largest eigenvalue is $2mp$, with unit eigenvector $f_0$. For $A_G$ we choose a measurable real orthonormal eigenbasis $(u_{j,n})_{j=1}^n$ in decreasing order of eigenvalue, and write $\Pi_{j,n}$ for the orthogonal projection onto the line spanned by $u_{j,n}$. On connected graphs we choose $u_{1,n}$ to be positive and call it the Perron eigenvector. Indeed, as shown in \cite{chakraborty2026bandrandom}, the graph is connected with probability tending to one in each of the bandwidth regimes we consider in this work.

\subsubsection{The operator limit at critical bandwidth}
\label{sec:critical-operator-result}

We write $\mathbb T=\mathbb R/\mathbb Z$ for the unit circle. Real white noise $\xi$ on $\mathbb T$ is the centered Gaussian random distribution with covariance
$$
 \mathbb E[\langle\xi,f\rangle\langle\xi,g\rangle]=\int_{\mathbb T}f(t)g(t)\,dt,
 \qquad f,g\in C^\infty(\mathbb T;\mathbb R).
$$
For $\gamma>0$ we define the periodic Schr\"odinger operator $\mathcal H_\gamma=\gamma\,d^2/dt^2+\sqrt2\,\xi$ through the quadratic form
$$
 -\gamma\|u'\|_2^2+\sqrt2\langle\xi,|u|^2\rangle,
 \qquad u\in H^1(\mathbb T).
$$
The potential term is a Sobolev pairing, since $\xi$ almost surely belongs to $H^{-1}(\mathbb T)$ and $|u|^2$ belongs to $H^1(\mathbb T)$. The form defines a self-adjoint operator bounded above with compact resolvent, as shown in Section~\ref{sec:periodic-stochastic-Hill-operator}. We list the eigenvalues $\Lambda_j(\gamma)$ in decreasing order and choose real unit eigenfunctions $\phi_j(\gamma)$, with $\phi_1(\gamma)$ positive. For each fixed $\gamma>0$ the eigenvalues are almost surely simple, and we write $\Pi_j(\gamma)$ for the orthogonal projection onto the line spanned by $\phi_j(\gamma)$.

We center the adjacency eigenvalues at $\nu_n$ and measure them in units of $\alpha_n$, using the normalized matrix
\begin{equation}
\label{eq:critical-alpha-nu-definition}
 \widetilde A_n=\frac{A_G-\nu_n I}{\alpha_n},\qquad
 \nu_n=2mp+1-p,\qquad
 \alpha_n=\sqrt{\frac{2mp(1-p)}{n}}.
\end{equation}
When $m\to\infty$ and $m=o(n)$, the gap from $2mp$ to the eigenvalue of $pA_H$ at a fixed nonzero frequency $k$ is asymptotic to $(2\pi k)^2pm^3/(3n^2)$. On the unit circle, $d^2/dt^2$ has eigenvalue $-(2\pi k)^2$ at that frequency. After division by $\alpha_n$, the leading term of the gap is $(2\pi k)^2\gamma_n$. When $m/n^{3/5}\to\rho\in(0,\infty)$, the coefficient $\gamma_n$ satisfies
$$
 \gamma_n=\frac{pm^3}{3n^2\alpha_n}
 \longrightarrow\gamma_\rho=\frac{p\rho^{5/2}}{3\sqrt{2p(1-p)}}.
$$

The limiting operator is $\mathcal H_{\gamma_\rho}=\gamma_\rho\,d^2/dt^2+\sqrt2\,\xi$. Under the same bandwidth assumption, for any fixed finite family of smooth real test functions $f$, we have the joint convergence
$$
 \frac{1}{n\alpha_n}\sum_{x\in\mathbb Z_n} d_x f(x/n)
 \Longrightarrow \sqrt2\langle\xi,f\rangle.
$$
To see this, let $f$ be any real linear combination of the test functions. Each edge $\{x,y\}\in E(H)$ contributes $B(x,y)(f(x/n)+f(y/n))/(n\alpha_n)$ to the normalized sum. These contributions are independent, centered and bounded in absolute value by $C_f/\sqrt{nm}$. Since $m/n\to0$, the difference $f(y/n)-f(x/n)$ tends to zero uniformly over the edges of $H$, so
$$
 \Var\left(\frac{1}{n\alpha_n}\sum_{x\in\mathbb Z_n}d_x f(x/n)\right)
 =\frac{1}{2nm}\sum_{\{x,y\}\in E(H)}\bigl(f(x/n)+f(y/n)\bigr)^2
 \longrightarrow 2\int_{\mathbb T}f(t)^2\,dt .
$$
The bound on the summands ensures the Lindeberg condition, so the Lindeberg--Feller theorem and the Cram\'er--Wold criterion give the joint convergence. For $f=1$, the variance is exactly two because each edge is counted at both endpoints, which explains the factor $\sqrt2$ in the potential.

To compare the graph eigenvectors with functions on $\mathbb T$, we place vertex $x$ at $x/n$ and extend vectors by Fourier interpolation. The isometry $\mathcal J_n\colon\mathbb C^n\to L^2(\mathbb T)$ is specified on the Fourier basis by
$$
 (\mathcal J_nf_k)(t)=e^{2\pi ikt},\qquad
 -\lfloor(n-1)/2\rfloor\le k\le\lfloor n/2\rfloor .
$$
Thus $(\mathcal J_nu)(x/n)=\sqrt n\,u(x)$ and $\mathcal J_nf_0=1$. When $n$ is even, the frequency $n/2$ has no conjugate partner in the chosen range, so the interpolation of a real vector can be complex. We therefore take the eigenvector limits in complex $L^2(\mathbb T)$, identifying a function $u$ with its negative by writing $[u]=\{u,-u\}$ and using the distance $\min_{\sigma\in\{-1,1\}}\|u-\sigma v\|_2$ between $[u]$ and $[v]$. The same isometry lets us regard a matrix $M$ on $\mathbb C^n$ as the operator $\mathcal J_nM\mathcal J_n^*$ on $L^2(\mathbb T)$, which acts as zero on the orthogonal complement of $\mathcal J_n(\mathbb C^n)$.

\begin{theorem}[Eigenpairs and resolvents at critical bandwidth]
\label{thm:critical-stochastic-Hill-limit}
If $m/n^{3/5}\to\rho\in(0,\infty)$, then for each fixed $r\ge1$, the $r$ largest eigenvalues of $A_G$ are simple with probability tending to one, and the normalized eigenvalues and interpolated eigenvectors converge jointly in distribution as
\begin{equation}
 \bigl(\lambda_j(\widetilde A_n),[\mathcal J_nu_{j,n}]\bigr)_{j=1}^r
 \Longrightarrow
 \bigl(\Lambda_j(\gamma_\rho),[\phi_j(\gamma_\rho)]\bigr)_{j=1}^r .
\end{equation}
With the positive choice of $u_{1,n}$ on connected graphs, $\mathcal J_nu_{1,n}\Longrightarrow\phi_1(\gamma_\rho)$ in $L^2(\mathbb T)$. The projections onto the lines spanned by the interpolated eigenvectors satisfy $\mathcal J_n\Pi_{j,n}\mathcal J_n^*\Longrightarrow\Pi_j(\gamma_\rho)$ for $1\le j\le r$.

For each nonreal $z$, the resolvents satisfy
\begin{equation}
 \mathcal J_n(\widetilde A_n-zI)^{-1}\mathcal J_n^*
 \Longrightarrow (\mathcal H_{\gamma_\rho}-zI)^{-1}.
\end{equation}
For each fixed bounded interval $\mathcal I$, the spectral projections onto $\mathcal I$ satisfy
\begin{equation}
 \mathcal J_n\mathbf1_{\mathcal I}(\widetilde A_n)\mathcal J_n^*
 \Longrightarrow \mathbf1_{\mathcal I}(\mathcal H_{\gamma_\rho}).
\end{equation}
The resolvents and projections converge in distribution in the operator norm on $L^2(\mathbb T)$, jointly with the eigenpair limits for each fixed $r$, any finite set of nonreal spectral parameters $z$, and any fixed bounded interval $\mathcal I$.
\end{theorem}

The eigenfunction limit also gives a bound on the mass on small vertex sets. A unit vector in the span of $f_{-K},\ldots,f_K$ has each coordinate bounded by $\sqrt{(2K+1)/n}$ by Cauchy--Schwarz, so the squared mass of the projection of $u_{j,n}$ onto these modes tends to zero uniformly over sets of $o(n)$ vertices. For fixed $K$, the squared norm of the remaining component converges in distribution to the squared norm of the corresponding Fourier tail of the limiting eigenfunction. This follows from continuity in $L^2(\mathbb T)$ and invariance under sign. The limiting squared norm tends to zero almost surely as $K\to\infty$.

\begin{corollary}[Mass on small vertex sets at critical bandwidth]
\label{cor:critical-no-mass-small-sets}
Under the assumptions of Theorem~\ref{thm:critical-stochastic-Hill-limit}, for every fixed $r\ge1$ and every sequence of nonnegative integers $q_n=o(n)$,
\begin{equation}
\label{eq:critical-no-mass-small-sets}
 \max_{1\le j\le r}\max_{\substack{S\subset\mathbb Z_n\\|S|\le q_n}}
 \sum_{x\in S}|u_{j,n}(x)|^2\xrightarrow{\mathbb P}0 .
\end{equation}
\end{corollary}

\subsubsection{Poisson statistics and localization below the critical bandwidth}

For $\log^5 n\ll m\ll n^{3/5}$, the coefficient $\gamma_n$ tends to zero. To keep the second derivative and the random potential on the same scale, we change the unit of distance. If one unit contains $\ell$ vertices, the quadratic expansion of the gaps from $2mp$ in the spectrum of $pA_H$ gives a leading coefficient $pm^3/(3\ell^2)$ for the second derivative in adjacency units. On an arc of $\ell$ vertices with $m\ll\ell\ll n$, the average centered degree has standard deviation asymptotic to $2\sqrt{mp(1-p)/\ell}$. Each interior edge contributes to both endpoint degrees, and only $O(m^2)$ edges have exactly one endpoint in the arc, compared with $m\ell(1+o(1))$ interior edges.

We choose $\ell_0$ by equating the leading derivative coefficient and the leading standard deviation, and take their common value $\varepsilon_0$ as the unit for differences between adjacency eigenvalues. This gives
\begin{equation}
\label{eq:subcritical-graph-intrinsic-scales}
 \ell_0=\left(\frac{pm^5}{36(1-p)}\right)^{1/3},\qquad
 \varepsilon_0=\left(\frac{48p(1-p)^2}{m}\right)^{1/3},\qquad
 L_n=\frac{n}{\ell_0}.
\end{equation}
The choice $\ell_0\asymp m^{5/3}$ satisfies $m\ll\ell_0\ll n$, and the circle in the coordinate $x/\ell_0$ has circumference $L_n\to\infty$. Dividing the centered adjacency eigenvalues by $\varepsilon_0$ puts the comparison operator in units in which the second derivative and standard white noise both have coefficient one.

For a circle of circumference $L>0$, we use the centering introduced by Dumaz and Labb\'e \cite{DumazLabbeLocalization2017} for the interval of length $L$. We denote by $a(L)$ the unique real solution of
\begin{equation}
\label{eq:subcritical-exact-centering}
 \sqrt{2\pi}\int_0^\infty v^{-1/2}e^{2a(L)v-v^3/6}\,dv=L .
\end{equation}
As $L\to\infty$, the leading approximation $(3\log L/8)^{2/3}$ differs from $a(L)$ by a term of order $a(L)^{-1/2}\log a(L)$, which exceeds the spacing of order $a(L)^{-1/2}$ between the largest continuum eigenvalues. We therefore use $a_n=a(L_n)$, which is positive for all sufficiently large $n$. Since these eigenvalues are of order $a_n$ on the circle of circumference $L_n$, we measure distances on that circle in units of $a_n^{-1/2}$, so that the coefficient of the second derivative becomes $a_n$. Returning to the graph, we obtain the center $b_n$ and the spacing scale $s_n$ for the largest adjacency eigenvalues and the localization length $\ell_n^{\mathrm{loc}}$ in vertices,
$$
 b_n=\nu_n+\varepsilon_0 a_n,\qquad
 s_n=\frac{\varepsilon_0}{4\sqrt{a_n}},\qquad
 \ell_n^{\mathrm{loc}}=\frac{\ell_0}{\sqrt{a_n}}.
$$

For each $j$, we denote by $x_{j,n}$ the smallest vertex index at which $|u_{j,n}|$ attains its maximum. We subtract each eigenvalue from $b_n$ so that the normalized values are ordered increasingly, and use a probability measure on the unit circle to describe where the eigenvector mass lies. Writing $\delta_y$ for the unit point mass at $y$, we set
\begin{equation}
 Y_{j,n}=\frac{b_n-\lambda_j(A_G)}{s_n},\qquad
 \mathsf M_{j,n}=\sum_{x\in\mathbb Z_n}|u_{j,n}(x)|^2\delta_{x/n}.
\end{equation}

\begin{theorem}[Poisson statistics and localization]
\label{thm:subcritical-graph-Anderson-localization}
If $\log^5 n\ll m\ll n^{3/5}$, then for every fixed $r\ge1$ the first $r$ eigenvalues of $A_G$ are simple with probability tending to one, and
\begin{equation}
\label{eq:subcritical-graph-joint-limit}
 \left(Y_{j,n},x_{j,n}/n,\mathsf M_{j,n}\right)_{j=1}^r
 \Longrightarrow
 \left(\zeta_j,\mathsf U_j,\delta_{\mathsf U_j}\right)_{j=1}^r ,
\end{equation}
where $\zeta_1<\zeta_2<\cdots$ are the ordered points of a Poisson point process on $\mathbb R$ with intensity $e^x\,dx$, and $\mathsf U_1,\ldots,\mathsf U_r$ are independent uniform points of $\mathbb T$ that are independent of the Poisson point process. The probability measures in this joint limit are equipped with the weak topology.

At distances of order $\ell_n^{\mathrm{loc}}$ from their maximizing vertices, the eigenvector moduli have a deterministic limiting profile. For each fixed $R>0$, with vertex indices read modulo $n$ and distances measured by $d_n$, the following limits hold
\begin{align}
\label{eq:subcritical-graph-local-profile}
 &\max_{1\le j\le r}\sup_{|t|\le R}
 \left|\sqrt{\ell_n^{\mathrm{loc}}}\,
 |u_{j,n}(x_{j,n}+\lfloor t\ell_n^{\mathrm{loc}}\rfloor)|
                -\frac{1}{\sqrt2\cosh t}\right|
 \xrightarrow{\mathbb P}0,\\
\label{eq:subcritical-graph-local-mass}
 &\max_{1\le j\le r}
 \left|\sum_{d_n(x,x_{j,n})\le R\ell_n^{\mathrm{loc}}}|u_{j,n}(x)|^2
                -\tanh R\right|\xrightarrow{\mathbb P}0 .
\end{align}
\end{theorem}

Substituting the leading asymptotic for $a_n$ into $\ell_n^{\mathrm{loc}}=\ell_0/\sqrt{a_n}$ gives the localization length in terms of $n$ and $m$
\begin{equation}
\label{eq:subcritical-localization-length}
 \ell_n^{\mathrm{loc}}\sim\left(\frac{p}{9(1-p)}\right)^{1/3}
 \frac{m^{5/3}}{[\log(n^{3/2}/m^{5/2})]^{1/3}}.
\end{equation}
Here $\ell_n^{\mathrm{loc}}\to\infty$ and $\ell_n^{\mathrm{loc}}/n\to0$. An arc of radius $\sqrt{n\ell_n^{\mathrm{loc}}}$ about $x_{j,n}$ thus contains $o(n)$ vertices and eventually contains the arc of radius $R\ell_n^{\mathrm{loc}}$ for every fixed $R>0$. By \eqref{eq:subcritical-graph-local-mass}, the squared mass of $u_{j,n}$ on this larger arc tends in probability to one, since $\tanh R\to1$ as $R\to\infty$. At the maximizing vertex, \eqref{eq:subcritical-graph-local-profile} gives $\ell_n^{\mathrm{loc}}\max_x|u_{j,n}(x)|^2\to1/2$ in probability. In particular, at displacement $t\ell_n^{\mathrm{loc}}$ from that vertex the modulus is asymptotic in probability to $1/\cosh t$ times its maximum, uniformly for bounded $t$.

Figures~\ref{fig:cumulative-perron}(a) and~\ref{fig:graph-and-operator}(a) illustrate the concentration on short arcs that characterizes the localized regime. In both simulations $m<(\log n)^5$, whereas the Poisson limit and the $1/\cosh$ profile in Theorem~\ref{thm:subcritical-graph-Anderson-localization} concern the range $(\log n)^5\ll m\ll n^{3/5}$.

The degree fluctuations around $x_{j,n}$ have a profile on the same length scale. We sum the centered degrees from $x_{j,n}$ to a displacement of $q_n(t)=\lfloor t\ell_n^{\mathrm{loc}}\rfloor$ vertices, with indices read modulo $n$ and the sign chosen according to the direction of the arc. In the coordinate measured from $x_{j,n}$ in units of the localization length, consecutive vertices are spaced by $1/\ell_n^{\mathrm{loc}}$. Each term in the sum is the centered degree in units of the eigenvalue displacement $b_n-\nu_n=\varepsilon_0a_n$, multiplied by this mesh size. The resulting cumulative degree fluctuation is
\begin{equation}
\label{eq:subcritical-cumulative-degrees}
 F_{j,n}(t)=\frac{1}{\varepsilon_0a_n\ell_n^{\mathrm{loc}}}
 \begin{cases}
  \displaystyle\sum_{k=1}^{q_n(t)}d_{x_{j,n}+k},&q_n(t)\ge0,\\[1ex]
  \displaystyle-\sum_{k=q_n(t)+1}^{0}d_{x_{j,n}+k},&q_n(t)<0 .
 \end{cases}
\end{equation}
\begin{corollary}[Degree profile around a localization center]
\label{cor:subcritical-degree-profile}
Under the hypotheses of Theorem~\ref{thm:subcritical-graph-Anderson-localization}, for each fixed $r\ge1$ and $R>0$,
\begin{equation}
\label{eq:subcritical-cumulative-degrees-limit}
 \max_{1\le j\le r}\sup_{|t|\le R}
 \big|F_{j,n}(t)-2\tanh t\big|\xrightarrow{\mathbb P}0 .
\end{equation}
Consequently, for each continuously differentiable compactly supported function $\chi$ on $\mathbb R$,
\begin{equation}
\label{eq:subcritical-degree-profile-limit}
 \max_{1\le j\le r}\left|
 \frac{1}{\varepsilon_0a_n\ell_n^{\mathrm{loc}}}
 \sum_{k\in\mathbb Z}d_{x_{j,n}+k}\,
          \chi\left(\frac{k}{\ell_n^{\mathrm{loc}}}\right)
 -2\int_{\mathbb R}\frac{\chi(t)}{\cosh^2 t}\,dt
 \right|\xrightarrow{\mathbb P}0 .
\end{equation}
\end{corollary}

The derivative of the limiting profile $2\tanh t$ in \eqref{eq:subcritical-cumulative-degrees-limit} is the function $2/\cosh^2 t$ that appears in the limit for weighted sums of centered degrees in \eqref{eq:subcritical-degree-profile-limit}. This same function plays the role of the potential in the Schr\"odinger equation for the limiting eigenvector profile. Indeed, when normalized to have maximum one, the profile $h(t)=1/\cosh t$ satisfies
\begin{equation}
\label{eq:subcritical-profile-equation}
 h''(t)+\frac{2}{\cosh^2 t}h(t)=h(t).
\end{equation}

\subsubsection{Delocalization above the critical bandwidth}

When $n^{3/5}\ll m\ll n$, the eigenvalues of $pA_H$ at distinct fixed nonnegative Fourier frequencies are separated by gaps of order $m^3/n^2$, larger than the fluctuation scale $\alpha_n$. At each fixed positive frequency $k$, the cosine and sine span the eigenspace of $pA_H$ corresponding to ranks $2k$ and $2k+1$ for all sufficiently large $n$. The two adjacency eigenvalues at those ranks fluctuate about the same center on the scale $\alpha_n$, and the projection onto the span of their eigenvectors converges in probability in operator norm to the projection onto the space spanned by the cosine and sine at frequency $k$.

We set $U_0=\operatorname{span}_{\mathbb R}\{f_0\}$. For $1\le k<n/2$ we define $U_k$ as the space with orthonormal basis $c_k=\sqrt2\operatorname{Re}f_k$ and $s_k=\sqrt2\operatorname{Im}f_k$, and denote the orthogonal projection onto $U_k$ by $\Pi_{U_k}$. The center for the eigenvalues associated with $U_k$ is the eigenvalue of $pA_H$ on that space plus $1-p$,
$$
 \mu_{k,n}=2p\sum_{h=1}^m\cos(2\pi kh/n)+1-p,\qquad 0\le k<n/2 .
$$
At $k=0$ this gives $\mu_{0,n}=\nu_n$, the center for the largest adjacency eigenvalue. For fixed $k\ne0$ we use the exact cosine sum because the quartic term in its expansion has order $m^5/n^4$, which is already of order $\alpha_n$ when $m\asymp n^{7/9}$.

\begin{theorem}[Eigenvalue pairs above critical bandwidth]
\label{thm:supercritical-fixed-K-joint-limit}
If $n^{3/5}\ll m\ll n$, then for every fixed $K\ge1$, the first $2K+1$ eigenvalues of $A_G$ are simple with probability tending to one, and the corresponding eigenvectors satisfy
\begin{equation}
 \|u_{1,n}-f_0\|_2\xrightarrow{\mathbb P}0,\qquad
 \max_{1\le k\le K}\|\Pi_{2k,n}+\Pi_{2k+1,n}-\Pi_{U_k}\|_{\op}
 \xrightarrow{\mathbb P}0 .
\end{equation}
For every sequence of nonnegative integers $q_n=o(n)$, the squared mass $\sum_{x\in S}|u_{j,n}(x)|^2$ tends to zero in probability uniformly over $1\le j\le 2K+1$ and vertex sets $S$ of size at most $q_n$.

Let $\bar d_n=n^{-1}\sum_{x\in\mathbb Z_n}d_x$ denote the average of the centered degrees $d_x=\deg_G(x)-2mp$. The largest adjacency eigenvalue and the average of each subsequent pair have the same leading fluctuation $\bar d_n$ about their respective centers, in the sense that
\begin{equation}
\label{eq:supercritical-pair-means}
 \begin{aligned}
 \lambda_1(A_G)-\nu_n-\bar d_n&=o_{\mathbb P}(\alpha_n),\\
 \max_{1\le k\le K}\left|
 \frac{\lambda_{2k}(A_G)+\lambda_{2k+1}(A_G)}2-\mu_{k,n}-\bar d_n
 \right|&=o_{\mathbb P}(\alpha_n).
 \end{aligned}
\end{equation}

To express the compressions of $\Pi_{2k,n}$ and $\Pi_{2k+1,n}$ in the cosine and sine basis of $U_k$, we use the isometry $\mathcal U_k\colon\mathbb R^2\to U_k$ given by
\begin{equation}
 \mathcal U_k(a,b)=a c_k+b s_k,\qquad (a,b)\in\mathbb R^2 .
\end{equation}
Let $Z_0$ be a standard real Gaussian random variable and let $\mathcal R_1,\ldots,\mathcal R_K$ have the standard Rayleigh distribution. For each $1\le k\le K$, let $P_k^+$ be the orthogonal projection onto a line chosen uniformly among the lines through the origin in $\mathbb R^2$, and let $P_k^-=I_2-P_k^+$ project onto the perpendicular line. We take $Z_0,\mathcal R_1,\ldots,\mathcal R_K$ and the $K$ chosen lines to be mutually independent.

Then the centered average degree divided by $\alpha_n$, the gaps within pairs divided by $2\alpha_n$ and the compressed eigenprojections have the joint limit
\begin{equation}
\label{eq:supercritical-gaps-and-eigenlines}
 \begin{aligned}
 &\left(\frac{\bar d_n}{\alpha_n},
   \left(\frac{\lambda_{2k}(A_G)-\lambda_{2k+1}(A_G)}{2\alpha_n},
     \mathcal U_k^*\Pi_{2k,n}\mathcal U_k,
     \mathcal U_k^*\Pi_{2k+1,n}\mathcal U_k\right)_{k=1}^K\right)\\
 &\hspace{2em}\Longrightarrow
   \left(\sqrt2 Z_0,(\mathcal R_k,P_k^+,P_k^-)_{k=1}^K\right),
 \end{aligned}
\end{equation}
where the space of $2\times2$ matrices carries the topology induced by the operator norm.
\end{theorem}

It follows from the limits for the pair averages and gaps that, after subtraction of $\mu_{k,n}$ and division by $\alpha_n$, the two eigenvalues in the $k$th pair converge jointly to $\sqrt2 Z_0+\mathcal R_k$ and $\sqrt2 Z_0-\mathcal R_k$. The largest eigenvalue, centered at $\nu_n$ and divided by $\alpha_n$, converges jointly with them to $\sqrt2 Z_0$.

At and below critical bandwidth, we construct the graph and the white noise on the same probability space and compare the leading adjacency eigenpairs with those of the periodic Schr\"odinger operator. The comparison takes place on the unit circle at critical bandwidth and on a circle of growing circumference below it.

For $n^{3/5}\ll m\ll n$, we center the adjacency eigenvalues at $\mu_{k,n}$ and the corresponding eigenvalues of $\mathcal H_\gamma$ at $-4\pi^2\gamma k^2$. At each fixed frequency $k\ge1$, we compress the two eigenprojections to the span of the normalized cosine and sine. Proposition~\ref{prop:large-curvature-stochastic-Hill-asymptotics} shows that, as $\gamma\to\infty$, the eigenvalue fluctuations and compressed eigenprojections of $\mathcal H_\gamma$ have the same joint limiting distribution as in Theorem~\ref{thm:supercritical-fixed-K-joint-limit}.

\begin{figure}[!htbp]
\centering
\includegraphics[width=\linewidth]{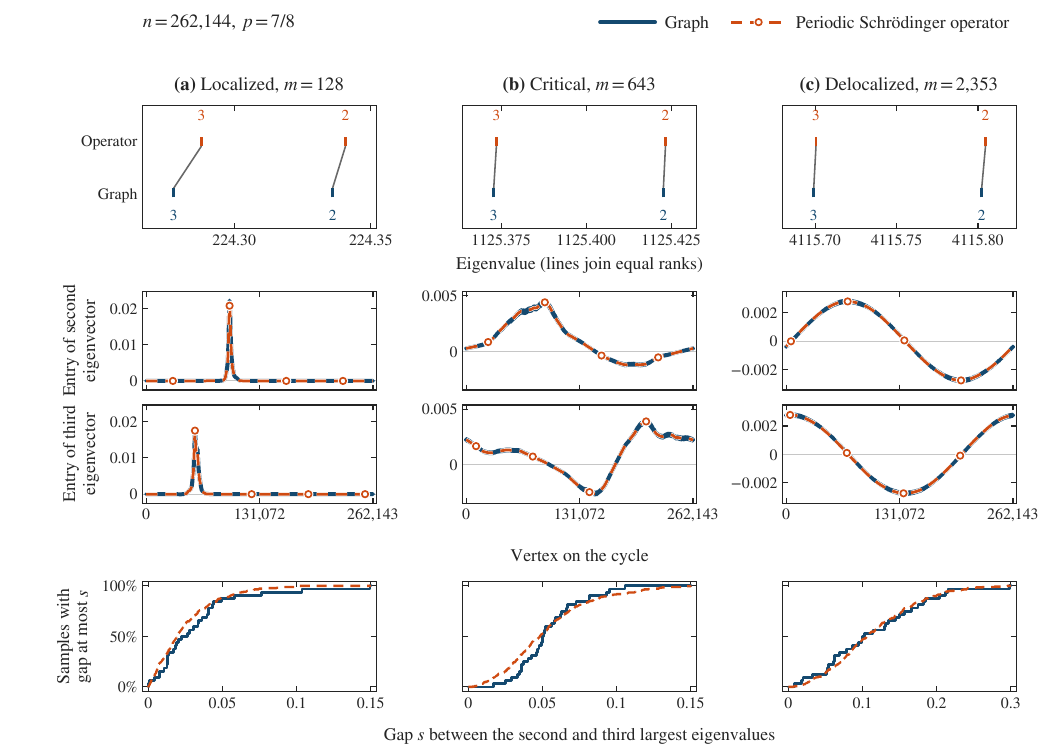}
\captionsetup{singlelinecheck=false}
\caption[The second and third graph and Schr\"odinger eigenpairs]{Second and third eigenpairs of a band random graph and a periodic Schr\"odinger operator. Here $n=262{,}144$ and $n^{3/5}\simeq1{,}783$. Each pair of vertices at cyclic distance from $1$ to $m$ is joined independently with probability $p=7/8$. To put both spectra on the same scale, we use the operator
\[
 (2mp+1-p)I+\frac{pm^3}{3n^2}\frac{d^2}{dt^2}
          +2\sqrt{\frac{mp(1-p)}{n}}\,\xi,
\]
on the unit circle, where $\xi$ is standard real white noise. In the upper three rows, the potential is sampled jointly with the retained edges of the graph. In the first row, segments join eigenvalues of equal rank, counted from the largest. The second and third rows give the entries $u_j(x)$ of the unit graph eigenvectors (solid) and $\phi_j(x/n)/\sqrt n$ for the unit eigenfunctions (dashed, with circles), for $j=2,3$. Their signs are chosen to give a nonnegative inner product. In (a), at $m=128$, both curves peak on the same short arc at each rank, illustrating the localized regime. At critical bandwidth ($m=643$), the two curves in (b) vary over wider arcs. In (c), at $m=2{,}353$, both curves at each rank closely follow the same sinusoid, illustrating the delocalized regime. The bottom row gives the fraction of $32$ graphs (solid) and $256$ independently sampled potentials (dashed) with gap at most $s$ between the second and third largest eigenvalues.}
\label{fig:graph-and-operator}
\end{figure}

Figure~\ref{fig:graph-and-operator} compares the second and third adjacency eigenpairs with those of the periodic Schr\"odinger operator. To sample the potential together with the graph, we count at each $x$ the retained edges to $x+1,\ldots,x+m$ modulo $n$. At successive bisections of the cycle we use the edge counts and auxiliary randomness to sample the integral of white noise over each arc. For disjoint arcs these integrals are independent normal random variables with mean zero and variance equal to the length of the corresponding arc on the unit circle.

Figure~\ref{fig:graph-and-operator}(a) illustrates the localized regime. The second and third graph eigenvectors concentrate on different short arcs. At each rank the continuum eigenfunction peaks on the same arc, although both graph eigenvalues lie below their continuum counterparts. At critical bandwidth, the graph and continuum profiles in (b) have their maxima and minima at similar positions. In (c), each graph eigenvector is close to a sinusoid with one period around the cycle, as predicted by Theorem~\ref{thm:supercritical-fixed-K-joint-limit} for the delocalized regime $m\gg n^{3/5}$. In (b) and (c) the eigenvalues of equal rank nearly coincide on the scales shown.

Theorem~\ref{thm:supercritical-fixed-K-joint-limit} and Proposition~\ref{prop:large-curvature-stochastic-Hill-asymptotics} show that the limiting eigendirections have the same joint distribution for the graph and the periodic operator. For the particular graph and potential sampled together in Figure~\ref{fig:graph-and-operator}(c), we also observe that the two sinusoids at each rank agree closely in phase.

We now turn to the leading eigenvector, whose overlap with the unit constant vector $f_0$ distinguishes the three bandwidth regimes. On a connected graph we choose $u_{1,n}$ to be positive, so that this overlap equals $n^{-1/2}\sum_{x\in\mathbb Z_n}u_{1,n}(x)$.

\begin{corollary}[Overlap with the constant vector]
\label{cor:perron-overlap-transition}
The overlap $\beta_n=|\langle u_{1,n},f_0\rangle|$ of the leading adjacency eigenvector with the unit constant vector satisfies
\begin{equation}
\label{eq:perron-overlap-transition}
 \begin{aligned}
 &\beta_n\xrightarrow{\mathbb P}0
 &&\text{if }\log^5 n\ll m\ll n^{3/5},\\
 &\beta_n\Longrightarrow\int_{\mathbb T}\phi_1(\gamma_\rho)(t)\,dt
 &&\text{if }m/n^{3/5}\to\rho\in(0,\infty),\\
 &\beta_n\xrightarrow{\mathbb P}1
 &&\text{if }n^{3/5}\ll m\ll n .
 \end{aligned}
\end{equation}
The integral of the positive unit eigenfunction $\phi_1(\gamma_\rho)$ lies strictly between zero and one almost surely.
\end{corollary}

\begin{proof}
Below critical bandwidth, Theorem~\ref{thm:subcritical-graph-Anderson-localization} gives an arc $S_n$ of $o(n)$ vertices on which the squared mass of $u_{1,n}$ tends to one in probability. Applying Cauchy--Schwarz to the overlap on the arc and its complement gives
$$
 \beta_n\le\sqrt{|S_n|/n}+\|\mathbf 1_{S_n^c}u_{1,n}\|_2\xrightarrow{\mathbb P}0 .
$$
At critical bandwidth, the isometry $\mathcal J_n$ sends $f_0$ to $1$, so Theorem~\ref{thm:critical-stochastic-Hill-limit} gives convergence in distribution of $\beta_n=|\langle\mathcal J_nu_{1,n},1\rangle|$ to the integral of $\phi_1(\gamma_\rho)$. This integral is positive, and equality with one in Cauchy--Schwarz would force the positive unit eigenfunction to be constant. Testing its eigenvalue equation against $\cos(2\pi t)$ would then give $\langle\xi,\cos(2\pi\,\cdot)\rangle=0$, which has probability zero because the pairing is Gaussian with variance $1/2$.

Above critical bandwidth, Theorem~\ref{thm:supercritical-fixed-K-joint-limit} gives convergence in probability of $u_{1,n}$ to $f_0$ in Euclidean norm, hence $\beta_n\to1$ in probability.
\end{proof}

On the event of connectivity, positivity gives $\|u_{1,n}-f_0\|_2^2=2(1-\beta_n)$. The distance therefore tends in probability to $\sqrt2$ below critical bandwidth and to zero above it, while at critical bandwidth it converges in distribution to $\|\phi_1(\gamma_\rho)-1\|_2$, which lies in $(0,\sqrt2)$ almost surely.

At critical bandwidth, Corollary~\ref{cor:critical-no-mass-small-sets} shows that for every sequence of nonnegative integers $q_n=o(n)$, the largest squared mass of $u_{1,n}$ on a set of at most $q_n$ vertices tends to zero in probability. This form of delocalization allows for a nonconstant profile on the scale of the whole cycle. Indeed, by Corollary~\ref{cor:perron-overlap-transition}, the overlap with the unit constant vector converges in distribution to a random variable that lies strictly between zero and one almost surely.

\begin{figure}[!htbp]
\centering
\includegraphics[width=\linewidth]{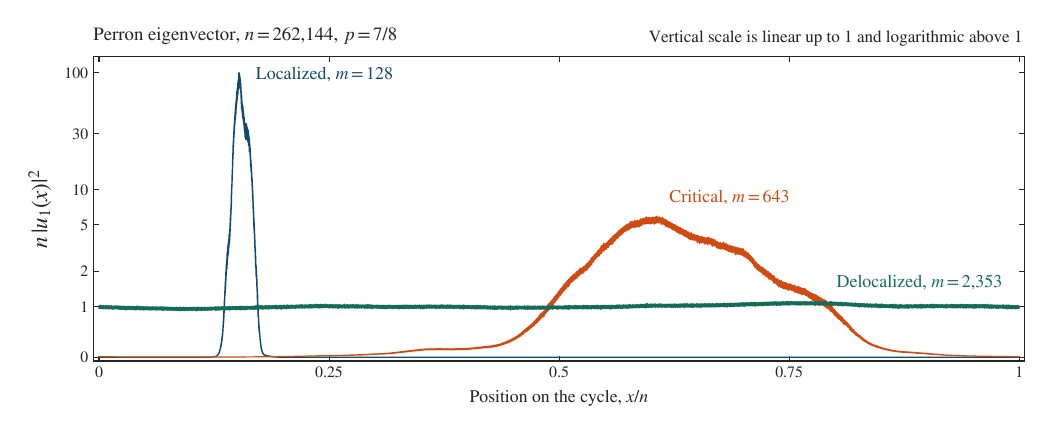}
\caption[Squared entries of the leading eigenvector at three bandwidths]{Squared entries of the leading eigenvector around the cycle. Here $n=262{,}144$, so $n^{3/5}\simeq1{,}783$. For each bandwidth $m$, pairs of vertices at cyclic distance from $1$ to $m$ are joined independently with probability $p=7/8$. Each curve gives $n|u_1(x)|^2$ at position $x/n$, where $u_1$ is the positive unit eigenvector of the largest adjacency eigenvalue. The unit constant vector has height $1$ in these coordinates. The narrow peak near $x/n=0.15$ at $m=128$ contains most of the squared norm, illustrating the localized regime. At critical bandwidth ($m=643$), the peak near $x/n=0.61$ is broader and lower. At $m=2{,}353$ the curve stays close to $1$ around the entire cycle, illustrating the approach to the unit constant vector in the delocalized regime. The vertical scale is linear up to $1$ and logarithmic above $1$.}
\label{fig:pointwise-perron}
\end{figure}

Figure~\ref{fig:pointwise-perron} plots the squared entries of the leading eigenvector for the three graphs in Figure~\ref{fig:graph-and-operator}. The concentration on a single short arc at $m=128$ illustrates the localized regime. At critical bandwidth ($m=643$), a much wider arc carries most of the squared norm. At $m=2{,}353$ the entries are nearly equal around the cycle, so the overlap with the unit constant vector is close to one, as predicted by Corollary~\ref{cor:perron-overlap-transition} for the delocalized regime.

\begin{remark}[The maximal-entropy walk]
For connected $G$, the maximal-entropy walk has transition probability $A_G(x,y)u_{1,n}(y)/(\lambda_1(A_G)u_{1,n}(x))$ from $x$ to $y$, and stationary mass $|u_{1,n}(x)|^2$ at $x$ \cite{Parry1964,BurdaDudaLuckWaclaw2010}. When $\log^5 n\ll m\ll n^{3/5}$, Theorem~\ref{thm:subcritical-graph-Anderson-localization} gives concentration of this stationary distribution on an arc of $o(n)$ vertices, with mass tending in probability to $\tanh R$ within cyclic distance $R\ell_n^{\mathrm{loc}}$ of $x_{1,n}$ for each fixed $R>0$. Under $x\mapsto x/n$ the stationary measure is $\mathsf M_{1,n}$ and converges in distribution, in the weak topology of probability measures, to unit mass at a uniformly distributed point of the circle. These limits hold conditional on connectivity, which has probability tending to one.
\end{remark}

\subsection{Outline of the proofs}
\label{sec:proof-overview}

In the Fourier eigenbasis of $pA_H$, only the centered matrix $B=A_G-pA_H$ couples different frequencies. In each regime we retain the Fourier modes up to a suitable cutoff. To eliminate the higher modes, we solve the eigenvector equation for their coefficients and substitute the solution into the equation for the retained modes. For $\log^5 n\ll m$ and $m=O(n^{3/5})$, the resulting Schur correction differs from $(1-p)$ times the identity on the retained frequencies by $O_{\mathbb P}(\sqrt{\log n/m})$ in operator norm.

At and below critical bandwidth, the gaps from $2mp$ to the eigenvalues of $pA_H$ at the retained frequencies are quadratic to leading order, giving the second derivative in the continuum operator. The centered degrees give the white-noise potential, while the rest of $B$ contributes at most a vanishing multiple of the squared derivative norm in the quadratic form. At critical bandwidth this comparison gives convergence of the resolvents to those of $\mathcal H_{\gamma_\rho}$ on the unit circle. Below critical bandwidth the circumference of the circle tends to infinity, and we need an error smaller than the gaps between consecutive leading eigenvalues.

Above critical bandwidth the eigenvalues of $pA_H$ at distinct fixed nonnegative frequencies are separated by gaps much larger than the scale $\alpha_n$ of a matrix element of $B$ between fixed Fourier modes. A second elimination reduces the equation for each pair of adjacency eigenvalues to the span of the corresponding modes at frequencies $k$ and $-k$.

\subsubsection{Eliminating the higher Fourier frequencies}
\label{subsec:ideas-schur}

We first consider bandwidths satisfying $\log^5 n\ll m$ and $m=O(n^{3/5})$, leaving the choice of Fourier cutoff above critical bandwidth to Section~\ref{subsec:ideas-above-critical}.

To resolve the leading eigenvalue spacings, the error in the Schur correction must be $o_{\mathbb P}(\alpha_n)$ at critical bandwidth and $o_{\mathbb P}(s_n)$ below it. We locate the eigenvalues by counting how many lie above $t_c=2mp+c$, which we call the trial energy. The estimates must hold uniformly for $c\in I_p=[(1-p)/2,2(1-p)]$, allowing us to vary $t_c$ around $\nu_n=2mp+1-p$.

We retain the frequencies $|k|\le M_n=\lfloor n/w\rfloor$, with shortest wavelength of order $w$. The gaps from $2mp$ in the spectrum of $pA_H$ are approximately quadratic in the retained frequencies when $w\gg m$. The smallest gap on the eliminated frequencies is of order $m^3/w^2$. We choose $w$ so that this gap dominates $\|B\|=O_{\mathbb P}(\sqrt{m\log n})$, making the block of $t_cI-A_G$ indexed by those frequencies invertible with probability tending to one. Together with $w\gg m$, this requires $m\ll w\ll m^{5/4}(\log n)^{-1/4}$. Within this range, the choice $w\asymp m^{6/5}$ balances the two fluctuation estimates in Lemma~\ref{lem:shared-schur-fluctuations}.

We write $P$ for the projection onto the retained frequencies and set $Q=I-P$. With probability tending to one, the gap bound makes $t_cI-QA_GQ$ positive on the range of $Q$ for all $c\in I_p$. Writing $R_Q(c)$ for its inverse there, we solve the equation at $t_c$ and substitute $Qu=R_Q(c)QBPu$ into the equation for $Pu$, whose matrix becomes
$$
 F(c)=PA_GP+\Sigma(c),\qquad \Sigma(c)=PBQ R_Q(c)QBP .
$$
By the Schur complement identity (Lemma~\ref{lem:prelim-schur-inertia}), the number of eigenvalues of $A_G$ above $t_c$ equals the number of eigenvalues of $F(c)$ above $t_c$ on the range of $P$.

We write $N_0(c)$ for the inverse of $t_cI-Q(pA_H)Q$ on the range of $Q$, extended by zero on the range of $P$, and put $\Sigma_0(c)=PBN_0(c)BP$. On all but a vanishing fraction of the eliminated frequencies, the gaps from $t_c$ are asymptotic to $2mp$. This suggests replacing $N_0(c)$ by $(2mp)^{-1}I$ inside $\mathbb E[BN_0(c)B]$. This gives $(2mp)^{-1}\mathbb E[B^2]=(1-p)I$. Indeed, independence and centering leave only the contribution from traversing an edge and returning along it, so each diagonal entry of $\mathbb E[B^2]$ is the sum of $2m$ edge variances $p(1-p)$. Lemma~\ref{lem:shared-schur-expectation} bounds the change in the expectation by $o(\sqrt{\log n/m})$ in operator norm, uniformly for $c\in I_p$. The same second-order shift occurs for dense Erd\H{o}s--R\'enyi graphs \cite{FurediKomlos1981}.

To bound the fluctuations of $\Sigma_0(c)$, we split the eliminated frequencies into two ranges. The first, $M_n<|k|\le n/(\pi m)$, contains only $O(n/m)$ frequencies. For the projection $P_{\mathrm{mid}}$ onto these frequencies, matrix Bernstein gives $\|P_{\mathrm{mid}}BP\|=O_{\mathbb P}(\sqrt{\log n})$ because the independent edge contributions have bounded variance parameter. On the remaining frequencies, where the gaps are of order $m$, the terms in $\Sigma_0(c)$ using the same edge twice form a sum of independent matrices after centering. We treat the terms using distinct edges by randomly splitting the edge set in two and conditioning on the indicators in one set, so that the other set contributes a sum of independent centered matrices (Lemma~\ref{lem:shared-schur-fluctuations}).

For a retained unit vector $v$, the resolvent identity gives the quadratic form of $\Sigma(c)-\Sigma_0(c)$ as $\langle N_0(c)QBv,QBQ R_Q(c)QBv\rangle$. Bounding the inverses and the factors of $B$ separately gives an estimate of order $m^{3/10}(\log n)^{3/2}$, which grows with $m$. The bound on $P_{\mathrm{mid}}BP$ gives $\|P_{\mathrm{mid}}N_0(c)QBv\|=o_{\mathbb P}(m^{-1/2})$. On the remaining frequencies, with projection $P_{\mathrm{hi}}=Q-P_{\mathrm{mid}}$, the reciprocal gaps are at most $C/m$, so $\|P_{\mathrm{hi}}N_0(c)QBv\|^2\le (C/m)\langle v,\Sigma_0(c)v\rangle=O_{\mathbb P}(m^{-1})$. Thus a bound on $\Sigma_0(c)$ already controls this part of $N_0(c)QBv$. The resolvent identity gives the same $O_{\mathbb P}(m^{-1/2})$ bound for $R_Q(c)QBv$ because $\|QBQ\|$ is small relative to the gap from $t_c$ to the spectrum of $pA_H$ on the range of $Q$.

The bounds for $N_0(c)QBv$ and $R_Q(c)QBv$, together with the bound on $\|B\|$, give $\|\Sigma(c)-\Sigma_0(c)\|=O_{\mathbb P}(\sqrt{\log n/m})$. The estimates on $\Sigma_0(c)$ give the same bound for $\Sigma(c)-(1-p)P$, uniformly over $I_p$ (Lemma~\ref{lem:shared-schur-replacement}). The error is $o_{\mathbb P}(\alpha_n)$ at critical bandwidth, and below it the ratio of the error scale to $s_n$ is $O((\log^5 n/m)^{1/6})$. This is the source of the hypothesis $m\gg\log^5 n$.

\subsubsection{The centered degrees and the white-noise potential}
\label{subsec:ideas-degrees}

For a vector $v$ supported on the retained Fourier frequencies, the contribution of a possible edge $\{x,y\}$ to $\langle v,Bv\rangle$ is its centered indicator $\mathbf 1_{\{\{x,y\}\in E(G)\}}-p$ times
$$
 2\operatorname{Re}(\overline{v(x)}v(y))
 =|v(x)|^2+|v(y)|^2-|v(y)-v(x)|^2.
$$
Summing the first two terms gives $\sum_xd_x|v(x)|^2$. The function $x\mapsto |v(x+h)-v(x)|^2$ has frequencies at most twice the cutoff for $v$, so the centered indicators of edges of length $h$ enter the sum of squared differences through their projection onto these frequencies. The projected value at each vertex is a weighted sum of independent indicators, with variance and largest summand both $O(m^{-6/5})$, as in an average over $m^{6/5}$ vertices. Bernstein's inequality bounds these values by $C\sqrt{\log n}/m^{3/5}$ simultaneously for all vertices and lengths with probability tending to one. Since $p\sum_{\{x,y\}\in E(H)}|v(y)-v(x)|^2=\langle v,(2mpI-pA_H)v\rangle$, the random weights change the quadratic form of $2mpI-pA_H$ by at most a relative $o(1)$.

To compare the degrees with white noise we use the units $\ell_0$ of length and $\varepsilon_0$ of energy from \eqref{eq:subcritical-graph-intrinsic-scales}. We assign each edge $\{x,x+h\}$ with $1\le h\le m$ to $x$ and order the indicators by their assigned vertices. The sum of centered degrees on an arc is twice the sum of the centered indicators assigned to it, up to contributions from edges crossing its endpoints. There are at most $O(m^2)$ such edges with independent bounded indicators, so Hoeffding's inequality bounds this discrepancy uniformly for arcs starting at a fixed vertex. The ordered indicators are independent bounded variables with a common distribution, so the Koml\'os--Major--Tusn\'ady theorem \cite{KomlosMajorTusnady1975} couples their partial sums to a Brownian motion. The normalization in the length and energy units makes the resulting Brownian motion standard on the interval of length $L=n/\ell_0$, with white noise $\xi_L$ on the corresponding circle.

For the Fourier interpolant $f$ of $v$, the graph degree term pairs $|f|^2$ with the jumps of the normalized cumulative degree sum, whereas the continuum term pairs it with white noise. Integration by parts bounds their difference by the uniform distance from the cumulative sum to the Brownian path, times a constant multiple of $\|f\|_2^2+\|f'\|_2^2$. The same uniform distance controls this difference for every $f$, so a single coupling gives the estimate simultaneously for all retained vectors.

In the units $\ell_0$ and $\varepsilon_0$, the quadratic approximation to the gaps from $2mp$ in the spectrum of $pA_H$ gives the term $-\|f'\|_2^2$. Together with the estimates for the centered degrees, the squared differences and the Schur correction, this yields Theorem~\ref{thm:shared-graph-continuum}. With probability tending to one, simultaneously for all retained vectors and all $c\in I_p$, the form of $(F(c)-\nu_nP)/\varepsilon_0$ at $v$ differs from $-\|f'\|_2^2+\langle\xi_L,|f|^2\rangle$ by at most $C(\delta_{0,n}\|f\|_2^2+\delta_{1,n}\|f'\|_2^2)$. The coefficients $\delta_{0,n}$ and $\delta_{1,n}$ in \eqref{eq:comparison-error-coefficients} both tend to zero, and we keep them separate because below critical bandwidth the squared derivative norm of a normalized leading eigenfunction is of order $a_n$.

\subsubsection{Resolvent convergence at critical bandwidth}
\label{subsec:ideas-critical}

When $m/n^{3/5}\to\rho\in(0,\infty)$, we make the comparison on the unit circle in energy units of $\alpha_n$. The second derivative then has coefficient $\gamma_n\to\gamma_\rho$, and we use the same potential $\sqrt2\,\xi$ for every $n$. At the highest retained frequencies the error proportional to $\|f'\|_2^2$ can grow even for unit vectors, which is why we compare inverses. We choose $E_\xi$ sufficiently large that the form of $E_\xi I-\mathcal H_{\gamma_\rho}$ is positive and controls $\|f\|_2^2+\|f'\|_2^2$. The uniform estimate at $c=1-p+\alpha_n E_\xi$ now bounds the error by a vanishing multiple of this positive form on the retained frequencies. This relative bound gives closeness of the inverses in operator norm (Lemma~\ref{lem:critical-inverse-comparison}).

Every fixed Fourier frequency is eventually retained, so Fourier truncation approximates each function in the norm of the positive continuum form. Compactness of the inclusion of its form domain into $L^2(\mathbb T)$ gives convergence of the approximating inverses in operator norm. On the graph side, the bounds on $R_Q(c)$ and $R_Q(c)QBP$ show that the blocks of the full rescaled inverse involving the eliminated frequencies tend to zero in norm. This proves convergence of the embedded graph inverse at $E_\xi$, and the resolvent identity gives convergence at nonreal spectral parameters. The spectral projections around each leading continuum eigenvalue then converge, and almost-sure simplicity gives the eigenvector limits up to sign.

\subsubsection{Localization on a circle of growing circumference}
\label{subsec:ideas-below-critical}

In the units $\ell_0$ of length and $\varepsilon_0$ of energy from \eqref{eq:subcritical-graph-intrinsic-scales}, the periodic operator acts on a circle of circumference $L_n=n/\ell_0\to\infty$. The centers of the leading interval eigenfunctions, divided by $L_n$, converge in distribution to uniform points, so the ends of the interval are far from these centers in units of the localization length with high probability \cite[Theorems~1 and~2]{DumazLabbeLocalization2017}. To quantify the effect of cutting the circle at a fixed point, we reverse the sign of the periodic operator and use the same Brownian path for the interval and the circle. Inclusion of the Dirichlet, periodic and Neumann form domains then brackets the periodic eigenvalues by the interval eigenvalues of the same rank. The Dirichlet and Neumann eigenvalues differ by $o_{\mathbb P}(a_n^{-1/2})$ at each fixed leading rank \cite[Theorem~4]{DumazLabbeLocalization2017}, so the Poisson limit for the eigenvalues holds on the circle as well.

The comparison with the graph uses only the retained Fourier frequencies, so we must also compare the periodic operator with the matrix of its quadratic form on those frequencies. The bound $O_{\mathbb P}(a_n)$ on the squared derivative norm of a leading unit eigenfunction leaves little of its squared norm above the cutoff. To compare eigenvalues at the scale of the spacings, we use the quadratic growth of the kinetic energy with frequency to control the coupling through the potential between the two frequency ranges. The resulting change in each leading eigenvalue is $o_{\mathbb P}(a_n^{-1/2})$ by Lemma~\ref{lem:subcritical-fourier-restriction}. In the comparison with the graph, we bound the error relative to the positive form obtained by subtracting the periodic operator from a real shift of order $a_n$. On the leading eigenvalues this yields an error bounded by a constant times $\delta_{0,n}+a_n\delta_{1,n}=o(a_n^{-1/2})$. Counting graph eigenvalues above two energies bracketing an eigenvalue of the restricted continuum operator, expressed in adjacency units, places the graph eigenvalue of the same rank between these energies.

An approximate eigenvector is close to the corresponding eigenspace when its residual in the eigenvalue equation is small compared with the gap to the other eigenvalues. We use this principle with the bound on the relative form error and the gaps between the leading eigenvalues, on the scale $a_n^{-1/2}$, to compare the graph and continuum eigenvectors in $L^2$ up to sign. The same separation of eigenvalues enters the variational comparison of the Dirichlet and periodic eigenfunctions. The first few Dirichlet eigenfunctions are admissible periodic test functions with a sum of energies within $o_{\mathbb P}(a_n^{-1/2})$ of the minimum for the sign-reversed operator. The energy excess is at least the gap at that rank times the sum of squared norms outside the corresponding periodic span. Since the excess is smaller than the gap, comparison at successive ranks identifies the individual eigenfunctions up to sign.

The $L^2$ comparison and the derivative bound give uniform closeness for the interpolated retained components by the one-dimensional Sobolev inequality. Together with the estimate for the eliminated components at the vertices, this bounds the difference between $\sqrt{\ell_0}|u_{j,n}(x)|$ and the modulus of the unit Dirichlet eigenfunction at $x/\ell_0$ by $o_{\mathbb P}(a_n^{1/4})$, uniformly in $x$. The Dirichlet eigenfunction peaks at height of order $a_n^{1/4}$, and its normalized modulus converges near that point to $1/\cosh t$ and decays exponentially away from it \cite[Theorem~2]{DumazLabbeLocalization2017}. The strict maximum of this profile and the uniform error place the maximizing graph vertex within $o_{\mathbb P}(\ell_n^{\mathrm{loc}})$ vertices of the Dirichlet center after multiplying the center's coordinate by $\ell_0$.

In the Dirichlet convention the Brownian path is $-W_{L_n}$, where $W_{L_n}$ approximates the normalized cumulative degree sums. Dumaz and Labb\'e show that its increments over displacements $t/\sqrt{a_n}$ from the Dirichlet center, divided by $\sqrt{a_n}$, converge locally uniformly to $-2\tanh t$ \cite[Theorem~2]{DumazLabbeLocalization2017}. The increments of $W_{L_n}$ thus have limit $2\tanh t$. Differentiating the limiting primitive gives the potential $2/\cosh^2 t$, for which $1/\cosh t$ solves the eigenvalue equation \eqref{eq:subcritical-profile-equation}. The uniform approximation of the cumulative degree sums by the Brownian path and the estimate of the maximizing vertex allow us to center the degree sums at that vertex.

\subsubsection{Splitting of the doubly degenerate eigenvalues above the critical bandwidth}
\label{subsec:ideas-above-critical}

When $n^{3/5}\ll m\ll n$, the Fourier modes at frequencies $\pm k$ for fixed $k>0$ span a two-dimensional eigenspace $U_k$ of $pA_H$. Its eigenvalue is separated from those at the other fixed nonnegative frequencies by gaps of order $m^3/n^2\asymp\alpha_n\gamma_n$, with $\gamma_n\to\infty$. Although the bound on $\|B\|$ can exceed these gaps, each Fourier matrix element of $B$ has second moment at most $2\alpha_n^2$. We estimate the couplings by summing these second moments with weights that decrease with frequency.

We first eliminate frequencies for which the eigenvalues of $pA_H$ lie below the trial energies by more than the bound on $\|B\|$. The cutoff keeps the retained frequencies in the range where the gaps from $2mp$ are quadratic to leading order. On the retained space we estimate the matrix of $B$ by multiplying its Fourier row and column of index $q$ by $(1+q^2)^{-\sigma/2}$. For $\sigma>1/2$, the squares of these weights are summable, so summing the second moments of the weighted entries bounds the Hilbert--Schmidt norm by $O_{\mathbb P}(\alpha_n)$. With the same weights, the difference between the correction from the first elimination and $1-p$ times the identity on the retained space has Hilbert--Schmidt norm $o_{\mathbb P}(\alpha_n)$ (Lemma~\ref{lem:supercritical-weighted-correction}).

We leave the equation on $U_k$ unweighted and apply the weights to its orthogonal complement in the retained space. On a Fourier mode of frequency $q$ in this complement, the gap from the eigenvalue of $pA_H$ on $U_k$ is comparable to $(m^3/n^2)|q^2-k^2|$. Taking $\sigma<1$ keeps $|q^2-k^2|/(1+q^2)^\sigma$ bounded away from zero for $|q|\ne k$, so these gaps still dominate the perturbation after weighting. The inverse of the weighted block thus has norm $O_{\mathbb P}((\alpha_n\gamma_n)^{-1})$. It is applied to couplings of order $\alpha_n$ on either side, so the correction on $U_k$ is $O_{\mathbb P}(\alpha_n/\gamma_n)=o_{\mathbb P}(\alpha_n)$. The eigenvalue count places one eigenvalue from the constant mode and two from each smaller positive frequency above the pair, which therefore occupies ranks $2k$ and $2k+1$. The same equations show that the corresponding unit eigenvectors have vanishing norm outside $U_k$ in probability, and at frequency zero the reduction to the constant mode gives convergence of the Perron eigenvector to the unit constant vector.

After centering at the eigenvalue of $pA_H$ on $U_k$ plus $1-p$, the fluctuations are thus given to leading order by the compression of $B$ to $U_k$. The sine and cosine at fixed $k$ vary by at most $O(m/n)$ of their amplitude across any edge. Summing variances in the squared-difference term of Section~\ref{subsec:ideas-degrees} gives an error $o_{\mathbb P}(\alpha_n)$, so we may use the compression of the centered degree matrix. The sum of the squares of the normalized sine and cosine is constant, so half the trace of the compression of the centered degree matrix is the centered average degree, which also gives the fluctuation at frequency zero. The sine and cosine coefficients at frequency $2k$ give the off-diagonal entry and half the difference of the diagonal entries. After division by $\alpha_n$, the central limit theorem gives independent centered real Gaussian limits for these quantities and the common scalar term, with variances $1$, $1$ and $2$, respectively. The gap divided by $2\alpha_n$ therefore converges in distribution to the Euclidean norm of two independent standard normal random variables, which has the Rayleigh distribution. The corresponding eigenvectors of the limiting matrix determine the two directions in $U_k$ up to sign.

\subsection{Relation to prior work}
\label{sec:relation-to-prior-work}

For $p=1/2$, the centered matrix $2B=2A_G-A_H$ has independent symmetric signs above the diagonal within the band and zero entries on the diagonal and outside the band. This is the real symmetric periodic ensemble for which Sodin proved convergence of the rescaled edge eigenvalues to the $\beta=1$ Airy point process when $m\gg n^{5/6}$ and a deterministic limit for the rescaled edge counting measures when $1\ll m\ll n^{5/6}$ \cite[Theorems~1.1 and~1.2]{Sodin2010}. When $m/n^{3/5}\to\rho\in(0,\infty)$, the counting-measure limit applies to $2B$, while Theorem~\ref{thm:critical-stochastic-Hill-limit} gives a periodic Schr\"odinger limit with white-noise potential for the leading eigenpairs of $A_G=B+A_H/2$. The norm estimate for $m\gg\log n$ in \cite[Theorem~1.3]{Sodin2010} and Weyl's inequality give $\lambda_1(A_G)=m+O_{\mathbb P}(\sqrt m)$, an error bound coarser than $\alpha_n$ by a factor of order $\sqrt n$.

For centered bands with unimodular entries, the mixing time of the walk defined by the variance profile gives criteria for Airy statistics \cite{LiuZou2024Edge,LiuZou2025EdgeUniversality}. The edge correlation measures converge at critical bandwidth for certain profiles on discrete tori and factorize below it for a class of one-dimensional profiles \cite{LiuZou2026EdgeII}. Yang and Yin proved eigenvector delocalization up to the edge for centered one-dimensional complex Gaussian block bands with $W\ge n^{5/6+\epsilon}$ and fixed $\epsilon>0$ \cite{YangYin2025Edge}. An edge transition also occurs in a model with a fixed number of Wigner blocks as the deterministic coupling between them is varied \cite{FanStoneYangYin2025BlockEdge}.

The opening discussion recalls results on localization and delocalization of eigenvectors and local eigenvalue statistics in the interior of the spectrum of centered one-dimensional band matrices. These results concern bandwidths on either side of the conjectured transition at $W\asymp\sqrt n$ \cite{CasatiMolinariIzrailev1990,FyodorovMirlin1991,Drogin2025,FanZou2026PoissonBand,YauYin2025Delocalization,ErdosRiabov2025}. Earlier results include localization bounds for bandwidths at most a sufficiently small power of $n$ and for Gaussian Wegner orbital models \cite{Schenker2009,PeledSchenkerShamisSodin2019,CipolloniPeledSchenkerShapiro2024}, Poisson statistics for certain fixed-width models \cite{BrodieHislop2022}, and universality for real symmetric bands with $W\ge n^{3/4+\epsilon}$ for fixed $\epsilon>0$ \cite{BourgadeYauYin2020}. The upper-edge localization length for the band random graph below critical bandwidth has order $m^{5/3}/(\log L_n)^{1/3}$, compared with the conjectured bulk length $W^2$ for centered bands.

F\"uredi and Koml\'os found the same centering correction $1-p$ for the largest adjacency eigenvalue of a dense Erd\H{o}s--R\'enyi graph with fixed edge probability $p$ \cite{FurediKomlos1981}. The mean adjacency matrix of the dense graph has a gap $pn$ below its largest eigenvalue, whereas at critical bandwidth the gaps between the largest eigenvalue of $pA_H$ and its eigenvalues at fixed nonzero Fourier frequencies are of order $\alpha_n$. Finite-rank deformations of centered periodic bands can produce outliers whose eigenvectors have nonvanishing overlap with eigenspaces of the perturbation \cite{Au2023BBPBand}. In Gaussian bands with a repeated perturbation eigenvalue above the outlier threshold, a finite Gaussian matrix can describe the fluctuations \cite{GengLiuZouOutliers}. Outlier results also extend to perturbations of rank $o(n)$ and generalized Wigner matrices with fixed-rank means \cite{Huang2018Mesoscopic,FanFanHanLv2022}. Above critical bandwidth, the eigenvalue of $pA_H$ at frequencies $\pm k$, for fixed $k\ge1$, is separated from the rest of the spectrum by gaps much larger than $\alpha_n$, and the compression of $B$ to this two-dimensional eigenspace determines the leading fluctuations of the corresponding pair of adjacency eigenvalues.

For one-dimensional chains with weak independent random potentials at the vertices, Kritchevski, Valk\'o, and Vir\'ag proved delocalization of eigenvectors and determined the limiting statistics of eigenvalues near a fixed energy in the interior of the spectrum \cite{Kritchevski2012scaling}. At the spectral edge, Schr\"odinger operators with white-noise potentials have also been studied in connection with weak disorder \cite{Halperin1965,CohenEconomouSoukoulis1985}. For a nearest-neighbor chain with site disorder of strength $n^{-3/2}$, Han showed that the rescaled edge eigenvalues converge to those of a white-noise Schr\"odinger operator with Dirichlet boundary conditions \cite[Theorem~1.8]{Han2023Edge}. The stochastic Airy operator for the tridiagonal $\beta$-Hermite and $\beta$-Laguerre models has white noise and a linear potential on the half-line \cite{RamirezRiderVirag2011}, and off-diagonal disorder can enter the white-noise term in tridiagonal semigroup limits \cite{GaudreauLamarre2020}. The operator for our graph is periodic, and its potential comes from degree fluctuations at fixed retention probability.

Classical localization results for random Schr\"odinger operators cover one-dimensional continuum disorder and lattice disorder at large disorder or in suitable energy ranges \cite{GoldsheidMolchanovPastur1977,FrohlichSpencer1983,AizenmanMolchanov1993}. For the white-noise operator on a growing interval, results on individual extreme eigenvalues \cite{McKean1994,Texier2000} were followed by the Poisson limit of Dumaz and Labb\'e in which the eigenvalues are marked by their localization centers \cite[Theorem~1]{DumazLabbeLocalization2017}. We use their comparison of Dirichlet and Neumann eigenvalues \cite[Theorem~4]{DumazLabbeLocalization2017} to pass from the interval to the circle, and their local eigenfunction and integrated potential profiles \cite[Theorem~2]{DumazLabbeLocalization2017} to obtain the profiles in Theorem~\ref{thm:subcritical-graph-Anderson-localization} and Corollary~\ref{cor:subcritical-degree-profile}. A marked Poisson limit also holds for lattice site potentials with doubly exponential upper tails \cite{BiskupKonig2016Edge}.

The eigenfunction profile $1/\cosh t$ and the potential profile proportional to $1/\cosh^2 t$ also arise in optimal-fluctuation calculations for Gaussian disorder and the associated sharp Gagliardo--Nirenberg problem \cite{HalperinLax1966,ZittartzLanger1966,HsuLabbe2023}, and for the stochastic Airy operator at high temperature \cite{DumazLabbeAiry2022}. For the white-noise operator on a growing interval, the extent of an eigenfunction varies with spectral energy \cite{DumazLabbeCrossover2024,DumazLabbeDelocalized2023}. For the band random graph below critical bandwidth, varying $m$ at fixed eigenvalue rank changes the circumference $L_n$ of the circle on which the comparison operator acts.

For sparse Erd\H{o}s--R\'enyi graphs of expected degree of order $\log n$ or smaller, the localized extreme nontrivial eigenpairs are associated with individual high-degree vertices and their neighborhoods \cite{BenaychGeorgesBordenaveKnowles2019,AltDucatezKnowles2021,AltDucatezKnowles2023,AltDucatezKnowles2024Localized}. In the band random graph below critical bandwidth the expected degree is much larger than $\log n$, and the excess degree summed over arcs around the maximizing vertex has a limiting profile on the scale $\ell_n^{\mathrm{loc}}$. Localization has also been studied numerically in a model with vertices sampled on the circle and edges determined by distance \cite{SchaeferDrossel2025}.

The identity $A_G=D_G-L_G$, with $D_G$ the degree matrix and $L_G$ the graph Laplacian, identifies the degrees as a potential \cite{KirschMuller2006,BurdaDudaLuckWaclaw2010}. Early work on quantum percolation treated site and bond disorder \cite{deGennesLaforeMillot1959,KirkpatrickEggarter1972,shapir1982localization}. In nearest-neighbor bond percolation on $\mathbb Z^d$, the upper adjacency edge corresponds to the bottom of the spectrum of $2dI-A$. For Bernoulli bond percolation on $\mathbb{Z}^d$ with $0<p<1$, the
integrated density of states of $2dI-A$ has a Lifshitz tail at its lower spectral edge~\cite{KirschMuller2006,MullerStollmann2007}. Bordenave studied bond percolation on finite graphs of bounded degree that locally approximate an infinite vertex-transitive graph \cite{Bordenave2015QuantumPercolation}. He assumed that, with positive probability, the adjacency spectral measure at the root of the infinite percolation graph has a nonzero absolutely continuous part. Under a quantitative bound on the number of vertices whose rooted neighborhoods differ from those of the infinite graph, he proved weak delocalization for a positive fraction of the adjacency eigenvectors of the finite percolation graph \cite[Theorem~9]{Bordenave2015QuantumPercolation}.

On a connected band random graph, the lazy walk has stationary mass proportional to the degree \cite{chakraborty2026bandrandom}, and the maximal-entropy walk has stationary mass $|u_{1,n}(x)|^2$ at $x$ \cite{Parry1964,BurdaDudaLuckWaclaw2010}. Localization of the latter measure was predicted on a ladder with randomly deleted rungs \cite{BurdaDudaLuckWaclaw2009}. For $\log^5 n\ll m\ll n^{3/5}$, the maximal-entropy stationary measure concentrates on an arc of $o(n)$ vertices, and the lazy walk's stationary masses are uniformly asymptotic to $1/n$ in probability.

\section{Preliminaries}
\label{sec:spectral-preliminaries}

The proofs in Sections~\ref{sec:shared-graph-continuum}--\ref{sec:supercritical-upper-edge} use two types of spectral gaps for $pA_H$. The gaps from $2mp$ control the inverse on the Fourier modes we eliminate, while the gaps between distinct eigenvalues near $2mp$ separate the pairs of adjacency eigenvalues above critical bandwidth. We then state the identities used to count eigenvalues and compare eigenspaces, and prove that $G$ is connected with probability tending to one in all three regimes.

\subsection{Eigenvalues of the cycle power}

We denote by $\vartheta_k(H)$ the eigenvalue of $A_H$ at frequency $k$ and by $D_k$ the gap from $2mp$ to the corresponding eigenvalue of $pA_H$. Applying $A_H$ to $f_k$ gives $(A_Hf_k)(x)=\sum_{h=1}^m[f_k(x+h)+f_k(x-h)]$, so
$$
 \vartheta_k(H)=2\sum_{h=1}^m\cos(2\pi kh/n),\qquad D_k=2mp-p\vartheta_k(H).
$$
For fixed $k\ne0$, expanding the cosines as $m\to\infty$ with $m=o(n)$ gives
\begin{equation}
\label{eq:introduction-opening-dispersion}
 D_k=p(2\pi k/n)^2\sum_{h=1}^m h^2+O_k(m^5/n^4)
    \sim \frac{4\pi^2p}{3}\frac{m^3k^2}{n^2}.
\end{equation}

The next term in the expansion determines when the error in the quadratic approximation to the center $\mu_{k,n}=2mp-D_k+1-p$ reaches the scale of the eigenvalue fluctuations above critical bandwidth. For fixed $k\ne0$, it gives
$$
 D_k=p(2\pi k/n)^2\sum_{h=1}^m h^2
 -\frac p{12}(2\pi k/n)^4\sum_{h=1}^m h^4+O_k(m^7/n^6).
$$
Since $\sum_{h=1}^m h^4\sim m^5/5$, the quartic term divided by $\alpha_n$ has magnitude of order $m^{9/2}/n^{7/2}$. Thus at $m\asymp n^{7/9}$ the quartic term contributes on the fluctuation scale.

At a trial energy $2mp+c$ with $c>0$, the inverse of $(2mp+c)I-pA_H$ on the modes to be eliminated has eigenvalues $(D_k+c)^{-1}$, so lower bounds on the gaps on these modes give an upper bound on its norm. The bound on $\sum_k|\vartheta_k(H)|$ controls the error when the reciprocals for the higher frequencies are replaced by $(2mp)^{-1}$ in the expected Schur correction.

\begin{lemma}[Gaps from $2m$ and sum of absolute eigenvalues]
\label{lem:top-eig-fourier-denominators}
If $m\to\infty$ and $m=o(n)$, then there are absolute constants $c,C>0$ such that, for all sufficiently large $n$,
\begin{align}
 c\frac{m^3|k|^2}{n^2}
 \le 2m-\vartheta_k(H)
 &\le C\frac{m^3|k|^2}{n^2}
 &&\left(1\le |k|\le\frac{n}{\pi m}\right),
 \label{eq:top-eig-low-gap}\\
 2m-\vartheta_k(H)&\ge cm
 &&\left(|k|>\frac{n}{\pi m}\right).
\end{align}
The eigenvalues of $A_H$ also satisfy
\begin{equation}
\label{eq:sum-theta-bound}
 \sum_{k\in\mathbb Z_n}|\vartheta_k(H)|\le C n\log m.
\end{equation}
\end{lemma}

\begin{proof}
We set $t=\pi|k|/n\in[0,\pi/2]$, so that $\vartheta_k(H)=2\sum_{h=1}^m\cos(2ht)$. The identity $1-\cos(2ht)=2\sin^2(ht)$ and the finite geometric sum give
$$
 2m-\vartheta_k(H)=4\sum_{h=1}^m\sin^2(ht),
 \qquad
 1+\vartheta_k(H)
 =\sum_{h=-m}^m e^{2iht}
 =\frac{\sin((2m+1)t)}{\sin t}\quad(t>0).
$$
For $0<t\le m^{-1}$, all the angles $ht$ lie in $[0,1]$, where $x/2\le\sin x\le x$. Hence
$$
 t^2\sum_{h=1}^m h^2
 \le 2m-\vartheta_k(H)
 \le 4t^2\sum_{h=1}^m h^2 .
$$
Since $\sum_{h=1}^m h^2=m(m+1)(2m+1)/6$, this gives \eqref{eq:top-eig-low-gap}. For $t>m^{-1}$, the inequalities $|\sin((2m+1)t)|\le1$ and $\sin t\ge2t/\pi$ imply
$$
 2m-\vartheta_k(H)
 \ge 2m+1-\frac{1}{\sin t}
 \ge 2m+1-\frac{\pi}{2t}
 \ge(2-\pi/2)m .
$$

For $k\ne0$, the geometric sum gives $|\vartheta_k(H)|\le 1+\pi/(2t)\le Cn/|k|$, while the cosine sum gives $|\vartheta_k(H)|\le2m$. We use the bound $2m$ up to cyclic distance $J=\lfloor n/m\rfloor$ and $Cn/|k|$ beyond it. There are at most two frequencies at each positive cyclic distance, so
$$
 \sum_{k\in\mathbb Z_n}|\vartheta_k(H)|
 \le 2m+4mJ+Cn\sum_{J<j\le\lfloor n/2\rfloor}\frac1j.
$$
For large $n$ we have $n/(2m)\le J\le n/m$. The harmonic sum is bounded by $\int_J^{n/2}dx/x=\log(n/(2J))\le\log m$. Together with $mJ\le n$ this proves \eqref{eq:sum-theta-bound}.
\end{proof}

Above critical bandwidth the centers $2mp-D_k+1-p$ and $2mp-D_q+1-p$ of the adjacency eigenvalues at different frequencies are separated by $|D_q-D_k|$. For adjacent frequencies this difference can be smaller than the errors in separate quadratic approximations to $D_q$ and $D_k$. We estimate it by integrating the derivative of the cosine sum between the two frequencies. Monotonicity at low frequencies and the lower bounds on the remaining gaps then identify the ranks of the eigenvalues of $pA_H$ near $2mp$.

\begin{lemma}[Ordering and separation of the largest eigenvalues of $pA_H$]
\label{lem:deterministic-gap-difference-wide-window}
Let $p\in(0,1)$ be fixed, and suppose $m\to\infty$ and $m=o(n)$. Then there is an absolute constant $c_*>0$ such that for $1\le k\le c_*n/m$,
\begin{equation}
\label{eq:top-sector-Dk-expansion}
 D_k=\frac{4\pi^2p}{3}\frac{m^3k^2}{n^2}
 \left[1+O\left(\frac1m+\frac{m^2k^2}{n^2}\right)\right].
\end{equation}
The gaps increase strictly for integers $0\le k\le c_*n/m$, and distinct integers $q,k$ in this range satisfy
\begin{equation}
\label{eq:D-two-point-comparison}
 |D_q-D_k|\asymp \frac{pm^3}{n^2}|q^2-k^2|.
\end{equation}
Both estimates are uniform in the indicated indices. For $k_*=\lfloor c_*n/m\rfloor$, every frequency with $|k|>k_*$ satisfies $D_k>D_{k_*}$ for all sufficiently large $n$. In particular, the top $2k_*+1$ eigenvalues of the mean matrix are
\begin{equation}
 \lambda_1(pA_H)=2mp,
 \qquad
 \lambda_{2k}(pA_H)=\lambda_{2k+1}(pA_H)=2mp-D_k
 \quad(1\le k\le k_*).
\end{equation}
\end{lemma}

\begin{proof}
We set $F(\theta)=2\sum_{h=1}^m\cos(h\theta)$ and $\theta_k=2\pi|k|/n$. Then $D_k=p(2m-F(\theta_k))$. For $0\le\theta\le m^{-1}$, Taylor's formula gives
$$
 2m-F(\theta)
 =\theta^2\sum_{h=1}^m h^2
   +O\left(\theta^4\sum_{h=1}^m h^4\right)
 =\frac{m^3\theta^2}{3}\bigl[1+O(m^{-1}+m^2\theta^2)\bigr].
$$
Here $\sum_{h=1}^m h^2=m^3/3+O(m^2)$ and $\sum_{h=1}^m h^4\le m^5$. We choose $c_*$ with $2\pi c_*\le1$, which ensures $\theta_k\le m^{-1}$ for $0\le k\le c_*n/m$. Substituting $\theta=\theta_k$ and multiplying by $p$ gives \eqref{eq:top-sector-Dk-expansion}.

To estimate the difference of two gaps, we apply $h\theta/2\le\sin(h\theta)\le h\theta$ to each term in the derivative of $F$. For $0<\theta\le m^{-1}$,
$$
 \theta\sum_{h=1}^m h^2
 \le -F'(\theta)=2\sum_{h=1}^m h\sin(h\theta)
 \le 2\theta\sum_{h=1}^m h^2 .
$$
Hence, for $0\le q<k\le c_*n/m$,
$$
 D_k-D_q
 =p\int_{\theta_q}^{\theta_k}(-F'(\theta))\,d\theta
 \asymp pm^3(\theta_k^2-\theta_q^2)
 \asymp\frac{pm^3}{n^2}(k^2-q^2).
$$
This gives strict increase of the gaps and, on interchanging the indices, the absolute-value bound in \eqref{eq:D-two-point-comparison}.

To identify the ranks of the eigenvalues $2mp-D_k$ for $1\le k\le k_*$, we show that every frequency with $|k|>k_*$ has a gap larger than $D_{k_*}$. Each $\sin(h\theta)$ is positive for $0<\theta<\pi/m$, so $-F'(\theta)>0$ on this interval. Hence $D_k>D_{k_*}$ for $k_*<|k|<n/(2m)$. For $|k|\ge n/(2m)$ we have $|k|>n/(\pi m)$, so Lemma~\ref{lem:top-eig-fourier-denominators} gives $D_k\ge cpm$. At $k_*$, \eqref{eq:top-eig-low-gap} gives
$$
 D_{k_*}\le Cp\frac{m^3k_*^2}{n^2}\le Cpc_*^2m.
$$
We decrease $c_*$ if necessary so that $Cc_*^2<c$. The only gap equal to zero is the gap of the constant mode. For each $1\le k\le k_*$, the frequencies $k$ and $-k$ both have gap $D_k$. Since $D_1<\cdots<D_{k_*}$ and every frequency with $|k|>k_*$ has gap greater than $D_{k_*}$, the eigenvalue $2mp-D_k$ has multiplicity two and occupies ranks $2k$ and $2k+1$.
\end{proof}

\subsection{Counting eigenvalues and comparing eigenspaces}

An eigenvalue of $A_G$ exceeds a real trial energy $t$ exactly when the corresponding eigenvalue of $tI-A_G$ is negative. When the block on the modes to be eliminated is positive definite, this count is the negative eigenvalue count of the Schur complement on the retained modes. At critical bandwidth we also use the formula for $(tI-A_G)^{-1}$ in terms of the inverses of the eliminated block and the Schur complement to compare the graph and continuum resolvents. Appendix~\ref{sec:appendix} contains the proofs of Lemmas~\ref{lem:prelim-schur-inertia}--\ref{lem:prelim-Borel-ordered-eigenbasis}.

\begin{lemma}[Schur complement and inertia]
\label{lem:prelim-schur-inertia}
Let $T$ be a Hermitian matrix with block form $T=\bigl(\begin{smallmatrix}A&C\\C^*&D\end{smallmatrix}\bigr)$ in an orthogonal decomposition, and suppose $D$ is invertible. Let $S=A-CD^{-1}C^*$ be the Schur complement of $D$ in $T$. Then the number of positive eigenvalues of $T$ is the sum of the numbers of positive eigenvalues of $S$ and $D$. The same holds for negative and zero eigenvalues, with multiplicities in each count. If $S$ is invertible, then $T$ is invertible and
\begin{equation}
\label{eq:prelim-schur-inverse}
 T^{-1}
 =\begin{pmatrix}I\\-D^{-1}C^*\end{pmatrix}S^{-1}
  \begin{pmatrix}I&-CD^{-1}\end{pmatrix}
  +\begin{pmatrix}0&0\\0&D^{-1}\end{pmatrix}.
\end{equation}
\end{lemma}
\begin{proof}
See Appendix~\ref{subsec:appendix-lem-prelim-schur-inertia}.
\end{proof}

Above critical bandwidth, the eigenvalue counts identify the two adjacency eigenvalues near $2mp-D_k+1-p$ at each fixed positive frequency $k$. The corresponding eigenvector equations bound the components of the two eigenvectors orthogonal to the mean eigenspace. The next identity turns these bounds into an operator norm estimate for the difference of the projections onto the span of the pair and the mean eigenspace.

\begin{lemma}[Equal-rank orthogonal projections]
\label{lem:equal-rank-projection-identity}
If $P$ and $\widehat P$ are orthogonal projections of equal finite rank, then
\begin{equation}
 \|P-\widehat P\|_{\op}
 =\|(I-P)\widehat P\|_{\op}
 =\|P(I-\widehat P)\|_{\op}.
\end{equation}
\end{lemma}
\begin{proof}
See Appendix \ref{subsec:appendix-lem-equal-rank-projection-identity}.
\end{proof}

The constant modulus of the Fourier basis gives a coordinate bound for vectors in a Fourier subspace. For $\mathcal I\subseteq\mathbb Z_n$, we write $P_{\mathcal I}$ for the orthogonal projection onto $\operatorname{span}\{f_k:k\in\mathcal I\}$, and $\mathbf e_x$ for the coordinate vector at $x$. Then
$$
 \|P_{\mathcal I}\mathbf e_x\|_2^2=\langle\mathbf e_x,P_{\mathcal I}\mathbf e_x\rangle
 =\sum_{k\in\mathcal I}|f_k(x)|^2=\frac{|\mathcal I|}{n}.
$$
For $v=P_{\mathcal I}v$, Cauchy--Schwarz gives $|v(x)|=|\langle P_{\mathcal I}\mathbf e_x,v\rangle|\le\|P_{\mathcal I}\mathbf e_x\|_2\|v\|_2$. Thus
\begin{equation}
\label{eq:deterministic-projection-row-norm}
 \|v\|_\infty\le\sqrt{|\mathcal I|/n}\,\|v\|_2
 \qquad (v\in\operatorname{Ran}P_{\mathcal I}).
\end{equation}
In particular, a unit vector supported on $|\mathcal I|$ Fourier modes has squared mass at most $|S||\mathcal I|/n$ on any vertex set $S$. We apply this estimate to the Fourier projection of an adjacency eigenvector and use the Euclidean norm of the remaining component to bound its contribution on $S$.

To discuss convergence of the individual adjacency eigenvectors, we choose the ordered eigenbasis as a measurable function of $A_G$, including at matrices with repeated eigenvalues.

\begin{lemma}[Measurable ordered eigenbasis]
\label{lem:prelim-Borel-ordered-eigenbasis}
An orthonormal eigenbasis of a real symmetric $n\times n$ matrix can be chosen as a Borel measurable function of the matrix, with vectors listed in decreasing eigenvalue order.
\end{lemma}
\begin{proof}
See Appendix~\ref{subsec:appendix-lem-prelim-Borel-ordered-eigenbasis}.
\end{proof}

We choose the sign of the first eigenvector so that its inner product with the unit constant vector $f_0$ is nonnegative, reversing the sign only when the inner product is negative. This choice is measurable and, on connected graphs, selects the strictly positive unit eigenvector by the Perron--Frobenius theorem. The condition $m/\log n\to\infty$ in the connectivity lemma holds in all three bandwidth regimes.

\begin{lemma}[Connectivity for fixed $p$]
\label{lem:perron-wideband-connectivity}
For fixed $p\in(0,1)$, if $m/\log n\to\infty$ then $G$ is connected with probability tending to one.
\end{lemma}
\begin{proof}
It suffices to join every consecutive pair of vertices on the cycle by a path in $G$. For the pair $0,1$, we use the paths $(0,y,1)$ with intermediate vertices $y\in\{1-m,\ldots,m\}\setminus\{0,1\}$. Each intermediate vertex is within cyclic distance $m$ of both endpoints, and these $2m-2$ vertices are distinct modulo $n$ because $2m<n$. The paths use disjoint pairs of edges, so the events that individual paths are present are independent, each with probability $p^2$. The probability that none of the paths is present is $(1-p^2)^{2m-2}$. The same bound holds for any consecutive pair by translation invariance. Taking the union over the $n$ pairs gives
$$
 \mathbb P(G\text{ is disconnected})
 \le n(1-p^2)^{2m-2}
 \le \exp\bigl(\log n-p^2(2m-2)\bigr)
 \longrightarrow0 .
$$
When $p$ varies with $n$, connectivity has a sharp threshold at $p=\log n/(2m)$ \cite[Theorem 3]{chakraborty2026bandrandom}.
\end{proof}

\section{The periodic Schr\"odinger operator with white-noise potential}
\label{sec:periodic-stochastic-Hill-operator}

The limit at critical bandwidth is a random operator on the unit circle. We construct it by first treating a deterministic potential in $H^{-1}$ and showing that its resolvent is compact and depends continuously on the potential. To recover individual eigenfunctions from the limiting spectral projections, we show that white noise makes the spectrum almost surely simple. At the largest eigenvalue, strict positivity fixes the sign of the eigenfunction.

The perturbation formula used to prove simplicity also gives the first-order splitting of the repeated eigenvalues of the periodic Laplacian when the coefficient of the second derivative tends to infinity. In the opposite limit, when this coefficient tends to zero, we change the spatial coordinate to make the coefficients of the second derivative and the white noise equal. The resulting circumference and energy scale are the ones used to describe localization below the critical bandwidth.

\subsection{Construction by quadratic forms}

Fukushima and Nakao studied the spectrum of the one-dimensional Schr\"odinger operator with white-noise potential \cite{FukushimaNakao1977}. With periodic boundary conditions, the distribution of the lowest eigenvalue and the lower-tail asymptotics of its density were obtained in \cite{CambroneroMcKean1999,CambroneroRamirezRider2006,CambroneroRamirezRider2006Erratum}. Here we use a form construction that keeps the dependence on the potential explicit. Kappeler and M\"ohr give estimates on periodic and Dirichlet eigenvalues with singular potentials \cite{KappelerMoehr2001}.

For $L>0$, we write
\begin{equation}
 \mathbb T_L=\mathbb R/(L\mathbb Z),\qquad \mathbb T=\mathbb T_1
\end{equation}
and equip this circle with Lebesgue measure on one period. Real white noise $\xi_L$ on $\mathbb T_L$ is a centered Gaussian random distribution with covariance
\begin{equation}
 \mathbb E[\langle\xi_L,f\rangle\langle\xi_L,g\rangle]
 =\int_{\mathbb T_L} f(x)g(x)\,dx
 \qquad(f,g\in C^\infty(\mathbb T_L;\mathbb R)).
\end{equation}
We write $\xi=\xi_1$ on the unit circle. With the distributional pairing linear in the test function and the $L^2$ inner product linear in its second argument, we use the Fourier basis
\begin{equation}
 e_k^{(L)}(x)=L^{-1/2}e^{2\pi ikx/L},\qquad k\in\mathbb Z,
\end{equation}
and the Fourier coefficients of a distribution $q$ are
\begin{equation}
 \widehat q_L(k)=\langle q,e_{-k}^{(L)}\rangle.
\end{equation}
Writing $e_k=e_k^{(1)}$ on the unit circle, we use the dual Sobolev norm
$$
 \|q\|_{H^{-1}(\mathbb T_L)}^2
 =\sum_{k\in\mathbb Z}\frac{|\widehat q_L(k)|^2}{1+(2\pi k/L)^2}.
$$
Complex linearity of the pairing and the covariance on real functions give
$$
 \mathbb E|\widehat\xi_L(k)|^2
 =\|\operatorname{Re}e_{-k}^{(L)}\|_2^2+\|\operatorname{Im}e_{-k}^{(L)}\|_2^2=1.
$$
Summing the nonnegative terms yields
$$
 \mathbb E\|\xi_L\|_{H^{-1}}^2
 =\sum_{k\in\mathbb Z}
    \frac{\mathbb E|\widehat\xi_L(k)|^2}{1+(2\pi k/L)^2}
 <\infty.
$$
In particular, $\xi_L$ belongs to $H^{-1}(\mathbb T_L)$ almost surely, so it suffices to construct the operator for deterministic potentials in this space.

For $\gamma>0$ and real $q\in H^{-1}(\mathbb T_L)$, we define the form
$$
 \mathfrak h_{\gamma,q}[u,v]
 =-\gamma\int_{\mathbb T_L}\overline{u'}v'\,dx
   +\langle q,\overline u v\rangle,
 \qquad u,v\in H^1(\mathbb T_L).
$$
To define the potential term by Sobolev duality, we bound the product $\overline u v$ in $H^1(\mathbb T_L)$. Choosing $x_0$ with $|u(x_0)|^2\le L^{-1}\|u\|_2^2$ and integrating the derivative of $|u|^2$ from $x_0$ gives
$$
 \|u\|_\infty^2
 \le L^{-1}\|u\|_2^2+\int_{\mathbb T_L}2|u||u'|
 \le L^{-1}\|u\|_2^2+2\|u\|_2\|u'\|_2 .
$$
The product rule gives
$$
 \|\overline uv\|_2\le\|u\|_\infty\|v\|_2,\qquad
 \|(\overline uv)'\|_2
 \le\|u'\|_2\|v\|_\infty+\|u\|_\infty\|v'\|_2 .
$$
These bounds give $\overline uv\in H^1$ and, by duality,
$$
 |\langle q,\overline uv\rangle|
 \le\|q\|_{H^{-1}}\|\overline uv\|_{H^1}
 \le C_L\|q\|_{H^{-1}}\|u\|_{H^1}\|v\|_{H^1}.
$$

To obtain coercivity of the shifted form $E\|u\|_2^2-\mathfrak h_{\gamma,q}[u,u]$, we bound the potential term by a multiple of $\|u\|_2^2$ plus a multiple of $\|u'\|_2^2$ with coefficient strictly smaller than $\gamma$. We obtain this bound by integrating by parts against a primitive of the mean-zero part of $q$. We set $q_0=L^{-1}\langle q,1\rangle$ and define $\beta_q$ by $\widehat{\beta_q}_L(0)=0$ and $\widehat{\beta_q}_L(k)=\widehat q_L(k)/(2\pi ik/L)$ for $k\ne0$. We then have $q=q_0+\beta_q'$, and Parseval's identity gives
$$
 \|\beta_q\|_2^2=\sum_{k\ne0}\frac{|\widehat q_L(k)|^2}{(2\pi k/L)^2}
 \le \bigl(1+(L/2\pi)^2\bigr)\|q\|_{H^{-1}}^2.
$$
Since $q_0=L^{-1/2}\widehat q_L(0)$, integration by parts gives
$$
 \begin{aligned}
 \langle q,|u|^2\rangle&=q_0\|u\|_2^2-\int_{\mathbb T_L}\beta_q(|u|^2)',\\
 |\langle q,|u|^2\rangle|
 &\le |q_0|\|u\|_2^2+2\|\beta_q\|_2\|u\|_\infty\|u'\|_2\\
 &\le C_L\|q\|_{H^{-1}}
 \bigl(\|u\|_2^2+\|u\|_2\|u'\|_2
       +\|u\|_2^{1/2}\|u'\|_2^{3/2}\bigr).
 \end{aligned}
$$
Applying Young's inequality to the two terms containing $\|u'\|_2$, with exponents $(2,2)$ and $(4/3,4)$, respectively, gives
$$
 \begin{aligned}
 C_L\|q\|_{H^{-1}}\|u\|_2\|u'\|_2
 &\le\tfrac{\eta}{2}\|u'\|_2^2+C_L'\eta^{-1}\|q\|_{H^{-1}}^2\|u\|_2^2,\\
 C_L\|q\|_{H^{-1}}\|u\|_2^{1/2}\|u'\|_2^{3/2}
 &\le\tfrac{\eta}{2}\|u'\|_2^2+C_L'\eta^{-3}\|q\|_{H^{-1}}^4\|u\|_2^2.
 \end{aligned}
$$
Consequently, for each $\eta>0$,
\begin{equation}
\label{eq:critical-Hill-infinitesimal-bound}
 |\langle q,|u|^2\rangle|
 \le \eta\|u'\|_2^2+C_{\eta,L,q}\|u\|_2^2.
\end{equation}
Here $C_{\eta,L,q}\le C_L'(\|q\|_{H^{-1}}+\eta^{-1}\|q\|_{H^{-1}}^2+\eta^{-3}\|q\|_{H^{-1}}^4)$, with $C_L'$ depending only on $L$. For fixed $\eta$ and $L$ this bound is uniform on bounded sets of potentials in $H^{-1}$.

\begin{definition}
Let $\mathcal H_\gamma(q)$ denote the self-adjoint operator associated with $\mathfrak h_{\gamma,q}$. The next lemma establishes its existence. On the unit circle, $\mathcal H_\gamma$ denotes the operator with form
\begin{equation}
 \mathfrak h_\gamma=\mathfrak h_{\gamma,\sqrt2\,\xi}.
\end{equation}
We use $\mathcal H_\gamma$ to describe the largest adjacency eigenvalues. Spatial dilation will relate its largest eigenvalues to the lowest eigenvalues of the following Schr\"odinger operator. On $\mathbb T_L$, let $\mathcal A_L$ denote the operator with form
\begin{equation}
 \mathfrak a_L[u,v]=
 \int_{\mathbb T_L}\overline{u'}v'\,dx
 +\langle\xi_L,\overline u v\rangle,
 \qquad u,v\in H^1(\mathbb T_L).
\end{equation}
Their formal expressions are
\begin{equation}
 \mathcal H_\gamma=\gamma\frac{d^2}{dt^2}+\sqrt2\,\xi,
 \qquad
 \mathcal A_L=-\frac{d^2}{dx^2}+\xi_L
\end{equation}
with periodic boundary conditions.
\end{definition}

Taking $\eta=\gamma/2$ in \eqref{eq:critical-Hill-infinitesimal-bound} gives a real shift $E$ at which the resolvent maps $L^2$ boundedly into $H^1$, and the compact inclusion $H^1\hookrightarrow L^2$ then yields a discrete spectrum.

\begin{lemma}[Closed forms and compact resolvents]
For every $\gamma,L>0$ and real $q\in H^{-1}(\mathbb T_L)$, $\mathfrak h_{\gamma,q}$ is closed and bounded above and $\mathcal H_\gamma(q)$ has compact resolvent. In particular, for fixed $\gamma,L>0$, almost surely $\mathcal H_\gamma$ is bounded above and $\mathcal A_L$ is bounded below, with compact resolvent in both cases. List the eigenvalues $\Lambda_j(\gamma)$ in decreasing order and the eigenvalues $\mu_j(L)$ in increasing order, counting multiplicities. As $j\to\infty$, $\Lambda_j(\gamma)\to-\infty$ and $\mu_j(L)\to+\infty$.
\end{lemma}

\begin{proof}
For $E\ge1+C_{\gamma/2,L,q}$, we write $t_E[u,v]=E\langle u,v\rangle-\mathfrak h_{\gamma,q}[u,v]$. By \eqref{eq:critical-Hill-infinitesimal-bound} and the product estimate,
$$
 \|u\|_2^2+\tfrac{\gamma}{2}\|u'\|_2^2
 \le t_E[u,u]\le C_{E,\gamma,L,q}\|u\|_{H^1}^2.
$$
The norm $t_E[u,u]^{1/2}$ is equivalent to the $H^1$ norm, so $t_E$ is closed and $\mathfrak h_{\gamma,q}$ is closed and bounded above. By Kato's representation theorem \cite[Chapter~VI, Section~2.1, Theorems~2.1 and~2.6]{Kato1995}, the self-adjoint operator $T_E$ associated with $t_E$ satisfies $T_E\ge I$, and $\mathcal H_\gamma(q)=EI-T_E$. For $f\in L^2$, the vector $u=T_E^{-1}f$ solves $t_E[v,u]=\langle v,f\rangle$ for every $v\in H^1$. Taking $v=u$ gives
$$
 \min\{1,\gamma/2\}\|u\|_{H^1}^2
 \le t_E[u,u]=|\langle u,f\rangle|
 \le \|u\|_{H^1}\|f\|_2 .
$$
Thus $\|T_E^{-1}f\|_{H^1}\le \min\{1,\gamma/2\}^{-1}\|f\|_2$. To prove compactness, we write $P_N$ for the orthogonal projection onto the Fourier modes $|k|\le N$. Parseval's identity gives
$$
 \|(I-P_N)u\|_2^2
 =\sum_{|k|>N}|\widehat u_L(k)|^2
 \le \left(\frac{L}{2\pi(N+1)}\right)^2\|u'\|_2^2.
$$
Taking $u=T_E^{-1}f$ gives $\|T_E^{-1}-P_NT_E^{-1}\|_{\op}\le C/(N+1)$. Thus $T_E^{-1}=(EI-\mathcal H_\gamma(q))^{-1}$ is a norm limit of finite-rank operators. It is positive and injective, so its eigenvalues $r_j$, listed in decreasing order, are positive and tend to zero. The corresponding eigenvalues $E-r_j^{-1}$ of $\mathcal H_\gamma(q)$ are in decreasing order and tend to $-\infty$. We obtain $\mathcal H_\gamma$ by taking $q=\sqrt2\,\xi$ on $\mathbb T$ and $-\mathcal A_L$ by taking $(\gamma,q)=(1,-\xi_L)$ on $\mathbb T_L$. Changing sign gives the increasing order of the eigenvalues of $\mathcal A_L$.
\end{proof}

For potentials in a bounded subset of $H^{-1}$, the uniform bound in \eqref{eq:critical-Hill-infinitesimal-bound} allows us to choose the same real shift in the resolvent comparison. This gives continuity of the ordered eigenvalues. We will also need a bound on their multiplicities, which follows by writing the eigenvalue equation as a first-order system whose solutions are determined by two initial values. The same uniqueness argument yields strict positivity and simplicity at the largest eigenvalue.

\begin{lemma}[Continuity and multiplicity]
\label{lem:Hill-simplicity-continuity-multiplicity}
For fixed $\gamma,L>0$, as the real potential $q$ varies in $H^{-1}(\mathbb T_L)$, each nonreal resolvent is continuous in operator norm and each ordered eigenvalue is continuous. Every eigenspace has dimension at most two. The largest eigenvalue is simple and has a strictly positive unit eigenfunction.
\end{lemma}

\begin{proof}
\emph{Continuity.} To compare the resolvents, we first write the equation $(zI-\mathcal H_\gamma(q))u=f$ in weak form on $H^1$. For $z\in\mathbb C$, we define the form operator $\mathcal T_z(q)\colon H^1\to H^{-1}$ by
$$
 \langle\mathcal T_z(q)u,\overline v\rangle
 =z\langle v,u\rangle-\mathfrak h_{\gamma,q}[v,u],
 \qquad u,v\in H^1(\mathbb T_L).
$$
If $q_n\to q$ in $H^{-1}$, then \eqref{eq:critical-Hill-infinitesimal-bound} gives a common real shift $E$ at which all the shifted forms are coercive with constant $c=\min\{1,\gamma/2\}$. The Lax--Milgram theorem bounds the inverses of their form operators from $H^{-1}$ to $H^1$ by $c^{-1}$. Together with the product estimate $\|\mathcal T_E(q_n)-\mathcal T_E(q)\|_{H^1\to H^{-1}}\le C_L\|q_n-q\|_{H^{-1}}$, this gives
$$
 \begin{aligned}
 \mathcal T_E(q_n)^{-1}-\mathcal T_E(q)^{-1}
 &=\mathcal T_E(q_n)^{-1}\bigl(\mathcal T_E(q)-\mathcal T_E(q_n)\bigr)\mathcal T_E(q)^{-1},\\
 \big\|\mathcal T_E(q_n)^{-1}-\mathcal T_E(q)^{-1}\big\|_{H^{-1}\to H^1}
 &\le c^{-2}C_L\|q_n-q\|_{H^{-1}}\longrightarrow0 .
 \end{aligned}
$$
We use the inclusions $\jmath\colon H^1\hookrightarrow L^2$ and $\iota\colon L^2\hookrightarrow H^{-1}$. By the defining form equation, for $q'\in\{q,q_1,q_2,\ldots\}$,
$$
 R_E(q')=(EI-\mathcal H_\gamma(q'))^{-1}=\jmath\,\mathcal T_E(q')^{-1}\iota.
$$
It follows that $R_E(q_n)\to R_E(q)$ in $L^2$ operator norm. We extend this convergence to any $z\notin\mathbb R$ by writing
$$
 (zI-\mathcal H_\gamma(q_n))^{-1}
 =R_E(q_n)\bigl[I+(z-E)R_E(q_n)\bigr]^{-1}.
$$
Since $z$ is nonreal, $1+(z-E)r$ is nonzero for every real $r\in[0,1]$, which contains the spectrum of $R_E(q)$. Thus $I+(z-E)R_E(q)$ is invertible. By norm continuity of inversion, the inverse factors for $q_n$ converge to the inverse factor for $q$, and the resolvents at $z$ converge in operator norm.

We denote by $r_j(q')$ the $j$th largest eigenvalue of the positive compact operator $R_E(q')$. The min--max principle gives
$$
 |r_j(q_n)-r_j(q)|\le\|R_E(q_n)-R_E(q)\|_{\op}\longrightarrow0 .
$$
Since $r_j(q)>0$ and $r\mapsto E-r^{-1}$ is continuous and increasing on $(0,\infty)$, the $j$th largest eigenvalue $E-r_j(q_n)^{-1}$ tends to $E-r_j(q)^{-1}$.

\emph{Multiplicity.} We write $T=-\gamma^{-1}\mathcal H_\gamma(q)=-d^2/dx^2+V$ with $V=-q/\gamma=V_0+\beta_V'$, $V_0=L^{-1}\langle V,1\rangle$, and $\int_{\mathbb T_L}\beta_V=0$. An eigenfunction $u\in H^1$ of $T$ at $\lambda$ satisfies $u''=(V_0-\lambda)u+\beta_V'u$ in distributions. We introduce the quasi-derivative $v=u'-\beta_Vu$ to replace this equation by a first-order system for $u,v$ with integrable coefficients \cite{SavchukShkalikov2003,MikhailetsMolyboga2008}. For a smooth test function $\varphi$,
$$
 \langle\beta_V'u,\varphi\rangle=-\int_{\mathbb T_L}\beta_V(u\varphi)'
 =\langle(\beta_Vu)',\varphi\rangle-\int_{\mathbb T_L}\beta_Vu'\varphi.
$$
Subtracting $(\beta_Vu)'$ from $u''$ therefore gives $v'=(V_0-\lambda)u-\beta_Vu'$. Substituting $u'=v+\beta_Vu$ yields
$$
 \binom{u}{v}'=
 \begin{pmatrix}
  \beta_V & 1\\
  V_0-\lambda-\beta_V^2 & -\beta_V
 \end{pmatrix}\binom{u}{v}
 \quad\text{in distributions}.
$$
Since $u\in H^1$ is bounded, $v=u'-\beta_Vu$ belongs to $L^2$. The terms $\beta_V^2u$ and $\beta_Vv$ are integrable, so the derivatives of $u$ and $v$ given by the system belong to $L^1$. We use their absolutely continuous representatives. We write $X=(u,v)^{\mathsf T}$ and denote the coefficient matrix by $K(x)$. If $X(x_0)=0$, periodic extension and integration from $x_0$ give
$$
 |X(x)|\le\int_{x_0}^x\|K(y)\|_{\op}|X(y)|\,dy
 \qquad(x_0\le x\le x_0+L).
$$
Since $K\in L^1$, Gronwall's inequality gives $X=0$. Thus the two initial values $u(x_0),v(x_0)$ determine $u$ in the eigenspace, whose dimension is at most two.

\emph{Positivity and simplicity of the largest eigenvalue.} The largest eigenvalue of $\mathcal H_\gamma(q)$ corresponds to the smallest eigenvalue $\lambda_0$ of $T$. Since $T$ commutes with complex conjugation, there is a real unit eigenfunction $w$ at $\lambda_0$. For $u=|w|$ we have $u^2=w^2$ and $\|u'\|_2\le\|w'\|_2$. The form of the nonnegative operator $T-\lambda_0 I$ gives
$$
 \begin{aligned}
 0\le\|(T-\lambda_0 I)^{1/2}u\|_2^2
 &=\|u'\|_2^2+\langle V,u^2\rangle-\lambda_0\|u\|_2^2\\
 &\le\|w'\|_2^2+\langle V,w^2\rangle-\lambda_0\|w\|_2^2=0.
 \end{aligned}
$$
The shifted form vanishes at $u$, so $u$ is also an eigenfunction at $\lambda_0$. If $u(x_0)=0$, we write $I_h$ for the interval between $x_0$ and $x_0+h$. Integration of $u'$ gives $|u(x)|\le |h|^{1/2}\|u'\|_{L^2(I_h)}$ for $x\in I_h$, hence $\|u\|_{L^2(I_h)}\le |h|\|u'\|_{L^2(I_h)}$. Cauchy--Schwarz now gives
$$
 \left|\int_{x_0}^{x_0+h}\beta_V u\right|
 \le |h|\|\beta_V\|_{L^2(I_h)}\|u'\|_{L^2(I_h)}
 =o(|h|).
$$
Since $v$ is continuous, the first equation of the system gives
$$
 u(x_0+h)=\int_{x_0}^{x_0+h}v(x)\,dx+\int_{x_0}^{x_0+h}\beta_V(x)u(x)\,dx
 =h v(x_0)+o(|h|).
$$
Nonnegativity of $u(x_0+h)$ for both signs of $h$ forces $v(x_0)=0$. Uniqueness for the first-order system with $u(x_0)=v(x_0)=0$ would imply $u=0$, contrary to $\|u\|_2=1$. Thus every nonnegative eigenfunction at $\lambda_0$ is strictly positive. If the real eigenspace at $\lambda_0$ had dimension at least two, there would be a nonzero real eigenfunction vanishing at any prescribed point $x_0$, since evaluation at $x_0$ is a linear functional. Its modulus would be a nonnegative eigenfunction vanishing there by the form argument above. This contradiction proves simplicity over $\mathbb R$, and conjugation symmetry gives simplicity over $\mathbb C$.
\end{proof}

\subsection{Almost-sure simplicity of the spectrum}

Every repeated eigenvalue of $\mathcal H_\gamma$ has multiplicity two by Lemma~\ref{lem:Hill-simplicity-continuity-multiplicity}. Starting at a potential with a doubly degenerate eigenvalue, we choose a real Fourier basis function for which the first-order perturbation matrix has two distinct eigenvalues. Varying its coefficient then separates the two eigenvalues to first order. This argument is related to Simon's proof that the gaps of Hill's equation are open for Baire-generic smooth potentials \cite{Simon1976HillGaps}. When the other Fourier coefficients are fixed near their starting values, the two eigenvalues coincide only at zeros of an analytic function of the chosen coefficient. We show that this function is nonzero at some point by perturbing the original doubly degenerate eigenvalue and using continuity in the remaining coefficients. Since the chosen coefficient of white noise is Gaussian and independent of the others, the zero set has conditional probability zero.

The lemma below constructs the finite-dimensional matrix whose eigenvalues agree with those of the perturbed operator near the given eigenvalue. Its first derivative is obtained by evaluating the perturbation in the original eigenspace. The same formula gives the first-order splitting of the repeated eigenvalues of $\gamma\,d^2/dt^2$ by white noise as $\gamma\to\infty$ in Section~\ref{sec:large-curvature-stochastic-Hill}.

\begin{lemma}[First-order splitting of an isolated eigenvalue]
\label{lem:Hill-form-cluster-perturbation}
Let $q,r\in H^{-1}(\mathbb T_L)$ be real, and let $\lambda$ be an eigenvalue of $\mathcal H_\gamma(q)$ of multiplicity $d$. For small real $s$, the spectrum of $\mathcal H_\gamma(q+sr)$ near $\lambda$ is the spectrum of a real symmetric $d\times d$ matrix $M(s)$, analytic in $s$. In a real orthonormal basis $u_1,\ldots,u_d$ of the eigenspace,
\begin{equation}
\label{eq:critical-Hill-first-order-compression}
 M(s)=\lambda I_d+s(\langle r,u_i u_j\rangle)_{i,j=1}^d+O(s^2).
\end{equation}
There are isometries $U(s)\colon\mathbb R^d\to L^2(\mathbb T_L;\mathbb R)$ onto the real spectral subspace near $\lambda$ that send eigenvectors of $M(s)$ to eigenfunctions of $\mathcal H_\gamma(q+sr)$ at the corresponding eigenvalues. As $s\to0$, $U(s)$ converges in operator norm to the isometry sending the $i$th coordinate vector to $u_i$.

The isometries and the corresponding matrices can be chosen for all real potentials in a sufficiently small $H^{-1}$-neighborhood of $q$, continuously in the potential and real analytically along each real affine line in that neighborhood. For the isometries, this dependence holds in operator norm from $\mathbb R^d$ to $H^1(\mathbb T_L;\mathbb R)$.
\end{lemma}

\begin{proof}
We construct a basis for the spectral subspace associated with the eigenvalues near $\lambda$ by projecting the original eigenvectors and orthonormalizing them. Since the form is defined on $H^1$, we need the projected vectors to depend continuously on the potential in $H^1$ and analytically along the direction of perturbation. We choose a positively oriented circle $\Gamma$ enclosing $\lambda$ and no other point of the spectrum of $\mathcal H_\gamma(q)$. With $E$ chosen so that $E\langle u,v\rangle-\mathfrak h_{\gamma,q}[u,v]$ is coercive, the form operator $\mathcal T_z(q)$ from the proof of Lemma~\ref{lem:Hill-simplicity-continuity-multiplicity} satisfies
$$
 \mathcal T_z(q)=\mathcal T_E(q)\bigl[I+(z-E)\mathcal T_E(q)^{-1}\iota\jmath\bigr].
$$
The Fourier tail bound implies that the inclusion $\jmath\colon H^1\to L^2$ is compact, so its composition with $\iota\colon L^2\to H^{-1}$ is compact as well. By coercivity, $\mathcal T_E(q)$ has a bounded inverse from $H^{-1}$ to $H^1$. For $z\in\Gamma$, a vector in the kernel of $\mathcal T_z(q)$ solves $\mathfrak h_{\gamma,q}[v,u]=z\langle v,u\rangle$ for all $v\in H^1$. Since $z$ belongs to the resolvent set, the kernel is trivial. The Fredholm alternative for the factor in brackets gives invertibility of $\mathcal T_z(q)$ on $\Gamma$. By continuity of inversion and compactness of $\Gamma$, $\sup_{z\in\Gamma}\|\mathcal T_z(q)^{-1}\|_{H^{-1}\to H^1}<\infty$.

For a perturbation $h\in H^{-1}$, we define $\mathcal M_h\colon H^1\to H^{-1}$ by $\langle\mathcal M_hu,\overline v\rangle=\langle h,\overline vu\rangle$. The product estimate gives $\|\mathcal M_h\|_{H^1\to H^{-1}}\le C_L\|h\|_{H^{-1}}$. Since $\mathcal T_z(q+h)=\mathcal T_z(q)-\mathcal M_h$, for $\|h\|_{H^{-1}}$ small enough we have
$$
 \sup_{z\in\Gamma}\|\mathcal M_h\mathcal T_z(q)^{-1}\|_{H^{-1}\to H^{-1}}
 \le C_{\Gamma,q}\|h\|_{H^{-1}}<\tfrac12.
$$
Thus $\mathcal T_z(q+h)$ is invertible for every $z\in\Gamma$ when $\|h\|_{H^{-1}}$ is sufficiently small. For real $h$ in this neighborhood the form equation gives the $L^2$ resolvent
$$
 (zI-\mathcal H_\gamma(q+h))^{-1}=\jmath\,\mathcal T_z(q+h)^{-1}\iota,
 \qquad z\in\Gamma.
$$
The Neumann series and the contour formula then give
$$
 \begin{aligned}
 \mathcal T_z(q+h)^{-1}
 &=\mathcal T_z(q)^{-1}\sum_{\ell=0}^\infty
             \bigl(\mathcal M_h\mathcal T_z(q)^{-1}\bigr)^\ell,\\
 P(h)f&=\frac{1}{2\pi i}\int_\Gamma\mathcal T_z(q+h)^{-1}\iota f\,dz,
 \qquad f\in L^2 .
 \end{aligned}
$$
The series converges uniformly in $z\in\Gamma$ for small complex $h$. Integrating it term by term shows that $P(h)$ is continuous in $h$ in operator norm from $L^2$ to $H^1$ and real analytic along every real affine line in the neighborhood.

Viewed as an operator on $L^2$, $P(h)$ is an orthogonal spectral projection for real $h$ and commutes with conjugation. By continuity we can take the neighborhood of $h=0$ small enough that $\|P(h)-P(0)\|_{\op}<1$. If $u=P(0)u$ and $P(h)u=0$, then $\|u\|_2\le\|P(h)-P(0)\|_{\op}\|u\|_2$, so $u=0$. The same inequality with the projections interchanged shows that $P(0)$ is injective on $\operatorname{Ran}P(h)$. These two injections give $\operatorname{rank}P(h)=\operatorname{rank}P(0)=d$.

We define $V_h\mathbf e_i=P(h)u_i$ and $U_h=V_h(V_h^*V_h)^{-1/2}$. The matrix $V_h^*V_h$ is the Gram matrix of the projected vectors in $L^2$, so the columns of $U_h$ form an orthonormal basis of the real spectral subspace. Since $V_0^*V_0=I_d$, the binomial series for the inverse square root converges when $h$ is sufficiently small. Thus $U_h\colon\mathbb R^d\to H^1$ is continuous in $h$ and real analytic along each real affine line. Evaluating $\mathfrak h_{\gamma,q+h}$ on pairs of these basis vectors gives matrix entries continuous in $h$ and real analytic along those lines, by the product estimate.

For $h=sr$, we write $u_i(s)=U_{sr}\mathbf e_i$ and $M_{ij}(s)=\mathfrak h_{\gamma,q+sr}[u_i(s),u_j(s)]$. This matrix represents the restriction of $\mathcal H_\gamma(q+sr)$ to $\operatorname{Ran}P(sr)$, and $M(0)=\lambda I_d$. Differentiating at zero gives
$$
 \begin{aligned}
 M_{ij}'(0)
 &=\langle r,u_i u_j\rangle
   +\mathfrak h_{\gamma,q}[\dot u_i(0),u_j]
   +\mathfrak h_{\gamma,q}[u_i,\dot u_j(0)]\\
 &=\langle r,u_i u_j\rangle
   +\lambda\left.\frac{d}{ds}\langle u_i(s),u_j(s)\rangle\right|_{s=0}
 =\langle r,u_i u_j\rangle .
 \end{aligned}
$$
In the second equality, the eigenvalue equations at $s=0$ turn the terms involving $\dot u_i(0)$ and $\dot u_j(0)$ into the derivative of the inner product, which vanishes by orthonormality. Taylor expansion gives \eqref{eq:critical-Hill-first-order-compression}, and continuity of $U_{sr}$ gives the asserted limit of the isometries.
\end{proof}

We now apply the perturbation formula near each potential with a doubly degenerate eigenvalue. A countable cover of these potentials then suffices to pass from the local conditioning argument to the statement for the whole spectrum.

\begin{theorem}[Almost-sure simplicity]
\label{thm:periodic-white-noise-simplicity}
For each fixed $\gamma>0$, all eigenvalues of $\mathcal H_\gamma$ are simple almost surely.
\end{theorem}

\begin{proof}
We fix $j$ and let $\mathcal C_j$ be the set of real potentials in $H^{-1}(\mathbb T)$ for which the $j$th and $(j+1)$st eigenvalues coincide. This set is closed by eigenvalue continuity. At $q\in\mathcal C_j$ the common eigenvalue is isolated and has multiplicity two by Lemma~\ref{lem:Hill-simplicity-continuity-multiplicity}. In a real orthonormal basis $u,v$ of its eigenspace, the off-diagonal entry and the difference of diagonal entries of the first-order matrix in the direction $r$ are
$$
 \langle r,uv\rangle,\qquad \langle r,u^2-v^2\rangle .
$$
If both vanished for every vector $r$ of a real orthonormal Fourier basis, completeness would give $uv=0$ and $u^2=v^2$ almost everywhere. These identities imply $u=v=0$, contrary to $\|u\|_2=1$. We can therefore choose a real Fourier basis function $r$ for which at least one of the two pairings is nonzero.

We write $q=q_\perp+s_0r$ with $s_0=\langle q,r\rangle$, and let $W_r=\{w\in H^{-1}(\mathbb T;\mathbb R):\langle w,r\rangle=0\}$. The decomposition $w+sr$ identifies the real potentials with $W_r\times\mathbb R$. We choose a product neighborhood $\mathcal U\times I$ of $(q_\perp,s_0)$ inside the neighborhood on which the contour projection is defined, with $I$ an open interval. By continuity of the ordered eigenvalues, the contour encloses the eigenvalues at ranks $j,j+1$ throughout this neighborhood. We write $M(w,s)$ for the real symmetric matrix of $\mathcal H_\gamma(w+sr)$ in the orthonormal basis given by Lemma~\ref{lem:Hill-form-cluster-perturbation}, chosen to agree with $u,v$ at $(q_\perp,s_0)$. The square of the gap between its eigenvalues is
$$
 \mathcal D(w,s)=\bigl(M_{11}(w,s)-M_{22}(w,s)\bigr)^2+4M_{12}(w,s)^2 .
$$
Since $q_\perp+(s_0+t)r=q+tr$, the first-order expansion \eqref{eq:critical-Hill-first-order-compression} gives
$$
 \mathcal D(q_\perp,s_0+t)
 =t^2\bigl(\langle r,u^2-v^2\rangle^2+4\langle r,uv\rangle^2\bigr)+O(|t|^3).
$$
By our choice of $r$, the coefficient of $t^2$ is positive, so we can fix $s_*\in I$ with $\mathcal D(q_\perp,s_*)>0$. By continuity we can shrink $\mathcal U$ so that $\mathcal D(w,s_*)>0$ for every $w\in\mathcal U$. For each such $w$, the analytic function $s\mapsto\mathcal D(w,s)$ is nonzero at $s_*$, so its zero set in $I$ has Lebesgue measure zero.

To apply this calculation to white noise, we write $s=\langle\sqrt2\,\xi,r\rangle$ and $w=\sqrt2\,\xi-sr$. The coefficient $s$ is Gaussian with variance two, and its covariance with $\langle w,f\rangle$ for any smooth real $f$ is
$$
 \mathbb E[s\langle w,f\rangle]
 =\mathbb E[s\langle\sqrt2\,\xi,f\rangle]-\mathbb E[s^2]\int_{\mathbb T}rf
 =2\int_{\mathbb T}rf-2\int_{\mathbb T}rf=0 .
$$
Joint Gaussianity gives independence of $s$ from every finite family of Fourier coefficients of $w$. The partial Fourier sums converge in $H^{-1}$ almost surely, so $s$ and $w$ are independent. Writing $\mathbb P_w$ for the distribution of $w$, the probability of a repeated eigenvalue at ranks $j,j+1$ in this neighborhood is
$$
 \int_{\mathcal U}\int_I \mathbf1_{\{\mathcal D(w,t)=0\}}
        \frac{e^{-t^2/4}}{\sqrt{4\pi}}\,dt\,\mathbb P_w(dw)=0 .
$$
The map $q\mapsto(q-\langle q,r\rangle r,\langle q,r\rangle)$ and its inverse $(w,s)\mapsto w+sr$ are continuous. As $q$ ranges over $\mathcal C_j$, the product neighborhoods in these coordinates give an open cover of $\mathcal C_j$ in the real $H^{-1}$ space. Since the real space $H^{-1}(\mathbb T)$ is a separable metric space, this cover has a countable subcover. In each neighborhood the probability that the two eigenvalues at ranks $j,j+1$ coincide is zero by the integral above. Taking the countable union of these events and then the union over $j$ proves almost-sure simplicity.
\end{proof}

\subsection{Spatial dilation}

To put the second derivative and white noise on the same scale as $\gamma$ tends to zero, we change coordinates from $t$ on the unit circle to $x=Lt$ on $\mathbb T_L$. The second derivative acquires a factor $L^2$ by the chain rule. For white noise, the covariance in the new coordinate is multiplied by $L$, giving a factor $\sqrt L$ in the potential. Equating the resulting coefficients $\gamma L^2$ and $\sqrt{2L}$ gives the circumference and the common factor in the spectrum
\begin{equation}
\label{eq:main-results-Anderson-scaling-parameters}
 L_\gamma=(2/\gamma^2)^{1/3},\qquad c_\gamma=2^{2/3}\gamma^{-1/3}.
\end{equation}

\begin{proposition}[Exact change of circumference]
\label{prop:critical-Hill-exact-spatial-scaling}
For $L_\gamma$ and $c_\gamma$ as in \eqref{eq:main-results-Anderson-scaling-parameters}, the unitary map $\mathcal S_\gamma:L^2(\mathbb T_{L_\gamma})\to L^2(\mathbb T)$ given by $(\mathcal S_\gamma f)(t)=\sqrt{L_\gamma}f(L_\gamma t)$ satisfies
\begin{equation}
\label{eq:critical-Hill-Anderson-sign-distribution}
 \mathcal S_\gamma^*\mathcal H_\gamma\mathcal S_\gamma
 \stackrel{d}{=}-c_\gamma\mathcal A_{L_\gamma}.
\end{equation}
In particular, the ordered eigenvalues satisfy
\begin{equation}
 (\Lambda_j(\gamma))_{j\ge1}
 \stackrel{d}{=}(-c_\gamma\mu_j(L_\gamma))_{j\ge1}.
\end{equation}
\end{proposition}

\begin{proof}
We set $L=L_\gamma$ and define $\widetilde\xi_L$ on $\mathbb T_L$ by $\langle\widetilde\xi_L,g\rangle=\sqrt L\langle\xi,g(L\cdot)\rangle$. The random distribution $\widetilde\xi_L$ is Gaussian and centered, and its covariance on real test functions $f,g$ is
$$
 \mathbb E\langle\widetilde\xi_L,f\rangle
           \langle\widetilde\xi_L,g\rangle
 =L\int_0^1 f(Lt)g(Lt)\,dt=\int_0^L f(y)g(y)\,dy .
$$
Thus $\widetilde\xi_L$ has the same distribution as $\xi_L$. The substitution $y=Lt$ gives $\|\mathcal S_\gamma u\|_{L^2(\mathbb T)}=\|u\|_{L^2(\mathbb T_L)}$, and the inverse map is $g\mapsto L^{-1/2}g(\cdot/L)$. Both maps preserve $H^1$ regularity. Since $(\mathcal S_\gamma u)'(t)=L^{3/2}u'(Lt)$, the two terms in the form satisfy
$$
 \begin{aligned}
 \int_{\mathbb T}\overline{(\mathcal S_\gamma u)'}(\mathcal S_\gamma v)'
 &=L^2\int_{\mathbb T_L}\overline{u'}v',\\
 \sqrt2\langle\xi,\overline{\mathcal S_\gamma u}\,\mathcal S_\gamma v\rangle
 &=\sqrt{2L}\langle\widetilde\xi_L,\overline u v\rangle,
 \qquad u,v\in H^1(\mathbb T_L).
 \end{aligned}
$$
Since $\gamma L^2=\sqrt{2L}=c_\gamma$, for the two noises $\xi$ and $\widetilde\xi_L$ on the same probability space we obtain
$$
 \mathfrak h_\gamma[\mathcal S_\gamma u,\mathcal S_\gamma v]
 =-c_\gamma\left(\int_{\mathbb T_L}\overline{u'}v'
                    +\langle-\widetilde\xi_L,\overline u v\rangle\right).
$$
The potential $-\widetilde\xi_L$ has the same distribution as $\xi_L$ by Gaussian symmetry. Uniqueness of the operator associated with the form gives \eqref{eq:critical-Hill-Anderson-sign-distribution}. Multiplication by $-c_\gamma$ reverses the order of the eigenvalues, proving the asserted equality in distribution of the eigenvalue sequences.
\end{proof}

At $\gamma=\gamma_n$, the dilation gives the scales in \eqref{eq:subcritical-graph-intrinsic-scales}, with
$$
 L_n=L_{\gamma_n}=\frac{n}{\ell_0},\qquad
 c_{\gamma_n}\alpha_n=\varepsilon_0.
$$
A unit of energy on this circle corresponds to $\varepsilon_0$ in adjacency units. We use these scales in Section~\ref{sec:shared-graph-continuum} to compare the graph and continuum forms. If $m/n^{3/5}\to\rho\in(0,\infty)$, the circumference tends to $L_{\gamma_\rho}$, whereas if $m/n^{3/5}\to0$, it tends to infinity. In the latter case, the sign in \eqref{eq:critical-Hill-Anderson-sign-distribution} explains why the spacings of the lowest eigenvalues on the growing circle determine the spacings of the largest adjacency eigenvalues in Section~\ref{sec:subcritical-graph-localization}.

\section{Comparison with the continuum operator}
\label{sec:shared-graph-continuum}

For $m=O(n^{3/5})$ and $\log^5 n=o(m)$, we compare the adjacency spectrum near $2mp+1-p$ with that of $d^2/dy^2+\xi_L$ on the circle of circumference $L=L_n$, after centering and rescaling. By symmetry of white noise, this operator has the same distribution as $-\mathcal A_L$ from Section~\ref{sec:periodic-stochastic-Hill-operator}. The scales relating the two spectra are listed in Table~\ref{tab:comparison-notation} of Appendix~\ref{app:scales}.

To locate the leading eigenvalues, we count how many exceed a chosen real number, called the trial energy. We set $c_0=1-p$ and $I_p=[c_0/2,2c_0]$, and take trial energies $t_c=2mp+c$ with $c\in I_p$. We eliminate the Fourier modes on which $pA_H$ has eigenvalues far below $2mp$ by solving for their components and substituting the solution into the equation for the retained modes. The resulting Schur correction differs from $(1-p)$ times the identity by at most $C\sqrt{\log n/m}$ in operator norm, with probability tending to one and uniformly over $c\in I_p$.

In the compression of $B$ to the retained modes, we separate the centered degree term $\sum_xd_x|v(x)|^2$ from a sum of squared differences across edges weighted by centered indicators. A Brownian coupling of the partial sums of the centered degrees compares the degree term with the white-noise potential, while the squared-difference term is bounded by a vanishing multiple of the quadratic form of $2mpI-pA_H$.

For $e=\{x,y\}\in E(H)$, we set $A_e=\mathbf e_x\mathbf e_y^*+\mathbf e_y\mathbf e_x^*$, where $\mathbf e_x$ is the coordinate vector at $x$. The centered indicators $\eta_e=\mathbf1_{\{e\in E(G)\}}-p$ are independent with variance $p(1-p)$. We will use the decompositions
$$
 B=\sum_{e\in E(H)}\eta_e A_e,\qquad
 d_x=\sum_{\substack{e\in E(H)\\e\ni x}}\eta_e.
$$
Since $m<n/2$, each edge of $H$ has a unique representation $\{x,x+h\}$ with $x\in\mathbb Z_n$ and $1\le h\le m$. Thus $H$ has $nm$ edges and each vertex has $2m$ neighbors. In these coordinates we write $\eta_h(x)=\eta_{\{x,x+h\}}$ for the centered indicator of the edge $\{x,x+h\}$.

\subsection{Reduction to the low Fourier modes}

Throughout this section we assume $\log^5 n=o(m)$ and $m\le C_*n^{3/5}$ for a fixed $C_*>0$. Constants may depend on $p$ and $C_*$. We write $L=L_n$ and use the length unit $\ell_0=n/L$ and the energy unit $\varepsilon_0$ from \eqref{eq:subcritical-graph-intrinsic-scales}. These units satisfy
$$
 \varepsilon_0\ell_0^2=\frac{pm^3}{3},
 \qquad
 \varepsilon_0\sqrt{\ell_0}=2\sqrt{mp(1-p)}.
$$
The first identity gives the eigenvalue of $-d^2/dy^2$ at frequency $k$ on $\mathbb T_L$ from the quadratic approximation to $D_k$.
$$
 \frac{pm^3}{3\varepsilon_0}\left(\frac{2\pi k}{n}\right)^2
 =\left(\frac{2\pi k}{L}\right)^2.
$$
The second identity determines the variance of the normalized edge sums. The pairs $\{x,x+h\}$ with $1\le x\le j$ and $1\le h\le m$ are distinct edges for every $j\le n$, with vertex labels taken modulo $n$. Independence gives
$$
 \Var\left(\frac{2}{\varepsilon_0\ell_0}
 \sum_{x=1}^j\sum_{h=1}^m\eta_h(x)\right)
 =\frac{4mjp(1-p)}{(\varepsilon_0\ell_0)^2}=\frac{j}{\ell_0}.
$$
This variance equals that of standard Brownian motion at time $j/\ell_0$. In Section~\ref{subsec:subcritical-degree-coupling}, we bound the difference between the normalized edge sums and centered degree sums and couple the normalized sums to Brownian motion.

To approximate $D_k$ by a quadratic uniformly in the retained modes, we keep wavelengths at least $\pi gm$ with $g\to\infty$. The choice of $g$ also depends on the fluctuation estimates proved in Section~\ref{subsec:shared-schur-correction}, where we replace the random inverse in the Schur correction by the inverse of the expected block. For the modes to be eliminated with frequencies of absolute value at most $n/(\pi m)$, the gaps are bounded below by a constant multiple of $m/g^2$, and the corresponding contribution to the fluctuations has norm at most $Cg^2\log n/m$ with probability tending to one. At higher frequencies the gaps are of order $m$, and at $c=c_0$ the expected norm of the sum over distinct edge indices is at most $C\log n/\sqrt{gm}$. Both bounds are $o(\sqrt{\log n/m})$ if $\log n\ll g\ll (m/\log n)^{1/4}$. Under the assumption $\log^5 n=o(m)$, we can choose $g$ in this range by balancing the two bounds,
$$
 \frac{g^2\log n}{m}\asymp\frac{\log n}{\sqrt{gm}}
 \qquad\Longleftrightarrow\qquad g^5\asymp m .
$$
We therefore set
\begin{equation}
\label{eq:graph-comparison-cutoff}
 g=m^{1/5},\qquad w=\pi gm,\qquad M_n=\lfloor n/w\rfloor .
\end{equation}
We write $|k|=d_n(k,0)$ for the cyclic distance of a Fourier index from zero. If $|k|\le M_n$ and $1\le h\le m$, then $\pi|k|h/n\le g^{-1}$, which permits a uniform Taylor expansion in the formula for $D_k$. Since $w=\pi m^{6/5}=O(n^{18/25})$ and $w\to\infty$, we have $M_n\sim n/w\to\infty$ and $M_n=o(n)$.

We write $P$ for the orthogonal projection onto the graph Fourier modes with $|k|\le M_n$ and put $Q=I-P$, the projection onto the modes to be eliminated. For all sufficiently large $n$ the retained indices have representatives $-M_n,\ldots,M_n$. We write $P_{M_n}$ for the orthogonal projection onto the same frequencies on $\mathbb T_L$. The isometry $J\colon\operatorname{Ran}P\to\operatorname{Ran}P_{M_n}$ sends $f_k$ to $L^{-1/2}e^{2\pi i k y/L}$. At $y=x/\ell_0$ this function equals $\sqrt{\ell_0}\,f_k(x)$ because $n=L\ell_0$. Hence
\begin{equation}
\label{eq:subcritical-fourier-interpolation}
 (Jv)(x/\ell_0)=\sqrt{\ell_0}\,v(x),
 \qquad v\in\operatorname{Ran}P,\quad x\in\mathbb Z_n.
\end{equation}

When the restriction of $t_cI-QA_GQ$ to $\operatorname{Ran}Q$ is invertible, we write $R_Q(c)$ for its inverse, extended by zero on $\operatorname{Ran}P$. Since $pA_H$ is diagonal in the Fourier basis, $QA_GP=QBP$ and $PA_GQ=PBQ$. Thus $A_Gu=t_cu$ gives the equations
$$
 \begin{aligned}
 (t_cI-QA_GQ)Qu&=QBPu,\\
 (t_cP-PA_GP)Pu&=PBQu.
 \end{aligned}
$$
Substituting $Qu=R_Q(c)QBPu$ into the second equation gives $(t_cP-F(c))Pu=0$, where
\begin{equation}
 \begin{aligned}
 \Sigma(c)&=PBQ R_Q(c)QBP,\\
 F(c)&=PA_GP+\Sigma(c).
 \end{aligned}
\end{equation}
An eigenvalue of $A_G$ exceeds $t_c$ exactly when the corresponding eigenvalue of $t_cI-A_G$ is negative. If $t_cI-QA_GQ$ is positive definite on $\operatorname{Ran}Q$, Lemma~\ref{lem:prelim-schur-inertia} identifies the number of such eigenvalues with the number of negative eigenvalues of $t_cP-F(c)$ on $\operatorname{Ran}P$.

We conjugate $F(c)-\nu_nP$ by the isometry $J$ and divide by $\varepsilon_0$ to obtain the matrix on the retained continuum modes
\begin{equation}
\label{eq:Z-definition}
 Z(c)=\varepsilon_0^{-1}J(F(c)-\nu_nP)J^*.
\end{equation}
The trial energy for $Z(c)$ is $(t_c-\nu_n)/\varepsilon_0=(c-c_0)/\varepsilon_0$. For real white noise $\xi_L$ on $\mathbb T_L$, we define $H_{M_n}$ as the self-adjoint matrix on $\operatorname{Ran}P_{M_n}$ with quadratic form
$$
 \langle f,H_{M_n}f\rangle=-\|f'\|_2^2+\langle\xi_L,|f|^2\rangle,
 \qquad f\in\operatorname{Ran}P_{M_n}.
$$
We keep separate coefficients for $\|f\|_2^2$ and $\|f'\|_2^2$ in the form estimate because below critical bandwidth the squared derivative norm of a normalized eigenfunction near the edge grows with $L$. The estimate holds on one event for every $c\in I_p$. We can therefore apply it at trial energies chosen using the eigenvalues of the coupled continuum operator.

\begin{theorem}[Uniform comparison at and below critical bandwidth]
\label{thm:shared-graph-continuum}
There is a coupling of $G$ and $\xi_L$ on which the following assertions hold with probability tending to one, simultaneously for all $c\in I_p$. The block $t_cI-QA_GQ$ is positive definite on $\operatorname{Ran}Q$, and
\begin{equation}
\label{eq:comparison-form}
 \big|\langle f,(Z(c)-H_{M_n})f\rangle\big|
 \le C\bigl(\delta_{0,n}\|f\|_2^2+\delta_{1,n}\|f'\|_2^2\bigr),
 \qquad f\in\operatorname{Ran}P_{M_n},
\end{equation}
where
\begin{equation}
\label{eq:comparison-error-coefficients}
 \delta_{0,n}=m^{-1/6}\sqrt{\log n},\qquad
 \delta_{1,n}=m^{-1/3}\sqrt{\log n}.
\end{equation}
For each such $c$, the numbers of eigenvalues strictly above $t_c$ of $A_G$ and of $F(c)|_{\operatorname{Ran}P}$ agree, counting multiplicity. Every unit eigenvector $u$ of $A_G$ with eigenvalue $t_c$ satisfies
\begin{equation}
\label{eq:discrete-eigenvector-recovery}
 Qu=R_Q(c)QBPu,\qquad \|Qu\|_2\le Cm^{-1/2}.
\end{equation}
The same eigenvectors satisfy the coordinate bound
\begin{equation}
\label{eq:discrete-eigenvector-recovery-sup}
 \|Qu\|_\infty\le C\frac{\sqrt{\log n}}{m}.
\end{equation}
\end{theorem}

An operator norm bound for $\Sigma(c)-c_0P$ gives an error proportional to $\|f\|_2^2$ in the quadratic form. The bound is of order $\sqrt{\log n/m}$, which becomes $\delta_{0,n}$ after division by $\varepsilon_0\asymp m^{-1/3}$. The quadratic approximation to $D_k$ and the sum of squared edge differences weighted by centered indicators give errors proportional to $\|f'\|_2^2$. The comparison between the centered degrees and white noise contributes $C\delta_{1,n}(\|f\|_2^2+\|f'\|_2^2)$.

When $m/n^{3/5}\to\rho\in(0,\infty)$, we use \eqref{eq:comparison-form} in Section~\ref{sec:critical-convergence-proof} to compare the graph and continuum resolvents at a real parameter above the continuum spectrum. When $m/n^{3/5}\to0$, the largest continuum eigenvalues are separated on the scale $a_n^{-1/2}$, and for each fixed $j$ the normalized eigenfunction corresponding to the $j$th largest eigenvalue has squared derivative norm $O_{\mathbb P}(a_n)$. We therefore need $\delta_{0,n}$ and $a_n\delta_{1,n}$ to be small compared with $a_n^{-1/2}$. Since $a_n=O((\log n)^{2/3})$,
$$
 \begin{aligned}
 \sqrt{a_n}\,\delta_{0,n}&\le C\left(\frac{\log^5 n}{m}\right)^{1/6},\\
 a_n^{3/2}\delta_{1,n}&\le C\left(\frac{\log^5 n}{m}\right)^{1/3}(\log n)^{-1/6}.
 \end{aligned}
$$
Both ratios tend to zero under $\log^5 n=o(m)$. In Section~\ref{sec:subcritical-graph-localization}, locating the vertices where the eigenvector modulus is maximal also requires a bound at every vertex. By \eqref{eq:subcritical-fourier-interpolation} and \eqref{eq:discrete-eigenvector-recovery-sup},
$$
 \max_{x\in\mathbb Z_n}\big|\sqrt{\ell_0}\,u(x)-(JPu)(x/\ell_0)\big|
 =\sqrt{\ell_0}\|Qu\|_\infty\le Cm^{-1/6}\sqrt{\log n}=o(1).
$$
The shortest retained wavelength is $n/M_n\sim w$. Below critical bandwidth it is smaller than the localization length $\ell_n^{\mathrm{loc}}=\ell_0/\sqrt{a_n}$, since
$$
 \frac{w}{\ell_n^{\mathrm{loc}}}
 =\frac{w\sqrt{a_n}}{\ell_0}
 =O\bigl(m^{-7/15}(\log n)^{1/3}\bigr)=o(1).
$$

\subsection{Resolvent bounds on the eliminated Fourier modes}

For $|k|>M_n$, the expected block of $t_cI-A_G$ acts on $f_k$ by multiplication by $D_k+c$. We write $\mathsf{D}=2mpI-pA_H$, so that $\mathsf{D}f_k=D_kf_k$. The inverse of this expected block on $\operatorname{Ran}Q$, extended by zero on $\operatorname{Ran}P$, is
$$
 N_0(c)=Q(\mathsf{D}+cI)^{-1}Q,
 \qquad N_0(c)f_k=\mathbf1_{\{|k|>M_n\}}(D_k+c)^{-1}f_k.
$$
We write $P_{\mathrm{mid}}$ and $P_{\mathrm{hi}}$ for the projections onto the modes $M_n<|k|\le n/(\pi m)$ and $|k|>n/(\pi m)$, respectively. Thus $Q=P_{\mathrm{mid}}+P_{\mathrm{hi}}$. The gaps $D_k$ are bounded below by constant multiples of $m/g^2$ and $m$, respectively.

The centered part of the block of $t_cI-A_G$ on $\operatorname{Ran}Q$ is $-QBQ$, whose norm is at most $\|B\|$. We will also need the same norm estimate for sums of centered adjacency contributions over deterministic sets of edges when estimating $\Sigma(c)$. For $\mathcal S\subseteq E(H)$, we set $B_{\mathcal S}=\sum_{e\in\mathcal S}\eta_e A_e$. The summands are independent and centered and have norm at most one. For $e=\{x,y\}$, one has $A_e^2=E_x+E_y$, where $E_x=\mathbf e_x\mathbf e_x^*$. Each vertex is incident to at most $2m$ edges in $\mathcal S$, so
$$
 \sum_{e\in\mathcal S}\mathbb E[(\eta_e A_e)^2]
 =p(1-p)\sum_{\{x,y\}\in\mathcal S}(E_x+E_y)
 \le 2mp(1-p)I .
$$
Applying matrix Bernstein~\cite[Theorem~1.4]{Tropp2012MatrixBernstein} to $B_{\mathcal S}$ and $-B_{\mathcal S}$ gives
$$
 \mathbb P(\|B_{\mathcal S}\|>t)
 \le 2n\exp\left(-\frac{t^2}{2(2mp(1-p)+t/3)}\right).
$$
For $t=C_D\sqrt{m\log n}$, we have $t\le m$ for all sufficiently large $n$ since $m/\log n\to\infty$. The right hand side is then at most $2n\exp(-cC_D^2\log n)$ with $c>0$ independent of $\mathcal S$. Hence for each $D>0$ there is a $C_D$ such that
\begin{equation}
 \mathbb P\bigl(\|B_{\mathcal S}\|>C_D\sqrt{m\log n}\bigr)\le n^{-D}
 \label{eq:discrete-Bnorm}
\end{equation}
for all sufficiently large $n$. The constant $C_D$ and the lower bound on $n$ are independent of the deterministic set $\mathcal S$. For the full edge set, independence and centering give $\mathbb E[\eta_e\eta_{e'}]=0$ when $e\ne e'$. The $2m$-regularity of $H$ then gives
$$
 \mathbb E[B^2]
 =p(1-p)\sum_{\{x,y\}\in E(C_n^m)}(E_x+E_y)
 =2mp(1-p)I.
$$

Since $\log^5 n=o(m)$, we have $\sqrt{m\log n}=o(m/g^2)$. With probability tending to one, $\|QBQ\|$ is therefore smaller than the least eigenvalue of the expected block on $\operatorname{Ran}Q$, uniformly for $c\in I_p$. The random block is then positive definite, so the Schur complement has the same number of negative eigenvalues as $t_cI-A_G$. We also bound the relative error in the quadratic approximation to $D_k$ on the retained frequencies for the comparison of the two kinetic forms.

\begin{lemma}[Fourier gap bounds and inversion on the eliminated modes]
\label{lem:dispersion-complementary-inversion}
The inverse of the expected block on $\operatorname{Ran}Q$ satisfies, uniformly for $c\in I_p$,
\begin{equation}
 \|N_0(c)\|\le Cg^2/m,\qquad
 \|N_0(c)P_{\mathrm{hi}}\|\le C/m .
 \label{eq:discrete-complement-norm}
\end{equation}
For every retained mode $|k|\le M_n$,
\begin{equation}
 \left|D_k-\frac{pm^3}{3}(2\pi k/n)^2\right|
 \le C(m^{-1}+g^{-2})\frac{pm^3}{3}(2\pi k/n)^2 .
 \label{eq:discrete-dispersion}
\end{equation}
With probability tending to one, the following assertions hold simultaneously for all $c\in I_p$. The restriction of $t_cI-QA_GQ$ to $\operatorname{Ran}Q$ is positive definite, its inverse satisfies $\|R_Q(c)\|\le Cg^2/m$, and
\begin{equation}
 \begin{aligned}
 \#\{j:\lambda_j(A_G)>t_c\}
   &=\#\{j:\lambda_j(F(c))>t_c\},\\
 \dim\ker(A_G-t_cI)&=\dim\ker(F(c)-t_cP).
 \end{aligned}
 \label{eq:discrete-inertia}
\end{equation}
The spectrum and kernel on the right are taken on $\operatorname{Ran}P$.
\end{lemma}

\begin{proof}
For $M_n<|k|\le n/(\pi m)$, we have $|k|\ge M_n+1>n/w$. Lemma~\ref{lem:top-eig-fourier-denominators} then gives
$$
 \begin{aligned}
 D_k&\ge c_1m^3|k|^2/n^2\ge c_1m^3/w^2=c_2m/g^2
     &&\text{for }M_n<|k|\le n/(\pi m),\\
 D_k&\ge c_3m&&\text{for }|k|>n/(\pi m).
 \end{aligned}
$$
The two bounds in \eqref{eq:discrete-complement-norm} follow by taking reciprocals of $D_k+c$, with $c>0$ and $g\ge1$.

For a retained index $k\in[-M_n,M_n]$, we put $x_h=\pi kh/n$ for $1\le h\le m$. Then $|x_h|\le g^{-1}$ and $D_k=4p\sum_{h=1}^m\sin^2 x_h$. Since $|\sin^2 x-x^2|\le Cx^4$ for $|x|\le1$, we have
$$
 \begin{aligned}
 \left|D_k-4p\sum_{h=1}^m x_h^2\right|
 &\le Cg^{-2}\,4p\sum_{h=1}^m x_h^2,\\
 4p\sum_{h=1}^m x_h^2
 &=p(2\pi k/n)^2\frac{m(m+1)(2m+1)}{6}\\
 &=\frac{pm^3}{3}(2\pi k/n)^2\bigl(1+O(m^{-1})\bigr).
 \end{aligned}
$$
This proves \eqref{eq:discrete-dispersion}, with both sides zero at $k=0$.

For the block of $t_cI-A_G$ on $\operatorname{Ran}Q$, we work on the event $\|B\|\le C_D\sqrt{m\log n}$ from \eqref{eq:discrete-Bnorm} with $\mathcal S=E(H)$. We set $C_Q(c)=N_0(c)^{1/2}QBQN_0(c)^{1/2}$. By \eqref{eq:discrete-complement-norm}, uniformly over $c\in I_p$,
$$
 \|C_Q(c)\|\le\|N_0(c)\|\|B\|
 \le Cg^2\sqrt{\log n/m}=C\left(\frac{\log^5 n}{m}\right)^{1/10}=o(1).
$$
On $\operatorname{Ran}Q$ we have $t_cI-QA_GQ=N_0(c)^{-1}-QBQ$, so the factorization and its inverse are
$$
 \begin{aligned}
 t_cI-QA_GQ
   &=N_0(c)^{-1/2}(I-C_Q(c))N_0(c)^{-1/2},\\
 R_Q(c)
   &=N_0(c)^{1/2}(I-C_Q(c))^{-1}N_0(c)^{1/2}.
 \end{aligned}
$$
For all sufficiently large $n$, the uniform bound on $\|C_Q(c)\|$ gives $I-C_Q(c)\ge I/2$ on $\operatorname{Ran}Q$. The factorization gives positivity of the block of $t_cI-A_G$ on $\operatorname{Ran}Q$, and the inverse formula gives $\|R_Q(c)\|\le 2\|N_0(c)\|$. The off-diagonal blocks of $t_cI-A_G$ in $\operatorname{Ran}P\oplus\operatorname{Ran}Q$ are $-PBQ$ and $-QBP$, so the Schur complement on $\operatorname{Ran}P$ is
$$
 t_cP-PA_GP-(-PBQ)R_Q(c)(-QBP)=t_cP-F(c).
$$
The block on $\operatorname{Ran}Q$ has only positive eigenvalues. Lemma~\ref{lem:prelim-schur-inertia} equates the negative and zero eigenvalue counts of $t_cI-A_G$ with those of $t_cP-F(c)$, giving \eqref{eq:discrete-inertia}.
\end{proof}

\subsection{The contribution of the centered degrees}

We first compare $\langle v,Bv\rangle$ with the centered degree sum $\sum_x d_x|v(x)|^2$, which we later couple to the white-noise potential. The difference is a sum of squared differences across edges weighted by centered indicators. To bound it, we use that $x\mapsto |v(x+h)-v(x)|^2$ has Fourier support in $[-2M_n,2M_n]$ for every edge length $h$ and every $v\in\operatorname{Ran}P$. Thus only the Fourier projection of the edge indicators onto these frequencies contributes. Each entry of this projected vector has variance $O(w^{-1})$. Summing the nonnegative weights $|v(x+h)-v(x)|^2$ over the edges gives $p^{-1}\langle v,\mathsf{D}v\rangle$.

\begin{lemma}[Approximation by the centered degree form]
\label{lem:shared-centered-degree-approximation}
With probability tending to one, every $v\in\operatorname{Ran}P$ satisfies
$$
 \left|\langle v,Bv\rangle-\sum_x d_x|v(x)|^2\right|
 \le C\sqrt{\frac{\log n}{w}}\,\langle v,\mathsf{D}v\rangle .
$$
\end{lemma}

\begin{proof}
For $e=\{x,y\}$, the contribution to $\langle v,Bv\rangle$ is $2\eta_e\operatorname{Re}(\overline{v(x)}v(y))$. Using
$$
 2\operatorname{Re}(\overline{v(x)}v(y))
 =|v(x)|^2+|v(y)|^2-|v(y)-v(x)|^2,
$$
we find that the first two terms contribute $\sum_x d_x|v(x)|^2$ after summation over the edges, since $\sum_{e\ni x}\eta_e=d_x$ at each vertex $x$. Writing each edge once as $\{x,x+h\}$ with $1\le h\le m$ gives
\begin{equation}
 \langle v,Bv\rangle
 =\sum_x d_x|v(x)|^2-\sum_{h=1}^m\sum_x\eta_h(x)
       |v(x+h)-v(x)|^2 .
 \label{eq:discrete-bond-degree-identity}
\end{equation}
For $1\le h\le m$, we determine the Fourier support of $a_h(x)=|v(x+h)-v(x)|^2$. Since $v\in\operatorname{Ran}P$ and translation by $h$ multiplies its $k$th Fourier coefficient by $e^{2\pi ikh/n}$, all frequencies of $v(\cdot+h)-v$ lie in $[-M_n,M_n]$. Each frequency of $a_h$ is therefore a difference $k-j$ in $[-2M_n,2M_n]$. For large $n$ we have $4M_n<n$, and the integers in this interval represent distinct residues modulo $n$. If $\Phi$ denotes the orthogonal projection onto the modes with $|k|\le 2M_n$, then $\Phi a_h=a_h$ and self-adjointness gives
$$
 \sum_x\eta_h(x)a_h(x)=\langle\eta_h,\Phi a_h\rangle
 =\langle\Phi\eta_h,a_h\rangle.
$$
The projection $\Phi$ is real because the retained Fourier indices occur in pairs $k,-k$. Its entries satisfy
$$
 \begin{aligned}
 \Phi_{xy}&=\frac1n\sum_{|k|\le 2M_n}e^{2\pi ik(x-y)/n},\\
 |\Phi_{xy}|&\le\Phi_{xx}=\frac{4M_n+1}{n}\le C/w,\qquad
 \sum_y|\Phi_{xy}|^2=(\Phi^2)_{xx}=\Phi_{xx}.
 \end{aligned}
$$
For each $h$, the indicators $\eta_h(y)$ are independent since $y\mapsto\{y,y+h\}$ is injective. Hence the summands of $(\Phi\eta_h)(x)=\sum_y\Phi_{xy}\eta_h(y)$ are centered, and
$$
 \max_y |\Phi_{xy}\eta_h(y)|\le C/w,
 \qquad
 \Var((\Phi\eta_h)(x))
   =p(1-p)\sum_y|\Phi_{xy}|^2=p(1-p)\Phi_{xx}\le C/w .
$$
The scalar Bernstein inequality and a union bound over the $nm$ pairs $(x,h)$ give, for $t>0$,
$$
 \mathbb P\left(\max_{x,h}|(\Phi\eta_h)(x)|>t\right)
 \le 2nm\exp\left(-\frac{cwt^2}{1+t}\right).
$$
For $t=C_1\sqrt{\log n/w}$, we have $t=o(1)$ and $wt^2=C_1^2\log n$. Since $nm<n^2$, taking $C_1$ sufficiently large gives, with probability tending to one,
\begin{equation}
 \max_{x,h}|(\Phi\eta_h)(x)|\le C\sqrt{\frac{\log n}{w}} .
 \label{eq:discrete-filtered-edge}
\end{equation}
Expanding the squared differences and counting each edge once gives
$$
 \begin{aligned}
 p\sum_{x,h}a_h(x)
 &=p\sum_{\{x,y\}\in E(H)}
       \bigl(|v(x)|^2+|v(y)|^2-2\operatorname{Re}(\overline{v(x)}v(y))\bigr)\\
 &=2mp\|v\|^2-p\langle v,A_Hv\rangle=\langle v,\mathsf{D}v\rangle.
 \end{aligned}
$$
Since $a_h(x)\ge0$, equations~\eqref{eq:discrete-bond-degree-identity} and~\eqref{eq:discrete-filtered-edge} yield
$$
 \left|\langle v,Bv\rangle-\sum_xd_x|v(x)|^2\right|
 \le \max_{x,h}|(\Phi\eta_h)(x)|\sum_{x,h}a_h(x)
 \le C\sqrt{\frac{\log n}{w}}\,\langle v,\mathsf{D}v\rangle .
$$
The event in \eqref{eq:discrete-filtered-edge} depends only on the edge indicators, so the bound holds simultaneously for all $v\in\operatorname{Ran}P$.
\end{proof}

\subsection{Mean and fluctuations of the Schur correction}
\label{subsec:shared-schur-correction}

Our aim is to show that $\sup_{c\in I_p}\|\Sigma(c)-c_0P\|\le C\sqrt{\log n/m}$ with probability tending to one. We first replace $R_Q(c)$ in the Schur correction by $N_0(c)$, the inverse of the mean block on $\operatorname{Ran}Q$, and write $\Sigma_0(c)=PBN_0(c)BP$. Adding and subtracting $\Sigma_0(c)$ and its expectation gives
$$
 \Sigma(c)-c_0P
 =\bigl(\mathbb E\Sigma_0(c)-c_0P\bigr)
  +\bigl(\Sigma_0(c)-\mathbb E\Sigma_0(c)\bigr)
  +\bigl(\Sigma(c)-\Sigma_0(c)\bigr).
$$
In the expectation of $\Sigma_0(c)$, independence and centering leave only terms with two copies of the same edge indicator. The diagonal entries of the circulant matrix $N_0(c)$ then give a scalar multiple of $P$, and only entries between adjacent vertices contribute to the other term. After subtracting the expectation, we estimate the independent terms with equal edge indices directly. For the terms with distinct edge indices, dependence can arise when two products share an edge. We therefore average, over all subsets $\mathcal S$ of the edge set, the sums of terms with the first edge in $\mathcal S$ and the second in $\mathcal S^c$. Every ordered pair of distinct edges appears for one quarter of these subsets, so four times the average gives the full sum. For each fixed $\mathcal S$, conditioning on the indicators in $\mathcal S^c$ leaves a sum of independent centered matrices over $\mathcal S$.

The resolvent identity expresses $\Sigma(c)-\Sigma_0(c)$ as the product of two inverses and three factors involving $B$. Bounding these five factors separately by Lemma~\ref{lem:dispersion-complementary-inversion} and \eqref{eq:discrete-Bnorm} gives a bound of order
$$
 \left(\frac{g^2}{m}\right)^2(m\log n)^{3/2}
 =g^4m^{-1/2}(\log n)^{3/2}.
$$
This bound grows as $m^{3/10}(\log n)^{3/2}$ for $g=m^{1/5}$. We therefore estimate the products $N_0(c)QBP$ and $R_Q(c)QBP$ directly and show that both have norm at most $Cm^{-1/2}$ with probability tending to one. Together with the bound $C\sqrt{m\log n}$ for $\|QBQ\|$, these estimates give the required order for the error.

Expanding $\mathbb E\Sigma_0(c)$ and the variance matrices in the matrix Bernstein estimates leads to sums of $A_eXA_e$. For $e=\{x,y\}$,
$$
 A_eXA_e
 =X_{yy}\mathbf e_x\mathbf e_x^*
  +X_{xx}\mathbf e_y\mathbf e_y^*
  +X_{yx}\mathbf e_x\mathbf e_y^*
  +X_{xy}\mathbf e_y\mathbf e_x^*.
$$
For real symmetric $X$, summing over $E(H)$ gives
\begin{equation}
 \sum_e A_e X A_e
  =\operatorname{diag}\left(\sum_{y:\,y\sim x}X_{yy}\right)_{x}
    +A_H\circ X,
 \label{eq:discrete-edge-matrix-identity}
\end{equation}
where $\circ$ denotes entrywise multiplication and $y\sim x$ denotes adjacency in $H$. For complex Hermitian $X$, the off-diagonal term is $A_H\circ X^\top$. If $X\ge0$, then $|X_{yx}|\le\sqrt{X_{xx}X_{yy}}$. For any $\mathcal S\subseteq E(H)$ the absolute row sum at $x$ is therefore at most
$$
 \sum_{y:\,\{x,y\}\in\mathcal S}\bigl(X_{yy}+|X_{yx}|\bigr)
 \le 4m\max_z X_{zz}.
$$
The sum is Hermitian, so its operator norm is bounded by its maximum absolute row sum. Thus
\begin{equation}
 \left\|\sum_{e\in\mathcal S}A_e X A_e\right\|
 \le 4m\max_x X_{xx}
 \label{eq:discrete-edge-psd-bound}
\end{equation}
for every positive semidefinite $X$.

In the expectation of $BN_0(c)B$, independence and centering leave only terms with equal edge indices. The diagonal contribution in \eqref{eq:discrete-edge-matrix-identity} is $2m$ times the diagonal entry of $N_0(c)$, which is asymptotic to $(2mp)^{-1}$. For off-diagonal entries, we use the fact that a multiplier equal to $(2mp)^{-1}$ at every Fourier frequency has zero Fourier coefficient at nonzero separation. We then bound the error in replacing the multiplier of $N_0(c)$ by this constant.

\begin{lemma}[Expectation of $\Sigma_0(c)$]
\label{lem:shared-schur-expectation}
Uniformly for $c\in I_p$,
\begin{equation}
 \|\mathbb E\Sigma_0(c)-c_0P\|
 \le \|\mathbb E[BN_0(c)B]-c_0 I\|
 \le C\left(\frac{w}{m^2}+\frac{\log m}{m}\right).
 \label{eq:discrete-mean-self-energy}
\end{equation}
\end{lemma}

\begin{proof}
The matrix $N_0=N_0(c)$ is real symmetric and circulant, with entries $(N_0)_{xy}=r_{x-y}$, where
$$
 r_h=\frac1n\sum_{|k|>M_n}\frac{e^{2\pi ikh/n}}{D_k+c}.
$$
Independence and centering give $\mathbb E[\eta_e\eta_f]=p(1-p)\mathbf 1_{\{e=f\}}$. Since $H$ is $2m$-regular, \eqref{eq:discrete-edge-matrix-identity} yields
$$
 \mathbb E[BN_0B]
 =p(1-p)\sum_e A_eN_0A_e
 =p(1-p)\bigl(2mr_0 I+A_H\circ N_0\bigr).
$$
The scalar term differs from $c_0I$ by a matrix of norm $c_0|2mp r_0-1|$. The other term uses only $r_h$ with $1\le |h|\le m$ because $A_H(x,y)=0$ when $d_n(x,y)>m$ or $x=y$. We prove
\begin{equation}
 \label{eq:discrete-mean-entry}
 \begin{aligned}
 |2mp r_0-1|&\le C(w/m^2+1/m),\\
 \max_{1\le |h|\le m}|r_h|&\le C(w/m^3+\log(m)/m^2).
 \end{aligned}
\end{equation}

For the frequencies $M_n<|k|\le n/(\pi m)$, the lower gap bound of Lemma~\ref{lem:top-eig-fourier-denominators} gives, for every $h$,
$$
 \left|\frac1n\sum_{M_n<|k|\le n/(\pi m)}
                  \frac{e^{2\pi ikh/n}}{D_k+c}\right|
 \le \frac{Cn}{m^3}\sum_{k\ge M_n+1}\frac1{k^2}
 \le \frac{Cw}{m^3}.
$$
Here $\sum_{k\ge M_n+1}k^{-2}\le M_n^{-1}$ and $M_n\sim n/w$. We set $S=\{|k|>n/(\pi m)\}$. On $S$ the gap bound gives $D_k+c\ge c_1m$, and $D_k+c=2mp-(p\vartheta_k(H)-c)$ gives
$$
 \frac{2mp}{D_k+c}-1
   =\frac{p\vartheta_k(H)-c}{2mp}
    +\frac{(p\vartheta_k(H)-c)^2}{2mp(D_k+c)}.
$$
The eigenvalues $\vartheta_k(H)$ sum to zero because $A_H$ has zero diagonal. Using $|S^c|=O(n/m)$, $|\vartheta_k(H)|\le2m$ and $c\in I_p$, we obtain
$$
 \left|\frac1n\sum_{k\in S}(p\vartheta_k(H)-c)\right|
 \le\frac{p}{n}\sum_{k\in S^c}|\vartheta_k(H)|+|c|\le C.
$$
For the term quadratic in $p\vartheta_k(H)-c$, we use $\sum_k\vartheta_k(H)^2=\operatorname{Tr} A_H^2=2mn$ and $D_k+c\ge c_1m$ on $S$ to obtain
$$
 \frac1n\sum_{k\in S}\frac{(p\vartheta_k(H)-c)^2}{2mp(D_k+c)}
 \le \frac{C}{nm^2}\sum_k\bigl(\vartheta_k(H)^2+1\bigr)
 \le \frac Cm.
$$
The preceding bounds on the linear and quadratic terms give
$$
 \frac1n\sum_{k\in S}\frac{2mp}{D_k+c}
 =\frac{|S|}{n}+O(m^{-1})=1+O(m^{-1}).
$$
Adding the contribution $O(w/m^2)$ from the intermediate frequencies proves the first bound in \eqref{eq:discrete-mean-entry}.

For $1\le |h|\le m$, the Fourier sum of the constant multiplier $(2mp)^{-1}$ over all frequencies vanishes at separation $h$. Restricting this sum to $S$ gives
$$
 \left|\frac1n\sum_{k\in S}\frac{e^{2\pi ikh/n}}{2mp}\right|
 \le \frac{|S^c|}{2mpn}\le Cm^{-2}.
$$
Using $D_k+c\ge c_1m$ on $S$ and \eqref{eq:sum-theta-bound}, we obtain
$$
 \frac1n\sum_{k\in S}\left|\frac1{D_k+c}-\frac1{2mp}\right|
 =\frac1n\sum_{k\in S}\frac{|p\vartheta_k(H)-c|}{2mp(D_k+c)}
 \le \frac{C}{nm^2}\sum_k\bigl(|\vartheta_k(H)|+1\bigr)
 \le \frac{C\log m}{m^2}.
$$
The sum of these bounds and the contribution from $M_n<|k|\le n/(\pi m)$ gives the second bound in \eqref{eq:discrete-mean-entry}, uniformly for $c\in I_p$.

The norm of $A_H\circ N_0$ is at most its maximum absolute row sum, which is bounded by $2m\max_{1\le|h|\le m}|r_h|$. Together with the bound for the scalar term, this gives
$$
 \|\mathbb E[BN_0(c)B]-c_0 I\|
 \le c_0|2mp r_0-1|+2mp(1-p)\max_{1\le |h|\le m}|r_h|
 \le C\left(\frac w{m^2}+\frac{\log m}{m}\right).
$$
Compression by $P$ gives the bound for $\mathbb E\Sigma_0(c)-c_0P$.
\end{proof}

\paragraph{A concentration bound for the row norms.}
We consider the part of $\Sigma_0(c)$ from frequencies $|k|>n/(\pi m)$, and let $N$ be the restriction of $N_0(c)$ to those modes, extended by zero. For a partition into $\mathcal S$ and $\mathcal S^c$, the products with the first edge in $\mathcal S$ and the second in $\mathcal S^c$ sum to $PB_{\mathcal S}NB_{\mathcal S^c}P$. Conditional on the indicators in $\mathcal S^c$, the matrix $NB_{\mathcal S^c}P$ is fixed. In the conditional Bernstein bound, one variance matrix is controlled by the operator norm of this fixed factor, and the other by the largest Euclidean norm of its rows. The row estimate below also gives the bound at each vertex for the component $Qu$ of an eigenvector $u$.

We use rectangular matrix Bernstein~\cite[Theorem~1.6]{Tropp2012MatrixBernstein}. For independent centered matrices $Y_e$ with dimensions at most $n$ and $\|Y_e\|\le b$ almost surely, we write
$$
 \sigma^2=\max\left\{\left\|\sum_e\mathbb E[Y_eY_e^*]\right\|,
                       \left\|\sum_e\mathbb E[Y_e^*Y_e]\right\|\right\}.
$$
With this variance parameter, the tail bound is
$$
 \mathbb P\left(\left\|\sum_eY_e\right\|>t\right)
 \le 2n\exp\left(-\frac{t^2}{2(\sigma^2+bt/3)}\right).
$$
In particular, for fixed $D>0$, taking $t=C_D(\sigma\sqrt{\log n}+b\log n)$ bounds the probability by $n^{-D}$. We also use this inequality under conditional distributions in which the summands are independent and centered.

\begin{lemma}[Row bound for compressed edge fluctuations]
Let $N$ be a deterministic $n\times n$ matrix and $\mathcal S\subseteq E(H)$ a deterministic set of edges. For each fixed $D>0$ and all sufficiently large $n$, with probability at least $1-n^{-D}$, one has
\begin{equation}
 \|NB_{\mathcal S}P\|_{2\to\infty}
 \le C_D\|N\|_{2\to\infty}\sqrt{\frac{m\log n}{w}}.
 \label{eq:discrete-compressed-row-bound}
\end{equation}
Here $\|N\|_{2\to\infty}=\max_x\|N^*\mathbf e_x\|$. The constant is independent of $\mathcal S$ and $N$.
\end{lemma}

\begin{proof}
For a fixed vertex $x$, we put $v=N^*\mathbf e_x$. The adjoint of row $x$ of $NB_{\mathcal S}P$ is $\sum_{e\in\mathcal S}Y_e$ with $Y_e=\eta_e PA_ev$. If $e=\{y,z\}$, then $PA_e v=v(z)P\mathbf e_y+v(y)P\mathbf e_z$. Using $\|P\mathbf e_y\|^2=P_{yy}=(2M_n+1)/n\le C/w$ and \eqref{eq:discrete-edge-psd-bound} with $X=P$, we obtain
$$
 \|Y_e\|\le C\|v\|/\sqrt w,\qquad
 \sum_{e\in\mathcal S}\mathbb E\|Y_e\|^2
 =p(1-p)\left\langle v,\left(\sum_{e\in\mathcal S}A_e PA_e\right)v\right\rangle
 \le C(m/w)\|v\|^2.
$$
For these column vectors, the first variance matrix $\sum_e\mathbb E[Y_eY_e^*]$ has trace $\sum_e\mathbb E\|Y_e\|^2$, and the second variance matrix is this same scalar. Hence $\sigma^2\le C(m/w)\|v\|^2$. The matrix Bernstein inequality gives
$$
 \left\|\sum_{e\in\mathcal S}Y_e\right\|
 \le C_D\|v\|\left(\sqrt{\frac{m\log n}{w}}+\frac{\log n}{\sqrt w}\right)
$$
with probability at least $1-n^{-D-1}$. The second term is smaller than the first by the factor $\sqrt{\log n/m}=o(1)$. A union bound over the $n$ vertices proves \eqref{eq:discrete-compressed-row-bound}.
\end{proof}

\paragraph{Fluctuations from the two ranges of eliminated frequencies.}
For $a\in\{\mathrm{mid},\mathrm{hi}\}$, we put $N_a(c)=P_aN_0(c)P_a$ and $\Sigma_a(c)=PBN_a(c)BP$, so that $\Sigma_0(c)=\Sigma_{\mathrm{mid}}(c)+\Sigma_{\mathrm{hi}}(c)$. Since $P_{\mathrm{mid}}$ has rank $O(n/m)$, the variance parameter for the sum defining $P_{\mathrm{mid}}BP$ is bounded. The resulting norm estimate for $P_{\mathrm{mid}}BP$, together with $\|N_{\mathrm{mid}}(c)\|=O(g^2/m)$, bounds $\|\Sigma_{\mathrm{mid}}(c)\|$. For $\Sigma_{\mathrm{hi}}(c)$ we use $\|N_{\mathrm{hi}}(c)\|=O(m^{-1})$ and separate the terms with equal edge indices from those with distinct indices.

\begin{lemma}[Fluctuations of the correction]
\label{lem:shared-schur-fluctuations}
With probability tending to one,
\begin{equation}
 \sup_{c\in I_p}\|\Sigma_0(c)-\mathbb E\Sigma_0(c)\|
 \le C\sqrt{\frac{\log n}{m}}.
 \label{eq:discrete-self-energy-fluctuation}
\end{equation}
\end{lemma}

\begin{proof}
\emph{Intermediate frequencies.} We put $X=P_{\mathrm{mid}}BP$. The diagonal of a Fourier projection is its rank divided by $n$, so $(P_{\mathrm{mid}})_{xx}\le C/m$ and $P_{xx}\le C/w$. For $e=\{x,y\}$,
$$
 \begin{aligned}
 P_{\mathrm{mid}}A_eP
 &=(P_{\mathrm{mid}}\mathbf e_x)(P\mathbf e_y)^*
   +(P_{\mathrm{mid}}\mathbf e_y)(P\mathbf e_x)^*,\\
 \|\eta_e P_{\mathrm{mid}}A_eP\|&\le C(mw)^{-1/2}.
 \end{aligned}
$$
By \eqref{eq:discrete-edge-psd-bound}, the variance matrices satisfy
$$
 \begin{aligned}
 \|\mathbb E[XX^*]\|
   &=p(1-p)\left\|P_{\mathrm{mid}}\Big(\sum_e A_e PA_e\Big)P_{\mathrm{mid}}\right\|
     \le C m/w,\\
 \|\mathbb E[X^*X]\|
   &=p(1-p)\left\|P\Big(\sum_e A_e P_{\mathrm{mid}}A_e\Big)P\right\|
     \le C.
 \end{aligned}
$$
Since $m/w=O(1)$ and $(mw)^{-1/2}\log n=o(\sqrt{\log n})$, the matrix Bernstein inequality gives $\|X\|\le C_D\sqrt{\log n}$ with probability at least $1-n^{-D}$. By \eqref{eq:discrete-complement-norm}, for all $c\in I_p$,
$$
 0\le\Sigma_{\mathrm{mid}}(c)
 =X^*N_{\mathrm{mid}}(c)X
 \le (Cg^2/m)X^*X .
$$
Taking expectations and using $\|\mathbb E[X^*X]\|\le C$ gives $\|\mathbb E\Sigma_{\mathrm{mid}}(c)\|\le Cg^2/m$. On the event $\|X\|\le C_D\sqrt{\log n}$, the same inequality bounds $\|\Sigma_{\mathrm{mid}}(c)\|$ by $Cg^2\log n/m$. Thus
$$
 \sup_{c\in I_p}\|\Sigma_{\mathrm{mid}}(c)-\mathbb E\Sigma_{\mathrm{mid}}(c)\|
 \le Cg^2\log n/m.
$$

\emph{Equal edge indices at high frequencies.} We first take $c=c_0$ and write $N=N_{\mathrm{hi}}(c_0)$ and $Z_e=PA_eNA_eP$. The expansion of the centered matrix is
$$
 \Sigma_{\mathrm{hi}}(c_0)-\mathbb E\Sigma_{\mathrm{hi}}(c_0)
 =\sum_e(\eta_e^2-\mathbb E\eta_e^2)Z_e
  +\sum_{e\ne f}\eta_e\eta_f PA_eNA_fP.
$$
For $e=\{x,y\}$, $A_e^2=\mathbf e_x\mathbf e_x^*+\mathbf e_y\mathbf e_y^*$. It follows that $\|A_eP\|^2=\|PA_e^2P\|\le P_{xx}+P_{yy}\le C/w$. Since $N\ge0$ and $\|N\|\le C/m$, we have $0\le Z_e\le (C/(mw))P$. Moreover, \eqref{eq:discrete-edge-psd-bound} gives $\|\sum_e Z_e\|\le4m\max_x N_{xx}\le C$. Using $Z_e^2\le\|Z_e\|Z_e$ and $\operatorname{Var}(\eta_e^2)\le1$, we obtain
$$
 \left\|\sum_e\operatorname{Var}(\eta_e^2)Z_e^2\right\|
 \le \left(\max_e\|Z_e\|\right)\left\|\sum_e Z_e\right\|
 \le C/(mw).
$$
Since each centered summand has norm at most $C/(mw)$, the matrix Bernstein inequality gives, with probability at least $1-n^{-D}$,
$$
 \left\|\sum_e(\eta_e^2-\mathbb E\eta_e^2)Z_e\right\|
 \le C_D\left(\sqrt{\frac{\log n}{mw}}+\frac{\log n}{mw}\right)
 \le C_D\sqrt{\frac{\log n}{mw}}.
$$

\emph{Distinct edge indices at high frequencies.} We form a random subset $\mathcal S$ of the possible edges by including each edge independently with probability $1/2$, independently of the graph. An ordered pair of distinct edges satisfies $e\in\mathcal S$ and $f\in\mathcal S^c$ with probability $1/4$. Thus, with $\mathbb E_{\mathcal S}$ denoting expectation over the partition for a fixed graph,
$$
 \sum_{e\ne f}\eta_e\eta_f PA_eNA_fP
 =4\mathbb E_{\mathcal S}\bigl[PB_{\mathcal S}NB_{\mathcal S^c}P\bigr].
$$

For a fixed partition, we put $T=NB_{\mathcal S^c}P$. Since $\|N\|_{2\to\infty}\le\|N\|\le C/m$, the estimates \eqref{eq:discrete-Bnorm} and \eqref{eq:discrete-compressed-row-bound} give
$$
 \|T\|\le C_D\sqrt{\frac{\log n}{m}},\qquad
 \|T\|_{2\to\infty}\le C_D\sqrt{\frac{\log n}{mw}}
$$
on an event of probability at least $1-2n^{-D}$ determined by the indicators in $\mathcal S^c$. Conditional on these indicators, the summands in $PB_{\mathcal S}T=\sum_{e\in\mathcal S}\eta_e PA_eT$ are independent and centered. On the event where the two preceding bounds on $T$ hold, \eqref{eq:discrete-edge-psd-bound} gives the conditional variance bounds
$$
 \begin{aligned}
 p(1-p)\left\|T^*\left(\sum_{e\in\mathcal S}A_e PA_e\right)T\right\|
 &\le C(m/w)\|T\|^2\le C_D\log n/w,\\
 p(1-p)\left\|P\left(\sum_{e\in\mathcal S}A_e TT^*A_e\right)P\right\|
 &\le C m\|T\|_{2\to\infty}^2\le C_D\log n/w.
 \end{aligned}
$$
For $e=\{x,y\}$, expanding $A_e$ as the sum of two rank-one matrices gives
$$
 \begin{aligned}
 PA_eT&=(P\mathbf e_x)(T^*\mathbf e_y)^*
         +(P\mathbf e_y)(T^*\mathbf e_x)^*,\\
 \|\eta_e PA_eT\|&\le Cw^{-1/2}\|T\|_{2\to\infty}
 \le C_D\frac{\sqrt{\log n}}{\sqrt m\,w}.
 \end{aligned}
$$
Whenever both bounds on $T$ hold, the matrix Bernstein inequality gives
$$
 \|PB_{\mathcal S}T\|\le C_D\left(\sqrt{\frac{\log n}{w}}\sqrt{\log n}
             +\frac{(\log n)^{3/2}}{\sqrt m\,w}\right)
 \le C_D'\frac{\log n}{\sqrt w}
$$
with conditional probability at least $1-n^{-D}$ given the indicators in $\mathcal S^c$. Since both bounds on $T$ hold simultaneously with probability at least $1-2n^{-D}$, we obtain
$$
 \mathbb P\left(\|PB_{\mathcal S}NB_{\mathcal S^c}P\|>
                   C_D'\frac{\log n}{\sqrt w}\right)\le 3n^{-D}.
$$

For every graph, the row sums of absolute entries give $\|B_{\mathcal S}\|,\|B_{\mathcal S^c}\|\le2m$, and hence $\|PB_{\mathcal S}NB_{\mathcal S^c}P\|\le Cm$. Taking $D>3$, the last probability estimate therefore gives
$$
 \mathbb E\|PB_{\mathcal S}NB_{\mathcal S^c}P\|
 \le C_D'\frac{\log n}{\sqrt w}+Cmn^{-D}
 \le C\frac{\log n}{\sqrt w}.
$$
The constants are independent of $\mathcal S$. Taking the norm of the average over partitions and then taking expectation over the edge indicators yields
$$
 \mathbb E\left\|\sum_{e\ne f}\eta_e\eta_f PA_eNA_fP\right\|
 \le 4\,\mathbb E_{\mathcal S}\mathbb E\|PB_{\mathcal S}NB_{\mathcal S^c}P\|
 \le C\frac{\log n}{\sqrt w}.
$$
Markov's inequality therefore bounds the probability that the norm of the sum over $e\ne f$ exceeds $\sqrt{\log n/m}$ by $C\sqrt{m\log n/w}$.

\emph{Uniformity in the trial energy.} The projection $P_{\mathrm{hi}}$ is independent of $c$. On its range, differentiation of $(D_k+c)^{-1}$ gives $-\partial_c N_{\mathrm{hi}}(c)=N_{\mathrm{hi}}(c)^2\le (C/m^2)I$. Consequently,
$$
 0\le-\partial_c\Sigma_{\mathrm{hi}}(c)\le(C/m^2)PB^2P .
$$
On the event of \eqref{eq:discrete-Bnorm}, the matrix $(C/m^2)PB^2P$ has norm $O(\log n/m)$. Its expectation has norm $O(1/m)$ by $\mathbb E[B^2]=2mp(1-p)I$. The graph has a finite sample space, so expectation commutes with differentiation. Integrating from $c_0$ to $c$ gives
$$
 \sup_{c\in I_p}
 \big\|(\Sigma_{\mathrm{hi}}(c)-\mathbb E\Sigma_{\mathrm{hi}}(c))
      -(\Sigma_{\mathrm{hi}}(c_0)-\mathbb E\Sigma_{\mathrm{hi}}(c_0))\big\|
 \le C\log n/m.
$$
Dividing the bound on $\|\Sigma_{\mathrm{mid}}(c)-\mathbb E\Sigma_{\mathrm{mid}}(c)\|$ and the expectation bound for the norm of the sum over distinct edge indices by $\sqrt{\log n/m}$ gives ratios of orders
$$
 g^2\sqrt{\frac{\log n}{m}}
 \qquad\text{and}\qquad
 \sqrt{\frac{m\log n}{w}}=\sqrt{\frac{\log n}{\pi g}},
$$
respectively. Since $g=m^{1/5}$ and $\log^5 n=o(m)$, both ratios are $O((\log^5 n/m)^{1/10})=o(1)$. In particular, the probability bound from Markov's inequality tends to zero. The estimates for the intermediate frequencies, the sums over equal and distinct edge indices at $c_0$, and the variation of the centered high-frequency term over $I_p$ therefore give, with probability tending to one,
$$
 \begin{aligned}
 \sup_{c\in I_p}\|\Sigma_0(c)-\mathbb E\Sigma_0(c)\|
 &\le C\left(\frac{g^2\log n}{m}
       +\sqrt{\frac{\log n}{mw}}
       +\sqrt{\frac{\log n}{m}}
       +\frac{\log n}{m}\right)\\
 &\le C'\sqrt{\frac{\log n}{m}},
 \end{aligned}
$$
which proves \eqref{eq:discrete-self-energy-fluctuation}.
\end{proof}

The ratio $g^2\sqrt{\log n/m}$ for the intermediate-frequency estimate also bounds $\sup_{c\in I_p}\|C_Q(c)\|$ in Lemma~\ref{lem:dispersion-complementary-inversion}.

\paragraph{Comparing $R_Q(c)$ with $N_0(c)$.}
The bound for $N_0(c)QBP$ uses different estimates on the ranges of $P_{\mathrm{hi}}$ and $P_{\mathrm{mid}}$. On the higher frequencies, $N_{\mathrm{hi}}(c)^2\le (C/m)N_{\mathrm{hi}}(c)$ reduces the bound to the operator norm of $PBN_0(c)BP$. On the intermediate frequencies, the bound $\|P_{\mathrm{mid}}BP\|\le C\sqrt{\log n}$ offsets the larger norm of $N_{\mathrm{mid}}(c)$. We obtain the estimate for $R_Q(c)QBP$ from the resolvent identity and then bound the difference of the Schur corrections.

\begin{lemma}[Bounds for the inverses on $\operatorname{Ran}Q$ and the Schur correction]
\label{lem:shared-schur-replacement}
Let $g,w,M_n$ be as in \eqref{eq:graph-comparison-cutoff}, and suppose $\log^5 n=o(m)$ and $m\le C_*n^{3/5}$. Then, on an event of probability tending to one, $t_cI-QA_GQ$ is positive definite on $\operatorname{Ran}Q$ for every $c\in I_p$ and
\begin{equation}
\label{eq:discrete-compressed-resolvents}
 \sup_{c\in I_p}\bigl(\|N_0(c)QBP\|+\|R_Q(c)QBP\|\bigr)
 \le Cm^{-1/2}.
\end{equation}
On the same event,
\begin{equation}
\label{eq:discrete-Neumann}
 \sup_{c\in I_p}\|\Sigma(c)-\Sigma_0(c)\|
 \le C\sqrt{\frac{\log n}{m}},
\end{equation}
and
$$
 \sup_{c\in I_p}\|\Sigma(c)-c_0P\|\le C\sqrt{\frac{\log n}{m}}.
$$
\end{lemma}

\begin{proof}
We intersect the events in Lemmas~\ref{lem:dispersion-complementary-inversion} and~\ref{lem:shared-schur-fluctuations}, the event of \eqref{eq:discrete-Bnorm} for $B$, and the event $\|P_{\mathrm{mid}}BP\|\le C\sqrt{\log n}$ from the intermediate-frequency estimate. The intersection has probability tending to one. By \eqref{eq:discrete-complement-norm},
$$
 \|N_{\mathrm{mid}}(c)BP\|
 \le \frac{Cg^2}{m}\|P_{\mathrm{mid}}BP\|
 \le \frac{Cg^2\sqrt{\log n}}{m}.
$$
On the range of $P_{\mathrm{hi}}$, we use $N_{\mathrm{hi}}(c)^2\le\|N_{\mathrm{hi}}(c)\|N_{\mathrm{hi}}(c)$. Since $0\le N_{\mathrm{hi}}(c)\le N_0(c)$,
$$
 \begin{aligned}
 \|N_{\mathrm{hi}}(c)BP\|^2
 &=\|PBN_{\mathrm{hi}}(c)^2BP\|\\
 &\le \|N_{\mathrm{hi}}(c)\|\|PBN_{\mathrm{hi}}(c)BP\|
 \le \frac Cm\|\Sigma_0(c)\|.
 \end{aligned}
$$
By \eqref{eq:discrete-mean-self-energy} and \eqref{eq:discrete-self-energy-fluctuation}, $\sup_{c\in I_p}\|\Sigma_0(c)\|\le C$. Adding the bounds for $N_{\mathrm{mid}}(c)BP$ and $N_{\mathrm{hi}}(c)BP$ gives
$$
 \|N_0(c)QBP\|
 \le C\left(\frac{g^2\sqrt{\log n}}{m}+\frac{1}{\sqrt m}\right)
 \le \frac{C}{\sqrt m},
$$
since $g^2\sqrt{\log n/m}=o(1)$.

On $\operatorname{Ran}Q$, the relation $R_Q(c)^{-1}=N_0(c)^{-1}-QBQ$ gives
$$
 R_Q(c)QBP=(I-N_0(c)QBQ)^{-1}N_0(c)QBP.
$$
By \eqref{eq:discrete-complement-norm} and \eqref{eq:discrete-Bnorm},
$$
 \sup_{c\in I_p}\|N_0(c)QBQ\|
 \le Cg^2\sqrt{\log n/m}=o(1).
$$
Consequently $\|(I-N_0(c)QBQ)^{-1}\|\le2$ uniformly for $c\in I_p$ for all sufficiently large $n$, which proves \eqref{eq:discrete-compressed-resolvents}. The identity $R_Q(c)-N_0(c)=N_0(c)QBQ R_Q(c)$ now gives
$$
 \begin{aligned}
 \|\Sigma(c)-\Sigma_0(c)\|
 &=\|(N_0(c)QBP)^*QBQ R_Q(c)QBP\|\\
 &\le \|N_0(c)QBP\|\,\|B\|\,\|R_Q(c)QBP\|
 \le C\sqrt{\frac{\log n}{m}} .
 \end{aligned}
$$
The triangle inequality, with the estimates on $\Sigma(c)-\Sigma_0(c)$, $\Sigma_0(c)-\mathbb E\Sigma_0(c)$ in \eqref{eq:discrete-self-energy-fluctuation}, and $\mathbb E\Sigma_0(c)-c_0P$ in \eqref{eq:discrete-mean-self-energy}, gives
$$
 \sup_{c\in I_p}\|\Sigma(c)-c_0P\|
 \le C\left(\sqrt{\frac{\log n}{m}}+\frac{w}{m^2}+\frac{\log m}{m}\right).
$$
Here $w/m^2=\pi m^{-4/5}=o(\sqrt{\log n/m})$ and $\log m/m\le\log n/m=o(\sqrt{\log n/m})$.
\end{proof}

\subsection{Pointwise error in the Fourier truncation of an eigenvector}

For a unit eigenvector $u$ with eigenvalue $t_c$, Lemma~\ref{lem:shared-schur-replacement} gives $\|Qu\|_2\le Cm^{-1/2}$. At $y=x/\ell_0$, the interpolated retained vector equals $\sqrt{\ell_0}(Pu)(x)$ by \eqref{eq:subcritical-fourier-interpolation}. Thus we need $\|Qu\|_\infty=o(\ell_0^{-1/2})$ to make the difference from $\sqrt{\ell_0}\,u(x)$ tend to zero uniformly in $x$, where $\ell_0^{-1/2}\asymp m^{-5/6}$. We bound the row norms of $N_0(c)$ by summing the squared Fourier multipliers. Applying the resolvent identity to $(R_Q(c)-N_0(c))QBP$ gives $N_0(c)$ on the left, where we can use its row norms, and $R_Q(c)QBP$ on the right, where we can use its operator norm.

\begin{lemma}[Coordinate bound for $R_Q(c)QBP$]
\label{lem:shared-omitted-row}
Under the assumptions of Lemma~\ref{lem:shared-schur-replacement}, with probability tending to one $t_cI-QA_GQ$ is positive definite on $\operatorname{Ran}Q$ for every $c\in I_p$ and
$$
 \sup_{c\in I_p}\|R_Q(c)QBP\|_{2\to\infty}\le C\frac{\sqrt{\log n}}{m}.
$$
\end{lemma}

\begin{proof}
For any matrix $T$ on $\mathbb C^n$, $\|T\|_{2\to\infty}=\max_x\|T^*\mathbf e_x\|_2$. The matrix $N_0(c)$ is self-adjoint, and the Fourier coefficients of $\mathbf e_x$ have modulus $n^{-1/2}$. The gap bounds in the proof of Lemma~\ref{lem:dispersion-complementary-inversion} give $D_k\ge c_1m^3|k|^2/n^2$ on the intermediate frequencies and $D_k\ge c_2m$ on the high frequencies. Parseval's identity therefore gives, for every $x$ and $c\in I_p$,
\begin{equation}
\label{eq:discrete-complement-row}
 \begin{aligned}
 \|N_0(c)\mathbf e_x\|_2^2
 &=\frac1n\sum_{|k|>M_n}\frac{1}{(D_k+c)^2}\\
 &\le \frac{C}{n}\sum_{|k|>n/(\pi m)}m^{-2}
     +\frac{Cn^3}{m^6}\sum_{M_n<|k|\le n/(\pi m)}|k|^{-4}\\
 &\le C\left(m^{-2}+\frac{n^3}{m^6 M_n^3}\right)
 \le Cm^{-2}.
 \end{aligned}
\end{equation}
Here the sum of $|k|^{-4}$ is at most $2\int_{M_n}^{\infty}t^{-4}\,dt$. Since $M_n\sim n/w$ and $w=\pi m^{6/5}$, the second term is $O(w^3/m^6)=O(m^{-12/5})$.

We intersect the event of Lemma~\ref{lem:shared-schur-replacement} with the event in \eqref{eq:discrete-Bnorm} for $B$ and the event in \eqref{eq:discrete-compressed-row-bound} for $N=N_0(c_0)$ and $\mathcal S=E(H)$. This intersection has probability tending to one. We first estimate $\|N_0(c_0)BP\|_{2\to\infty}$ and then use the resolvent identity to bound the variation in $c$. At $c_0$, \eqref{eq:discrete-compressed-row-bound} and \eqref{eq:discrete-complement-row} give
$$
 \|N_0(c_0)BP\|_{2\to\infty}
 \le C\|N_0(c_0)\|_{2\to\infty}\sqrt{\frac{m\log n}{w}}
 \le C\sqrt{\frac{\log n}{mw}}.
$$
Since $N_0(c)Q=N_0(c)$, the resolvent identity on $\operatorname{Ran}Q$ gives
$$
 (N_0(c)-N_0(c_0))BP=(c_0-c)N_0(c)N_0(c_0)QBP.
$$
By \eqref{eq:discrete-complement-row} and \eqref{eq:discrete-compressed-resolvents}, this yields
$$
 \|(N_0(c)-N_0(c_0))BP\|_{2\to\infty}
 \le |c-c_0|\,\|N_0(c)\|_{2\to\infty}\,\|N_0(c_0)QBP\|
 \le Cm^{-3/2}.
$$
The ratio of $m^{-3/2}$ to $\sqrt{\log n/(mw)}$ is $\sqrt{w}/(m\sqrt{\log n})=o(1)$. Hence the bound at $c_0$ holds, with a larger constant, for all $c\in I_p$.

From $N_0(c)^{-1}-R_Q(c)^{-1}=QBQ$ on $\operatorname{Ran}Q$ we obtain
$$
 (R_Q(c)-N_0(c))QBP=N_0(c)QBQ R_Q(c)QBP.
$$
We use \eqref{eq:discrete-complement-row} for the $2\to\infty$ norm of $N_0(c)$ and \eqref{eq:discrete-compressed-resolvents} for the operator norm of $R_Q(c)QBP$. This gives
$$
 \begin{aligned}
 \|(R_Q(c)-N_0(c))QBP\|_{2\to\infty}
 &\le \|N_0(c)\|_{2\to\infty}\,\|B\|\,\|R_Q(c)QBP\|\\
 &\le \frac{C}{m}\sqrt{m\log n}\,m^{-1/2}
 = C\frac{\sqrt{\log n}}{m}.
 \end{aligned}
$$
Adding the bound on $\|N_0(c)BP\|_{2\to\infty}$ proves the lemma, since $w\ge m$. All estimates hold for every $c\in I_p$ on the same event.
\end{proof}

If $u$ is a unit eigenvector with eigenvalue $t_c$, then $Qu=R_Q(c)QBPu$, and the $2\to\infty$ bound in the lemma gives $\|Qu\|_\infty\le C\sqrt{\log n}/m$.

\subsection{Coupling the centered degrees to white noise}
\label{subsec:subcritical-degree-coupling}

We assign each edge $\{x,x+h\}$, $1\le h\le m$, to its starting vertex $x$, so the sums of centered indicators assigned to distinct vertices are independent. In the degree sum over an arc, an edge with both endpoints in the arc appears twice. The difference between this degree sum and twice the sum assigned to vertices in the arc therefore involves only edges with exactly one endpoint in the arc. We bound this difference simultaneously over all arcs with a fixed starting vertex and couple the partial sums of the independent indicators to Brownian motion. Integration by parts then compares $\varepsilon_0^{-1}\sum_xd_x|v(x)|^2$ with the white-noise pairing against $|Jv|^2$.

\begin{lemma}[Coupling of the quadratic forms]
\label{lem:loc-degree-coupling}
There is a coupling of the graph and real white noise $\xi_L$ on $\mathbb T_L$ such that, with probability tending to one, every $v\in\operatorname{Ran}P$ satisfies
\begin{equation}
\label{eq:loc-degree-coupling}
 \left|
 \frac{1}{\varepsilon_0}\sum_{x=1}^n d_x|v(x)|^2
 -\langle \xi_L,|Jv|^2\rangle
 \right|
 \le C m^{-1/3}\sqrt{\log n}
 \bigl(\|Jv\|_2^2+\|(Jv)'\|_2^2\bigr).
\end{equation}
\end{lemma}

\begin{proof}
We represent the vertices by $1,\ldots,n$, with addition modulo $n$, and use the notation $\eta_h(x)=\eta_{\{x,x+h\}}$ for $1\le h\le m$. For each edge exactly one orientation has displacement in $\{1,\ldots,m\}$, since $m<n/2$. Thus the $nm$ variables $\eta_h(x)$ are independent, centered, and of variance $\sigma^2=p(1-p)$. For $I_j=\{1,\ldots,j\}$ and $0\le j\le n$, we define
$$
 S_j=\sum_{x=1}^j d_x,\qquad
 T_j=\sum_{x=1}^j\sum_{h=1}^m\eta_h(x),
 \qquad S_0=T_0=0.
$$
The coefficients of $\eta_h(x)$ in $S_j$ and $2T_j$ are $\mathbf1_{I_j}(x)+\mathbf1_{I_j}(x+h)$ and $2\mathbf1_{I_j}(x)$, respectively. Their difference gives
$$
 S_j-2T_j
 =\sum_{x=1}^n\sum_{h=1}^m
 \bigl(\mathbf1_{I_j}(x+h)-\mathbf1_{I_j}(x)\bigr)\eta_h(x).
$$
The indicator of an arc changes value at most twice as one goes around the circle. For each $h$ we therefore have
$$
 \sum_x |\mathbf1_{I_j}(x+h)-\mathbf1_{I_j}(x)|
 \le \sum_{r=0}^{h-1}\sum_x
          |\mathbf1_{I_j}(x+r+1)-\mathbf1_{I_j}(x+r)|
 \le 2h.
$$
There are at most $m(m+1)$ nonzero summands in $S_j-2T_j$, each centered and supported in an interval of length one. Hoeffding's inequality \cite[Theorem~2, Eq.~(2.6)]{Hoeffding1963} and a union bound yield
$$
 \mathbb P\left(\max_{0\le j\le n}|S_j-2T_j|>u\right)
 \le 2(n+1)\exp\left(-\frac{2u^2}{m(m+1)}\right).
$$
For $u=2m\sqrt{\log n}$ the right hand side is $O(n^{-3})$.

We order the edges lexicographically by $(x,h)$, so that $T_j$ is the sum of the first $mj$ indicators in this order. The variables $\eta_h(x)/\sigma$ have a common lattice distribution with mean zero, variance one, and a finite exponential moment. The Koml\'os--Major--Tusn\'ady theorem \cite[Theorem~1(ii), Eq.~(1.1)]{KomlosMajorTusnady1975} couples their partial sums to those of independent standard normal variables. Realizing the Gaussian variables as the increments of a Brownian motion $W$ at integer times, with independent Brownian bridges between those times, gives
$$
 \mathbb P\left(\max_{0\le j\le n}|T_j-\sigma W(mj)|>
                  C_1\log(nm)+z\right)\le C_2 e^{-c_1 z},
 \qquad z\ge0,
$$
where the constants depend only on $p$. With $z=2c_1^{-1}\log n$ this gives an error of order $\log(nm)$ outside an event of probability $O(n^{-2})$.

We set $y_j=j/\ell_0$ and $W_L(y)=(m\ell_0)^{-1/2}W(m\ell_0 y)$, a standard Brownian motion on $[0,L]$. At the mesh points, the identity $\varepsilon_0\sqrt{\ell_0}=2\sigma\sqrt m$ gives
$$
 \frac{2\sigma W(mj)}{\varepsilon_0\ell_0}
 =\frac{2\sigma\sqrt{m}}{\varepsilon_0\sqrt{\ell_0}}W_L(y_j)
 =W_L(y_j).
$$
For $y\in[0,L]$, we write $S^\sharp(y)=S_{\lfloor y\ell_0\rfloor}/(\varepsilon_0\ell_0)$. The step function $S^\sharp$ has jump $d_j/(\varepsilon_0\ell_0)$ at $y_j$. Vertex $0$ in $\mathbb Z_n$ is represented by $j=n$ at $y_n=L$. Combining the bounds on $S_j-2T_j$ and $T_j-\sigma W(mj)$, we obtain, with probability $1-O(n^{-2})$,
$$
 \max_{0\le j\le n}|S^\sharp(y_j)-W_L(y_j)|
 \le \frac{\max_j|S_j-2T_j|+2\max_j|T_j-\sigma W(mj)|}
          {\varepsilon_0\ell_0}
 \le C\frac{m\sqrt{\log n}+\log(nm)}{\varepsilon_0\ell_0}.
$$
Between adjacent mesh points, $S^\sharp$ is constant on the half-open interval $[y_j,y_{j+1})$. The reflection principle gives
$$
 \mathbb P\left(\sup_{y_j\le y\le y_{j+1}}
       |W_L(y)-W_L(y_j)|>u\right)\le 4e^{-u^2\ell_0/2}.
$$
For $u=\sqrt{6(\log n)/\ell_0}$, a union bound gives probability at most $4n^{-2}$ that any of the $n$ intervals has a larger Brownian fluctuation. On the event that both the mesh point estimates and the bounds between mesh points hold,
$$
 \begin{aligned}
 \|S^\sharp-W_L\|_\infty
 &\le C\left(\frac{m\sqrt{\log n}+\log(nm)}{\varepsilon_0\ell_0}
              +\sqrt{\frac{\log n}{\ell_0}}\right)\\
 &\le C\left(m^{-1/3}\sqrt{\log n}+m^{-4/3}\log n
                    +m^{-5/6}\sqrt{\log n}\right),
 \end{aligned}
$$
using $\varepsilon_0\ell_0\asymp m^{4/3}$, $\ell_0\asymp m^{5/3}$ and $m<n/2$. Dividing the last two terms by the first gives $m^{-1}\sqrt{\log n}$ and $m^{-1/2}$, both tending to zero under $\log^5 n=o(m)$. Hence with probability $1-O(n^{-2})$,
\begin{equation}
\label{eq:loc-primitive-error}
 \|S^\sharp-W_L\|_\infty\le C m^{-1/3}\sqrt{\log n}.
\end{equation}

The total increment $W_L(L)$ determines the constant mode of the white noise, and subtracting the line joining the endpoints leaves the Brownian bridge. For smooth periodic $f$, we define
$$
 \langle\xi_L,f\rangle
 =W_L(L)f(L)-\int_0^L W_L(y)f'(y)\,dy .
$$
For deterministic real $f$, integration by parts identifies this expression with $\int_0^L f\,dW_L$. These integrals are jointly centered Gaussian, with
$$
 \mathbb E[\langle\xi_L,f\rangle\langle\xi_L,g\rangle]
 =\int_0^L f(y)g(y)\,dy,\qquad
 \langle\xi_L,1\rangle=W_L(L).
$$
Thus $\xi_L$ is white noise on $\mathbb T_L$. In distributional terms it is the derivative of the periodic Brownian bridge $W_L(y)-yW_L(L)/L$ plus the constant $W_L(L)/L$.

For a retained vector $v$, we put $u=Jv$ and $f=|u|^2$. The interpolation formula \eqref{eq:subcritical-fourier-interpolation} gives $f(y_j)=\ell_0|v(j)|^2$. The Stieltjes integral against $S^\sharp$ is therefore
$$
 \int_{(0,L]} f\,dS^\sharp
 =\sum_{j=1}^n\frac{d_j}{\varepsilon_0\ell_0}f(y_j)
 =\frac{1}{\varepsilon_0}\sum_{j=1}^n d_j|v(j)|^2 .
$$
Since $S^\sharp(0)=0$, Stieltjes integration by parts gives $\int_{(0,L]}f\,dS^\sharp=S^\sharp(L)f(L)-\int_0^L S^\sharp(y)f'(y)\,dy$. We subtract the white-noise pairing and write $E_{\mathrm{prim}}=S^\sharp-W_L$. The identity $\int_0^L y f'(y)\,dy=Lf(L)-\int_0^L f(y)\,dy$ isolates the constant term $E_{\mathrm{prim}}(L)/L$ in the difference of the two potentials.
$$
 \begin{aligned}
 \int_{(0,L]} f\,dS^\sharp-\langle\xi_L,f\rangle
 &=E_{\mathrm{prim}}(L)f(L)-\int_0^L E_{\mathrm{prim}}(y)f'(y)\,dy\\
 &=\frac{E_{\mathrm{prim}}(L)}L\int_0^L f(y)\,dy
  -\int_0^L\left(E_{\mathrm{prim}}(y)-\frac{y}{L}E_{\mathrm{prim}}(L)\right) f'(y)\,dy.
 \end{aligned}
$$
Since $f'=2\operatorname{Re}(\overline u u')$, the Cauchy--Schwarz inequality gives $\|f'\|_1\le 2\|u\|_2\|u'\|_2$. Also $L^{-1}=\ell_0/n\le C$ by $m\le C_*n^{3/5}$. The error is therefore bounded by
$$
 \|E_{\mathrm{prim}}\|_\infty
 \left(L^{-1}\|u\|_2^2+4\|u\|_2\|u'\|_2\right)
 \le C\|E_{\mathrm{prim}}\|_\infty\bigl(\|u\|_2^2+\|u'\|_2^2\bigr).
$$
The bound on $\|E_{\mathrm{prim}}\|_\infty$ in \eqref{eq:loc-primitive-error} holds on an event defined by the graph and the Brownian path. On that event the quadratic form estimate \eqref{eq:loc-degree-coupling} holds for every $v\in\operatorname{Ran}P$.
\end{proof}

\subsection{Proof of Theorem~\ref{thm:shared-graph-continuum}}

On the probability space of Lemma~\ref{lem:loc-degree-coupling}, the graph has its original marginal distribution. By the union bound, the estimates in Lemmas~\ref{lem:dispersion-complementary-inversion}, \ref{lem:shared-centered-degree-approximation}, \ref{lem:shared-schur-replacement} and~\ref{lem:shared-omitted-row} therefore hold together with \eqref{eq:loc-degree-coupling} on an event of probability tending to one. On this event $t_cI-QA_GQ$ is positive definite on $\operatorname{Ran}Q$ for every $c\in I_p$, and \eqref{eq:discrete-inertia} gives
$$
 \#\{j:\lambda_j(A_G)>t_c\}
 =\#\{j:\lambda_j(F(c)|_{\operatorname{Ran}P})>t_c\}
 \qquad(c\in I_p).
$$
For a unit eigenvector $u$ of $A_G$ with eigenvalue $t_c$, the equation on $\operatorname{Ran}Q$ gives $Qu=R_Q(c)QBPu$. Applying the operator norm bound in \eqref{eq:discrete-compressed-resolvents} and the $2\to\infty$ bound in Lemma~\ref{lem:shared-omitted-row} to $Pu$, with $\|Pu\|_2\le1$, proves \eqref{eq:discrete-eigenvector-recovery} and \eqref{eq:discrete-eigenvector-recovery-sup}.

To compare the forms, we first bound the contribution of the weighted edge differences and the error from replacing the Schur correction by $c_0P$. For $v\in\operatorname{Ran}P$, the identities $PA_GP=2mpP-P\mathsf{D}P+PBP$ and $\nu_n=2mp+c_0$ give
$$
 \begin{aligned}
 \langle v,(F(c)-\nu_nP)v\rangle
 &=-\langle v,\mathsf{D}v\rangle+\sum_x d_x|v(x)|^2
   +E_B(v)+\langle v,(\Sigma(c)-c_0P)v\rangle,\\
 E_B(v)&=\langle v,Bv\rangle-\sum_x d_x|v(x)|^2 .
 \end{aligned}
$$
Lemma~\ref{lem:shared-centered-degree-approximation} bounds $|E_B(v)|$ by $C\sqrt{\log n/w}\,\langle v,\mathsf{D}v\rangle$. By Lemma~\ref{lem:shared-schur-replacement}, $\sup_{c\in I_p}\|\Sigma(c)-c_0P\|\le C\sqrt{\log n/m}$. Therefore
\begin{equation}
\label{eq:discrete-effective-form}
 \begin{aligned}
 &\left|\langle v,(F(c)-\nu_nP)v\rangle+\langle v,\mathsf{D}v\rangle
                  -\sum_xd_x|v(x)|^2\right|\\
 &\qquad \le C\sqrt{\frac{\log n}{w}}\,\langle v,\mathsf{D}v\rangle
             +C\sqrt{\frac{\log n}{m}}\|v\|_2^2 .
 \end{aligned}
\end{equation}
The term from the Schur correction is at most $C\delta_{0,n}\|v\|_2^2$ after division by $\varepsilon_0\asymp m^{-1/3}$.

We write $v=\sum_{|k|\le M_n}v_kf_k$ and $f=Jv$. The graph kinetic energy is $\sum_kD_k|v_k|^2$, and $\|f'\|_2^2=\sum_k(2\pi k/L)^2|v_k|^2$. Since $\varepsilon_0\ell_0^2=pm^3/3$ and $n=L\ell_0$, \eqref{eq:discrete-dispersion} gives
$$
 \begin{aligned}
 \left|\varepsilon_0^{-1}\langle v,\mathsf{D}v\rangle-\|f'\|_2^2\right|
 &\le\sum_{|k|\le M_n}|v_k|^2
       \left|\frac{D_k}{\varepsilon_0}-(2\pi k/L)^2\right|\\
 &\le C(m^{-1}+g^{-2})\|f'\|_2^2.
 \end{aligned}
$$
It follows that $\varepsilon_0^{-1}\langle v,\mathsf{D}v\rangle\le C\|f'\|_2^2$, so the error from $E_B(v)$ in \eqref{eq:discrete-effective-form} is at most $C\sqrt{\log n/w}\,\|f'\|_2^2$ after division by $\varepsilon_0$. We now use \eqref{eq:loc-degree-coupling} to replace the rescaled degree term by the white-noise potential. Since $\|v\|_2=\|f\|_2$, the bounds give
$$
 \begin{aligned}
 |\langle f,(Z(c)-H_{M_n})f\rangle|
 &\le C\left(m^{-1}+g^{-2}+\sqrt{\frac{\log n}{w}}+\delta_{1,n}\right)\|f'\|_2^2\\
 &\quad+C(\delta_{0,n}+\delta_{1,n})\|f\|_2^2 .
 \end{aligned}
$$
The derivative coefficient is at most $C\delta_{1,n}$ because
$$
 m^{-1}+g^{-2}+\sqrt{\frac{\log n}{w}}
 =m^{-1}+m^{-2/5}+\pi^{-1/2}m^{-3/5}\sqrt{\log n}
 \le C m^{-1/3}\sqrt{\log n}.
$$
Since $\delta_{1,n}\le\delta_{0,n}$, the coefficient of $\|f\|_2^2$ is at most $C\delta_{0,n}$. Thus \eqref{eq:comparison-form} holds for every $f\in\operatorname{Ran}P_{M_n}$ and $c\in I_p$ on the common event.\hfill\qedsymbol

\section{The limit at critical bandwidth}
\label{sec:critical-convergence-proof}

To prove Theorem~\ref{thm:critical-stochastic-Hill-limit}, we take the inverse of the full rescaled adjacency matrix at a real shift, embed this inverse in $L^2(\mathbb T)$, and compare it in operator norm with the inverse of the periodic operator at the same shift. We choose the shift above the spectrum of the periodic operator and show that it also lies above the graph spectrum with probability tending to one. At such a shift, the largest eigenvalues of the inverses correspond in order to the largest eigenvalues of the original operators, with their eigenspaces preserved. Convergence at the real shift will also give convergence of the resolvents at nonreal parameters.

Throughout the section we assume $m/n^{3/5}\to\rho\in(0,\infty)$ and write $\gamma=\gamma_\rho$. In particular, $\log^5 n=o(m)$ and $m\le C_*n^{3/5}$ for some fixed $C_*$, so the uniform form estimate of Theorem~\ref{thm:shared-graph-continuum} applies.

\subsection{Convergence of the shifted inverses}

Theorem~\ref{thm:shared-graph-continuum} compares the graph and continuum forms after the graph modes with $|k|>M_n$ have been eliminated. At critical bandwidth the circumference $L_n$ tends to a positive finite limit, so dilation to the unit circle leaves the order of the derivative error unchanged. On an $L^2$-normalized Fourier mode of frequency $M_n\asymp n^{7/25}$, the term $\delta_{1,n}\|f'\|_2^2$ in the bound is of order $n^{9/25}\sqrt{\log n}$. Taking the supremum of the bound over unit vectors would therefore give an estimate that grows with $n$. For a sufficiently large real shift $E_\xi$, the form of $E_\xi I-\mathcal H_\gamma$ is bounded below by a positive multiple of $\|f\|_{H^1}^2$. The form error is then at most a vanishing multiple of this positive form, which suffices to compare inverses by the following lemma.

\begin{lemma}[Convergence of inverses under relative form bounds]
\label{lem:critical-inverse-comparison}
Let $t$ be a densely defined closed positive sesquilinear form on a Hilbert space $\mathcal X$, with $t[u]\ge\|u\|_{\mathcal X}^2$. Suppose its domain $\mathcal V$, equipped with the norm $\|u\|_t=t[u]^{1/2}$, has a compact inclusion $i\colon\mathcal V\to\mathcal X$. Let $\mathcal W_n\subset\mathcal V$ be finite-dimensional subspaces whose orthogonal projections $E_n$ in the $t$ inner product converge strongly to the identity on $\mathcal V$. Suppose that $S_n$ is self-adjoint on $\mathcal W_n$ for the inner product inherited from $\mathcal X$ and that
\begin{equation}
\label{eq:critical-abstract-relative-form}
 \big|\langle u,S_nu\rangle_{\mathcal X}-t[u]\big|
 \le\epsilon_n t[u],\qquad u\in\mathcal W_n,\qquad 0\le\epsilon_n<1.
\end{equation}
Let $T$ be the inverse of the positive self-adjoint operator associated with $t$. Then $T=ii^*$, $S_n\ge(1-\epsilon_n)I$, and $\|S_n^{-1}\|_{\op}\le(1-\epsilon_n)^{-1}$. Extend $S_n^{-1}$ by zero on $\mathcal W_n^\perp$ in $\mathcal X$. Then
\begin{equation}
\label{eq:critical-abstract-inverse-bound}
 \begin{aligned}
 \|S_n^{-1}-iE_ni^*\|_{\op}
 &\le\frac{\epsilon_n}{1-\epsilon_n},\\
 \|iE_ni^*-T\|_{\op}
 &\le\|(I-E_n)i^*\|_{\mathcal X\to\mathcal V}\longrightarrow0.
 \end{aligned}
\end{equation}
In particular, if $\epsilon_n\to0$, then $S_n^{-1}\to T$ in operator norm.
\end{lemma}
\begin{proof}
See Appendix~\ref{subsec:appendix-lem-critical-inverse-comparison}.
\end{proof}

The next proposition applies this lemma on the retained modes and then recovers the inverse on the full graph space by the block inverse formula. For a bounded interval $\mathcal I$, we choose the shift above $\sup\mathcal I$ as well as above the continuum spectrum, so that $\lambda\mapsto(E_\xi-\lambda)^{-1}$ sends $\mathcal I$ to a bounded interval separated from zero.

\begin{proposition}[Shifted inverse of the full adjacency matrix]
\label{prop:critical-shifted-inverse}
For any nonempty bounded interval $\mathcal I$, there is a coupling of the graphs with periodic white noise $\xi$ and an almost surely finite shift $E_\xi>\sup\mathcal I$ such that $E_\xi I-\mathcal H_\gamma\ge I$. There are measurable events $\mathcal E_n$ with $\mathbb P(\mathcal E_n)\to1$ on which $E_\xi I-\widetilde A_n$ is positive definite and the estimates of Theorem~\ref{thm:shared-graph-continuum} and Lemmas~\ref{lem:dispersion-complementary-inversion} and~\ref{lem:shared-schur-replacement} hold for every $c\in I_p$. If $T_n=\mathcal J_n(E_\xi I-\widetilde A_n)^{-1}\mathcal J_n^*$ on $\mathcal E_n$ and $T_n=0$ elsewhere, then $T_n$ converges in probability in operator norm to $T=(E_\xi I-\mathcal H_\gamma)^{-1}$.
\end{proposition}

\begin{proof}
After dilation, the continuum form at size $n$ has kinetic coefficient $\gamma_n$ and a periodic white-noise potential on the unit circle. To compare it with the limiting form, we use the same white noise at every size. We construct this coupling from a single Brownian path on $[0,1]$, preserving at each size the joint distribution of the graph and the Brownian path in the degree comparison.

We take $(G^{(n)},W_{L_n})$ with the joint distribution constructed in Section~\ref{subsec:subcritical-degree-coupling}. For every $n$, the rescaled path $W^{(n)}(t)=L_n^{-1/2}W_{L_n}(L_nt)$ has Wiener measure $\mu$ on $C([0,1])$. For each graph realization $\mathfrak g$ at size $n$, we define
$$
 \mu_{n,\mathfrak g}(A)=\mathbb P(G^{(n)}=\mathfrak g,\ W^{(n)}\in A),
 \qquad A\subseteq C([0,1])\text{ Borel}.
$$
Since $\sum_{\mathfrak g}\mu_{n,\mathfrak g}=\mu$, each $\mu_{n,\mathfrak g}$ has a nonnegative density $K_n(\mathfrak g,\cdot)$ with respect to $\mu$, and $\sum_{\mathfrak g} K_n(\mathfrak g,w)=1$ for $\mu$-almost every $w$. The exceptional sets can be combined into a single $\mu$-null set because the sizes are countable. We take $W$ of distribution $\mu$ and sample each graph $G_n$ conditional on $W=w$ using the probabilities $K_n(\mathfrak g,w)$, so that
$$
 \mathbb P(G_n=\mathfrak g,\ W\in A)
 =\int_A K_n(\mathfrak g,w)\,\mu(dw)=\mu_{n,\mathfrak g}(A).
$$
Thus for each $n$ the pair $(G_n,\sqrt{L_n}W(\cdot/L_n))$ has the distribution of the graph and Brownian path used in the form estimate. From now on we write $G$ for $G_n$, put $W_{L_n}(y)=\sqrt{L_n}W(y/L_n)$, and define $\xi$ from $W$ by the periodic pairing of Section~\ref{subsec:subcritical-degree-coupling}.

Since $L_{\gamma_n}=L_n$, the unitary dilation $\mathcal S_{\gamma_n}\colon L^2(\mathbb T_{L_n})\to L^2(\mathbb T)$ of Proposition~\ref{prop:critical-Hill-exact-spatial-scaling} allows us to compare the two forms on the unit circle. The formula $(\mathcal S_{\gamma_n}u)(t)=\sqrt{L_n}u(L_nt)$ gives $\mathcal S_{\gamma_n}Jf_k=e_k$ for each $|k|\le M_n$, so $\mathcal S_{\gamma_n}J=\mathcal J_n|_{\operatorname{Ran}P}$, with range $\mathcal W_n=\operatorname{span}\{e_k:|k|\le M_n\}$.

The periodic pairing and the identity for $W_{L_n}$ give, for smooth periodic $\psi$ on $\mathbb T_{L_n}$,
$$
 \begin{aligned}
 \langle\xi_{L_n},\psi\rangle
 &=W_{L_n}(L_n)\psi(L_n)-\int_0^{L_n}W_{L_n}(y)\psi'(y)\,dy\\
 &=\sqrt{L_n}\left(W(1)\psi(L_n)-\int_0^1 W(t)L_n \psi'(L_nt)\,dt\right)\\
 &=\sqrt{L_n}\langle\xi,\psi(L_n\cdot)\rangle .
 \end{aligned}
$$
For $f\in\mathcal W_n$ and $u=\mathcal S_{\gamma_n}^*f$, we have $u(y)=L_n^{-1/2}f(y/L_n)$ and $u'(y)=L_n^{-3/2}f'(y/L_n)$. Applying the pairing identity to $\psi=|u|^2$ and changing variables in the kinetic term gives
$$
 \|u'\|_2^2=L_n^{-2}\|f'\|_2^2,
 \qquad
 \langle\xi_{L_n},|u|^2\rangle=L_n^{-1/2}\langle\xi,|f|^2\rangle.
$$
On $\mathcal W_n$, we set $\widetilde Z_n(c)=c_{\gamma_n}\mathcal S_{\gamma_n} Z(c)\mathcal S_{\gamma_n}^*$, where $Z(c)$ is the matrix in \eqref{eq:Z-definition} and the factor $c_{\gamma_n}=\varepsilon_0/\alpha_n$ converts to the eigenvalue scale of Theorem~\ref{thm:critical-stochastic-Hill-limit}. By \eqref{eq:main-results-Anderson-scaling-parameters}, $c_{\gamma_n}L_n^{-2}=\gamma_n$ and $c_{\gamma_n}L_n^{-1/2}=\sqrt2$, so the comparison form on the unit circle is
$$
 c_{\gamma_n}\bigl(-\|u'\|_2^2+\langle\xi_{L_n},|u|^2\rangle\bigr)
 =-\gamma_n\|f'\|_2^2+\sqrt2\langle\xi,|f|^2\rangle
 =\mathfrak h_{\gamma_n}[f].
$$
Applying \eqref{eq:comparison-form} to $u$ yields, simultaneously for all $c\in I_p$ and $f\in\mathcal W_n$ on the event in Theorem~\ref{thm:shared-graph-continuum},
$$
 \big|\langle f,\widetilde Z_n(c)f\rangle-\mathfrak h_{\gamma_n}[f]\big|
 \le Cc_{\gamma_n}\bigl(\delta_{0,n}\|f\|_2^2+\delta_{1,n}L_n^{-2}\|f'\|_2^2\bigr).
$$
Under the coupling the potential terms agree, so $\mathfrak h_{\gamma_n}[f]-\mathfrak h_\gamma[f]=(\gamma-\gamma_n)\|f'\|_2^2$. Since $\gamma_n\to\gamma>0$, the factors $c_{\gamma_n}$ and $L_n^{-1}$ are bounded. We thus obtain, on the same event,
\begin{equation}
\label{eq:critical-form-common}
 \begin{split}
 \big|\langle f,\widetilde Z_n(c)f\rangle-\mathfrak h_\gamma[f]\big|
 &\le \delta_n\|f\|_{H^1(\mathbb T)}^2
 \quad(f\in\mathcal W_n,\ c\in I_p),\\
 \delta_n&=C(\delta_{0,n}+\delta_{1,n})+|\gamma_n-\gamma|\longrightarrow0.
 \end{split}
\end{equation}

To bound the error in \eqref{eq:critical-form-common} relative to $E_\xi\|f\|_2^2-\mathfrak h_\gamma[f]$, we choose $E_\xi$ so that this form is bounded below by a positive multiple of $\|f\|_{H^1}^2$. We obtain the required bound by separating the constant component of the white noise, writing $\xi=\xi_0+\beta'$ with $\xi_0=W(1)$ and $\beta(t)=W(t)-tW(1)$. Since $\beta(0)=\beta(1)=0$, integration by parts on the circle gives, for $f\in H^1(\mathbb T)$,
$$
 \langle\xi,|f|^2\rangle=\xi_0\|f\|_2^2-\int_0^1\beta(t)(|f|^2)'(t)\,dt.
$$
By $\|(|f|^2)'\|_1\le2\|f\|_2\|f'\|_2$ and Young's inequality,
$$
 \begin{aligned}
 \sqrt2|\langle\xi,|f|^2\rangle|
 &\le \sqrt2|\xi_0|\|f\|_2^2+2\sqrt2\|\beta\|_\infty\|f\|_2\|f'\|_2\\
 &\le C_\xi\|f\|_2^2+\tfrac{\gamma}{2}\|f'\|_2^2,
 \qquad C_\xi=\sqrt2|\xi_0|+4\gamma^{-1}\|\beta\|_\infty^2 .
 \end{aligned}
$$
With $E_\xi=1+\max\{C_\xi,\sup\mathcal I\}$, this estimate implies that for every $f\in H^1(\mathbb T)$,
\begin{equation}
\label{eq:critical-real-coercivity}
 t[f]:=E_\xi\|f\|_2^2-\mathfrak h_\gamma[f]
 \ge \|f\|_2^2+\tfrac{\gamma}{2}\|f'\|_2^2 .
\end{equation}
The first term in the lower bound gives $E_\xi I-\mathcal H_\gamma\ge I$, and the derivative term will control the error in the retained form.

On the original adjacency scale, the shift corresponds to the trial energy $\nu_n+\alpha_n E_\xi=2mp+c_n$, with $c_n=c_0+\alpha_n E_\xi$. Since $E_\xi$ is finite almost surely and $\alpha_n\to0$, we have $c_n\to c_0$ almost surely. As $c_0$ belongs to the interior of $I_p$, the probability that $c_n\in I_p$ tends to one. For sufficiently large $n$, we write $\mathcal E_n$ for the intersection of $\{c_n\in I_p\}$ with the events on which the estimates of Theorem~\ref{thm:shared-graph-continuum} and Lemmas~\ref{lem:dispersion-complementary-inversion} and~\ref{lem:shared-schur-replacement} hold uniformly in $c\in I_p$. We take $\mathcal E_n=\varnothing$ for the remaining finitely many $n$. The uniform estimates allow us to use the random parameter $c_n$ on $\mathcal E_n$, whose probability tends to one. For $S_n=E_\xi I-\widetilde Z_n(c_n)$ on $\mathcal W_n$, \eqref{eq:critical-form-common} and \eqref{eq:critical-real-coercivity} yield
$$
 \big|\langle f,S_nf\rangle-t[f]\big|
 \le\delta_n\|f\|_{H^1}^2
 \le C_\rho\delta_n t[f],\qquad f\in\mathcal W_n.
$$
We take $n$ large enough that $C_\rho\delta_n<1/2$, in which case $\langle f,S_nf\rangle\ge(1-C_\rho\delta_n)\|f\|_2^2$ on $\mathcal E_n$. Consequently $S_n$ is positive definite and $\|S_n^{-1}\|_{\op}\le(1-C_\rho\delta_n)^{-1}$.

We can now compare $S_n^{-1}$ with the shifted continuum inverse by Lemma~\ref{lem:critical-inverse-comparison}, using the form $t$ on $\mathcal V=H^1(\mathbb T)$ and $\mathcal X=L^2(\mathbb T)$. The potential bound and \eqref{eq:critical-real-coercivity} show that $\|\cdot\|_t$ is equivalent to the $H^1$ norm and that the inclusion $i\colon\mathcal V\to\mathcal X$ has norm at most one. If $P_b$ is the $L^2$ projection onto $|k|\le b$, then Parseval's identity and \eqref{eq:critical-real-coercivity} give
$$
 \|(I-P_b)iu\|_2
 \le\frac{\|u'\|_2}{2\pi(b+1)}
 \le\frac{\sqrt{2/\gamma}}{2\pi(b+1)}\|u\|_t.
$$
It follows that $i$ is compact, since the finite-rank operators $P_bi$ converge to $i$ in norm. The orthogonal projections $E_n$ onto $\mathcal W_n$ in the $t$ inner product converge strongly to the identity on $\mathcal V$, since trigonometric polynomials are dense in this norm and $M_n\to\infty$.

The operator associated with $t$ is $E_\xi I-\mathcal H_\gamma$, so its inverse is $T=ii^*$. The relative error for $S_n$ on $\mathcal E_n$ is at most $C_\rho\delta_n$, so Lemma~\ref{lem:critical-inverse-comparison} gives, with $S_n^{-1}$ extended by zero on $\mathcal W_n^\perp$,
$$
 \begin{aligned}
 \|S_n^{-1}-iE_ni^*\|_{\op}
 &\le\frac{C_\rho\delta_n}{1-C_\rho\delta_n},\\
 \|iE_ni^*-T\|_{\op}
 &\le\|(I-E_n)i^*\|_{L^2\to\mathcal V}\longrightarrow0.
 \end{aligned}
$$
For almost every Brownian path, the compact inclusion and strong convergence of the projections give the second limit.

To pass from the inverse on $\mathcal W_n$ to the full graph inverse, we use the smallness of both the inverse on the eliminated modes and its product with the off-diagonal block. On $\mathcal E_n$, we write $R_Q=R_Q(c_n)$ and set $Y=R_QQBP$ from $\operatorname{Ran}P$ to $\operatorname{Ran}Q$. Lemmas~\ref{lem:dispersion-complementary-inversion} and~\ref{lem:shared-schur-replacement} give
$$
 \|R_Q\|_{\op}\le Cg^2/m,\qquad \|Y\|_{\op}\le Cm^{-1/2} .
$$
The full shifted matrix and its Schur complement on $\operatorname{Ran}P$ are
$$
 E_\xi I-\widetilde A_n=\alpha_n^{-1}((2mp+c_n)I-A_G),
 \qquad
 S_{n,P}=\alpha_n^{-1}((2mp+c_n)P-F(c_n)) .
$$
The identity $2mp+c_n=\nu_n+\alpha_n E_\xi$ and the definition of $\widetilde Z_n$ give $S_n=(\mathcal S_{\gamma_n}J)S_{n,P}(\mathcal S_{\gamma_n}J)^*$, so $S_{n,P}>0$ on $\mathcal E_n$. The block on $\operatorname{Ran}Q$ is positive with inverse $\alpha_n R_Q$, and the product of this inverse with the off-diagonal block $-\alpha_n^{-1}QBP$ is $-Y$. The positivity of the two blocks after Schur elimination gives positivity of $E_\xi I-\widetilde A_n$ by Lemma~\ref{lem:prelim-schur-inertia}, and the block inverse formula gives
$$
 (E_\xi I-\widetilde A_n)^{-1}
 =\begin{pmatrix}I\\Y\end{pmatrix}S_{n,P}^{-1}
    \begin{pmatrix}I&Y^*\end{pmatrix}
   +\begin{pmatrix}0&0\\0&\alpha_nR_Q\end{pmatrix} .
$$
Subtracting the inverse of the Schur complement, extended by zero on $\operatorname{Ran}Q$, gives
$$
 (E_\xi I-\widetilde A_n)^{-1}-(S_{n,P}^{-1}\oplus0)
 =\begin{pmatrix}
  0 & S_{n,P}^{-1}Y^*\\
  YS_{n,P}^{-1} & YS_{n,P}^{-1}Y^*+\alpha_n R_Q
 \end{pmatrix}.
$$
Taking operator norms and applying the triangle inequality, we obtain
$$
 \left\|(E_\xi I-\widetilde A_n)^{-1}-(S_{n,P}^{-1}\oplus0)\right\|_{\op}
 \le (2\|Y\|_{\op}+\|Y\|_{\op}^2)\|S_{n,P}^{-1}\|_{\op}
       +\alpha_n\|R_Q\|_{\op} .
$$
Since $\mathcal S_{\gamma_n}J=\mathcal J_n|_{\operatorname{Ran}P}$, embedding $S_{n,P}^{-1}\oplus0$ by $\mathcal J_n$ gives the extension of $S_n^{-1}$ by zero. Using $\|S_{n,P}^{-1}\|_{\op}=\|S_n^{-1}\|_{\op}\le 2$, we combine the block inverse estimate with the bound on $S_n^{-1}-T$ to obtain on $\mathcal E_n$
$$
 \|T_n-T\|_{\op}
 \le \|iE_ni^*-T\|_{\op}+C\bigl(\delta_n+m^{-1/2}+\alpha_n g^2/m\bigr) .
$$
To check measurability, first fix a graph realization. Positivity of $t_cI-QA_GQ$ on $\operatorname{Ran}Q$ for all $c\in I_p$ is a condition on the graph, which takes finitely many values. Where this condition holds, the quantities in the uniform estimates are continuous in the trial parameter and in the retained vector, and measurable in $W$. The inequalities can therefore be tested on countable dense subsets of $I_p$ and of the retained subspace. As $E_\xi$ is continuous in $W$ for the supremum norm, the additional condition $c_n\in I_p$ is also measurable. This proves measurability of $\mathcal E_n$, and continuity of matrix inversion gives that of $T_n$. For the continuum inverse, the map from $w$ to $\xi(w)=w(1)+(w-tw(1))'$ is continuous into $H^{-1}(\mathbb T)$, since
$$
 |\langle\xi(w)-\xi(\widetilde w),f\rangle|
 \le \|w-\widetilde w\|_\infty(\|f\|_2+2\|f'\|_2),\qquad f\in H^1(\mathbb T).
$$
The form bound in the proof of Lemma~\ref{lem:Hill-simplicity-continuity-multiplicity} gives continuity of $\mathcal T_{E_\xi}(\sqrt2\,\xi)\colon H^1\to H^{-1}$ in $E_\xi$ and $\xi$, and \eqref{eq:critical-real-coercivity} gives invertibility. Its inverse, composed with the inclusions $L^2\hookrightarrow H^{-1}$ and $H^1\hookrightarrow L^2$, is $T$. Thus $T$ is continuous in $W$ in the $L^2$ operator norm.

In the bound on $\|T_n-T\|_{\op}$, the term $\|iE_ni^*-T\|_{\op}$ tends to zero almost surely. The remaining terms are deterministic and vanish, since $\delta_n\to0$, $m\to\infty$, and $\alpha_n g^2/m=O(m^{-1/10}n^{-1/2})$. As $\mathbb P(\mathcal E_n)\to1$, it follows that
\begin{equation}
\label{eq:critical-positive-inverse}
 T_n\xrightarrow{\mathbb P}T
 \qquad\text{in operator norm on }L^2(\mathbb T).
\end{equation}

\end{proof}

\subsection{Convergence of the resolvents and eigenpairs}

Under the map $\lambda\mapsto(E_\xi-\lambda)^{-1}$, the eigenspaces are preserved and the image of a bounded interval below $E_\xi$ is separated from zero. To obtain convergence of the spectral projections on such an interval, we also need to exclude eigenvalues at its endpoints. For the periodic operator this follows by conditioning on the nonconstant part of the potential, since its independent constant Gaussian component shifts all eigenvalues by the same amount.

\begin{proof}[Proof of Theorem~\ref{thm:critical-stochastic-Hill-limit}]
We fix $r\ge1$, a finite set of nonreal spectral parameters, and a nonempty bounded interval $\mathcal I$, and use the coupling and shift of Proposition~\ref{prop:critical-shifted-inverse}. If the interval in the theorem is empty, its projections are zero and any nonempty bounded interval may be used in the proposition.

It suffices to prove the asserted convergences almost surely along a further subsequence of any given subsequence. We choose the further subsequence so that $\mathcal E_n$ occurs and the graph is connected for all sufficiently large indices, allowing the positive choice of the first eigenvector. The convergence in \eqref{eq:critical-positive-inverse}, the limit $\mathbb P(\mathcal E_n)\to1$, and the connectivity estimate in Lemma~\ref{lem:perron-wideband-connectivity}, which applies since $m/\log n\to\infty$, allow us to choose indices $(n_\ell)$ with
$$
 \mathbb P\bigl(\{\|T_{n_\ell}-T\|_{\op}>2^{-\ell}\}
       \cup\mathcal E_{n_\ell}^{\,c}
       \cup\{G\text{ is disconnected at size }n_\ell\}\bigr)\le 2^{-\ell} .
$$
The Borel--Cantelli lemma gives $T_{n_\ell}\to T$ in operator norm and, for all sufficiently large $\ell$, connectivity of the graph and occurrence of $\mathcal E_{n_\ell}$, almost surely. We work along these indices on the probability-one event where these conclusions hold and where the periodic operator has simple spectrum by Theorem~\ref{thm:periodic-white-noise-simplicity}.

\emph{Resolvents at nonreal parameters.} For $z\in\mathbb C\setminus\mathbb R$, we put $a=E_\xi-z$, $C_n=I-aT_n$, and $C=I-aT$. The self-adjointness of $T_n$ and $T$ implies that $a^{-1}$ belongs to both resolvent sets, so $C_n$ and $C$ are invertible. Factoring the resolvents at $E_\xi$ gives
$$
 \begin{aligned}
 \mathcal J_n(\widetilde A_n-zI)^{-1}\mathcal J_n^*&=-T_nC_n^{-1},\\
 (\mathcal H_\gamma-zI)^{-1}&=-TC^{-1}.
 \end{aligned}
$$
Indeed, on the graph space the factorization is $\widetilde A_n-zI=-(E_\xi I-\widetilde A_n)[I-a(E_\xi I-\widetilde A_n)^{-1}]$. On $(\operatorname{Ran}\mathcal J_n)^\perp$ the factor $C_n^{-1}$ is the identity and $T_nC_n^{-1}$ vanishes. Since $\|C_n-C\|_{\op}=|a|\|T_n-T\|_{\op}\to0$, the Neumann series gives $\|C_n^{-1}\|_{\op}\le2\|C^{-1}\|_{\op}$ for large $n$. The difference of the two products satisfies
$$
 T_nC_n^{-1}-TC^{-1}
 =C_n^{-1}(T_nC-C_nT)C^{-1}
 =C_n^{-1}(T_n-T)C^{-1}.
$$
The norm of this difference is at most $2\|C^{-1}\|_{\op}^2\|T_n-T\|_{\op}$, which tends to zero. Taking the maximum of these bounds over any fixed finite set of nonreal spectral parameters gives joint convergence.

\emph{Ordered eigenvalues and their projections.} The map $\lambda\mapsto(E_\xi-\lambda)^{-1}$ is increasing on $(-\infty,E_\xi)$. Thus the $j$th largest eigenvalues of $T_n$ and $T$, for fixed $j$ and $n\ge j$, are
$$
 \tau_{j,n}=(E_\xi-\lambda_j(\widetilde A_n))^{-1},\qquad
 \tau_j=(E_\xi-\Lambda_j(\gamma))^{-1}.
$$
The zero eigenvalues from the extension on $(\operatorname{Ran}\mathcal J_n)^\perp$ lie below all these positive eigenvalues. By the min--max principle, $|\tau_{j,n}-\tau_j|\le\|T_n-T\|_{\op}$, so $\tau_{j,n}\ge\tau_j/2$ for all sufficiently large $n$. Inverting the change of spectral parameter, we get
$$
 |\lambda_j(\widetilde A_n)-\Lambda_j(\gamma)|
 =\frac{|\tau_{j,n}-\tau_j|}{\tau_{j,n}\tau_j}
 \le\frac{2}{\tau_j^2}\|T_n-T\|_{\op}\longrightarrow0.
$$

We compare the spectral projections of the inverses using a contour estimate that applies both to a single eigenvalue and to an interval. We take a positively oriented simple closed contour $\Gamma$ in the resolvent set of $T$, and put $d=\operatorname{dist}(\Gamma,\sigma(T))>0$. For $w\in\Gamma$, the spectral theorem gives $\|(wI-T)^{-1}\|_{\op}\le d^{-1}$. Once $\|T_n-T\|_{\op}<d/2$, a Neumann series gives $\|(wI-T_n)^{-1}\|_{\op}\le2/d$ uniformly on $\Gamma$. The resolvent identity then yields
$$
 \sup_{w\in\Gamma}\|(wI-T_n)^{-1}-(wI-T)^{-1}\|_{\op}
 \le\frac{2}{d^2}\|T_n-T\|_{\op}.
$$
By the contour formula for spectral projections \cite[Chapter~III, Section~6.4, Eq.~(6.19)]{Kato1995}, the projections $\mathcal P_n$ and $\mathcal P$ onto the spectra inside $\Gamma$ satisfy
$$
 \begin{aligned}
 \mathcal P_n-\mathcal P
 &=\frac{1}{2\pi i}\int_\Gamma
      \bigl((wI-T_n)^{-1}-(wI-T)^{-1}\bigr)\,dw,\\
 \|\mathcal P_n-\mathcal P\|_{\op}
 &\le\frac{\operatorname{length}(\Gamma)}{\pi d^2}\|T_n-T\|_{\op}.
 \end{aligned}
$$
We take $\Gamma$ to be a circle about $\tau_j$ of radius smaller than its distance to $\sigma(T)\setminus\{\tau_j\}$. The projection onto the enclosed eigenspace is $\Pi_j(\gamma)$, which has rank one by simplicity of the continuum spectrum. If $v\in\operatorname{Ran}\mathcal P$, then $\|\mathcal P_nv\|_2\ge(1-\|\mathcal P_n-\mathcal P\|_{\op})\|v\|_2$. The same inequality with $\mathcal P_n$ and $\mathcal P$ interchanged holds on $\operatorname{Ran}\mathcal P_n$. Thus each projection is injective on the range of the other once $\|\mathcal P_n-\mathcal P\|_{\op}<1$, and their ranks agree. Since $\tau_{j,n}\to\tau_j$, the eigenvalue $\tau_{j,n}$ is inside the circle for large $n$. The rank-one projection then implies that $\tau_{j,n}$ is simple and $\mathcal P_n=\mathcal J_n\Pi_{j,n}\mathcal J_n^*$.

\emph{Projections on bounded intervals.} To apply the contour estimate to the image of $\mathcal I$, we first show that its endpoints avoid the limiting spectrum. The constant component $\xi_0=W(1)$ is a standard Gaussian independent of the bridge $\beta$, since the pair is jointly Gaussian and $\mathbb E[W(1)(W(t)-tW(1))]=0$ for every $t$. The ordered eigenvalues $\lambda_j^0$ of $\gamma\,d^2/dt^2+\sqrt2\,\beta'$ are measurable in $\beta'$ by Lemma~\ref{lem:Hill-simplicity-continuity-multiplicity}. Conditional on $\beta'$, each eigenvalue of $\mathcal H_\gamma$ is obtained by adding the same independent Gaussian shift $\sqrt2\,\xi_0$ to the corresponding $\lambda_j^0$. Hence for each endpoint $b$ of $\mathcal I$,
$$
 \mathbb P\bigl(b\in\sigma(\mathcal H_\gamma)\mid\beta'\bigr)
 \le\sum_{j\ge1}\mathbb P\bigl(\sqrt2\,\xi_0=b-\lambda_j^0\mid\beta'\bigr)=0.
$$
The image $\mathcal I_* = \{(E_\xi-\lambda)^{-1}:\lambda\in\mathcal I\}$ has closure bounded away from zero because $\mathcal I$ is bounded and $E_\xi>\sup\mathcal I$. In particular, its projection for $T_n$ vanishes on the orthogonal complement of the embedded graph space, where $T_n$ is zero. The spectral theorem therefore gives
$$
 \mathbf1_{\mathcal I}(\mathcal H_\gamma)=\mathbf1_{\mathcal I_*}(T),\qquad
 \mathcal J_n\mathbf1_{\mathcal I}(\widetilde A_n)\mathcal J_n^*=\mathbf1_{\mathcal I_*}(T_n).
$$
Almost surely the endpoints of $\mathcal I_*$ have positive distance from $\sigma(T)$, so by norm convergence and the Neumann series they also lie outside $\sigma(T_n)$ for large $n$. If $\mathcal I_*$ has positive length, a rectangle with vertical sides through its endpoints and horizontal sides off the real axis encloses exactly the eigenvalues in $\mathcal I_*$. Applying the contour estimate on this rectangle gives convergence of the interval projections. If $\mathcal I$ is a singleton, both projections vanish for all sufficiently large $n$.

\emph{Eigenvectors and their signs.} We write $u_{j,n}^{\mathrm{emb}}=\mathcal J_nu_{j,n}$ and $\phi_j=\phi_j(\gamma)$. The norm convergence of the rank-one projections gives
$$
 |\langle\phi_j,u_{j,n}^{\mathrm{emb}}\rangle|^2
 =\langle\phi_j,\mathcal J_n\Pi_{j,n}\mathcal J_n^*\phi_j\rangle
 \longrightarrow1.
$$
To obtain convergence up to real signs from the modulus of the overlap, we use that the Fourier interpolation is real on the retained modes, which occur in conjugate pairs. The trial parameter at the $j$th graph eigenvalue is $c_0+\alpha_n\lambda_j(\widetilde A_n)$ and belongs to $I_p$ for large $n$ because $\lambda_j(\widetilde A_n)\to\Lambda_j(\gamma)$ and $\alpha_n\to0$. On $\mathcal E_n$, \eqref{eq:discrete-eigenvector-recovery} then gives $\|Qu_{j,n}\|_2\le Cm^{-1/2}$. Since $\mathcal J_nPu_{j,n}$ and $\phi_j$ are real, we have
$$
 \big|\operatorname{Im}\langle\phi_j,u_{j,n}^{\mathrm{emb}}\rangle\big|
 \le |\langle\phi_j,\mathcal J_nQu_{j,n}\rangle|
 \le Cm^{-1/2}.
$$
The absolute value of the real part of the overlap therefore tends to one. Since both vectors have unit norm,
$$
 \min_{\sigma=\pm1}\|\sigma u_{j,n}^{\mathrm{emb}}-\phi_j\|_2^2
 =2-2|\operatorname{Re}\langle\phi_j,u_{j,n}^{\mathrm{emb}}\rangle|
 \longrightarrow0.
$$
For $j=1$, the graph is eventually connected and $\langle1,u_{1,n}^{\mathrm{emb}}\rangle=\langle f_0,u_{1,n}\rangle>0$. Since $\phi_1$ is positive and $\|1\|_2=1$,
$$
 \|-u_{1,n}^{\mathrm{emb}}-\phi_1\|_2
 \ge\big|\langle1,-u_{1,n}^{\mathrm{emb}}-\phi_1\rangle\big|
 \ge\langle1,\phi_1\rangle>0.
$$
The minimizing sign is therefore $+1$ for large $n$, and $u_{1,n}^{\mathrm{emb}}\to\phi_1$. Because $\mathcal J_n$ is an isometry and $\mathcal J_nf_0=1$, this also gives $\|u_{1,n}-f_0\|_2\to\|\phi_1-1\|_2$. As shown in the proof of Corollary~\ref{cor:perron-overlap-transition}, testing the eigenvalue equation against $\cos(2\pi t)$ gives $\|\phi_1-1\|_2>0$ almost surely.

\emph{Measurability.} The graph resolvents and projections are measurable because the graph takes finitely many values. For the continuum projections, a circle around a simple eigenvalue stays in the resolvent set under small changes in $T$. The endpoints of $\mathcal I_*$ also stay in the same spectral gaps under small changes in $T$ and $E_\xi$, so the rectangular contour may be held fixed locally. For a singleton $\mathcal I$ the interval projection is locally zero. The contour estimate thus gives local norm continuity and hence measurability, with arbitrary fixed values on the exceptional null set. For each $j\ge2$, we choose $\phi_j$ by normalizing the projection of the first vector in a fixed real Fourier basis with nonzero projection. The projections are measurable and the basis is countable, so this choice is measurable. For $j=1$ we normalize the projection of $1$, which gives the positive eigenfunction.

All the convergences hold along the same further subsequence, on which the first $r$ graph eigenvalues are eventually simple. Since every subsequence admits such a further subsequence, we obtain joint convergence in probability on the coupling and simplicity with probability tending to one. The coupling preserves the distribution of the graph at each size, so this proves the asserted joint convergence in distribution.
\end{proof}

To deduce Corollary~\ref{cor:critical-no-mass-small-sets}, we approximate each limiting eigenfunction by finitely many Fourier modes and use the corresponding coordinate bound on the graph.

\begin{proof}[Proof of Corollary~\ref{cor:critical-no-mass-small-sets}]
For a fixed nonnegative integer $b$, we write $P_{b,n}$ and $P_b$ for the orthogonal projections onto the modes $|k|\le b$ on the graph and on the circle, respectively. For $n>2b$, $\mathcal J_nP_{b,n}=P_b\mathcal J_n$. Each row of $P_{b,n}$ has Euclidean norm $\sqrt{(2b+1)/n}$, so Cauchy--Schwarz gives, for any vertex set $S$ with $|S|\le q_n$,
$$
 \begin{aligned}
 \|\mathbf1_Su_{j,n}\|_2
 &\le \sqrt{q_n}\|P_{b,n}u_{j,n}\|_\infty
       +\|(I-P_{b,n})u_{j,n}\|_2\\
 &\le \sqrt{(2b+1)q_n/n}+\|(I-P_b)\mathcal J_nu_{j,n}\|_2.
 \end{aligned}
$$
On the coupling of Theorem~\ref{thm:critical-stochastic-Hill-limit}, we write $\phi_j=\phi_j(\gamma)$ and $\Delta_{j,n}=\min_{\sigma=\pm1}\|\mathcal J_nu_{j,n}-\sigma\phi_j\|_2$. For a minimizing sign $\sigma$, the triangle inequality gives
$$
 \begin{aligned}
 \|(I-P_b)\mathcal J_nu_{j,n}\|_2
 &\le\|(I-P_b)(\mathcal J_nu_{j,n}-\sigma\phi_j)\|_2+\|(I-P_b)\phi_j\|_2\\
 &\le\Delta_{j,n}+\|(I-P_b)\phi_j\|_2 .
 \end{aligned}
$$
For fixed $b$, the sum $\sqrt{(2b+1)q_n/n}+\max_{j\le r}\Delta_{j,n}$ tends to zero in probability. The preceding inequalities therefore imply, for every $\eta>0$,
$$
 \limsup_{n\to\infty}\mathbb P\left(
       \max_{j\le r}\max_{|S|\le q_n}\|\mathbf1_Su_{j,n}\|_2>\eta\right)
 \le \mathbb P\left(\max_{j\le r}\|(I-P_b)\phi_j\|_2>\eta/2\right).
$$
For each $j\le r$, Parseval's identity gives $\|(I-P_b)\phi_j\|_2\to0$ almost surely as $b\to\infty$. Since $r$ is fixed, the probability on the right tends to zero. Taking $\eta=\sqrt{\varepsilon}$ proves \eqref{eq:critical-no-mass-small-sets} for every mass threshold $\varepsilon>0$.
\end{proof}

\section{Poisson statistics and localization below the transition}
\label{sec:subcritical-graph-localization}

We prove Theorem~\ref{thm:subcritical-graph-Anderson-localization} and Corollary~\ref{cor:subcritical-degree-profile}. Throughout this section, we fix $r\ge1$ and assume $\log^5 n=o(m)$ and $m=o(n^{3/5})$. We use the length and energy units $\ell_0$ and $\varepsilon_0$ of \eqref{eq:subcritical-graph-intrinsic-scales}. The continuum circle then has circumference $L_n=n/\ell_0\to\infty$, and the largest eigenvalues of the periodic operator are centered at $a_n=a(L_n)$ from \eqref{eq:subcritical-exact-centering}.

The comparison uses the Dirichlet and Neumann operators of Dumaz and Labb\'e, defined on the same Brownian path as the periodic operator. After reversing the sign of the periodic operator, its eigenvalue at each rank lies between the two interval eigenvalues. At the first $r+1$ ranks the difference between the interval eigenvalues is $o_{\mathbb P}(a_n^{-1/2})$. We show that the graph eigenvalues, after centering at $\nu_n$ and dividing by $\varepsilon_0$, differ from the largest periodic eigenvalues by $o_{\mathbb P}(a_n^{-1/2})$ as well. This accuracy is needed because consecutive eigenvalues at fixed leading ranks are separated on the scale $a_n^{-1/2}$. Both comparisons include rank $r+1$ so that they also give the gap below rank $r$.

To compare eigenfunctions, we expand the retained part of the graph eigenvector at rank $j$ in an eigenbasis of the matrix obtained by restricting the periodic form to the same Fourier modes. At each rank $i\ne j$, the coefficient in this expansion is the corresponding coefficient of the residual divided by the difference between the restricted continuum eigenvalue at rank $i$ and the centered and rescaled graph eigenvalue at rank $j$. The small gaps thus impose the same accuracy on the form comparison as for the eigenvalues. To locate the maximizing vertex, we then strengthen the $L^2$ comparison with the Dirichlet eigenfunction to an estimate uniform over the vertices. The limiting profile of the modulus of the Dirichlet eigenfunction has a unique maximum, and the decay estimate bounds the modulus outside the neighborhood where the local limit applies. Together these estimates place the continuum coordinate of the maximizing graph vertex within cyclic distance $o_{\mathbb P}(a_n^{-1/2})$ of the point maximizing the modulus of the Dirichlet eigenfunction. This accuracy lets us center the Brownian increment in the degree profile at the graph vertex.

\subsection{Centering the lowest Dirichlet eigenvalues}
\label{sec:subcritical-continuum-centering}

For the Dirichlet operator on $[0,L]$, Dumaz and Labb\'e \cite[Section~2.2]{DumazLabbeLocalization2017} choose $a(L)$ so that the mean time to the first explosion of the Riccati diffusion at energy $-a(L)$ equals $L$. We recall how this diffusion arises and give the calculation leading to their expansion of $a(L)$. The first correction to $(3\log L/8)^{2/3}$ is larger than the typical spacing between consecutive eigenvalues near the bottom of the Dirichlet spectrum, which explains the use of the exact centering in \eqref{eq:subcritical-exact-centering}.

We fix $a\in\mathbb R$ and take a standard Brownian motion $W$ on the half-line. The Dirichlet solution of $-u''+W'u=-au$ with $u'(0)=1$ satisfies the stochastic system
$$
 du=u'\,dy,\qquad d(u')=a u\,dy+u\,dW,\qquad u(0)=0,\quad u'(0)=1.
$$
On any interval where $u$ is nonzero, $u$ has finite variation and the quotient $R_a=u'/u$ satisfies
$$
 dR_a=u^{-1}\,d(u')-u'u^{-2}\,du=(a-R_a^2)\,dy+dW(y).
$$
To examine the zeros, we write $q=u'-Wu$. The product rule gives $dq=a u\,dy-Wu'\,dy$, so
$$
 u'=q+Wu,\qquad q'=(a-W^2)u-Wq.
$$
If both $u$ and $u'$ vanished at $y_0$, then $q(y_0)$ would also vanish. Uniqueness for this linear system with continuous coefficients would then force $u$ to vanish identically, contrary to $u'(0)=1$. At every zero $y_0$ we therefore have $u(y)=u'(y_0)(y-y_0)+o(|y-y_0|)$ and $u'(y)=u'(y_0)+o(1)$, with $u'(y_0)\ne0$. Since $R_a(y)\sim1/(y-y_0)$ near each zero, the diffusion starts at $+\infty$ and at every subsequent zero explodes to $-\infty$ and restarts at $+\infty$. The number of explosions before $L$ equals the number of Dirichlet eigenvalues below $-a$ on $[0,L]$ \cite[Remark~2.2]{DumazLabbeLocalization2017}.

Taking $\lambda=-a$ in the first-passage formula of Fukushima and Nakao \cite[Eq.~(3.8)]{FukushimaNakao1977} gives the mean time to the first explosion,
$$
 M(a)=\sqrt{2\pi}\int_0^\infty v^{-1/2}e^{2av-v^3/6}\,dv.
$$
This is the formula used by Dumaz and Labb\'e \cite[Eqs.~(9), (10) and~(12) of the \href{https://arxiv.org/abs/1711.04700v2}{arXiv version}]{DumazLabbeLocalization2017} to obtain the asymptotics of $M(a)$ and of its inverse $a(L)$.

For each $v>0$, the integrand defining $M(a)$ is strictly increasing in $a$. For $a\le A$ it is bounded by the integrable function $\sqrt{2\pi}v^{-1/2}e^{2Av-v^3/6}$. Dominated convergence gives continuity and $M(a)\to0$ as $a\to-\infty$. For $a>0$, integration over $1\le v\le2$ gives $M(a)\ge c e^{2a}$ with $c>0$. Consequently, for each $L>0$ the equation $M(a)=L$ has a unique real solution $a(L)$, which tends to infinity with $L$.

For $a>0$, the exponent $\Phi_a(v)=2av-v^3/6$ has its unique maximum at $v=2\sqrt a$, with $\Phi_a(2\sqrt a)=8a^{3/2}/3$. On $0<v<\sqrt a$, $\Phi_a(v)\le\Phi_a(\sqrt a)=11a^{3/2}/6$, so the contribution of this range is $O(a^{1/4}e^{11a^{3/2}/6})$. On $v\ge\sqrt a$, the change of variables $v=2\sqrt a+a^{-1/4}t$ gives
$$
 \Phi_a(v)=\tfrac83a^{3/2}-t^2-\tfrac16 a^{-3/4}t^3,
 \qquad t\ge-a^{3/4}.
$$
After multiplying $M(a)$ by $a^{1/2}e^{-8a^{3/2}/3}$, the contribution from $v<\sqrt a$ is $o(1)$ and the contribution from $v\ge\sqrt a$ is
$$
 \sqrt{2\pi}\int_{-a^{3/4}}^\infty
 (2+a^{-3/4}t)^{-1/2}e^{-t^2(1+a^{-3/4}t/6)}\,dt.
$$
For $t\ge-a^{3/4}$ the prefactor $(2+a^{-3/4}t)^{-1/2}$ is at most one and $1+a^{-3/4}t/6\ge5/6$. These bounds give an integrable Gaussian majorant after extending the integrand by zero to $t<-a^{3/4}$. Dominated convergence gives
$$
 a^{1/2}e^{-8a^{3/2}/3}M(a)\longrightarrow\sqrt\pi\int_{\mathbb R}e^{-t^2}\,dt=\pi.
$$
In particular, for fixed $s\in\mathbb R$ and $b=a+s/(4\sqrt a)$, we have $b/a\to1$ and $\tfrac83(b^{3/2}-a^{3/2})=s+O_s(a^{-3/2})$, so that $M(b)/M(a)\to e^s$. At $a=a_n$, the corresponding shift in the adjacency eigenvalues has magnitude $\varepsilon_0|s|/(4\sqrt{a_n})=s_n|s|$, which accounts for the factor $4$ in the definition of $s_n$.

For $L>1$, we denote the leading approximation to $a(L)$ by $a_0(L)=(3\log L/8)^{2/3}$. Taking logarithms in $M(a(L))=L$ gives $a(L)\sim a_0(L)$ and
$$
 \tfrac83\bigl(a(L)^{3/2}-a_0(L)^{3/2}\bigr)
 =\tfrac12\log a(L)-\log\pi+o(1).
$$
Since the derivative of $x^{3/2}$ between $a(L)$ and $a_0(L)$ is of order $\sqrt{a(L)}$, the mean value theorem gives $a(L)-a_0(L)=O(a(L)^{-1/2}\log a(L))$. Expanding about $a(L)$, we obtain
$$
 \begin{aligned}
 \tfrac83\bigl(a(L)^{3/2}-a_0(L)^{3/2}\bigr)
 &=4\sqrt{a(L)}(a(L)-a_0(L))+O\left(a(L)^{-3/2}(\log a(L))^2\right),\\
 4\sqrt{a(L)}(a(L)-a_0(L))&=\tfrac12\log a(L)-\log\pi+o(1).
 \end{aligned}
$$
Since $\tfrac12\log a(L)-\log\pi\to\infty$, replacing $a(L)$ by $a_0(L)$ changes the normalized eigenvalues by a quantity that diverges. We therefore use the exact centering $a(L)$ for the eigenvalue limit, whereas the equivalence $a(L)\sim a_0(L)$ suffices to determine the localization length. Indeed, \eqref{eq:subcritical-graph-intrinsic-scales} gives
$$
 \log L_n=\log n-\tfrac53\log m+O(1)
 =\tfrac23\log(n^{3/2}/m^{5/2})+O(1).
$$
Using $\sqrt{a_n}\sim(3\log L_n/8)^{1/3}$ and the formula for $\ell_0$ therefore gives
$$
 \ell_n^{\mathrm{loc}}=\frac{\ell_0}{\sqrt{a_n}}
 \sim\left(\frac{p}{9(1-p)}\right)^{1/3}
 \frac{m^{5/3}}{[\log(n^{3/2}/m^{5/2})]^{1/3}}.
$$

\subsection{Comparison of periodic, Dirichlet and Neumann boundary conditions}

\paragraph{A common form for the three boundary conditions.}
The graph comparison concerns eigenvalues counted from the top of the periodic spectrum, whereas the interval estimates concern eigenvalues counted from the bottom. Reversing the sign of the periodic operator and constructing all three forms from the same Brownian path lets us compare the eigenvalues in increasing order by inclusion of the form domains.

For $L>0$, we take a standard Brownian motion $W_L$ on $[0,L]$. When $L=L_n$, we use the path in the graph coupling of Section~\ref{subsec:subcritical-degree-coupling}. On $\mathbb T_L=\mathbb R/L\mathbb Z$, we write $\xi_L$ for the white noise defined by the periodic pairing in that section. We denote by $\mathcal H_L^{\mathrm{per}}$ the operator with form
\begin{equation}
 \mathfrak h_L[u]=-\|u'\|_2^2+\langle\xi_L,|u|^2\rangle,
 \qquad u\in H^1(\mathbb T_L).
\end{equation}
Its eigenvalues in decreasing order are $\Lambda_1\ge\Lambda_2\ge\cdots$, with real unit eigenfunctions $\varphi_{j,L}^{\mathrm{per}}$.

We set $\beta=-W_L$ and, for $f\in H^1(0,L)$, define
$$
 \langle\beta',f\rangle=\beta(L)f(L)-\int_0^L\beta(y)f'(y)\,dy.
$$
For deterministic real $f$, integration by parts identifies this pairing with $\int_0^L f\,d\beta$. Thus the pairings are jointly centered Gaussian, with $\mathbb E[\langle\beta',f\rangle\langle\beta',g\rangle]=\int_0^L fg$. The periodic pairing with $W_L$ gives the pathwise identity $\langle\beta',f\rangle=-\langle\xi_L,f\rangle$ for periodic $f$. In particular, the endpoint term is included for all three domains.

We identify the three $L^2$ spaces with $L^2(0,L)$ and use the form
$$
 \mathfrak a_\beta[v,u]=\int_0^L\overline{v'}u'\,dy+\langle\beta',\overline v u\rangle
$$
on the nested domains
$$
 \mathcal V_{\mathrm D}=H_0^1(0,L)\subset
 \mathcal V_{\mathrm{per}}=\{u\in H^1(0,L):u(0)=u(L)\}\subset
 \mathcal V_{\mathrm N}=H^1(0,L).
$$
In one dimension, $H^1(0,L)\subset L^\infty(0,L)$. The product rule then gives $\overline v u\in H^1(0,L)$. The middle domain is $H^1(\mathbb T_L)$, and the restriction of $\mathfrak a_\beta$ to this domain is the form of $-\mathcal H_L^{\mathrm{per}}$.

To construct the three operators, we bound the noise pairing on $H^1(0,L)$. For each $u\in H^1(0,L)$, there is a point $y_0$ with $|u(y_0)|^2\le L^{-1}\|u\|_2^2$. Integrating $(|u|^2)'$ from $y_0$ to $L$ gives $|u(L)|^2\le L^{-1}\|u\|_2^2+2\|u\|_2\|u'\|_2$. Using $\|(|u|^2)'\|_1\le2\|u\|_2\|u'\|_2$ and Young's inequality, for each $\epsilon>0$ we obtain
$$
 \begin{aligned}
 |\langle\beta',|u|^2\rangle|
 &\le\|\beta\|_\infty\bigl(L^{-1}\|u\|_2^2+4\|u\|_2\|u'\|_2\bigr)\\
 &\le\epsilon\|u'\|_2^2+C_\epsilon\|u\|_2^2,
 \qquad C_\epsilon=L^{-1}\|\beta\|_\infty+4\epsilon^{-1}\|\beta\|_\infty^2.
 \end{aligned}
$$
For a fixed $0<\epsilon<1$, we set $C=C_\epsilon+1$. The shifted form then satisfies
$$
 (1-\epsilon)\|u'\|_2^2+\|u\|_2^2
 \le\mathfrak a_\beta[u,u]+C\|u\|_2^2
 \le(1+\epsilon)\|u'\|_2^2+(C+C_\epsilon)\|u\|_2^2.
$$
Each form domain is closed in $H^1(0,L)$, and the shifted form norm is equivalent to the $H^1$ norm by these inequalities. Thus each restriction is closed and bounded below. The compact embedding $H^1(0,L)\hookrightarrow L^2(0,L)$ implies that its associated operator has compact resolvent.

For $u$ in any of the operator domains, we set $q=u'-\beta u$. Testing with functions of compact support in $(0,L)$ identifies the operator value with the distribution
$$
 -u''+\beta'u=-q'-\beta u'=-q'-\beta q-\beta^2u.
$$
The distribution $-u''+\beta'u$ belongs to $L^2(0,L)$, and $\beta$ is bounded. Since $q,u'\in L^2(0,L)$, the equality $-u''+\beta'u=-q'-\beta u'$ implies $q'\in L^2(0,L)$ and hence $q\in H^1(0,L)$. The identity $u'=q+\beta u$ gives a continuous representative of $u'$. For any $v$ in the form domain, integration by parts and $\beta(0)=0$ yield
$$
 \begin{aligned}
 \mathfrak a_\beta[v,u]
 &=\int_0^L\bigl(\overline{v'}q-\overline v\,\beta u'\bigr)\,dy
    +\beta(L)\overline{v(L)}u(L)\\
 &=\int_0^L\overline v\,(-q'-\beta u')\,dy
    +\overline{v(L)}u'(L)-\overline{v(0)}u'(0).
 \end{aligned}
$$
In $\mathcal V_{\mathrm D}$ the test function vanishes at both endpoints. In $\mathcal V_{\mathrm{per}}$ the two endpoint values of $v$ are equal and can take any common value, so the boundary term vanishes for every $v$ precisely when $u'(0)=u'(L)$. In $\mathcal V_{\mathrm N}$ the endpoint values vary independently, so we obtain $u'(0)=u'(L)=0$. Conversely, if $u$ is in the form domain, $q\in H^1(0,L)$, and the corresponding boundary condition holds, the integral above represents the form against $-q'-\beta u'\in L^2(0,L)$. Hence $u$ belongs to the operator domain. The interval operators are therefore the Dirichlet and Neumann operators of \cite[Sections~1 and~6]{DumazLabbeLocalization2017}, with the same noise $\beta'$.

\paragraph{Ordered eigenvalues and gaps.}
We denote by $\mu_j^{\mathrm D}$, $\mu_j^{\mathrm{per}}=-\Lambda_j$, and $\mu_j^{\mathrm N}$ the eigenvalues, in increasing order, of the operators associated with the common form on the three domains. For $b\in\{\mathrm D,\mathrm{per},\mathrm N\}$ the min--max formula reads
$$
 \mu_j^b=\inf_{\substack{S\subset\mathcal V_b\\\dim S=j}}
          \sup_{\substack{u\in S\\\|u\|_2=1}}\mathfrak a_\beta[u,u].
$$
The domains are nested and the form agrees on their intersections. Hence, on each path,
$$
 \mu_j^{\mathrm N}\le\mu_j^{\mathrm{per}}\le\mu_j^{\mathrm D}.
$$

In the following argument we write $a$ for $a(L)$ and let $\varphi_{j,L}^{\mathrm D}$ be a real unit eigenfunction at $\mu_j^{\mathrm D}$. We denote the maximum modulus by $A_j=\|\varphi_{j,L}^{\mathrm D}\|_\infty$ and let $V_j$ be the first point in $[0,L]$ where $|\varphi_{j,L}^{\mathrm D}|=A_j$. We include rank $r+1$ to control the gap between ranks $r$ and $r+1$. We use the joint limit of the Dirichlet eigenvalues and maximizing points in \cite[Theorem~1]{DumazLabbeLocalization2017} and the Dirichlet--Neumann eigenvalue estimate for a common Brownian path in \cite[Theorem~4]{DumazLabbeLocalization2017}. As $L\to\infty$, these results give
\begin{equation}
\label{eq:subcritical-interval-limit}
 \begin{aligned}
 \left(4\sqrt a(\mu_j^{\mathrm D}+a),V_j/L\right)_{j=1}^{r+1}
    &\Longrightarrow (\zeta_j,\mathsf U_j)_{j=1}^{r+1},\\
 \max_{j\le r+1}\sqrt a\,
     |\mu_j^{\mathrm D}-\mu_j^{\mathrm N}|
    &\xrightarrow{\mathbb P}0 .
 \end{aligned}
\end{equation}
Here $(\zeta_j)$ are the increasing points of the Poisson process with intensity $e^x\,dx$, and the $\mathsf U_j$ are independent uniform points of $[0,1]$, independent of that process. The eigenvalue inequalities imply
$$
 0\le\max_{j\le r+1}\sqrt a(\mu_j^{\mathrm D}-\mu_j^{\mathrm{per}})
 \le\max_{j\le r+1}\sqrt a(\mu_j^{\mathrm D}-\mu_j^{\mathrm N})
 \xrightarrow{\mathbb P}0 .
$$
By Slutsky's theorem, the joint convergence in \eqref{eq:subcritical-interval-limit} holds with $\mu_j^{\mathrm{per}}$ in place of $\mu_j^{\mathrm D}$. Since $\mu_j^{\mathrm{per}}=-\Lambda_j$, the difference of the rescaled eigenvalues at ranks $j+1$ and $j$ is $4\sqrt a(\Lambda_j-\Lambda_{j+1})$. In particular,
$$
 4\sqrt a\,\Delta_r\Longrightarrow\min_{j\le r}(\zeta_{j+1}-\zeta_j),
 \qquad \Delta_r=\min_{j\le r}(\Lambda_j-\Lambda_{j+1}).
$$
For each fixed $L$, the periodic spectrum is almost surely simple by the unit-circle result in Section~\ref{sec:periodic-stochastic-Hill-operator} and the dilation in Proposition~\ref{prop:critical-Hill-exact-spatial-scaling}. The Poisson points are almost surely distinct, so the minimum of the first $r$ limiting gaps is positive. Taking reciprocals in the gap limit and using tightness of the normalized eigenvalues gives
\begin{equation}
\label{eq:subcritical-periodic-gaps}
 \Lambda_j=a+O_{\mathbb P}(a^{-1/2})\quad(j\le r+1),
 \qquad \Delta_r^{-1}=O_{\mathbb P}(\sqrt a).
\end{equation}

McKean obtained the limiting distribution of the periodic ground-state eigenvalue \cite{McKean1994}. The joint convergence proved above also determines the limit of any fixed number of leading eigenvalues of the unit-circle operator as $\gamma\downarrow0$.

\begin{corollary}[Poisson limit as the kinetic coefficient decreases]
\label{cor:small-curvature-poisson}
For $L=L_\gamma$, write $a$ for $a(L)$. Then for every fixed $r\ge1$, as $\gamma\downarrow0$,
$$
 \left(4\sqrt a\left[a-\frac{\Lambda_j(\gamma)}{c_\gamma}\right]\right)_{j=1}^r
 \Longrightarrow (\zeta_j)_{j=1}^r .
$$
\end{corollary}

\begin{proof}
By Proposition~\ref{prop:critical-Hill-exact-spatial-scaling}, the vector on the left has the same distribution as $(4\sqrt a(\mu_j^{\mathrm{per}}+a))_{j=1}^r$ at $L=L_\gamma$. Since $L_\gamma\to\infty$ as $\gamma\downarrow0$, the periodic limit applies.
\end{proof}

The difference between the Dirichlet and periodic eigenvalues also controls the difference between their spectral projections. The first $k$ Dirichlet eigenfunctions belong to the periodic form domain. The sum of their form values exceeds the sum of the first $k$ eigenvalues of the sign-reversed periodic operator by $o_{\mathbb P}(a^{-1/2})$. Expanding the Dirichlet eigenfunctions in the periodic eigenbasis shows that this excess is at least the product of the periodic gap at rank $k$ and the sum of the squared norms of the components orthogonal to the first $k$ periodic eigenfunctions. Once the projections onto the first $k$ eigenfunctions are close for every $k\le r$, subtracting the projections at ranks $k$ and $k-1$ gives the comparison at an individual rank.

\begin{lemma}[Periodic and Dirichlet eigenfunctions]
\label{lem:subcritical-periodic-dirichlet-eigenfunctions}
Let $r\ge1$ be fixed, and let $\mathcal H_L^{\mathrm{per}}$ be the periodic operator driven by $W_L$ at circumference $L$. The Dirichlet operator is $-d^2/dy^2+\beta'$ with $\beta=-W_L$. Their real unit eigenfunctions are ordered from the top of the periodic spectrum and the bottom of the Dirichlet spectrum, respectively. As $L\to\infty$,
\begin{equation}
\label{eq:subcritical-per-dir-L2}
 \max_{j\le r}\min_{\tau\in\{-1,1\}}
 \|\varphi_{j,L}^{\mathrm{per}}-\tau\varphi_{j,L}^{\mathrm D}\|_2
 =o_{\mathbb P}(1).
\end{equation}
\end{lemma}

\begin{proof}
For $1\le k\le r$, we write $E_k^{\mathrm D}$ and $E_k^{\mathrm{per}}$ for the orthogonal projections onto the spans of the first $k$ Dirichlet and periodic eigenfunctions in the order of the statement. We write $v_i=\varphi_{i,L}^{\mathrm{per}}$ and define
$$
 t_i=\|E_k^{\mathrm D}v_i\|_2^2
    =\sum_{j=1}^k|\langle v_i,\varphi_{j,L}^{\mathrm D}\rangle|^2.
$$
Since $E_k^{\mathrm D}$ is an orthogonal projection of rank $k$, we have $0\le t_i\le1$ and $\sum_i t_i=k$. Each $\varphi_{j,L}^{\mathrm D}$ belongs to $\mathcal V_{\mathrm D}\subset\mathcal V_{\mathrm{per}}$. For the positive shift $C$ chosen above, its form value therefore has the expansion
$$
 \mu_j^{\mathrm D}+C=\mathfrak a_\beta[\varphi_{j,L}^{\mathrm D},\varphi_{j,L}^{\mathrm D}]+C
 =\sum_{i\ge1}(\mu_i^{\mathrm{per}}+C)|\langle v_i,\varphi_{j,L}^{\mathrm D}\rangle|^2.
$$
We sum over $j\le k$ and subtract the sum of the first $k$ shifted periodic eigenvalues. The terms $Ck$ cancel, and the identity $\sum_{i\le k}(1-t_i)=\sum_{i>k}t_i$ gives
$$
 \begin{aligned}
 \sum_{j=1}^k(\mu_j^{\mathrm D}-\mu_j^{\mathrm{per}})
 &=\sum_{i>k}(\mu_i^{\mathrm{per}}-\mu_k^{\mathrm{per}})t_i
   +\sum_{i\le k}(\mu_k^{\mathrm{per}}-\mu_i^{\mathrm{per}})(1-t_i)\\
 &\ge (\mu_{k+1}^{\mathrm{per}}-\mu_k^{\mathrm{per}})\sum_{i>k}t_i .
 \end{aligned}
$$
Thus the Dirichlet--periodic eigenvalue comparison and \eqref{eq:subcritical-periodic-gaps} imply
$$
 \sum_{i>k}t_i
 \le\frac{\sum_{j=1}^k(\mu_j^{\mathrm D}-\mu_j^{\mathrm{per}})}{\mu_{k+1}^{\mathrm{per}}-\mu_k^{\mathrm{per}}}
 =o_{\mathbb P}(a^{-1/2})\,O_{\mathbb P}(\sqrt a)=o_{\mathbb P}(1).
$$
Since $\operatorname{tr}(E_k^{\mathrm{per}}E_k^{\mathrm D})=\sum_{i\le k}t_i$, the Hilbert--Schmidt norm satisfies
$$
 \|E_k^{\mathrm D}-E_k^{\mathrm{per}}\|_{\mathrm{HS}}^2
 =2k-2\operatorname{tr}(E_k^{\mathrm{per}}E_k^{\mathrm D})
 =2\sum_{i>k}t_i=o_{\mathbb P}(1).
$$
We use the convention $E_0^{\mathrm D}=E_0^{\mathrm{per}}=0$. For $b\in\{\mathrm D,\mathrm{per}\}$, the rank-one projection at rank $k$ is $E_k^b-E_{k-1}^b$. The Hilbert--Schmidt convergence at successive ranks therefore gives convergence of the rank-one projections. For real unit vectors $u,v$, we have
$$
 \min_{\tau=\pm1}\|u-\tau v\|_2^2
 =2(1-|\langle u,v\rangle|)
 \le2(1-|\langle u,v\rangle|^2)
 =\|uu^*-vv^*\|_{\mathrm{HS}}^2.
$$
Applying this inequality at each of the fixed ranks proves \eqref{eq:subcritical-per-dir-L2}.
\end{proof}

To locate the maximizing vertices of the graph eigenvector moduli, we need pointwise estimates both near and away from the points $V_j$ where the Dirichlet eigenfunctions have maximal modulus. We extend the Dirichlet eigenfunctions by zero outside $[0,L]$. By \cite[Theorem~2]{DumazLabbeLocalization2017},
\begin{equation}
\label{eq:subcritical-interval-profile}
 \frac{\sqrt2}{a^{1/4}}
 |\varphi_{j,L}^{\mathrm D}(V_j+t/\sqrt a)|
 \xrightarrow{\mathbb P}\frac1{\cosh t}
 \qquad\text{locally uniformly in }t.
\end{equation}
Taking $t=0$ gives $A_j/a^{1/4}\xrightarrow{\mathbb P}1/\sqrt2$. The same theorem gives, with probability tending to one,
$$
 \frac{|\varphi_{j,L}^{\mathrm D}(y)|}{A_j}
 \le C_j\exp\left[-\left(\sqrt a-\frac{(\log a)^2}{a^{1/4}}\right)|y-V_j|\right]
 \qquad(y\in[0,L]),
$$
where $C_j$ is deterministic. Since $(\log a)^2/a^{1/4}=o(\sqrt a)$, for all sufficiently large $L$ the same event gives
\begin{equation}
\label{eq:subcritical-interval-envelope}
 |\varphi_{j,L}^{\mathrm D}(y)|\le
 C_j A_j\exp(-\sqrt a\,|y-V_j|/2),\qquad y\in[0,L].
\end{equation}
The profile and decay estimates hold jointly for the fixed set of indices $j\le r$. To use these estimates for the graph, we first compare the periodic operator with the matrix of its form on the Fourier modes retained in the graph comparison.

\subsection{Restricting the continuum form to Fourier modes}

For the rest of the section, we write $L=L_n$ and $a=a_n$. Since $a_n\sim(3\log L_n/8)^{2/3}$, we have $a\to\infty$ and $a=O((\log n)^{2/3})$. On the circle we denote by $P_{M_n}$ the projection onto the retained Fourier modes $|k|\le M_n$. We denote by $H_{M_n}$ the matrix of $\mathfrak h_L$ on $\operatorname{Ran}P_{M_n}$ and by $\Lambda_j^{M_n}$ its eigenvalues in decreasing order.

Linear interpolation of the Brownian path splits the white noise into the slope of the interpolant and the derivative of the remainder. On a mesh of spacing comparable to $a^{-1/2}$, their contributions to $\langle\xi_L,|u|^2\rangle$ are bounded with probability tending to one by $Ca\|u\|_2^2$ and $C\sqrt a\|u\|_2\|u'\|_2$, respectively. The negative kinetic term then bounds $\|u'\|_2$ by $C\sqrt a$ whenever $u$ is a unit vector of nonnegative form value. We use this estimate for leading eigenfunctions and to compare the graph and continuum forms.

To estimate the error from restricting the Fourier expansion to $|k|\le M_n$, we use a finer mesh of spacing comparable to $\Omega^{-1}$, where $\Omega=2\pi M_n/L$ is the largest retained angular frequency. The slope bound on this mesh is $C\Omega\kappa$ and the remainder is bounded by $C\kappa$, with $\kappa=\sqrt{\log n/\Omega}$. For vectors in the retained and omitted spaces, respectively, we have $\|f'\|_2\le\Omega\|f\|_2$ and $\|q\|_2\le\Omega^{-1}\|q'\|_2$. Thus the two parts of the potential that couple $f$ and $q$ contribute at most $C\kappa\|f\|_2\|q'\|_2$. The negative kinetic energy of $q$ absorbs this product at a cost of order $\kappa^2\|f\|_2^2$, which is below the spacing of the leading eigenvalues.

\paragraph{Brownian interpolation and a derivative bound.}
For $\omega>0$ with $L\omega\ge1$, we divide $[0,L]$ into $N=\lceil L\omega\rceil$ intervals of length $T=L/N$, with endpoints $y_i=iT$. We write $W^{\mathrm{lin}}$ for the linear interpolant of $W_L$ at the endpoints, and set $V=(W^{\mathrm{lin}})'$ and $\mathcal R=W_L-W^{\mathrm{lin}}$. In the periodic pairing for $b\in H^1(\mathbb T_L)$, the boundary term of $W_L$ agrees with that of $W^{\mathrm{lin}}$ because $\mathcal R(0)=\mathcal R(L)=0$. Integrating the piecewise linear part by parts gives
$$
 \langle\xi_L,b\rangle=\int_0^L Vb\,dy-\int_0^L\mathcal R b'\,dy.
$$

On $[y_{i-1},y_i]$, the slope is $(W_L(y_i)-W_L(y_{i-1}))/T$, a centered Gaussian of variance $1/T$. With $B_i(t)=W_L(y_{i-1}+t)-W_L(y_{i-1})$ for $0\le t\le T$, the remainder there is $B_i(t)-t B_i(T)/T$, bounded in absolute value by $2\sup_{0\le t\le T}|B_i(t)|$. The Gaussian tail estimate and the reflection principle, followed by the union bound over intervals, give
$$
 \mathbb P(\|V\|_\infty>u)\le2N e^{-Tu^2/2},
 \qquad
 \mathbb P(\|\mathcal R\|_\infty>u)\le4N e^{-u^2/(8T)}.
$$
Since $(2\omega)^{-1}\le T\le\omega^{-1}$, the thresholds $C\sqrt{\omega\log N}$ and $C\sqrt{(\log N)/\omega}$ give a total exceptional probability at most $2N^{1-C^2/4}+4N^{1-C^2/8}$. For a sufficiently large deterministic $C$, this proves the following bounds with probability tending to one as $N\to\infty$.
\begin{equation}
\label{eq:subcritical-brownian-split}
 \|V\|_\infty\le C\sqrt{\omega\log N},
 \qquad
 \|\mathcal R\|_\infty\le C\sqrt{(\log N)/\omega}.
\end{equation}

We first take $\omega=\sqrt a$. Then $\log N=\log L+O(\log a)\asymp a^{3/2}$, so the bounds are $\|V\|_\infty\le Ca$ and $\|\mathcal R\|_\infty\le C\sqrt a$. For any $u\in H^1(\mathbb T_L)$, the inequality $\|(|u|^2)'\|_1\le2\|u\|_2\|u'\|_2$ and Young's inequality give
$$
 \begin{aligned}
 |\langle\xi_L,|u|^2\rangle|
 &\le \|V\|_\infty\|u\|_2^2+2\|\mathcal R\|_\infty\|u\|_2\|u'\|_2\\
 &\le \tfrac14\|u'\|_2^2+Ca\|u\|_2^2.
 \end{aligned}
$$
Consequently, with probability tending to one,
\begin{equation}
\label{eq:loc-continuum-energy}
 \mathfrak h_L[u]\le-\tfrac34\|u'\|_2^2+Ca\|u\|_2^2
 \qquad (u\in H^1(\mathbb T_L)).
\end{equation}
The same inequality holds for functions in $H_0^1(0,L)$, which have equal endpoint traces. In either domain it gives $\|u'\|_2\le C\sqrt a$ when $\|u\|_2=1$ and $\mathfrak h_L[u]\ge0$.

\paragraph{Coupling across the Fourier cutoff.}
We now take $\omega=\Omega$. Since $M_n\sim n/w$ by \eqref{eq:graph-comparison-cutoff} and $L=n/\ell_0$, we have
$$
 \Omega\asymp\ell_0/w\asymp m^{7/15},
 \qquad N=\lceil 2\pi M_n\rceil\asymp M_n\to\infty.
$$
Since $N=O(n)$, \eqref{eq:subcritical-brownian-split} gives $\|V\|_\infty\le C\Omega\kappa$ and $\|\mathcal R\|_\infty\le C\kappa$ on this mesh. For $f\in\operatorname{Ran}P_{M_n}$ and $q\in\operatorname{Ran}(I-P_{M_n})\cap H^1(\mathbb T_L)$, the Fourier multipliers of the derivative give $\|f'\|_2\le\Omega\|f\|_2$ and $\|q\|_2\le\Omega^{-1}\|q'\|_2$. Applying the pairing to $\overline f q$ and $|q|^2$ yields
$$
 \begin{aligned}
 |\langle\xi_L,\overline f q\rangle|
 &\le \|V\|_\infty\|f\|_2\|q\|_2
     +\|\mathcal R\|_\infty\bigl(\|f'\|_2\|q\|_2+\|f\|_2\|q'\|_2\bigr)\\
 &\le C\kappa\|f\|_2\|q'\|_2,\\
 |\langle\xi_L,|q|^2\rangle|
 &\le \|V\|_\infty\|q\|_2^2+2\|\mathcal R\|_\infty\|q\|_2\|q'\|_2
 \le C\kappa\Omega^{-1}\|q'\|_2^2.
 \end{aligned}
$$
Here $\kappa/\Omega=O(m^{-7/10}\sqrt{\log n})=o(1)$ under $\log^5 n=o(m)$. Thus with probability tending to one, simultaneously for all such $f$ and $q$,
\begin{equation}
 |\langle\xi_L,\overline f q\rangle|\le C\kappa\|f\|_2\|q'\|_2,
 \qquad
 \mathfrak h_L[q]\le-\tfrac34\|q'\|_2^2.
\end{equation}
For the min--max comparison, Young's inequality bounds the increase in form value due to the Fourier components above the cutoff by $C\kappa^2\|f\|_2^2$. This error is smaller than the spacing at fixed leading ranks, since
$$
 \sqrt a\,\kappa^2=O\left(m^{-7/15}(\log n)^{4/3}\right)
 =O\left(\frac{1}{\log n}\left(\frac{\log^5 n}{m}\right)^{7/15}\right)=o(1).
$$

The same mixed term governs the error in the eigenfunction equation. Testing that equation against the component above the cutoff first bounds its derivative. Inserting this estimate in the equation tested against the retained modes gives an $L^2$ residual of order $\kappa^2$, which we divide by the eigenvalue gaps to compare eigenfunctions.

\begin{lemma}[Eigenvalue and eigenfunction estimates under Fourier restriction]
\label{lem:subcritical-fourier-restriction}
Let $r\ge1$ be fixed, and suppose $\log^5 n=o(m)$ and $m=o(n^{3/5})$. With $L=L_n$, $a=a_n$, and the cutoff $M_n$ of \eqref{eq:graph-comparison-cutoff}, let $\Omega=2\pi M_n/L$ and $\kappa=\sqrt{\log n/\Omega}$. Then there is a deterministic constant $C$ such that, with probability tending to one,
\begin{equation}
\label{eq:loc-continuum-truncation-eigenvalues}
 0\le\Lambda_j-\Lambda_j^{M_n}\le C\kappa^2
 \qquad(j\le r+1).
\end{equation}
The first $r$ restricted eigenvalues are simple with probability tending to one. For $j\le r$, let $g_j=\min_{i\ne j}|\Lambda_j-\Lambda_i^{M_n}|$. Then $\max_{j\le r}g_j^{-1}=O_{\mathbb P}(\sqrt a)$. Let $\psi_j^{M_n}$ be a real unit eigenvector at $\Lambda_j^{M_n}$, with its sign chosen so that $\langle\psi_j^{M_n},P_{M_n}\varphi_{j,L}^{\mathrm{per}}\rangle\ge0$. Then
\begin{equation}
\label{eq:loc-continuum-truncation-eigenvectors}
 \max_{j\le r}\|\varphi_{j,L}^{\mathrm{per}}-\psi_j^{M_n}\|_2
 =O_{\mathbb P}(\kappa^2\sqrt a+\kappa/\Omega)=o_{\mathbb P}(1).
\end{equation}
\end{lemma}

\begin{proof}
\emph{Eigenvalues.} The components $f$ and $q$ have disjoint Fourier supports and are orthogonal both in $L^2$ and in the derivative form. Young's inequality gives $2|\langle\xi_L,\overline f q\rangle|\le C\kappa^2\|f\|_2^2+\tfrac14\|q'\|_2^2$. On the event of the finer mesh estimates we therefore have
$$
 \begin{aligned}
 \mathfrak h_L[f+q]
 &=\mathfrak h_L[f]+\mathfrak h_L[q]
     +2\operatorname{Re}\langle\xi_L,\overline f q\rangle\\
 &\le\mathfrak h_L[f]+C\kappa^2\|f\|_2^2-\tfrac12\|q'\|_2^2.
 \end{aligned}
$$
By \eqref{eq:subcritical-periodic-gaps}, we have $\Lambda_{r+1}>0$ with probability tending to one. On this event, fix $1\le j\le r+1$ and let $u$ belong to the span of the first $j$ periodic eigenfunctions. Writing $f=P_{M_n}u$ and $q=u-f$, we obtain from the preceding estimate and the inequality $\mathfrak h_L[u]\ge\Lambda_j\|u\|_2^2$ that
$$
 \mathfrak h_L[f]\ge\Lambda_j\bigl(\|f\|_2^2+\|q\|_2^2\bigr)
              -C\kappa^2\|f\|_2^2+\tfrac12\|q'\|_2^2.
$$
Since $\Lambda_j>0$, the inequality implies that $f=0$ only if $u=0$, so the image of this span under $P_{M_n}$ has dimension $j$. The Rayleigh quotient of $H_{M_n}$ on this image is bounded below by $\Lambda_j-C\kappa^2$, whence the min--max principle gives $\Lambda_j^{M_n}\ge\Lambda_j-C\kappa^2$. For the reverse bound, every trial subspace for $H_{M_n}$ is admissible in the min--max formula for $\Lambda_j$, so $\Lambda_j^{M_n}\le\Lambda_j$. Together these bounds prove \eqref{eq:loc-continuum-truncation-eigenvalues}.

\emph{Gaps.} By \eqref{eq:loc-continuum-truncation-eigenvalues},
$$
 \Lambda_j^{M_n}-\Lambda_{j+1}^{M_n}\ge\Delta_r-C\kappa^2
 \qquad(j\le r).
$$
Because $\sqrt a\,\kappa^2\to0$ and $(\sqrt a\,\Delta_r)^{-1}=O_{\mathbb P}(1)$ by \eqref{eq:subcritical-periodic-gaps}, the event $\Delta_r>2C\kappa^2$ has probability tending to one. On its intersection with the event in \eqref{eq:loc-continuum-truncation-eigenvalues}, the bound for $\Lambda_j-\Lambda_j^{M_n}$ separates the first $r$ eigenvalues of $H_{M_n}$ from their immediate successors. Moreover, for $j\le r$,
$$
 \begin{aligned}
 \Lambda_i^{M_n}-\Lambda_j&\ge\Lambda_{j-1}-\Lambda_j-C\kappa^2&& (i<j),\\
 \Lambda_j-\Lambda_i^{M_n}&\ge\Lambda_j-\Lambda_{j+1}&& (i>j).
 \end{aligned}
$$
Thus $g_j\ge\Delta_r/2$ for all $j\le r$ on the same event, proving the asserted bound on $\max_{j\le r}g_j^{-1}$.

\emph{Eigenfunctions.} For $j\le r$, we decompose the unit eigenfunction $\varphi_{j,L}^{\mathrm{per}}=f+q$ into its Fourier components on $|k|\le M_n$ and $|k|>M_n$, respectively. Testing the form equation against $q$ and taking real parts gives
$$
 0\le\Lambda_j\|q\|_2^2
 =\mathfrak h_L[q]+\operatorname{Re}\langle\xi_L,\overline q f\rangle
 \le-\tfrac34\|q'\|_2^2+C\kappa\|f\|_2\|q'\|_2.
$$
Since $\|f\|_2\le1$, it follows that $\|q'\|_2\le C\kappa$ and $\|q\|_2\le C\kappa/\Omega$. Testing against a unit vector $v\in\operatorname{Ran}P_{M_n}$ now gives the equation for $f$. Taking the supremum over such $v$ and using the mixed potential estimate bounds its residual as follows.
$$
 \langle v,(H_{M_n}-\Lambda_j)f\rangle
 =-\langle\xi_L,\overline v q\rangle,
 \qquad \|(H_{M_n}-\Lambda_j)f\|_2\le C\kappa\|q'\|_2\le C\kappa^2.
$$
Let $f_\perp$ be the component of $f$ orthogonal to $\psi_j^{M_n}$. Expanding $f$ and its residual in a real orthonormal eigenbasis $(\psi_i^{M_n})$ of $H_{M_n}$ gives
$$
 \begin{aligned}
 \|f_\perp\|_2^2
 &=\sum_{i\ne j}|\langle\psi_i^{M_n},f\rangle|^2\\
 &=\sum_{i\ne j}
   \frac{|\langle\psi_i^{M_n},(H_{M_n}-\Lambda_j)f\rangle|^2}
        {|\Lambda_i^{M_n}-\Lambda_j|^2}
 \le g_j^{-2}\|(H_{M_n}-\Lambda_j)f\|_2^2 .
 \end{aligned}
$$
Combining the residual estimate with the bound on $g_j^{-1}$ gives $\|f_\perp\|_2=O_{\mathbb P}(\kappa^2\sqrt a)$. With our choice of sign for $\psi_j^{M_n}$, we have $\omega_j=\langle\psi_j^{M_n},f\rangle\ge0$. Since $1-\omega_j^2=\|q\|_2^2+\|f_\perp\|_2^2$ by orthogonality, it follows that
$$
 \|\varphi_{j,L}^{\mathrm{per}}-\psi_j^{M_n}\|_2^2
 =2(1-\omega_j)\le2\bigl(\|q\|_2^2+\|f_\perp\|_2^2\bigr).
$$
All estimates hold on the same event for the fixed ranks $j\le r$, which proves \eqref{eq:loc-continuum-truncation-eigenvectors}.
\end{proof}

\subsection{Comparison of graph and continuum eigenpairs}

Theorem~\ref{thm:shared-graph-continuum} compares the periodic form on the retained modes with the graph matrix $Z(c)$ obtained by eliminating the graph Fourier modes above the cutoff at a trial energy. Inserting $\|f'\|_2\le\Omega\|f\|_2$ in the form bound would give an operator norm error of order $\delta_{0,n}+\Omega^2\delta_{1,n}$, too large to resolve the spacing $a^{-1/2}$. With probability tending to one, the derivative of a leading unit continuum eigenfunction is bounded in $L^2$ by $C\sqrt a$. We bound the error relative to $E_*\|f\|_2^2-\mathfrak h_L[f]$, with $E_*$ chosen of order $a$ so that this form is positive. This gives an error of order $\delta_{0,n}+a\delta_{1,n}$ for the leading centered and rescaled graph eigenvalues and controls the residual in the eigenvector equation.

The form comparison holds uniformly in the trial parameter $c$, so it applies at energies on either side of a given restricted continuum eigenvalue. Once the counts above these trial energies locate the graph eigenvalue, we evaluate the reduced matrix at that energy and use the gaps from Lemma~\ref{lem:subcritical-fourier-restriction} to compare the eigenvectors. We write $P$ and $Q$ for the projections onto the retained and eliminated graph Fourier modes from Section~\ref{sec:shared-graph-continuum}, and $J$ for the isometry from $\operatorname{Ran}P$ to $\operatorname{Ran}P_{M_n}$.

\begin{proposition}[Approximation of the leading graph eigenvalues and eigenvectors]
\label{prop:subcritical-graph-eigenpair-comparison}
Let $r\ge1$ be fixed, and suppose $\log^5 n=o(m)$ and $m=o(n^{3/5})$. On the coupling of Theorem~\ref{thm:shared-graph-continuum}, with $L=L_n$ and $a=a_n$, let $z_j=(\lambda_j(A_G)-\nu_n)/\varepsilon_0$ and $v_j=JPu_{j,n}$. With $\delta_{0,n}$ and $\delta_{1,n}$ as in \eqref{eq:comparison-error-coefficients}, we have
\begin{equation}
\label{eq:graph-eigenvalue-error}
 \max_{j\le r+1}|z_j-\Lambda_j^{M_n}|=O_{\mathbb P}(\delta_{0,n}+a\delta_{1,n}),
 \qquad
 \sqrt a\max_{j\le r+1}|z_j-\Lambda_j|\xrightarrow{\mathbb P}0 .
\end{equation}
The first $r$ graph eigenvalues are simple with probability tending to one. The functions $v_j$ satisfy
$$
 \max_{j\le r}\|v_j'\|_2=O_{\mathbb P}(\sqrt a),
 \qquad \max_{j\le r}\min_{\tau\in\{-1,1\}}
 \|v_j-\tau\varphi_{j,L}^{\mathrm D}\|_2=o_{\mathbb P}(1).
$$
\end{proposition}

\begin{proof}
\emph{Comparison of the forms.} To resolve the spacing $a^{-1/2}$, the error in comparing the centered and rescaled graph eigenvalues $z_j$ with $\Lambda_j^{M_n}$ must be $o_{\mathbb P}(a^{-1/2})$, in addition to the Fourier restriction estimate $O(\kappa^2)=o(a^{-1/2})$ from Lemma~\ref{lem:subcritical-fourier-restriction}. We seek a bound of order $\delta_{0,n}+a\delta_{1,n}$ for this error, corresponding to a derivative of size $\sqrt a$ in \eqref{eq:comparison-form}. This accuracy suffices, since \eqref{eq:comparison-error-coefficients} and $a^{3/2}=O(\log n)$ give
\begin{equation}
\label{eq:subcritical-form-error-at-spacing}
 \begin{aligned}
 \delta_{0,n}\sqrt a+\delta_{1,n}a^{3/2}
 &\le C\left[
 \left(\frac{\log^5 n}{m}\right)^{1/6}
 +\left(\frac{(\log n)^{9/2}}{m}\right)^{1/3}
 \right]\longrightarrow0.
 \end{aligned}
\end{equation}
The first term comes from replacing the Schur correction by $(1-p)P$ and accounts for the condition $\log^5 n=o(m)$.

To obtain this accuracy by the min--max principle, we bound the error on the whole retained subspace relative to the positive form $E_*\|f\|_2^2-\mathfrak h_L[f]$. On the event in \eqref{eq:loc-continuum-energy}, we set $E_*=(C_0+2)a$, where $C_0$ is the deterministic constant in that bound. On the retained subspace the positive square root $S=(E_*I-H_{M_n})^{1/2}$ satisfies
$$
 \|Sf\|_2^2=E_*\|f\|_2^2-\mathfrak h_L[f]
 \ge 2a\|f\|_2^2+\tfrac34\|f'\|_2^2.
$$
Applying this estimate to $S^{-1}f$ gives $\|S^{-1}f\|_2^2\le\|f\|_2^2/(2a)$ and $\|(S^{-1}f)'\|_2^2\le(4/3)\|f\|_2^2$. Thus, on the intersection of the events in \eqref{eq:loc-continuum-energy} and Theorem~\ref{thm:shared-graph-continuum}, the form comparison applied to $S^{-1}f$ gives, for a sufficiently large deterministic constant $C$,
$$
 \sup_{c\in I_p}\bigl\|S^{-1}(Z(c)-H_{M_n})S^{-1}\bigr\|\le\eta,\qquad \eta=C\left(\frac{\delta_{0,n}}{2a}+\frac43\delta_{1,n}\right).
$$
Equivalently, $-\eta S^2\le Z(c)-H_{M_n}\le\eta S^2$ in the order of Hermitian forms. Since $S^2=E_*I-H_{M_n}$, we have
$$
 (1+\eta)H_{M_n}-\eta E_*I
 \le Z(c)\le (1-\eta)H_{M_n}+\eta E_*I.
$$
For all sufficiently large $n$, the two matrices $(1+\eta)H_{M_n}-\eta E_*I$ and $(1-\eta)H_{M_n}+\eta E_*I$ have eigenvalues ordered in the same way as those of $H_{M_n}$ because $1\pm\eta>0$. The min--max principle therefore gives
$$
 \big|\lambda_j(Z(c))-\Lambda_j^{M_n}\big|
 \le\eta(E_*-\Lambda_j^{M_n})\qquad(c\in I_p).
$$
By \eqref{eq:subcritical-periodic-gaps} and \eqref{eq:loc-continuum-truncation-eigenvalues}, $\Lambda_j^{M_n}=a+O_{\mathbb P}(a^{-1/2})$ for $j\le r+1$, since $\kappa^2\sqrt a=o(1)$. In particular, $\Lambda_j^{M_n}>0$ for these ranks with probability tending to one. On this event the difference $E_*-\Lambda_j^{M_n}$ is bounded by $(C_0+2)a$, giving an eigenvalue error at most $(C_0+2)\eta a$ uniformly in $c$.

\emph{Counting above the trial energies.} For $j\le r+1$, we define
$$
 z_\pm=\Lambda_j^{M_n}\pm(C_0+3)\eta a,
 \qquad c_\pm=c_0+\varepsilon_0 z_\pm.
$$
The bound on $\Lambda_j^{M_n}$ gives $z_\pm=O_{\mathbb P}(a)$. As $\varepsilon_0\asymp m^{-1/3}$ and $a=O((\log n)^{2/3})$, we have $\varepsilon_0a=O(((\log n)^2/m)^{1/3})=o(1)$. It follows that $c_\pm=c_0+o_{\mathbb P}(1)$, so both belong to $I_p$ with probability tending to one. The form comparison is uniform in $c$ and therefore applies at these random parameters. In particular,
$$
 \lambda_j(Z(c_-))\ge z_-+\eta a>z_-,
 \qquad
 \lambda_j(Z(c_+))\le z_+-\eta a<z_+.
$$
For $z$ with $c=c_0+\varepsilon_0z\in I_p$, the graph trial energy is $t_c=\nu_n+\varepsilon_0 z$. Equations~\eqref{eq:Z-definition} and~\eqref{eq:discrete-inertia} give, counting multiplicities,
$$
 \#\{i:\lambda_i(A_G)>\nu_n+\varepsilon_0 z\}
 =\#\{i:\lambda_i(Z(c))>z\}.
$$
Since the count is at least $j$ at $z_-$ and at most $j-1$ at $z_+$, we have $z_-<z_j\le z_+$. The first estimate in \eqref{eq:graph-eigenvalue-error} now follows from $\eta a=O(\delta_{0,n}+a\delta_{1,n})$. Using the Fourier restriction estimate at the same ranks gives
$$
 \sqrt a\max_{j\le r+1}|z_j-\Lambda_j|
 =O_{\mathbb P}(\eta a^{3/2}+\kappa^2\sqrt a).
$$
By the definition of $\eta$, the first term tends to zero by \eqref{eq:subcritical-form-error-at-spacing}, and the second tends to zero by the estimate for $\kappa^2$ in the Fourier restriction argument. This proves the second limit in \eqref{eq:graph-eigenvalue-error}. To compare consecutive eigenvalues, we write $E_n=\max_{j\le r+1}|z_j-\Lambda_j|$. Then
$$
 \min_{j\le r}(z_j-z_{j+1})\ge\Delta_r-2E_n,
 \qquad \frac{E_n}{\Delta_r}=\sqrt a\,E_n\cdot(\sqrt a\,\Delta_r)^{-1}
 =o_{\mathbb P}(1)
$$
by \eqref{eq:subcritical-periodic-gaps} and the second limit of \eqref{eq:graph-eigenvalue-error}. Thus the gaps through rank $r$ are positive with probability tending to one.

\emph{Components on the retained Fourier modes.} For $j\le r$, we write $c_j=\lambda_j(A_G)-2mp=c_0+\varepsilon_0 z_j$. By \eqref{eq:graph-eigenvalue-error} and \eqref{eq:subcritical-periodic-gaps}, $z_j=a+O_{\mathbb P}(a^{-1/2})$, so $z_j>0$ and $c_j\in I_p$ with probability tending to one. Substituting $Qu_{j,n}=R_Q(c_j)QBPu_{j,n}$ from \eqref{eq:discrete-eigenvector-recovery} into the retained block equation yields
$$
 F(c_j)Pu_{j,n}=\lambda_j(A_G)Pu_{j,n},
 \qquad Z(c_j)v_j=z_jv_j.
$$
We denote the difference of the two matrices by $\mathcal E_j=Z(c_j)-H_{M_n}$. The reduced equation gives
$$
 \|Sv_j\|_2^2
 =(E_*-z_j)\|v_j\|_2^2+\langle v_j,\mathcal E_jv_j\rangle
 \le E_*+\eta\|Sv_j\|_2^2,
$$
where we used $z_j>0$, $\|v_j\|_2\le1$, and the relative form bound. Consequently $\|Sv_j\|_2^2\le E_* /(1-\eta)=O(a)$ on this event. The lower bound $\|Sf\|_2^2\ge(3/4)\|f'\|_2^2$ then gives $\max_{j\le r}\|v_j'\|_2=O_{\mathbb P}(\sqrt a)$.

To bound the component of $v_j$ orthogonal to $\psi_j^{M_n}$, we expand the residual in an orthonormal eigenbasis of $H_{M_n}$ and divide its coefficients by $\Lambda_i^{M_n}-z_j$ for $i\ne j$. We set $d=\min_{i\ne j}|z_j-\Lambda_i^{M_n}|$, and recall the distance $g_j=\min_{i\ne j}|\Lambda_j-\Lambda_i^{M_n}|$ in Lemma~\ref{lem:subcritical-fourier-restriction}. The triangle inequality gives $d\ge g_j-|z_j-\Lambda_j|$. Since $g_j^{-1}=O_{\mathbb P}(\sqrt a)$ and $\sqrt a\,|z_j-\Lambda_j|=o_{\mathbb P}(1)$, we have $d\ge g_j/2$ with probability tending to one and $d^{-1}=O_{\mathbb P}(\sqrt a)$.

The reduced equation has residual $-\mathcal E_j v_j$ when evaluated with $H_{M_n}$, and the form comparison bounds this residual after applying $S^{-1}$. With $r_j=S^{-1}\mathcal E_j v_j$, we have
$$
 \|r_j\|_2\le\|S^{-1}\mathcal E_j S^{-1}\|\,\|Sv_j\|_2
 \le\eta\|Sv_j\|_2.
$$
Since the form of $H_{M_n}$ is real and the retained Fourier space is closed under conjugation, we may extend $\psi_j^{M_n}$ to a real orthonormal eigenbasis $(\psi_i^{M_n})$ indexed by decreasing eigenvalues $\Lambda_i^{M_n}$. In this basis $S$ multiplies each coefficient by $\sqrt{E_*-\Lambda_i^{M_n}}$, so the equation $(H_{M_n}-z_j)v_j=-Sr_j$ gives, for $i\ne j$,
$$
 (\Lambda_i^{M_n}-z_j)\langle\psi_i^{M_n},v_j\rangle
 =-\sqrt{E_*-\Lambda_i^{M_n}}\,\langle\psi_i^{M_n},r_j\rangle.
$$
For eigenvalues close to $z_j$, the numerator from $S$ is of order $\sqrt a$ and the denominator is bounded below by $d$. For eigenvalues far below $z_j$, the denominator also controls the growth of the numerator. Indeed, $E_*-t\le E_*+|t-z_j|$ for $t=\Lambda_i^{M_n}$ because $z_j\ge0$, and hence
$$
 \frac{\sqrt{E_*-t}}{|t-z_j|}
 \le\frac{\sqrt{E_*}}{|t-z_j|}+\frac1{\sqrt{|t-z_j|}}
 \le\frac{\sqrt{E_*}}d+\frac1{\sqrt d}.
$$
Writing $v_{j,\perp}$ for the orthogonal component, Parseval's identity gives
$$
 \begin{aligned}
 \|v_{j,\perp}\|_2^2
 &=\sum_{i\ne j}\frac{E_*-\Lambda_i^{M_n}}{|\Lambda_i^{M_n}-z_j|^2}
                     |\langle\psi_i^{M_n},r_j\rangle|^2\\
 &\le\left(\frac{\sqrt{E_*}}d+\frac1{\sqrt d}\right)^2\|r_j\|_2^2.
 \end{aligned}
$$
Here $\sqrt{E_*}=O(\sqrt a)$, $d^{-1}=O_{\mathbb P}(\sqrt a)$, and $\|r_j\|_2=O_{\mathbb P}(\eta\sqrt a)$. Taking square roots bounds the component orthogonal to $\psi_j^{M_n}$ by $\|v_{j,\perp}\|_2=O_{\mathbb P}(\eta a^{3/2})=o_{\mathbb P}(1)$, where the last limit follows from \eqref{eq:subcritical-form-error-at-spacing}.

The frequencies retained by $P$ occur in conjugate pairs, so $v_j$ is real. Its squared norm is $1-\|Qu_{j,n}\|_2^2=1-O_{\mathbb P}(m^{-1})$ by \eqref{eq:discrete-eigenvector-recovery}. Thus $\omega_j=\langle\psi_j^{M_n},v_j\rangle$ is real and $\omega_j^2=\|v_j\|_2^2-\|v_{j,\perp}\|_2^2\xrightarrow{\mathbb P}1$. It follows that
$$
 \min_{\tau=\pm1}\|v_j-\tau\psi_j^{M_n}\|_2^2
 =(|\omega_j|-1)^2+\|v_{j,\perp}\|_2^2=o_{\mathbb P}(1).
$$
Lemma~\ref{lem:subcritical-fourier-restriction} compares $\psi_j^{M_n}$ with the periodic eigenfunction. Combining this estimate with Lemma~\ref{lem:subcritical-periodic-dirichlet-eigenfunctions} gives the comparison of $v_j$ with the Dirichlet eigenfunction up to sign, jointly for the fixed ranks $j\le r$.
\end{proof}

\subsection{Localization centers and profiles of the graph eigenvectors}

By \eqref{eq:subcritical-interval-profile}, the modulus of the Dirichlet eigenfunction attains a maximum of order $a^{1/4}$ at $V_j$ and varies on the scale $a^{-1/2}$ near that point. To locate a maximizing vertex on this scale, we compare the moduli uniformly over the vertices to accuracy $o_{\mathbb P}(a^{1/4})$. For the retained modes, this follows from the $L^2$ comparison and the derivative bounds by integrating the derivative of the squared difference. The component on the eliminated graph modes is controlled at each vertex by \eqref{eq:discrete-eigenvector-recovery-sup}. The local Dirichlet profile separates its maximum from points a fixed number of localization lengths away, and the decay estimate gives the separation outside the range of the local limit.

\begin{lemma}[Uniform comparison and maximizing vertices]
\label{lem:subcritical-graph-maximizers}
Under the hypotheses and coupling of Proposition~\ref{prop:subcritical-graph-eigenpair-comparison}, let $A_j=\|\varphi_{j,L}^{\mathrm D}\|_\infty$. Let $V_j$ be the first point maximizing $|\varphi_{j,L}^{\mathrm D}|$, and let $x_{j,n}$ be the smallest vertex index maximizing $|u_{j,n}|$. Then
\begin{equation}
\label{eq:mesh-comparison}
 \max_{j\le r}\max_{x\in\mathbb Z_n}
 \left|\sqrt{\ell_0}|u_{j,n}(x)|
       -|\varphi_{j,L}^{\mathrm D}(x/\ell_0)|\right|
 =o_{\mathbb P}(a^{1/4}).
\end{equation}
Let $h_{j,n}(x)=\sqrt{\ell_0}|u_{j,n}(x)|/A_j$ and let $d_{\mathbb T_L}$ denote the arclength distance on the circle. Jointly for $j\le r$,
\begin{equation}
\label{eq:subcritical-graph-peak-location}
 \sqrt a\,d_{\mathbb T_L}(x_{j,n}/\ell_0,V_j)
 \xrightarrow{\mathbb P}0,\qquad
 h_{j,n}(x_{j,n})
 \xrightarrow{\mathbb P}1.
\end{equation}
\end{lemma}

We write $h(t)=1/\cosh t$, extend the Dirichlet eigenfunction by zero outside $[0,L]$, and define
$$
 h_j(t)=\frac{|\varphi_{j,L}^{\mathrm D}(V_j+t/\sqrt a)|}{A_j},
 \qquad
 e_{j,n}=\max_{x\in\mathbb Z_n}
  \left|h_{j,n}(x)-\frac{|\varphi_{j,L}^{\mathrm D}(x/\ell_0)|}{A_j}\right|.
$$
By \eqref{eq:subcritical-interval-profile}, $A_j/a^{1/4}\to1/\sqrt2$ in probability and $h_j\to h$ locally uniformly in probability.

\begin{proof}
\emph{Uniform comparison at the vertices.} The Dirichlet eigenfunction belongs to the periodic form domain and $\mathfrak h_L[\varphi_{j,L}^{\mathrm D}]=-\mu_j^{\mathrm D}$. Since it has unit norm, the continuum form bound \eqref{eq:loc-continuum-energy} gives
$$
 -\mu_j^{\mathrm D}
 \le Ca-\tfrac34\|(\varphi_{j,L}^{\mathrm D})'\|_2^2 .
$$
By \eqref{eq:subcritical-interval-limit}, $\mu_j^{\mathrm D}=-a+O_{\mathbb P}(a^{-1/2})$, so $\|(\varphi_{j,L}^{\mathrm D})'\|_2=O_{\mathbb P}(\sqrt a)$. We choose $\tau_j\in\{-1,1\}$ attaining the minimum in Proposition~\ref{prop:subcritical-graph-eigenpair-comparison} and put $f_j=v_j-\tau_j\varphi_{j,L}^{\mathrm D}$. The proposition gives $\|f_j\|_2=o_{\mathbb P}(1)$ and $\|v_j'\|_2=O_{\mathbb P}(\sqrt a)$, hence $\|f_j'\|_2=O_{\mathbb P}(\sqrt a)$. Integrating $(|f_j|^2)'$ from a point where $|f_j|^2$ is at most its spatial average, we obtain
$$
 \|f_j\|_\infty^2
 \le L^{-1}\|f_j\|_2^2+2\|f_j\|_2\|f_j'\|_2
 =o_{\mathbb P}(\sqrt a).
$$
At the mesh point $x/\ell_0$, \eqref{eq:subcritical-fourier-interpolation} gives $v_j(x/\ell_0)=\sqrt{\ell_0}(Pu_{j,n})(x)$. Equations~\eqref{eq:graph-eigenvalue-error} and \eqref{eq:subcritical-periodic-gaps} give $z_j=a+O_{\mathbb P}(a^{-1/2})$. Since $\varepsilon_0 a=O(m^{-1/3}(\log n)^{2/3})=o(1)$, the trial parameter $c_0+\varepsilon_0 z_j$ lies in $I_p$ with probability tending to one. By \eqref{eq:discrete-eigenvector-recovery-sup} and $\ell_0\asymp m^{5/3}$,
$$
 \sqrt{\ell_0}\|Qu_{j,n}\|_\infty
 =O_{\mathbb P}(m^{-1/6}\sqrt{\log n})=o_{\mathbb P}(1).
$$
Taking moduli and using the reverse triangle inequality, we find
$$
\max_{x\in\mathbb Z_n}
   \left|\sqrt{\ell_0}|u_{j,n}(x)|-|\varphi_{j,L}^{\mathrm D}(x/\ell_0)|\right|
 \le \|f_j\|_\infty+\sqrt{\ell_0}\|Qu_{j,n}\|_\infty
 =o_{\mathbb P}(a^{1/4}).
$$
The maximum over the fixed set $j\le r$ satisfies the same bound.

\emph{Location and value of the maximum.} Dividing \eqref{eq:mesh-comparison} by $A_j$ gives $e_{j,n}=o_{\mathbb P}(1)$.

For a fixed $\delta>0$, we choose $R>\delta$ so that $\max_{j\le r}C_j e^{-R/2}\le1/2$, with $C_j$ from \eqref{eq:subcritical-interval-envelope}. That bound gives $h_j(t)\le1/2$ for $|t|\ge R$ with probability tending to one. For $\delta\le |t|\le R$, monotonicity of $h$ in $|t|$ gives
$$
 \sup_{\delta\le |t|\le R}h_j(t)
 \le h(\delta)+\sup_{|t|\le R}|h_j(t)-h(t)|
 =h(\delta)+o_{\mathbb P}(1).
$$
As $d_{\mathbb T_L}(y,V_j)\le|y-V_j|$, it follows that with probability tending to one
$$
 \sup_{\substack{y\in[0,L]\\ d_{\mathbb T_L}(y,V_j)\ge\delta/\sqrt a}}
 \frac{|\varphi_{j,L}^{\mathrm D}(y)|}{A_j}
 \le 1-c_\delta,\qquad
 c_\delta=\tfrac12\bigl(1-\max\{1/2,h(\delta)\}\bigr)>0.
$$

The point $V_j$ belongs to $(0,L)$ because the Dirichlet eigenfunction vanishes at the endpoints. Thus $\widehat x_j=\lfloor\ell_0 V_j\rfloor$ belongs to $\{0,\ldots,n-1\}$. The distance between its continuum coordinate $\widehat x_j/\ell_0$ and $V_j$, divided by $a^{-1/2}$, satisfies
$$
 \sqrt a\,|\widehat x_j/\ell_0-V_j|
 \le \sqrt a/\ell_0
 =O\bigl(m^{-5/3}(\log n)^{1/3}\bigr)=o(1).
$$
Local uniform convergence of $h_j$ and $h(0)=1$ give $h_{j,n}(\widehat x_j)=1+o_{\mathbb P}(1)$. Since $h_j$ has maximum one, the uniform error $e_{j,n}$ gives $\max_x h_{j,n}(x)\le1+e_{j,n}$ and
$$
 \sup_{\substack{x\in\mathbb Z_n\\ d_{\mathbb T_L}(x/\ell_0,V_j)\ge\delta/\sqrt a}}
 h_{j,n}(x)\le 1-c_\delta+e_{j,n}
$$
with probability tending to one. On the event $e_{j,n}<c_\delta/4$ and $h_{j,n}(\widehat x_j)>1-c_\delta/2$, the continuum coordinate of every maximizing vertex therefore lies within cyclic distance $\delta/\sqrt a$ of $V_j$. The bounds $h_{j,n}(\widehat x_j)\le\max_x h_{j,n}(x)\le 1+e_{j,n}$ give convergence of the maximum to one in probability. Since $\delta>0$ is arbitrary and $r$ is fixed, both conclusions in \eqref{eq:subcritical-graph-peak-location} hold jointly for $j\le r$.
\end{proof}

\begin{proof}[Completion of the proof of Theorem~\ref{thm:subcritical-graph-Anderson-localization}]
By \eqref{eq:subcritical-graph-peak-location}, centering at the maximizing graph vertex shifts the profile by $o_{\mathbb P}(1)$ in units of the localization length. Squaring the resulting local profile and summing it over the arc of radius $R\ell_n^{\mathrm{loc}}$ gives a mass tending to $\tanh R$ for fixed $R$. Since the arc shrinks on the unit circle and $\tanh R\to1$ as $R\to\infty$, the mass outside any fixed neighborhood of the rescaled maximizing vertex tends to zero in probability.

\paragraph{Local profiles and squared mass.}
For a fixed $R>0$, we write $y_{j,n}=x_{j,n}/\ell_0$. By \eqref{eq:subcritical-interval-limit}, $V_j/L$ converges to a uniform point of $[0,1]$. Since $(R+2)/(L\sqrt a)\to0$, for each fixed $\epsilon\in(0,1/2)$ we have
$$
 \limsup_{n\to\infty}
 \mathbb P\bigl(\min\{V_j,L-V_j\}\le (R+2)/\sqrt a\bigr)
 \le \limsup_{n\to\infty}
   \mathbb P\bigl(V_j/L\in[0,\epsilon]\cup[1-\epsilon,1]\bigr)
 \le 2\epsilon .
$$
Letting $\epsilon\downarrow0$ and applying \eqref{eq:subcritical-graph-peak-location}, we obtain an event of probability tending to one on which $V_j$ is farther than $(R+2)/\sqrt a$ from both endpoints and $d_{\mathbb T_L}(y_{j,n},V_j)<1/\sqrt a$. On this event the two centers have ordinary distance less than $1/\sqrt a$. For all large $n$, the points $y_{j,n}+t/\sqrt a$ and $(x_{j,n}+\lfloor t\ell_n^{\mathrm{loc}}\rfloor)/\ell_0$ lie in $[0,L)$ for $|t|\le R$, since the two points differ by at most $1/\ell_0=o(a^{-1/2})$.

The rescaled coordinate of the mesh point measured from $V_j$ is
$$
 s_{j,n}(t)
 =\sqrt a\left(\frac{x_{j,n}+\lfloor t\ell_n^{\mathrm{loc}}\rfloor}{\ell_0}-V_j\right)
 =\sqrt a(y_{j,n}-V_j)+\frac{\lfloor t\ell_n^{\mathrm{loc}}\rfloor}{\ell_n^{\mathrm{loc}}}.
$$
Thus on the same event,
$$
 \sup_{|t|\le R}|s_{j,n}(t)-t|
 \le \sqrt a\,d_{\mathbb T_L}(y_{j,n},V_j)+(\ell_n^{\mathrm{loc}})^{-1}
 =o_{\mathbb P}(1).
$$
The event $s_{j,n}([-R,R])\subseteq[-R-1,R+1]$ also has probability tending to one. On this event, we compare $h_j(s_{j,n}(t))$ with $h(s_{j,n}(t))$ by the local uniform estimate and compare $h(s_{j,n}(t))$ with $h(t)$ using $|h'|\le1$. This gives
$$
 \sup_{|t|\le R}
 \left|h_{j,n}(x_{j,n}+\lfloor t\ell_n^{\mathrm{loc}}\rfloor)-h(t)\right|
 \le e_{j,n}+\sup_{|s|\le R+1}|h_j(s)-h(s)|
        +\sup_{|t|\le R}|s_{j,n}(t)-t|
 =o_{\mathbb P}(1).
$$
Finally, $\sqrt{\ell_n^{\mathrm{loc}}}|u_{j,n}(x)|=(A_j/a^{1/4})h_{j,n}(x)$ and $A_j/a^{1/4}\to1/\sqrt2$ in probability. This proves \eqref{eq:subcritical-graph-local-profile} jointly for $j\le r$. The supremum there is measurable because the sampled vertex is constant on each interval of a finite deterministic partition of $[-R,R]$ and $h$ is continuous.

The arc of radius $R\ell_n^{\mathrm{loc}}$ consists of the distinct vertices $x_{j,n}+k$ with $|k|\le R\ell_n^{\mathrm{loc}}$, since $\ell_n^{\mathrm{loc}}/n=1/(L\sqrt a)\to0$. At $t=k/\ell_n^{\mathrm{loc}}$ the floor in \eqref{eq:subcritical-graph-local-profile} equals $k$. The rescaled eigenvector moduli are uniformly bounded in probability at these vertices, so squaring the uniform approximation gives
$$
 \max_{|k|\le R\ell_n^{\mathrm{loc}}}
 \left|\ell_n^{\mathrm{loc}}|u_{j,n}(x_{j,n}+k)|^2
       -\tfrac12 h(k/\ell_n^{\mathrm{loc}})^2\right|
 =o_{\mathbb P}(1).
$$
The sum of the uniform errors, divided by $\ell_n^{\mathrm{loc}}$, is $o_{\mathbb P}(1)$ because the arc has at most $2R\ell_n^{\mathrm{loc}}+1$ vertices. The spacing of the arguments $k/\ell_n^{\mathrm{loc}}$ tends to zero since $(\ell_n^{\mathrm{loc}})^{-1}=\sqrt a/\ell_0\to0$. The Riemann sum therefore gives
$$
 \sum_{d_n(x,x_{j,n})\le R\ell_n^{\mathrm{loc}}}|u_{j,n}(x)|^2
 =\frac1{2\ell_n^{\mathrm{loc}}}\sum_{|k|\le R\ell_n^{\mathrm{loc}}}
        h\left(\frac{k}{\ell_n^{\mathrm{loc}}}\right)^2+o_{\mathbb P}(1)
 \xrightarrow{\mathbb P}\tfrac12\int_{-R}^R\frac{dt}{\cosh^2 t}=\tanh R.
$$
This proves \eqref{eq:subcritical-graph-local-mass} jointly for $j\le r$.

\paragraph{Joint convergence on the unit circle.}
We write $d_{\mathrm{BL}}$ for the bounded Lipschitz distance on probability measures on $\mathbb T$, using test functions $\chi$ with $\|\chi\|_\infty\le1$ and Lipschitz constant at most one. This distance metrizes weak convergence on $\mathbb T$. For each such $\chi$, the difference $|\chi(x/n)-\chi(x_{j,n}/n)|$ is at most $R/(L\sqrt a)$ on the centered arc of radius $R\ell_n^{\mathrm{loc}}/n$ and at most two outside it. Thus
$$
 d_{\mathrm{BL}}(\mathsf M_{j,n},\delta_{x_{j,n}/n})
 \le\frac{R}{L\sqrt a}
   +2\left(1-\sum_{d_n(x,x_{j,n})\le R\ell_n^{\mathrm{loc}}}
                |u_{j,n}(x)|^2\right).
$$
For fixed $R$, the right hand side tends to $2(1-\tanh R)$ in probability by \eqref{eq:subcritical-graph-local-mass}. Since this quantity tends to zero as $R\to\infty$, we obtain $d_{\mathrm{BL}}(\mathsf M_{j,n},\delta_{x_{j,n}/n})\to0$ in probability. The location estimate gives
$$
 d_{\mathbb T}(x_{j,n}/n,V_j/L)
 =L^{-1}d_{\mathbb T_L}(x_{j,n}/\ell_0,V_j)
 =o_{\mathbb P}\bigl((L\sqrt a)^{-1}\bigr).
$$
Since $d_{\mathrm{BL}}(\delta_y,\delta_z)\le d_{\mathbb T}(y,z)$, we also have $d_{\mathrm{BL}}(\mathsf M_{j,n},\delta_{V_j/L})\to0$ in probability.

For the eigenvalue coordinate, $Y_{j,n}=4\sqrt a(a-z_j)$ and $\mu_j^{\mathrm{per}}=-\Lambda_j$ give
$$
 Y_{j,n}-4\sqrt a(\mu_j^{\mathrm D}+a)
 =4\sqrt a\bigl[(\Lambda_j-z_j)
               +(\mu_j^{\mathrm{per}}-\mu_j^{\mathrm D})\bigr]
 =o_{\mathbb P}(1).
$$
By \eqref{eq:graph-eigenvalue-error}, the difference between the centered and scaled graph eigenvalue $z_j$ and $\Lambda_j$ is $o_{\mathbb P}(a^{-1/2})$. The difference between $\mu_j^{\mathrm{per}}$ and $\mu_j^{\mathrm D}$ is of the same order by the Dirichlet--Neumann estimate. The quotient map from $[0,1]$ to $\mathbb T$ and the map $y\mapsto\delta_y$ are continuous. By \eqref{eq:subcritical-interval-limit}, the vector $\bigl(4\sqrt a(\mu_j^{\mathrm D}+a),V_j/L,\delta_{V_j/L}\bigr)_{j=1}^r$ therefore converges in distribution to $\bigl(\zeta_j,\mathsf U_j,\delta_{\mathsf U_j}\bigr)_{j=1}^r$. The differences from the graph quantities $\bigl(Y_{j,n},x_{j,n}/n,\mathsf M_{j,n}\bigr)_{j=1}^r$ tend to zero in probability, jointly because $r$ is fixed. Slutsky's theorem gives \eqref{eq:subcritical-graph-joint-limit}.
\end{proof}

\subsection{The degree profile near a localization center}

The uniform estimate for $S^\sharp-W_L$ in Section~\ref{subsec:subcritical-degree-coupling} relates normalized sums of centered degrees about $x_{j,n}$ to increments of $W_L$ about $x_{j,n}/\ell_0$. Dumaz and Labb\'e \cite[Theorem~2]{DumazLabbeLocalization2017} determine the limiting profile of the rescaled increments of $\beta=-W_L$ about $V_j$, where the modulus of the Dirichlet eigenfunction attains its maximum. To apply their result at the graph vertex, we use \eqref{eq:subcritical-graph-peak-location} to show that the shift from $V_j$ to $x_{j,n}/\ell_0$ is negligible on the scale $a^{-1/2}$.

\begin{proof}[Proof of Corollary~\ref{cor:subcritical-degree-profile}]
We write $L=L_n$ and $a=a_n$. The Dirichlet operator on $[0,L]$ has potential $\beta'$ with $\beta=-W_L$. We extend $\beta$ constantly outside $[0,L]$, so that increments centered at $V_j$ are defined for every $t\in\mathbb R$. For each fixed $j$, the result of Dumaz and Labb\'e gives
\begin{equation}
\label{eq:subcritical-brownian-profile}
 \mathcal B_j(t):=\frac{\beta(V_j+t/\sqrt a)-\beta(V_j)}{\sqrt a}
 \xrightarrow{\mathbb P}-2\tanh t
\end{equation}
uniformly on compact intervals. For every fixed $R>0$, the event $\min_{j\le r}\min\{V_j,L-V_j\}>(R+2)/\sqrt a$ has probability tending to one. Indeed, $V_j/L$ converges to a uniform point by \eqref{eq:subcritical-interval-limit}, and $(R+2)/(L\sqrt a)\to0$.

We write $y_{j,n}=x_{j,n}/\ell_0$ and $t_{j,n}=\sqrt a(y_{j,n}-V_j)$. By \eqref{eq:subcritical-graph-peak-location}, the event
$$
 \max_{j\le r}d_{\mathbb T_L}(y_{j,n},V_j)<1/\sqrt a
$$
also has probability tending to one. On its intersection with the preceding event that keeps the $V_j$ away from the endpoints, the cyclic distance equals $|y_{j,n}-V_j|$, and thus $\max_{j\le r}|t_{j,n}|=o_{\mathbb P}(1)$. The interval between $y_{j,n}$ and $y_{j,n}+t/\sqrt a$ lies in $(0,L)$ for $|t|\le R$. The mesh index at the latter point is exactly
$$
 \left\lfloor\ell_0(y_{j,n}+t/\sqrt a)\right\rfloor
 =x_{j,n}+\lfloor t\ell_n^{\mathrm{loc}}\rfloor=x_{j,n}+q_n(t).
$$
We write $S_j=\sum_{x=1}^j d_x$ as in Section~\ref{subsec:subcritical-degree-coupling}, so $S^\sharp(y)=S_{\lfloor y\ell_0\rfloor}/(\varepsilon_0\ell_0)$. For integer indices with $0\le x,x+k\le n$,
$$
 S_{x+k}-S_x=
 \begin{cases}
  \displaystyle\sum_{h=1}^{k}d_{x+h},& k\ge0,\\[1ex]
  \displaystyle-\sum_{h=k+1}^{0}d_{x+h},& k<0.
 \end{cases}
$$
Since $a\ell_n^{\mathrm{loc}}=\ell_0\sqrt a$, the definition \eqref{eq:subcritical-cumulative-degrees} yields
\begin{equation}
\label{eq:subcritical-degree-increment}
 F_{j,n}(t)
 =\frac{S^\sharp(y_{j,n}+t/\sqrt a)-S^\sharp(y_{j,n})}{\sqrt a},
 \qquad |t|\le R.
\end{equation}
Replacing $S^\sharp$ by $W_L$ changes this increment by at most $2\|S^\sharp-W_L\|_\infty/\sqrt a$. By \eqref{eq:loc-primitive-error}, this is $O_{\mathbb P}(m^{-1/3}\sqrt{\log n/a})=o_{\mathbb P}(1)$.

Since $W_L=-\beta$ and $y_{j,n}=V_j+t_{j,n}/\sqrt a$, the Brownian increment centered at $y_{j,n}$ can be written as
\begin{equation}
\label{eq:subcritical-degree-brownian-shift}
 \frac{W_L(y_{j,n}+t/\sqrt a)-W_L(y_{j,n})}{\sqrt a}
 =-\mathcal B_j(t+t_{j,n})+\mathcal B_j(t_{j,n}).
\end{equation}
On the event where the two centers lie away from the endpoints and $|t_{j,n}|<1$, both arguments of $\mathcal B_j$ lie in $[-R-1,R+1]$ for $|t|\le R$. The derivative of $\tanh$ is bounded by one and $\tanh 0=0$. Comparing the increments of $S^\sharp$ and $W_L$, and then replacing the Brownian profile by its limit, gives
$$
 \begin{aligned}
 \sup_{|t|\le R}|F_{j,n}(t)-2\tanh t|
 &\le \frac{2\|S^\sharp-W_L\|_\infty}{\sqrt a}
      +2\sup_{|s|\le R+1}|\mathcal B_j(s)+2\tanh s|+4|t_{j,n}| .
 \end{aligned}
$$
The uniform error in approximating $S^\sharp$ by $W_L$, the error in the Brownian increment limit \eqref{eq:subcritical-brownian-profile}, and the displacement $|t_{j,n}|$ all give terms tending to zero in probability in this bound. Since $r$ is fixed, this proves \eqref{eq:subcritical-cumulative-degrees-limit} for the maximum over $j\le r$.

To obtain the limit for weighted sums of centered degrees, we write these sums as Stieltjes integrals against $F_{j,n}$. The step function $F_{j,n}$ has a jump of size $d_{x_{j,n}+k}/(\varepsilon_0a\ell_n^{\mathrm{loc}})$ at $k/\ell_n^{\mathrm{loc}}$ for every integer $k$. At $k=0$ this follows from $F_{j,n}(0)=0$ and the left limit $-d_{x_{j,n}}/(\varepsilon_0a\ell_n^{\mathrm{loc}})$ in the negative sum. Thus for $\chi\in C_c^1(\mathbb R)$, Stieltjes integration by parts gives
$$
 \begin{aligned}
 \frac{1}{\varepsilon_0a\ell_n^{\mathrm{loc}}}\sum_{k\in\mathbb Z}
   d_{x_{j,n}+k}\chi\left(\frac{k}{\ell_n^{\mathrm{loc}}}\right)
 &=\int_{\mathbb R}\chi(t)\,dF_{j,n}(t)
 =-\int_{\mathbb R}F_{j,n}(t)\chi'(t)\,dt .
 \end{aligned}
$$
We choose $R$ such that $\operatorname{supp}\chi\subset[-R,R]$. The error in replacing $F_{j,n}$ by $2\tanh$ is bounded by
$$
 \left|\int_{\mathbb R}\bigl(F_{j,n}(t)-2\tanh t\bigr)\chi'(t)\,dt\right|
 \le \|\chi'\|_{L^1}\sup_{|t|\le R}|F_{j,n}(t)-2\tanh t|.
$$
The bound tends to zero in probability by \eqref{eq:subcritical-cumulative-degrees-limit}, simultaneously for $j\le r$. Integrating $-2\tanh(t)\chi'(t)$ by parts gives the limit in \eqref{eq:subcritical-degree-profile-limit}.
\end{proof}

\section{Delocalization and eigenvalue splitting above the transition}
\label{sec:supercritical-upper-edge}

We fix $K\ge1$ and assume $n^{3/5}\ll m\ll n$. We prove Theorem~\ref{thm:supercritical-fixed-K-joint-limit} by showing that the adjacency eigenvalues centered at $\mu_{k,n}$ are approximated, to accuracy $o_{\mathbb P}(\alpha_n)$, by the eigenvalues of $B$ compressed to the eigenspace $U_k$ of $pA_H$. The norms of the components of the corresponding graph eigenvectors orthogonal to $U_k$ tend to zero in probability. We take $U_0$ to be the span of the unit constant vector $f_0$, and for $k\ge1$ we use the span of the vectors $c_k$ and $s_k$ from Section~\ref{sec:main-results}, with the same notation for the complexified spaces. For $k\ge1$, the eigenvalues at ranks $2k$ and $2k+1$ fluctuate about $\mu_{k,n}$ on the scale $\alpha_n$, while \eqref{eq:introduction-opening-dispersion} gives the larger separation scale $\alpha_n\gamma_n$ between the eigenvalues of $pA_H$ at distinct fixed nonnegative frequencies
$$
 \frac{D_q-D_k}{\alpha_n\gamma_n}\longrightarrow4\pi^2(q^2-k^2),
 \qquad \gamma_n\longrightarrow\infty
$$
for fixed nonnegative $q\ne k$.

Since $\alpha_n\gamma_n=pm^3/(3n^2)$, the ratio of the Bernstein bound $\sqrt{m\log n}$ to the separation scale is of order $n^2m^{-5/2}\sqrt{\log n}$, which can diverge even when $m\gg n^{3/5}$. After computing the limiting distribution of the compression to $U_k$, we justify the comparison in two steps. We first solve the eigenvector equation on the Fourier modes where the eigenvalues of $pA_H$ lie below $2mp$ by gaps much larger than the norm bound for $B$. Substituting this solution into the equation on the retained modes adds $1-p$ to the diagonal, up to an error controlled in a weighted norm. We then use the same weights to solve the equation on the retained modes orthogonal to $U_k$. Counting the positive eigenvalues of the eliminated blocks determines the ranks of the graph eigenvalues near $\mu_{k,n}$, and the resulting equation on $U_k$ gives their fluctuations and the corresponding eigenvector directions.

\subsection{Gaussian limits on the Fourier subspaces}
\label{subsec:Gaussian-limits-Fourier}

For $k\ge1$, the two diagonal entries of the compression of $B$ in the basis $(f_k,f_{-k})$ are equal and have the same leading fluctuation as $\langle f_0,Bf_0\rangle$. The gap between its eigenvalues is $2|\langle f_k,Bf_{-k}\rangle|$. We use the independence of the centered edge indicators to derive the joint Gaussian limit of the normalized entries. Comparing the compressions of $B$ and $\operatorname{diag}(d_x)$ to $U_k$ explains why, to leading order, the average of the centered degrees determines the common fluctuation and their Fourier coefficient at frequency $2k$ determines the splitting of the pair.

\paragraph{Fourier coefficients of $B$.}
Since $m<n/2$, we can write each edge uniquely as $e=\{x,x+h\}$ with $x\in\mathbb Z_n$ and $1\le h\le m$. As in Section~\ref{sec:shared-graph-continuum}, we write $\eta_h(x)$ for the centered indicator $\eta_e$ in these coordinates. The two nonzero entries of $A_e$ give
\begin{equation}
\label{eq:short-supercritical-edge-coeff}
 \langle f_q,A_e f_r\rangle
 =\overline{f_q(x)}f_r(x+h)+\overline{f_q(x+h)}f_r(x)
 =\frac{e^{2\pi i(r-q)x/n}}{n}
   \bigl(e^{2\pi i r h/n}+e^{-2\pi i q h/n}\bigr).
\end{equation}
For each integer $j$, we define
$$
 Z_{j,n}=\frac{1}{\sqrt{nm p(1-p)}}
 \sum_{x\in\mathbb Z_n}\sum_{h=1}^m
 \eta_h(x)e^{-2\pi ijx/n}.
$$
In the expression for $\langle f_q,Bf_r\rangle/\alpha_n$, setting the factors $e^{2\pi i r h/n}$ and $e^{-2\pi i q h/n}$ equal to one gives $\sqrt2 Z_{q-r,n}$ because $n\alpha_n=\sqrt{2nm p(1-p)}$. The centered indicators for distinct edges are independent, so the cross terms in the mean squared error have expectation zero. Using $|e^{iv}-1|\le |v|$ and $n^2\alpha_n^2=2nmp(1-p)$, we obtain
$$
 \begin{aligned}
 \mathbb E\left|\frac{\langle f_q,Bf_r\rangle}{\alpha_n}-\sqrt2 Z_{q-r,n}\right|^2
 &=\frac{p(1-p)}{n^2\alpha_n^2}
 \sum_{x\in\mathbb Z_n}\sum_{h=1}^m
 \bigl|e^{2\pi i r h/n}+e^{-2\pi i q h/n}-2\bigr|^2\\
 &\le \frac{p(1-p)\,nm}{n^2\alpha_n^2}
      \Big(\frac{2\pi(|q|+|r|)m}{n}\Big)^2
 =\frac12\Big(\frac{2\pi(|q|+|r|)m}{n}\Big)^2.
 \end{aligned}
$$
Thus for fixed $q,r$,
\begin{equation}
\label{eq:short-supercritical-Fourier-CLT}
 \frac{\langle f_q,Bf_r\rangle}{\alpha_n}
 =\sqrt2 Z_{q-r,n}+o_{L^2}(1).
\end{equation}

To see how the vertex degrees determine the common fluctuation and the splitting of each pair, we compare the matrix elements of $B$ and $\operatorname{diag}(d_x)$ for fixed Fourier indices $q,r$. We write $E_x=\mathbf e_x\mathbf e_x^*$ for the projection onto the coordinate at $x$. The difference between the adjacency and degree contributions of the edge $e=\{x,x+h\}$ is
$$
 \langle f_q,(A_e-E_x-E_{x+h})f_r\rangle
 =-\frac{e^{2\pi i(r-q)x/n}}{n}
      (e^{2\pi i r h/n}-1)(e^{-2\pi i q h/n}-1).
$$
Since $\operatorname{diag}(d_x)=\sum_e\eta_e(E_x+E_{x+h})$, independence and the same phase bounds give
$$
 \begin{aligned}
 \mathbb E\Big|\frac{\langle f_q,(B-\operatorname{diag}(d_x))f_r\rangle}{\alpha_n}\Big|^2
 &=\frac{p(1-p)}{n^2\alpha_n^2}\sum_{x\in\mathbb Z_n}\sum_{h=1}^m
   \big|e^{2\pi i r h/n}-1\big|^2\big|e^{-2\pi i q h/n}-1\big|^2\\
 &\le\frac12\Big(\frac{2\pi |q|m}{n}\Big)^2
             \Big(\frac{2\pi |r|m}{n}\Big)^2.
 \end{aligned}
$$

For $k\ge1$, we represent the isometry $\mathcal U_k$ by the $n\times2$ matrix with columns $c_k$ and $s_k$. In this basis, the degree matrix has compression
$$
 \mathcal U_k^*\operatorname{diag}(d_x)\mathcal U_k
 =\frac{1}{n}\sum_x d_x\left[I_2+
 \begin{pmatrix}
 \cos(4\pi kx/n)&\sin(4\pi kx/n)\\
 \sin(4\pi kx/n)&-\cos(4\pi kx/n)
 \end{pmatrix}\right].
$$
The spatial average of the centered degrees gives the common scalar part, while the sine and cosine coefficients at frequency $2k$ determine the difference of the eigenvalues and the two eigendirections.

For the constant mode $f_0$, both phases in \eqref{eq:short-supercritical-edge-coeff} equal one. Since each edge contributes to the degrees of both endpoints, we obtain
\begin{equation}
\label{eq:supercritical-average-degree-identity}
 \langle f_0,Bf_0\rangle=\sqrt2\alpha_n Z_{0,n}
 =\frac2n\sum_{e\in E(H)}\eta_e
 =\bar d_n.
\end{equation}

\paragraph{Joint Gaussian limit.}
In each second moment the cross terms for distinct edges have expectation zero by independence and centering. For fixed $j,\ell$ and sufficiently large $n$, we obtain
$$
 \begin{aligned}
 \mathbb E[Z_{j,n}\overline{Z_{\ell,n}}]
 &=\frac{1}{nmp(1-p)}\sum_{x\in\mathbb Z_n}\sum_{h=1}^m
   p(1-p)e^{-2\pi i(j-\ell)x/n}\\
 &=\frac1n\sum_{x\in\mathbb Z_n}e^{-2\pi i(j-\ell)x/n}
 =\mathbf1_{\{j=\ell\}},\\
 \mathbb E[Z_{j,n}Z_{\ell,n}]
 &=\frac1n\sum_{x\in\mathbb Z_n}e^{-2\pi i(j+\ell)x/n}
 =\mathbf1_{\{j=-\ell\}}.
 \end{aligned}
$$
The first identity gives $\mathbb E|Z_{j,n}|^2=1$. For fixed $j>0$ the second gives $\mathbb E Z_{j,n}^2=0$ for sufficiently large $n$, so $\operatorname{Re}Z_{j,n}$ and $\operatorname{Im}Z_{j,n}$ have variance $1/2$ and zero covariance. For distinct fixed nonnegative indices $j,\ell$, both mixed moments vanish for sufficiently large $n$. Since $Z_{0,n}$ is real, for $n>4K$ the vector
$$
 \mathbf Z_n=\bigl(Z_{0,n},
       (\sqrt2\operatorname{Re}Z_{2k,n},-\sqrt2\operatorname{Im}Z_{2k,n})_{k=1}^K\bigr)
$$
has covariance $I_{2K+1}$. To prove its Gaussian limit, we consider an arbitrary nonzero vector $v=(v_0,(v_{k,1},v_{k,2})_{k=1}^K)\in\mathbb R^{2K+1}$. We have $v\cdot\mathbf Z_n=\sum_{x,h}X_{x,h,n}$, where
$$
 X_{x,h,n}=\frac{\eta_h(x)}{\sqrt{nm p(1-p)}}
 \left[v_0+\sqrt2\sum_{k=1}^K
 \bigl(v_{k,1}\cos(4\pi kx/n)+v_{k,2}\sin(4\pi kx/n)\bigr)\right].
$$
The summands are independent and centered, and
$$
 \sum_{x,h}\operatorname{Var}(X_{x,h,n})=\|v\|_2^2,
 \qquad \max_{x,h}|X_{x,h,n}|\le C_{v,K,p}(nm)^{-1/2}.
$$
For each fixed $\epsilon>0$, the bound on the summands is eventually below $\epsilon$, so the Lindeberg condition holds. The Lindeberg--Feller theorem and the Cram\'er--Wold criterion \cite[Theorems~27.2 and~29.4]{Billingsley1995Probability} give
$$
 \mathbf Z_n\Longrightarrow
 \bigl(Z_0,(Z_{k,1},Z_{k,2})_{k=1}^K\bigr)
$$
with independent standard real Gaussian coordinates.

\paragraph{The limiting matrices and their eigenspaces.}
We write $M_{k,n}$ for the compression of $B/\alpha_n$ to $U_k$. For $k\ge1$, we write $d_{k,n}=\langle f_k,Bf_k\rangle/\alpha_n$ and $w_{k,n}=\langle f_k,Bf_{-k}\rangle/\alpha_n$. Since $f_{-k}=\overline{f_k}$ and $B$ is real symmetric, both diagonal entries in $(f_k,f_{-k})$ equal the real number $d_{k,n}$. The columns of $\mathsf C=2^{-1/2}\left(\begin{smallmatrix}1&-i\\1&i\end{smallmatrix}\right)$ give the coordinates of $c_k$ and $s_k$ in the basis $(f_k,f_{-k})$. In the real basis $(c_k,s_k)$, we therefore have
$$
 M_{k,n}
 =\mathsf C^*\begin{pmatrix}d_{k,n}&w_{k,n}\\\overline{w_{k,n}}&d_{k,n}\end{pmatrix}\mathsf C
 =d_{k,n}I_2+
 \begin{pmatrix}
  \operatorname{Re}w_{k,n}&-\operatorname{Im}w_{k,n}\\
  -\operatorname{Im}w_{k,n}&-\operatorname{Re}w_{k,n}
 \end{pmatrix}.
$$
By \eqref{eq:short-supercritical-Fourier-CLT}, $d_{k,n}=\sqrt2 Z_{0,n}+o_{L^2}(1)$ and $w_{k,n}=\sqrt2 Z_{2k,n}+o_{L^2}(1)$. By \eqref{eq:supercritical-average-degree-identity}, the compression to $U_0$ is exactly $M_{0,n}=\sqrt2 Z_{0,n}$. For fixed $K$, the maximum of the entrywise errors over $1\le k\le K$ tends to zero in probability, so the Gaussian limit of $\mathbf Z_n$ gives
\begin{equation}
\label{eq:short-supercritical-compression-limit}
 (M_{0,n},M_{1,n},\ldots,M_{K,n})
 \Longrightarrow
 (\sqrt2 Z_0,\sqrt2 Z_0 I_2+\mathsf G_1,
              \ldots,\sqrt2 Z_0 I_2+\mathsf G_K),
\end{equation}
where, in terms of the independent Gaussian coordinates above, we set
$$
 \mathsf G_k=\begin{pmatrix}Z_{k,1}&Z_{k,2}\\Z_{k,2}&-Z_{k,1}\end{pmatrix},
 \qquad \mathcal R_k=\sqrt{Z_{k,1}^2+Z_{k,2}^2}.
$$
Since $\mathsf G_k$ has trace zero and $\mathsf G_k^2=\mathcal R_k^2 I_2$, its eigenvalues are $\mathcal R_k$ and $-\mathcal R_k$. In polar coordinates $(Z_{k,1},Z_{k,2})=\mathcal R_k(\cos\theta_k,\sin\theta_k)$, the joint density of the radius and angle is
$$
 \frac1{2\pi}r e^{-r^2/2},\qquad r>0,\quad 0\le\theta_k<2\pi.
$$
The radius therefore has the standard Rayleigh distribution and is independent of the angle, which is uniform on $[0,2\pi)$. Since $\mathcal R_k>0$ almost surely, we can write the orthogonal projections onto the eigenspaces at $\pm\mathcal R_k$ as
$$
 P_k^\pm=\tfrac12\bigl(I_2\pm\mathsf G_k/\mathcal R_k\bigr).
$$
The identity
$$
 \frac{\mathsf G_k}{\mathcal R_k}
 \binom{\cos(\theta_k/2)}{\sin(\theta_k/2)}
 =\begin{pmatrix}\cos\theta_k&\sin\theta_k\\
                 \sin\theta_k&-\cos\theta_k\end{pmatrix}
 \binom{\cos(\theta_k/2)}{\sin(\theta_k/2)}
 =\binom{\cos(\theta_k/2)}{\sin(\theta_k/2)}
$$
shows that the eigenspace for $\mathcal R_k$ is the line at angle $\theta_k/2$ modulo $\pi$, and the eigenspace for $-\mathcal R_k$ is its orthogonal complement. Since $\theta_k$ is uniform on $[0,2\pi)$, the line at angle $\theta_k/2$ is uniform among the lines through the origin. By independence of the Gaussian coordinates, $Z_0$, the radii $\mathcal R_k$ and the ranges of $P_k^+$ are mutually independent, as required in Theorem~\ref{thm:supercritical-fixed-K-joint-limit}. Adding the scalar matrix $\sqrt2 Z_0 I_2$ gives the same eigenspaces for the eigenvalues $\sqrt2 Z_0\pm\mathcal R_k$.

\subsection{Schur complement on the retained Fourier modes}

We choose the set of retained Fourier modes so that the quadratic approximation to the gaps from $2mp$ in the spectrum of $pA_H$ holds uniformly on this set. On the modes to be eliminated, the gaps from $2mp$ must dominate both the absolute displacement of the trial energy from $2mp$ and the norm of the random perturbation. To meet both requirements we set
$$
 \omega_n=\min\{\log n,\sqrt{n/m}\},
 \qquad N_n=\left\lfloor\frac{n}{m\omega_n}\right\rfloor.
$$
Since $\omega_n\le\sqrt{n/m}$, we have $n/(m\omega_n)\ge\sqrt{n/m}\to\infty$ and hence $N_n\sim n/(m\omega_n)$. Also $mN_n/n\le\omega_n^{-1}\to0$. We write $|q|=d_n(q,0)$ for the cyclic distance of the frequency $q$ from zero, denote by $P$ the projection onto the Fourier modes with $|q|\le N_n$, and set $Q=I-P$. We use the integer representatives in $[-N_n,N_n]$ for the retained frequencies.

For a fixed $T>0$, we write $\sup_{k,|z|\le T}$ for the supremum over $0\le k\le K$ and real $z\in[-T,T]$. To locate the graph eigenvalues near $\mu_{k,n}=p\vartheta_k(H)+1-p$, we vary the trial energy by $\alpha_n z$ around this center. Since $p\vartheta_k(H)=2mp-D_k$, we can also express the trial energy in terms of its displacement from $2mp$ as
$$
 t=\mu_{k,n}+\alpha_n z=2mp+c_{\mathrm{trial}},
 \qquad c_{\mathrm{trial}}=1-p-D_k+\alpha_n z.
$$
We use the notation of Section~\ref{sec:shared-graph-continuum} with the cutoff $N_n$ and trial energy $t$. We take the inverses on $\operatorname{Ran}Q$ and, whenever they exist, extend them by zero on $\operatorname{Ran}P$. The inverses and the corresponding corrections on $\operatorname{Ran}P$ are then given by
$$
 \begin{aligned}
 N_0&=(tI-QpA_HQ)^{-1}, & R_Q&=(tI-QA_GQ)^{-1},\\
 \Sigma_0&=PBQ N_0 QBP, & \Sigma&=PBQ R_Q QBP.
 \end{aligned}
$$
We suppress the dependence on $k$ and $z$ unless we compare trial energies at a fixed $k$, in which case the argument $z$ in $N_0(z)$ and $\Sigma_0(z)$ refers to $t=\mu_{k,n}+\alpha_n z$. The Fourier basis diagonalizes $pA_H$, so $QA_GP=QBP$. Projecting $A_Gu=tu$ onto $\operatorname{Ran}Q$ gives $(tI-QA_GQ)Qu=QBPu$. Solving for $Qu$ and substituting into the equation on $\operatorname{Ran}P$ gives
$$
 Qu=R_Q QBPu,
 \qquad
 (PA_GP+\Sigma-tP)Pu=0.
$$

To solve the eigenvector equation on $\operatorname{Ran}P\ominus U_k$, we will bound $\Sigma-(1-p)P$ by $o_{\mathbb P}(\alpha_n)$ after weighting its Fourier entries. For $1/2<\sigma<1$, we write $\langle q\rangle=(1+q^2)^{1/2}$ and define $\Lambda^{-\sigma}f_q=\langle q\rangle^{-\sigma}f_q$ on $\operatorname{Ran}P$. The inequality $\sigma>1/2$ makes $\sum_q\langle q\rangle^{-2\sigma}$ finite, so a uniform variance bound on the entries yields a bound on the expected square of the weighted Hilbert--Schmidt norm. The inequality $\sigma<1$ ensures that the gaps in the spectrum of $pA_H$ still grow as $|q|^{2-2\sigma}$ after weighting.

\begin{lemma}[Correction from the eliminated Fourier modes]
\label{lem:supercritical-weighted-correction}
Suppose $n^{3/5}\ll m\ll n$, and let $K\ge1$, $T>0$ and $1/2<\sigma<1$ be fixed. With probability tending to one, the matrices $tI-QpA_HQ$ and $tI-QA_GQ$ on $\operatorname{Ran}Q$ are positive definite simultaneously for all trial energies. The Schur correction satisfies
\begin{equation}
\label{eq:short-supercritical-weighted-error}
 \sup_{k,|z|\le T}\left\|\Lambda^{-\sigma}
 \frac{\Sigma-(1-p)P}{\alpha_n}
 \Lambda^{-\sigma}\right\|_{\mathrm{HS}}
 =o_{\mathbb P}(1).
\end{equation}
Moreover, $\sup_{k,|z|\le T}\|R_Q QBP\|=o_{\mathbb P}(1)$. Thus for a unit eigenvector $u$ of $A_G$ with eigenvalue $t$, the equation $Qu=R_Q QBPu$ bounds $\|Qu\|$ by a quantity tending to zero in probability.
\end{lemma}

\begin{proof}
For each $k$, we separate the effect of replacing the inverse of $tI-QA_GQ$ by that of $tI-QpA_HQ$ on $\operatorname{Ran}Q$, the variation of $\Sigma_0$ with the trial energy, and the fluctuation and mean of $\Sigma_0$ at $z=0$. This gives
$$
 \begin{aligned}
 \Sigma(z)-(1-p)P={}&[\Sigma(z)-\Sigma_0(z)]+[\Sigma_0(z)-\Sigma_0(0)]\\
 &+[\Sigma_0(0)-\mathbb E\Sigma_0(0)]+[\mathbb E\Sigma_0(0)-(1-p)P].
 \end{aligned}
$$
We estimate the centered fluctuation in the weighted Hilbert--Schmidt norm. For the other three terms we use operator norm bounds, which imply the weighted Hilbert--Schmidt bounds since the squared Fourier weights are summable.

\emph{Inversion on the Fourier modes to be eliminated.} We first verify that the gaps from $2mp$ on $\operatorname{Ran}Q$ dominate the displacement of the trial energy and $\|QBQ\|$, so that both inverses exist and their difference can be estimated by the resolvent identity. Lemma~\ref{lem:top-eig-fourier-denominators} and $N_n+1>n/(m\omega_n)$ give
$$
 \min_{|q|>N_n} D_q
 \ge c\min\left\{\frac{m^3(N_n+1)^2}{n^2},m\right\}
 \ge c\frac{m}{\omega_n^2}.
$$
The eigenvalues of $tI-QpA_HQ$ on $\operatorname{Ran}Q$ are $D_q+c_{\mathrm{trial}}$ with $|q|>N_n$. For $1\le k\le K$, the same lemma gives $D_k\le C_Km^3/n^2$, and $D_0=0$. Since $\alpha_n=O(\sqrt{m/n})$, we have
$$
 \frac{\omega_n^2}{m}\sup_{k,|z|\le T}|c_{\mathrm{trial}}|
 \le C_{K,T}\left(\frac{\omega_n^2}{m}
                     +\left(\frac{m\omega_n}{n}\right)^2\right)
 =o(1),
$$
using $\omega_n\le\log n$ and $m\omega_n/n\le\sqrt{m/n}$. Thus $D_q+c_{\mathrm{trial}}\ge D_q/2$ for every frequency $|q|>N_n$ and all trial energies once $n$ is large.

The assumption $m\gg\log n$ allows us to apply \eqref{eq:discrete-Bnorm} with $\mathcal S=E(H)$, obtaining $\|B\|=O_{\mathbb P}(\sqrt{m\log n})$. Thus
$$
 \frac{\omega_n^2}{m}\|QBQ\|
 =O_{\mathbb P}\left(\omega_n^2\sqrt{\frac{\log n}{m}}\right)
 =o_{\mathbb P}(1).
$$
On $\operatorname{Ran}Q$, subtracting $QBQ$ from $tI-QpA_HQ$ gives $tI-QA_GQ$. The bound on $\|QBQ\|$ and the lower bound on $D_q+c_{\mathrm{trial}}$ imply that, with probability tending to one, both matrices are bounded below by $cm/\omega_n^2$ simultaneously for all trial energies, for a possibly smaller constant $c$. Their inverses then have norms at most $C\omega_n^2/m$. The resolvent identity gives
$$
 \begin{aligned}
 R_Q-N_0&=R_Q QBQ N_0,\\
 \Sigma-\Sigma_0&=PBQ R_Q QBQ N_0 QBP.
 \end{aligned}
$$
Using the bounds on the two inverses and $\|B\|$ in the identity for $\Sigma-\Sigma_0$ and in $R_Q QBP$ gives
\begin{equation}
\label{eq:short-supercritical-resolvent-errors}
 \begin{aligned}
 \sup_{k,|z|\le T}\|\Sigma-\Sigma_0\|
 &=O_{\mathbb P}\left(\frac{\omega_n^4(\log n)^{3/2}}{\sqrt m}\right)
   =o_{\mathbb P}(\alpha_n),\\
 \sup_{k,|z|\le T}\|R_Q QBP\|
 &=O_{\mathbb P}\left(\omega_n^2\sqrt{\frac{\log n}{m}}\right)
   =o_{\mathbb P}(1).
 \end{aligned}
\end{equation}
For $\Sigma-\Sigma_0$, the deterministic scale $\omega_n^4(\log n)^{3/2}/\sqrt m$ divided by $\alpha_n\asymp\sqrt{m/n}$ is at most $C(\log n)^{11/2}\sqrt n/m$, which tends to zero since $n^{3/5}\ll m$.

\emph{Mean of the correction.} To identify the deterministic contribution, we compute $\mathbb E\Sigma_0$ in the Fourier basis. The distribution of $B$ is invariant under conjugation by the cyclic shift. The matrices $P,Q,N_0$ commute with that shift, so $\mathbb E\Sigma_0$ also commutes with it and is diagonal in the Fourier basis. Since $\mathbb E[\eta_e\eta_f]=p(1-p)\mathbf 1_{\{e=f\}}$ and $N_0f_\ell=(D_\ell+c_{\mathrm{trial}})^{-1}f_\ell$ for $|\ell|>N_n$, we obtain for each retained frequency $|q|\le N_n$
$$
 \langle f_q,\mathbb E\Sigma_0 f_q\rangle
 =p(1-p)\sum_{|\ell|>N_n}
   \frac{\sum_e|\langle f_\ell,A_e f_q\rangle|^2}{D_\ell+c_{\mathrm{trial}}}.
$$
For each length $h$, the squared modulus of \eqref{eq:short-supercritical-edge-coeff} is independent of $x$. Summing over all starting vertices gives
$$
 \sum_e|\langle f_\ell,A_e f_q\rangle|^2
 =\frac1n\sum_{h=1}^m\bigl[2+2\cos(2\pi(q+\ell)h/n)\bigr]
 =\frac{2m+\vartheta_{q+\ell}(H)}n.
$$
Substitution in the diagonal entry gives
\begin{equation}
\label{eq:short-supercritical-mean}
 \langle f_q,\mathbb E\Sigma_0 f_q\rangle
 =\frac{p(1-p)}n
    \sum_{|\ell|>N_n}\frac{2m+\vartheta_{q+\ell}(H)}{D_\ell+c_{\mathrm{trial}}}.
\end{equation}

On $N_n<|\ell|\le n/(\pi m)$, the denominator is at least $D_\ell/2\ge cm^3|\ell|^2/n^2$ and the numerator is at most $4m$. The contribution of this range is bounded by
$$
 \frac{Cm}{n}\sum_{|\ell|>N_n}\frac{n^2}{m^3|\ell|^2}
 \le\frac{Cn}{m^2N_n}=O(\omega_n/m).
$$
For the remaining set $S=\{\ell:|\ell|>n/(\pi m)\}$, the denominators are at least $cm$. To identify the contribution $1-p$, we use $D_\ell=2mp-p\vartheta_\ell(H)$ to separate the constant part of each summand.
$$
 p\frac{2m+\vartheta_{q+\ell}(H)}{D_\ell+c_{\mathrm{trial}}}
 =1+\frac{p\vartheta_{q+\ell}(H)+p\vartheta_\ell(H)-c_{\mathrm{trial}}}{D_\ell+c_{\mathrm{trial}}}.
$$
Since $|S|=n-O(n/m)$, the constant term contributes $(1-p)|S|/n=1-p+O(m^{-1})$. Summing the second term with the factor $(1-p)/n$ gives an absolute bound
$$
 \frac{C}{mn}\sum_{\ell\in S}\bigl(|\vartheta_{q+\ell}(H)|+|\vartheta_\ell(H)|\bigr)
   +C\frac{|c_{\mathrm{trial}}|}{m}
 \le C\frac{\log m+|c_{\mathrm{trial}}|}{m}.
$$
Here translation by $q$ permutes the full frequency set, so \eqref{eq:sum-theta-bound} controls both sums uniformly in $q$. Taking the largest diagonal error and using $|c_{\mathrm{trial}}|/m\le C_{K,T}(m^{-1}+(m/n)^2)$ gives
$$
 \sup_{k,|z|\le T}\|\mathbb E\Sigma_0-(1-p)P\|
 \le C_{K,T}\left(\frac{\omega_n+\log m}{m}
                          +\left(\frac{m}{n}\right)^2\right).
$$
Dividing the right hand side by $\alpha_n$ gives at most $C_{K,T}((\log n)\sqrt n/m^{3/2}+(m/n)^{3/2})$, which tends to zero because $n^{3/5}\ll m\ll n$.

\emph{Fluctuations at a fixed trial energy.} We bound the variance of each Fourier entry of $\Sigma_0$ and sum these bounds against the squared weights. For retained frequencies $q,r$ and edges $e,f$, we set
$$
 C_{ef}=\langle QA_e f_q,N_0QA_f f_r\rangle.
$$
Expanding both copies of $B$ in $\Sigma_0$ gives terms with equal edge indices and terms with two distinct indices. In the latter sum we combine the terms indexed by $(e,f)$ and $(f,e)$.
$$
 \langle f_q,(\Sigma_0-\mathbb E\Sigma_0)f_r\rangle
 =\sum_e C_{ee}\bigl(\eta_e^2-p(1-p)\bigr)
   +\sum_{e<f}(C_{ef}+C_{fe})\eta_e\eta_f.
$$
The centered squares are independent across edges. In the product of two terms from distinct unordered edge pairs, some centered edge variable occurs just once, so the expectation vanishes. The same argument applies to the product of a centered square and a term indexed by two distinct edges, even if the terms share an edge. All the random factors in the two sums are therefore pairwise uncorrelated and each has variance at most one. Hence
$$
 \mathbb E|\langle f_q,(\Sigma_0-\mathbb E\Sigma_0)f_r\rangle|^2
 \le\sum_e|C_{ee}|^2+\sum_{e<f}|C_{ef}+C_{fe}|^2
 \le2\sum_{e,f}|C_{ef}|^2.
$$

We set $\Gamma_q=\sum_e QA_e f_q f_q^*A_e Q$. Since the diagonal entries of $f_q f_q^*$ all equal $1/n$, \eqref{eq:discrete-edge-psd-bound} gives $\|\Gamma_q\|\le4m/n$. To bound the squared Hilbert--Schmidt norm of $N_0$, we use $D_\ell\ge cm^3|\ell|^2/n^2$ for $N_n<|\ell|\le n/(\pi m)$ and $D_\ell\ge cm$ for $|\ell|>n/(\pi m)$.
$$
 \begin{aligned}
 \|N_0\|_{\mathrm{HS}}^2
 &=\sum_{|\ell|>N_n}(D_\ell+c_{\mathrm{trial}})^{-2}\\
 &\le C\left(\frac{n^4}{m^6}\sum_{|\ell|>N_n}|\ell|^{-4}
                 +\frac{n}{m^2}\right)
 \le C\left(\frac{n^4}{m^6N_n^3}+\frac{n}{m^2}\right).
 \end{aligned}
$$
For $x_e=QA_e f_q$ and $y_f=QA_f f_r$, the squared coefficient is $\operatorname{Tr}(x_e x_e^*N_0y_f y_f^*N_0^*)$. Summing over $e,f$ and using $N_n\sim n/(m\omega_n)$ gives
\begin{align}
 \sum_{e,f}|C_{ef}|^2
 &=\operatorname{Tr}\bigl(\Gamma_q N_0\Gamma_r N_0^*\bigr)
   =\|\Gamma_q^{1/2}N_0\Gamma_r^{1/2}\|_{\mathrm{HS}}^2\notag\\
 &\le C(m/n)^2\|N_0\|_{\mathrm{HS}}^2
 \le C\left(\frac{\omega_n^3}{mn}+\frac1n\right).
\label{eq:short-supercritical-variance}
\end{align}
It follows from $\alpha_n^2=2mp(1-p)/n$ and the summability of $\langle q\rangle^{-2\sigma}$ that
$$
 \begin{aligned}
 \mathbb E\left\|\Lambda^{-\sigma}
   \frac{\Sigma_0-\mathbb E\Sigma_0}{\alpha_n}
   \Lambda^{-\sigma}\right\|_{\mathrm{HS}}^2
 &=\frac1{\alpha_n^2}\sum_{|q|,|r|\le N_n}
     \frac{\mathbb E|\langle f_q,(\Sigma_0-\mathbb E\Sigma_0)f_r\rangle|^2}
          {\langle q\rangle^{2\sigma}\langle r\rangle^{2\sigma}}\\
 &\le C_\sigma\left(\frac{\omega_n^3}{m^2}+\frac1m\right)=o(1).
 \end{aligned}
$$

\emph{Dependence on the trial energy.} The second-moment bound and Markov's inequality give the required estimate for the centered fluctuation at $z=0$. The remaining term is the change in $\Sigma_0$ from $z=0$ to $z\in[-T,T]$. The matrices inverted in $N_0(z)$ and $N_0(0)$ differ by $\alpha_n zI$ on $\operatorname{Ran}Q$, so the resolvent identity gives
$$
 N_0(z)-N_0(0)
 =-\alpha_n zN_0(z)N_0(0),
$$
and
$$
 \sup_{|z|\le T}\frac{\|\Sigma_0(z)-\Sigma_0(0)\|}{\alpha_n}
 \le CT\|B\|^2\omega_n^4/m^2
 =O_{\mathbb P}(\omega_n^4\log n/m)=o_{\mathbb P}(1).
$$
For any matrix $D$ on $\operatorname{Ran}P$, we have
$$
 \|\Lambda^{-\sigma}D\Lambda^{-\sigma}\|_{\mathrm{HS}}
 \le\|\Lambda^{-\sigma}\|_{\mathrm{HS}}\|D\|,
 \qquad
 \|\Lambda^{-\sigma}\|_{\mathrm{HS}}^2
 \le\sum_{q\in\mathbb Z}\langle q\rangle^{-2\sigma}.
$$
The bounds for $\Sigma(z)-\Sigma_0(z)$, $\Sigma_0(z)-\Sigma_0(0)$ and $\mathbb E\Sigma_0(0)-(1-p)P$ therefore also hold in the weighted Hilbert--Schmidt norm, and the second-moment estimate gives $o_{\mathbb P}(\alpha_n)$ in this norm for the centered term at $z=0$. Taking the maximum over the fixed set $0\le k\le K$ proves \eqref{eq:short-supercritical-weighted-error}.
\end{proof}

\subsection{Eigenvalue fluctuations and limiting eigendirections}

We now solve the equation on the retained Fourier modes orthogonal to $U_k$. The Fourier weights make the random perturbation on these modes bounded in probability after division by $\alpha_n$. The weighted deterministic diagonal entries still have absolute values bounded below by a positive multiple of $\gamma_n$, so their signs determine the number of positive eigenvalues contributed by this block. We apply the weights only to the orthogonal complement of $U_k$, leaving the equation on $U_k$ in its original coordinates.

By Lemma~\ref{lem:supercritical-weighted-correction}, the block of $A_G-tI$ on $\operatorname{Ran}Q$ is negative definite simultaneously for all trial energies, with probability tending to one. Its Schur complement on $\operatorname{Ran}P$, divided by $\alpha_n$, is
$$
 \begin{aligned}
 S_k(z)&=\frac{PA_GP-tP+\Sigma}{\alpha_n}
 =\operatorname{diag}_{|q|\le N_n}\left(\frac{D_k-D_q}{\alpha_n}\right)
   +B_k(z)-zP,\\
 B_k(z)&=\frac{PBP+\Sigma-(1-p)P}{\alpha_n}.
 \end{aligned}
$$
We set $C_k=P-\Pi_{U_k}$ and write $W_k$ for the restriction of $\Lambda^{-\sigma}$ to $\operatorname{Ran}C_k$. Multiplying $S_k(z)$ on both sides by the invertible matrix $L_k=I_{U_k}\oplus W_k$ preserves the numbers of positive and negative eigenvalues and gives
$$
 L_k S_k(z)L_k=
 \begin{pmatrix}
  \Pi_{U_k} B_k(z)\Pi_{U_k}-zI_{U_k} & V_k(z)^*\\
  V_k(z)&H_k(z)
 \end{pmatrix},
 \qquad V_k(z)=W_kC_kB_k(z)\Pi_{U_k} ,
$$
where
$$
 H_k(z)=\operatorname{diag}_{\substack{|q|\le N_n\\|q|\ne k}}
  \left(\frac{D_k-D_q}{\alpha_n\langle q\rangle^{2\sigma}}\right)
  +W_kC_k\bigl(B_k(z)-zP\bigr)C_kW_k .
$$

\begin{lemma}[Reduction to the eigenspace $U_k$ of $pA_H$]
\label{lem:supercritical-one-level}
Under the assumptions of Lemma~\ref{lem:supercritical-weighted-correction}, the matrix $tI-QA_GQ$ on $\operatorname{Ran}Q$ and the matrix $H_k(z)$ on $\operatorname{Ran}C_k$ are invertible simultaneously at all trial energies with probability tending to one. Uniformly over $0\le k\le K$ and $|z|\le T$, the inverse of $H_k(z)$ has norm $O_{\mathbb P}(\gamma_n^{-1})$ and $\|V_k(z)\|=O_{\mathbb P}(1)$. Eliminating $H_k(z)$ gives the Schur complement on $U_k$
\begin{equation}
\label{eq:short-supercritical-final-Schur}
 M_{k,n}-zI_{U_k}+E_{k,n}(z),
 \qquad
 \sup_{k,|z|\le T}\|E_{k,n}(z)\|=o_{\mathbb P}(1).
\end{equation}
Write $n_+(D)$ for the number of strictly positive eigenvalues of $D$, counted with multiplicity. On the same event, for $r_0=0$ and $r_k=2k-1$ when $k\ge1$, the eigenvalue count at every trial energy is
\begin{equation}
\label{eq:supercritical-trial-eigenvalue-count}
 \#\{j:\lambda_j(A_G)>\mu_{k,n}+\alpha_n z\}
 =r_k+n_+\bigl(M_{k,n}-zI_{U_k}+E_{k,n}(z)\bigr).
\end{equation}
The dimension of the kernel of the matrix in \eqref{eq:short-supercritical-final-Schur} equals the multiplicity of the trial energy as an eigenvalue of $A_G$.
\end{lemma}

\begin{proof}
There are $nm$ possible edges and $|\langle f_q,A_e f_r\rangle|\le2/n$. Independence and centering give
$$
 \mathbb E|\langle f_q,Bf_r\rangle|^2
 =p(1-p)\sum_e|\langle f_q,A_e f_r\rangle|^2\le2\alpha_n^2 .
$$
Multiplying by the squared weights and summing over the retained indices, we get
$$
 \mathbb E\left\|\Lambda^{-\sigma}\frac{PBP}{\alpha_n}\Lambda^{-\sigma}\right\|_{\mathrm{HS}}^2
 =\sum_{|q|,|r|\le N_n}
    \frac{\mathbb E|\langle f_q,Bf_r\rangle|^2}
         {\alpha_n^2\langle q\rangle^{2\sigma}\langle r\rangle^{2\sigma}}\le 2\left(\sum_{q\in\mathbb Z}\langle q\rangle^{-2\sigma}\right)^2<\infty .
$$
Since $\sigma>1/2$, the bound on the expected squared Hilbert--Schmidt norm is independent of $n$. The operator norm is at most the Hilbert--Schmidt norm, so Markov's inequality bounds the weighted perturbation from $PBP/\alpha_n$ in probability. Combining this with \eqref{eq:short-supercritical-weighted-error} gives
$$
 \sup_{k,|z|\le T}\|\Lambda^{-\sigma}B_k(z)\Lambda^{-\sigma}\|
 =O_{\mathbb P}(1).
$$
The perturbation in $H_k(z)$ is the compression of this weighted matrix to $\operatorname{Ran}C_k$ minus $zW_k^2$. Its norm is bounded in probability uniformly in $k,z$.

Since $mN_n/n\to0$, Lemma~\ref{lem:deterministic-gap-difference-wide-window} applies throughout the retained range. Using $pm^3/(n^2\alpha_n)=3\gamma_n$, for $|q|\ne k$ we obtain
$$
 \frac{|D_k-D_q|}{\alpha_n\langle q\rangle^{2\sigma}}
 \ge c\gamma_n\frac{|q^2-k^2|}{\langle q\rangle^{2\sigma}}
 \ge c_K\gamma_n .
$$
The quotient $|q^2-k^2|/(1+q^2)^\sigma$ is bounded below by $c|q|^{2-2\sigma}$ for $|q|\ge2K+1$, and its minimum over the remaining indices with $|q|\ne k$ is positive. Since $D_q<D_k$ holds exactly when $|q|<k$ in the retained range, these are precisely the positive diagonal entries. Because $\gamma_n\to\infty$, the perturbation has norm at most $c_K\gamma_n/2$ with probability tending to one, uniformly in the trial energy. Weyl's inequality gives
$$
 \min_{\lambda\in\operatorname{spec} H_k(z)}|\lambda|\ge c_K\gamma_n/2,
 \qquad n_+(H_k(z))=r_k .
$$
For $k\ge1$, the positive eigenvalues come from the constant mode and the two modes at each smaller positive frequency, for a total of $1+2(k-1)$. For $k=0$, every retained frequency $q\ne0$ has $D_q>0$, so all the deterministic diagonal entries are negative.

The restriction of $\Lambda^{-\sigma}$ to $U_k$ is $\langle k\rangle^{-\sigma}I_{U_k}$. Thus
$$
 V_k(z)=\langle k\rangle^{\sigma}
 C_k\Lambda^{-\sigma} B_k(z)\Lambda^{-\sigma}\Pi_{U_k}
$$
has norm $O_{\mathbb P}(1)$ uniformly in $k,z$. Eliminating the block $H_k(z)$ gives \eqref{eq:short-supercritical-final-Schur} with
$$
 E_{k,n}(z)
 =\frac{\Pi_{U_k}(\Sigma-(1-p)P)\Pi_{U_k}}{\alpha_n}
  -V_k(z)^*H_k(z)^{-1}V_k(z).
$$
The first term has norm at most $\langle k\rangle^{2\sigma}$ times the weighted error in \eqref{eq:short-supercritical-weighted-error}, since the weight is scalar on $U_k$. The second has norm at most $\|V_k(z)\|^2\|H_k(z)^{-1}\|=O_{\mathbb P}(\gamma_n^{-1})$. Both bounds are uniform over the trial energies.

We apply Lemma~\ref{lem:prelim-schur-inertia} to both Schur complements. The block on $\operatorname{Ran}Q$ is negative definite, while the block $H_k(z)$ on $\operatorname{Ran}C_k$ has $r_k$ positive eigenvalues. Multiplication by the positive scalar $\alpha_n^{-1}$ and congruence by $L_k$ preserve the numbers of positive and negative eigenvalues. Thus
$$
 n_+(A_G-tI)=n_+(S_k(z))
 =r_k+n_+\bigl(M_{k,n}-zI_{U_k}+E_{k,n}(z)\bigr).
$$
Both eliminated blocks are invertible, so the kernel of $A_G-tI$ has the same dimension as the kernel of the final Schur complement.
\end{proof}

\begin{proof}[Completion of the proof of Theorem~\ref{thm:supercritical-fixed-K-joint-limit}]
We use Lemma~\ref{lem:supercritical-one-level} first at the endpoints of $(\mu_{k,n}-\alpha_n T,\mu_{k,n}+\alpha_n T)$ to determine the ranks of the adjacency eigenvalues in this interval. We then count at trial energies immediately above and below $\mu_{k,n}+\alpha_n\lambda_i(M_{k,n})$ to bound the difference between this value and the adjacency eigenvalue at the corresponding rank.

\paragraph{Eigenvalue ranks and gaps.}
We fix $\eta>0$. By tightness in \eqref{eq:short-supercritical-compression-limit}, we can choose $T>1$ such that $\max_{k\le K}\|M_{k,n}\|\le T-1$ with probability at least $1-\eta$ for all sufficiently large $n$. On the event of Lemma~\ref{lem:supercritical-one-level}, we write $e_{n,T}=\sup_{k,|z|\le T}\|E_{k,n}(z)\|$. When $\max_{k\le K}\|M_{k,n}\|\le T-1$ and $e_{n,T}<1$, the Schur complement on $U_k$ is positive definite at $z=-T$ and negative definite at $z=T$. Indeed, its eigenvalues are within $e_{n,T}$ of those of $M_{k,n}-zI_{U_k}$. The equality of kernel dimensions in Lemma~\ref{lem:supercritical-one-level} excludes eigenvalues of $A_G$ at either endpoint. The counts are $r_k+\dim U_k$ at the lower endpoint and $r_k$ at the upper endpoint. Thus the interval $(\mu_{k,n}-\alpha_nT,\mu_{k,n}+\alpha_nT)$ contains the eigenvalues at ranks $r_k+1,\ldots,r_k+\dim U_k$, counting multiplicity. This gives rank $1$ for $k=0$ and ranks $2k,2k+1$ for $k\ge1$.

We fix $0<\epsilon<1$ and assume $e_{n,T}\le\epsilon/2$. For $1\le i\le\dim U_k$ the trial values
$$
 z_\pm=\lambda_i(M_{k,n})\pm\epsilon
$$
belong to $[-T,T]$ whenever $\|M_{k,n}\|\le T-1$. The estimate for $E_{k,n}(z)$ is uniform in $z$, so we can apply it at these random trial values. At $z_-$ the $i$th largest eigenvalue of the Schur complement on $U_k$ is at least $\epsilon/2$, and at $z_+$ it is at most $-\epsilon/2$. The counting identity \eqref{eq:supercritical-trial-eigenvalue-count} therefore gives
$$
 \begin{aligned}
 \#\{j:\lambda_j(A_G)>\mu_{k,n}+\alpha_n z_-\}&\ge r_k+i,\\
 \#\{j:\lambda_j(A_G)>\mu_{k,n}+\alpha_n z_+\}&\le r_k+i-1.
 \end{aligned}
$$
It follows that the eigenvalue at rank $r_k+i$ satisfies
$$
 z_-<\frac{\lambda_{r_k+i}(A_G)-\mu_{k,n}}{\alpha_n}\le z_+ .
$$
For each fixed $\epsilon$, the bounds hold jointly over $k$ and $i$ with probability at least $1-\eta-o(1)$. Since $\eta>0$ was arbitrary,
$$
 \max_{0\le k\le K}\max_{1\le i\le\dim U_k}
 \left|\frac{\lambda_{r_k+i}(A_G)-\mu_{k,n}}{\alpha_n}-\lambda_i(M_{k,n})\right|
 =o_{\mathbb P}(1).
$$
For $k=0$, we obtain $(\lambda_1(A_G)-\nu_n)/\alpha_n=M_{0,n}+o_{\mathbb P}(1)$. For $1\le k\le K$, taking the average and difference of the adjacency eigenvalues at ranks $2k$ and $2k+1$ gives
$$
 \begin{aligned}
 \frac{\bigl(\lambda_{2k}(A_G)+\lambda_{2k+1}(A_G)\bigr)/2-\mu_{k,n}}{\alpha_n}
 &=\tfrac12\operatorname{tr}M_{k,n}+o_{\mathbb P}(1),\\
 \frac{\lambda_{2k}(A_G)-\lambda_{2k+1}(A_G)}{2\alpha_n}
 &=\frac{\lambda_+(M_{k,n})-\lambda_-(M_{k,n})}{2}+o_{\mathbb P}(1).
 \end{aligned}
$$
By \eqref{eq:short-supercritical-Fourier-CLT}, $\tfrac12\operatorname{tr}M_{k,n}=\sqrt2 Z_{0,n}+o_{\mathbb P}(1)$ for every $k\ge1$, while $M_{0,n}=\sqrt2 Z_{0,n}$ exactly. Substituting $\sqrt2\alpha_n Z_{0,n}=\bar d_n$ from \eqref{eq:supercritical-average-degree-identity} gives \eqref{eq:supercritical-pair-means}. The joint Gaussian limit in \eqref{eq:short-supercritical-compression-limit} gives convergence of the normalized gap in \eqref{eq:supercritical-gaps-and-eigenlines} to $\mathcal R_k$. Since $\mathcal R_k>0$ almost surely, the Portmanteau theorem on the closed set $\{0\}$ shows that the probability of a zero gap tends to zero. The counts at the endpoints of each trial interval separate its eigenvalues from the rest of the spectrum. The interval associated with $U_0$ contains exactly one eigenvalue, counted with multiplicity. Letting $\eta$ decrease to zero gives simplicity of all selected eigenvalues with probability tending to one.

\paragraph{The components orthogonal to $U_k$.}
We consider a unit eigenvector $u$ of $A_G$ with eigenvalue $t=\mu_{k,n}+\alpha_n z$ and $|z|\le T$. Solving the equation on $\operatorname{Ran}Q$ gives $Qu=R_Q QBPu$. Substitution into the equation on $\operatorname{Ran}P$ gives $S_k(z)Pu=0$. After congruence by $L_k$, the latter equation is $(L_kS_k(z)L_k)L_k^{-1}Pu=0$. Its component on $\operatorname{Ran}C_k$ is
$$
 H_k(z)W_k^{-1}C_ku=-V_k(z)\Pi_{U_k}u,
 \qquad
 C_ku=-W_k H_k(z)^{-1}V_k(z)\Pi_{U_k}u .
$$
Since $\|W_k\|\le1$ and $\|\Pi_{U_k}u\|\le1$, Lemmas~\ref{lem:supercritical-weighted-correction} and~\ref{lem:supercritical-one-level} give
$$
 \|Qu\|\le\|R_Q QBP\|=o_{\mathbb P}(1),\qquad
 \|C_ku\|\le\|H_k(z)^{-1}\|\|V_k(z)\|
          =O_{\mathbb P}(\gamma_n^{-1})
$$
uniformly for $|z|\le T$. Since $Q$ and $C_k$ project onto orthogonal subspaces and $Q+C_k=I-\Pi_{U_k}$, these estimates bound $\|(I-\Pi_{U_k})u\|$. For every $\eta>0$, we chose $T$ so that the eigenvalues at ranks $r_k+1,\ldots,r_k+\dim U_k$ lie in the corresponding intervals with probability at least $1-\eta-o(1)$ jointly over $0\le k\le K$. Applying the uniform estimates on this event and letting $\eta\downarrow0$ gives $\|(I-\Pi_{U_k})u\|=o_{\mathbb P}(1)$ for eigenvectors at these ranks.

\paragraph{Convergence of one-dimensional eigenspaces.}
For $k\ge1$, we take real unit eigenvectors $v_+,v_-$ of $M_{k,n}$ at its larger and smaller eigenvalues. The eigenvalue gap of $M_{k,n}$ converges in distribution to $2\mathcal R_k$, which is positive almost surely, so its eigenvalues are distinct with probability tending to one. We consider a unit eigenvector $u$ of $A_G$ at rank $2k$ (upper sign) or $2k+1$ (lower sign), and write its eigenvalue as $\mu_{k,n}+\alpha_n z$. Since $\|(I-\Pi_{U_k})u\|\to0$ in probability, we have $\|\Pi_{U_k}u\|\to1$ in probability. On the event $\Pi_{U_k}u\ne0$, we set $\widehat u=\Pi_{U_k}u/\|\Pi_{U_k}u\|$. Substituting the equation on $\operatorname{Ran}C_k$ into the equation on $U_k$ gives
$$
 (M_{k,n}-zI_{U_k}+E_{k,n}(z))\widehat u=0.
$$
Taking its inner product with $v_{\mp}$ gives
$$
 (\lambda_{\mp}(M_{k,n})-z)\langle v_{\mp},\widehat u\rangle
 =-\langle v_{\mp},E_{k,n}(z)\widehat u\rangle.
$$
The uniform estimate \eqref{eq:short-supercritical-final-Schur} applies at the random rescaled eigenvalue $z$, since the probability that it lies in $[-T,T]$ can be made arbitrarily close to one. Thus $\|E_{k,n}(z)\|=o_{\mathbb P}(1)$. Combining the eigenvalue comparison $z=\lambda_\pm(M_{k,n})+o_{\mathbb P}(1)$ with the reverse triangle inequality, we obtain
$$
 \begin{aligned}
 |\lambda_{\mp}(M_{k,n})-z|
 &=\lambda_+(M_{k,n})-\lambda_-(M_{k,n})+o_{\mathbb P}(1)\\
 &\Longrightarrow 2\mathcal R_k .
 \end{aligned}
$$
Since $\mathcal R_k>0$ almost surely, the event $\{\lambda_{\mp}(M_{k,n})\ne z\}$ has probability tending to one, and $|\lambda_{\mp}(M_{k,n})-z|^{-1}$ is bounded in probability. On this event the identity for $\langle v_{\mp},\widehat u\rangle$ gives
$$
 |\langle v_{\mp},\widehat u\rangle|
 \le\frac{\|E_{k,n}(z)\|}{|\lambda_{\mp}(M_{k,n})-z|}
 =o_{\mathbb P}(1).
$$
By the triangle inequality and Lemma~\ref{lem:equal-rank-projection-identity},
$$
 \begin{aligned}
 \|(\Pi_{U_k}u)(\Pi_{U_k}u)^*-v_\pm v_\pm^*\|
 &\le\bigl|1-\|\Pi_{U_k}u\|^2\bigr|
       +\|(I-v_\pm v_\pm^*)\widehat u\|\\
 &=\bigl|1-\|\Pi_{U_k}u\|^2\bigr|
       +|\langle v_{\mp},\widehat u\rangle|=o_{\mathbb P}(1).
 \end{aligned}
$$
In the real Fourier basis, $\mathcal U_k^*(\Pi_{U_k}u)(\Pi_{U_k}u)^*\mathcal U_k=\mathcal U_k^*uu^*\mathcal U_k$. For a two-dimensional Hermitian matrix $M$ with distinct eigenvalues, the ordered spectral projections are
$$
 P_\pm(M)=\frac{M-\lambda_{\mp}(M)I}{\lambda_\pm(M)-\lambda_{\mp}(M)}.
$$
The eigenvalue gap and the two ordered projections are continuous at every matrix with distinct eigenvalues. Each limit $\sqrt2 Z_0 I_2+\mathsf G_k$ has distinct eigenvalues almost surely because $\mathcal R_k>0$. The continuous mapping theorem applied to \eqref{eq:short-supercritical-compression-limit} gives joint convergence of $M_{0,n}$, the gaps of the matrices $M_{k,n}$ divided by two, and their ordered projections. The comparison with the adjacency eigenvalues and eigenprojections and the identity for the centered average degree then yield \eqref{eq:supercritical-gaps-and-eigenlines} by Slutsky's theorem.

\paragraph{Convergence of eigenspaces and mass on small sets.}
For $k\ge1$, we set $\widehat\Pi=\Pi_{2k,n}+\Pi_{2k+1,n}$. The two eigenvectors are orthonormal, so for any unit $v$,
$$
 \|(I-\Pi_{U_k})\widehat\Pi v\|^2
 \le\left(\sum_{j=2k}^{2k+1}|\langle u_{j,n},v\rangle|^2\right)
    \left(\sum_{j=2k}^{2k+1}\|(I-\Pi_{U_k})u_{j,n}\|^2\right)
 \le\sum_{j=2k}^{2k+1}\|(I-\Pi_{U_k})u_{j,n}\|^2 .
$$
The sum tends to zero in probability. Both projections have rank two, so Lemma~\ref{lem:equal-rank-projection-identity} gives $\|\widehat\Pi-\Pi_{U_k}\|=\|(I-\Pi_{U_k})\widehat\Pi\|\xrightarrow{\mathbb P}0$. For $k=0$, the graph is connected with probability tending to one by Lemma~\ref{lem:perron-wideband-connectivity}. On that event the chosen Perron eigenvector is positive and $\beta_n=\langle u_{1,n},f_0\rangle\in(0,1]$. Hence
$$
 \|u_{1,n}-f_0\|_2^2=2(1-\beta_n)
 \le2(1-\beta_n^2)=2\|(I-\Pi_{U_0})u_{1,n}\|_2^2=o_{\mathbb P}(1).
$$

For any vertex set $S$, we take $u=u_{1,n}$ when $k=0$ and $u\in\{u_{2k,n},u_{2k+1,n}\}$ when $k\ge1$. The coordinate estimate \eqref{eq:deterministic-projection-row-norm} gives
$$
 \|\mathbf 1_Su\|_2
 \le\|(I-\Pi_{U_k})u\|_2+\sqrt{|S|}\,\|\Pi_{U_k} u\|_\infty
 \le\|(I-\Pi_{U_k})u\|_2+\sqrt{2|S|/n}.
$$
The first term tends to zero in probability jointly over the first $2K+1$ eigenvectors. For $|S|\le q_n=o(n)$, the second term is bounded by $\sqrt{2q_n/n}\to0$. Taking the maximum over the first $2K+1$ eigenvectors and all such sets $S$, and then squaring, proves the assertion of Theorem~\ref{thm:supercritical-fixed-K-joint-limit} about the squared mass on sets of $o(n)$ vertices, including sets chosen as a function of $G$.

\end{proof}

\subsection{The periodic Schr\"odinger operator for large \texorpdfstring{$\gamma$}{gamma}}
\label{sec:large-curvature-stochastic-Hill}

To compare Theorem~\ref{thm:supercritical-fixed-K-joint-limit} with the limit of $\mathcal H_\gamma$ as $\gamma\to\infty$, we subtract the eigenvalues of $\gamma\,d^2/dt^2$ at the same ranks. After division by $\gamma$, the perturbation of the periodic Laplacian has quadratic form $\gamma^{-1}\sqrt2\langle\xi,|u|^2\rangle$. The first-order matrix on the eigenspace at $-4\pi^2 k^2$ uses the constant coefficient of the white noise and its sine and cosine coefficients at frequency $2k$. These are precisely the frequencies of the centered degrees that determine the corresponding matrix for the graph.

\begin{proposition}[The limit as the kinetic coefficient grows]
\label{prop:large-curvature-stochastic-Hill-asymptotics}
For each fixed $K\ge1$, as $\gamma\to\infty$,
\begin{equation}
\begin{aligned}
 &\left(
 \Lambda_1(\gamma),\,
 \bigl(\Lambda_{2k}(\gamma)+4\pi^2\gamma k^2,\,
       \Lambda_{2k+1}(\gamma)+4\pi^2\gamma k^2\bigr)_{k=1}^K
 \right)\\
 &\qquad\Longrightarrow
 \left(\sqrt2 Z_0,\,
       (\sqrt2 Z_0+\mathcal R_k,\,\sqrt2 Z_0-\mathcal R_k)_{k=1}^K\right),
\end{aligned}
\end{equation}
where $Z_0,\mathcal R_1,\ldots,\mathcal R_K$ are mutually independent, with $Z_0$ standard normal and each $\mathcal R_k$ having the standard Rayleigh distribution, as in Theorem~\ref{thm:supercritical-fixed-K-joint-limit}. With the same white noise for every $\gamma$, the projection onto the span of the eigenfunctions at ranks $2k$ and $2k+1$ converges almost surely in operator norm to the projection onto the span of $\sqrt2\cos(2\pi kt)$ and $\sqrt2\sin(2\pi kt)$. The individual eigenprojections converge almost surely in operator norm to rank-one projections in that span. The range of the limiting projection at rank $2k$ is uniformly distributed among the lines in this span, and the range of the limiting projection at rank $2k+1$ is its orthogonal complement within the span. These pairs of lines are independent across $k$ and independent of the limiting eigenvalue shifts.
\end{proposition}

\begin{proof}
We use the same realization of $\xi\in H^{-1}(\mathbb T)$ for every $\gamma$. With $\tau=\gamma^{-1}$, the form of $\gamma^{-1}\mathcal H_\gamma$ is $-\|u'\|_2^2+\tau\sqrt2\langle\xi,|u|^2\rangle$ on $H^1(\mathbb T)$. The potential $\tau\sqrt2\,\xi$ tends to zero in $H^{-1}$. Applying Lemma~\ref{lem:Hill-simplicity-continuity-multiplicity} with kinetic coefficient one gives convergence of the ordered eigenvalues through rank $2K+2$ to the corresponding eigenvalues of $d^2/dt^2$. For small $\tau$ the eigenvalue near zero is the largest, and the two eigenvalues near $-4\pi^2k^2$ have ranks $2k$ and $2k+1$, for $1\le k\le K$.

We write $\mathfrak c_k=\sqrt2\cos(2\pi kt)$ and $\mathfrak s_k=\sqrt2\sin(2\pi kt)$. The products that enter the first-order matrix in the basis $(\mathfrak c_k,\mathfrak s_k)$ are
$$
 \mathfrak c_k^2=1+\mathfrak c_{2k}/\sqrt2,\qquad
 \mathfrak s_k^2=1-\mathfrak c_{2k}/\sqrt2,\qquad
 \mathfrak c_k\mathfrak s_k=\mathfrak s_{2k}/\sqrt2 .
$$
We denote the noise coefficients by $Z_0=\langle\xi,1\rangle$, $Z_{k,1}=\langle\xi,\mathfrak c_{2k}\rangle$, and $Z_{k,2}=\langle\xi,\mathfrak s_{2k}\rangle$. By orthonormality of the test functions, these coefficients are independent standard real Gaussian random variables, from which we construct $\mathsf G_k$, $\mathcal R_k$ and $P_k^\pm$ as in Section~\ref{subsec:Gaussian-limits-Fourier}. We apply Lemma~\ref{lem:Hill-form-cluster-perturbation} with kinetic coefficient one, $q=0$ and $r=\sqrt2\,\xi$. We write $M_k(\tau)$ for the resulting matrix for the spectral subspace near $-4\pi^2k^2$, using $(\mathfrak c_k,\mathfrak s_k)$ at $\tau=0$. Pairing the three products with $\sqrt2\,\xi$ in \eqref{eq:critical-Hill-first-order-compression} and multiplying by $\gamma$ gives
$$
 A_k(\gamma):=\gamma M_k(\gamma^{-1})+4\pi^2\gamma k^2 I_2=\sqrt2 Z_0 I_2+
   \mathsf G_k
   +O_{\xi,K}(\gamma^{-1}).
$$
The remainder is bounded in operator norm by $C_{\xi,K}\gamma^{-1}$. The expansion at the constant mode gives $\Lambda_1(\gamma)=\sqrt2 Z_0+O_{\xi,K}(\gamma^{-1})$. By Weyl's inequality, the decreasing eigenvalues $\lambda_k^+(\gamma),\lambda_k^-(\gamma)$ of $A_k(\gamma)$ satisfy
$$
 \lambda_k^\pm(\gamma)=\sqrt2 Z_0\pm\mathcal R_k+O_{\xi,K}(\gamma^{-1}).
$$
The two eigenvalues of $A_k(\gamma)$ are the eigenvalues of $\mathcal H_\gamma$ at ranks $2k,2k+1$ after centering. Because we use one realization of the white noise for all $\gamma$, the expansions give joint almost-sure convergence over $k\le K$ and hence joint convergence in distribution.

Almost surely, $\mathcal R_k>0$ for every $1\le k\le K$, so the two eigenvalues in each pair are distinct for all sufficiently large $\gamma$. Since multiplication by $\gamma>0$ and addition of a scalar matrix preserve the order of the eigenvalues and their eigenprojections, the ordered projections $E_k^\pm(\tau)$ of $M_k(\tau)$ satisfy
$$
 \begin{aligned}
 E_k^+(\tau)
 &=\frac{A_k(\gamma)-\lambda_k^-(\gamma)I_2}
         {\lambda_k^+(\gamma)-\lambda_k^-(\gamma)}
 \longrightarrow \tfrac12(I_2+\mathsf G_k/\mathcal R_k)=P_k^+,\\
 E_k^-(\tau)&=I_2-E_k^+(\tau)\longrightarrow I_2-P_k^+=P_k^- .
 \end{aligned}
$$
If $J_k(\tau)$ denotes the isometry of Lemma~\ref{lem:Hill-form-cluster-perturbation} onto the corresponding spectral subspace, the two eigenprojections of $\mathcal H_\gamma$ at ranks $2k$ and $2k+1$ are $J_k(\tau)E_k^\pm(\tau)J_k(\tau)^*$, respectively. The map $J_k(\tau)$ converges in operator norm to $J_k(0)$, whose columns are $\mathfrak c_k$ and $\mathfrak s_k$. Hence
$$
 \begin{aligned}
 &\|J_k(\tau)E_k^\pm(\tau)J_k(\tau)^*-J_k(0)P_k^\pm J_k(0)^*\|_{\op}\\
 &\qquad\le 2\|J_k(\tau)-J_k(0)\|_{\op}
       +\|E_k^\pm(\tau)-P_k^\pm\|_{\op}\longrightarrow0.
 \end{aligned}
$$
Since $P_k^++P_k^-=I_2$, the limiting projections sum to the orthogonal projection onto $\operatorname{span}\{\mathfrak c_k,\mathfrak s_k\}$. In the basis $(\mathfrak c_k,\mathfrak s_k)$, the range of $P_k^+$ is a uniformly distributed line and the range of $P_k^-$ is its orthogonal complement. The independence established in Section~\ref{subsec:Gaussian-limits-Fourier} shows that these pairs of lines are independent across $k$ and independent of the limiting shifts $\sqrt2 Z_0\pm\mathcal R_k$.
\end{proof}
\par\vspace{2\baselineskip}
\noindent
\textbf{Statement on AI use.~}SC and KL initiated this project over three years ago, and almost all of the mathematical work underlying the present paper was carried out alongside the work reported in \cite{chakraborty2026bandrandom}, without the use of AI. In particular, SC established the results for the delocalized regime $n^{3/5}\ll m\ll n$ while SC and KL proved the convergence of the leading adjacency eigenpairs to those of a periodic Schr\"odinger operator with a white-noise potential at the critical bandwidth $m\asymp n^{3/5}$.

For bandwidths below the critical scale, SC had already formulated a precise conjecture predicting Poisson statistics for the largest adjacency eigenvalues, localization of the corresponding eigenvectors, including the Perron vector, around asymptotically independent and uniformly distributed points on the circle, the localization length, and the limiting eigenvector profile $1/\cosh t$. SC and KL had also identified how the same continuum Schr\"odinger operator could be used to describe this regime. What remained was to obtain quantitative estimates comparing the graph eigenvalues and eigenvectors with those of the continuum operator on a circle of diverging circumference, with sufficient accuracy to resolve the eigenvalue spacings and the spatial profiles of the localized eigenvectors. SC obtained the remaining estimates needed to complete the proof through interactions with Claude Opus 5.5. SC then fixed minor errors in the proof and simplified the exposition.

The manuscript was written by SC and KL, with Claude Opus 5.5 used to assist in checking the mathematical proofs and refining the exposition. SC and KL take full responsibility for the correctness of the results, proofs, and all other contents of the manuscript.

\bibliographystyle{unsrt}
\bibliography{band-edge}

\appendix

\section{Proofs of auxiliary lemmas}
\label{sec:appendix}

\subsection{The Schur complement (Lemma~\ref{lem:prelim-schur-inertia})}
\label{subsec:appendix-lem-prelim-schur-inertia}
We set $V=\bigl(\begin{smallmatrix}I&CD^{-1}\\0&I\end{smallmatrix}\bigr)$, so that $V^{-1}=\bigl(\begin{smallmatrix}I&-CD^{-1}\\0&I\end{smallmatrix}\bigr)$. Left multiplication by $V^{-1}$ eliminates the upper right block, and right multiplication by $(V^{-1})^*$ eliminates the lower left block. Since $D=D^*$, this gives
$$
 V^{-1}T=\begin{pmatrix}S&0\\C^*&D\end{pmatrix},
 \qquad
 V^{-1}T(V^{-1})^*=\begin{pmatrix}S&0\\0&D\end{pmatrix}.
$$
Invariance of inertia under congruence gives the counts of positive, negative, and zero eigenvalues \cite{Haynsworth1968,Zhang2005Schur}. If $S$ is invertible, then the block diagonal matrix $S\oplus D$ is invertible and
$$
 T^{-1}=(V^{-1})^*(S^{-1}\oplus0)V^{-1}
        +(V^{-1})^*(0\oplus D^{-1})V^{-1}.
$$
The first block column of $(V^{-1})^*$ is $\binom{I}{-D^{-1}C^*}$ and the second is $\binom{0}{I}$. Substituting these columns into the two terms of the inverse gives \eqref{eq:prelim-schur-inverse}.

\subsection{Orthogonal projections of equal rank (Lemma~\ref{lem:equal-rank-projection-identity})}
\label{subsec:appendix-lem-equal-rank-projection-identity}
If both projections have rank zero, all three norms vanish. Otherwise, we consider the map $C=P|_{\operatorname{Ran}\widehat P}$ from $\operatorname{Ran}\widehat P$ to $\operatorname{Ran}P$. Then
$$
 C^*C=\widehat P P\widehat P\big|_{\operatorname{Ran}\widehat P},
 \qquad
 CC^*=P\widehat P P\big|_{\operatorname{Ran}P}.
$$
The nonzero eigenvalues of $C^*C$ and $CC^*$ are the squared singular values of $C$. Since the two matrices have equal dimensions, zero also has the same multiplicity. Thus $\widehat P(I-P)\widehat P$ on $\operatorname{Ran}\widehat P$ and $P(I-\widehat P)P$ on $\operatorname{Ran}P$ have the same eigenvalues, obtained by subtracting each eigenvalue of $C^*C$ from one. Hence
$$
 \|(I-P)\widehat P\|_{\op}^2
 =\|\widehat P(I-P)\widehat P\|_{\op}
 =\|P(I-\widehat P)P\|_{\op}
 =\|P(I-\widehat P)\|_{\op}^2.
$$
To compare these norms with $\|P-\widehat P\|_{\op}$, we use the following block decomposition relative to $\operatorname{Ran}P\oplus\ker P$:
$$
 \begin{aligned}
 (P-\widehat P)^2
 &=P+\widehat P-P\widehat P-\widehat P P\\
 &=P(I-\widehat P)P+(I-P)\widehat P(I-P).
 \end{aligned}
$$
The first block has norm $\|(I-P)\widehat P\|_{\op}^2$ by the preceding equality. The second has the same norm because it is $XX^*$ with $X=(I-P)\widehat P$. Since $P-\widehat P$ is self-adjoint, $\|P-\widehat P\|_{\op}^2=\|(P-\widehat P)^2\|_{\op}$. Taking square roots gives the identity.

\subsection{Measurable choice of an eigenbasis (Lemma~\ref{lem:prelim-Borel-ordered-eigenbasis})}
\label{subsec:appendix-lem-prelim-Borel-ordered-eigenbasis}
We denote by $P_j(M)$ the projection onto the eigenspace corresponding to $\lambda_j(M)$. The spectral theorem gives
$$
 P_j(M)=\lim_{q\to\infty}\exp[-q(M-\lambda_j(M)I)^2].
$$
On the eigenspace at $\lambda_i(M)$, the multiplier is $e^{-q(\lambda_i(M)-\lambda_j(M))^2}$. It tends to one if $\lambda_i(M)=\lambda_j(M)$ and to zero if $\lambda_i(M)\ne\lambda_j(M)$. For each positive integer $q$, the matrix exponential is a continuous function of $M$, since the ordered eigenvalues depend continuously on $M$. Its pointwise limit $M\mapsto P_j(M)$ is therefore Borel measurable.

We construct a basis separately for each distinct eigenspace, indexed by $j=1$ and by those $2\le j\le n$ for which $\lambda_{j-1}(M)>\lambda_j(M)$. Each inequality defines a Borel subset of the space of real symmetric matrices. For each selected index $j$, the vectors $(P_j(M)\mathbf e_x)_{x=0}^{n-1}$ span $\operatorname{Ran}P_j(M)$. We apply Gram--Schmidt to these vectors in coordinate order. If $v_1,\ldots,v_r$ have already been chosen in the eigenspace, the residual at coordinate $x$ is
$$
 w=\left(I-\sum_{i=1}^r v_iv_i^*\right)P_j(M)\mathbf e_x.
$$
When $\|w\|_2>0$, we take $w/\|w\|_2$ as the next basis vector. If $w=0$, we continue to the next coordinate. By induction, $w$ is a Borel function of $M$ on each set where the coordinate indices chosen at preceding steps are fixed. The condition $\|w\|_2>0$ is Borel, and normalization is continuous there. Since only finitely many coordinate selections are possible, each chosen vector is a Borel function of $M$. Listing the resulting bases in decreasing eigenvalue order proves the lemma.

\subsection{Convergence of inverses under relative form bounds (Lemma~\ref{lem:critical-inverse-comparison})}
\label{subsec:appendix-lem-critical-inverse-comparison}

The bound $t[u]\ge\|u\|_{\mathcal X}^2$ gives $\|i\|_{\op}\le1$. For $f\in\mathcal X$, the adjoint $i^*\colon\mathcal X\to\mathcal V$ is characterized by
$$
 t[v,i^*f]=\langle iv,f\rangle_{\mathcal X},\qquad v\in\mathcal V.
$$
This is the variational equation for the inverse of the operator associated with $t$, so $T=ii^*$. In particular, $T$ is compact because $i$ is compact.

We write $i_n\colon\mathcal W_n\to\mathcal X$ for the restriction of $i$, with $\mathcal W_n$ carrying the $t$ inner product. Since $E_n$ is the orthogonal projection in this inner product,
$$
 t[v,E_ni^*f]=t[v,i^*f]=\langle i_nv,f\rangle_{\mathcal X},
 \qquad v\in\mathcal W_n.
$$
Thus $i_n^*=E_ni^*$ as a map from $\mathcal X$ to $\mathcal W_n$. The variational equation on $\mathcal W_n$ shows that $i_ni_n^*=iE_ni^*$ is the inverse of the operator associated with the restricted form, extended by zero on the $\mathcal X$ orthogonal complement of $\mathcal W_n$.

Compactness of $i^*$ makes the image of the unit ball of $\mathcal X$ relatively compact in $\mathcal V$. For any $\epsilon>0$, we choose a finite $\epsilon$-net $\{v_a\}$ for this image in the $t$ norm. Since $\|I-E_n\|_t\le1$, the net gives
$$
 \|(I-E_n)i^*\|_{\mathcal X\to\mathcal V}
 \le\max_a\|(I-E_n)v_a\|_t+\epsilon.
$$
Taking $n\to\infty$ and then $\epsilon\downarrow0$ proves
$$
 \|iE_ni^*-T\|_{\op}
 \le\|i\|_{\op}\|(I-E_n)i^*\|_{\mathcal X\to\mathcal V}
 \le\|(I-E_n)i^*\|_{\mathcal X\to\mathcal V}\longrightarrow0.
$$

For the perturbed form on $\mathcal W_n$, \eqref{eq:critical-abstract-relative-form} gives the lower bound
$$
 \langle u,S_nu\rangle_{\mathcal X}
 \ge(1-\epsilon_n)t[u]\ge(1-\epsilon_n)\|u\|_{\mathcal X}^2.
$$
Hence $S_n$ is invertible and $\|S_n^{-1}\|_{\op}\le(1-\epsilon_n)^{-1}$. We define the operator $A_n$, which is self-adjoint in the $t$ inner product, by
$$
 t[v,A_nu]=\langle v,S_nu\rangle_{\mathcal X}-t[v,u],
 \qquad v,u\in\mathcal W_n.
$$
Self-adjointness and \eqref{eq:critical-abstract-relative-form} imply
$$
 \|A_n\|_t=\sup_{t[u]=1}|t[u,A_nu]|\le\epsilon_n.
$$
For $f\in\mathcal X$, the variational equation for the inverse of $S_n$ on $\mathcal W_n$ is $t[v,(I+A_n)u]=\langle i_nv,f\rangle_{\mathcal X}$ for every $v\in\mathcal W_n$, or $(I+A_n)u=i_n^*f$. Extending the inverse by zero on the $\mathcal X$ orthogonal complement of $\mathcal W_n$ gives
$$
 \begin{aligned}
 S_n^{-1}&=i_n(I+A_n)^{-1}i_n^*,\\
 \|S_n^{-1}-iE_ni^*\|_{\op}
 &\le\|i_n\|_{\op}^2\|(I+A_n)^{-1}A_n\|_t
 \le\frac{\epsilon_n}{1-\epsilon_n}.
 \end{aligned}
$$
Here $\|i_n\|_{\op}\le1$, and $\|(I+A_n)^{-1}\|_t\le(1-\epsilon_n)^{-1}$ follows from $\|A_n\|_t\le\epsilon_n<1$. These estimates prove \eqref{eq:critical-abstract-inverse-bound}. If $\epsilon_n\to0$, the triangle inequality gives $\|S_n^{-1}-T\|_{\op}\to0$.

\clearpage
\section{Notation for the three bandwidth regimes}
\label{app:scales}

\begin{table}[!htb]
\centering
\captionsetup{position=top}
\caption{The eigenvalues $\lambda_j(A_G)$ are in decreasing order, with corresponding unit eigenvectors $u_{j,n}$. The vertices are numbered from $0$ to $n-1$. The symbols $\xi$ and $\xi_L$ denote standard real white noise on circles of circumference $1$ and $L$, respectively.}
\label{tab:comparison-notation}
\small
\renewcommand{\arraystretch}{1.42}
\begin{tabular*}{\linewidth}{@{\extracolsep{\fill}}lll@{}}
\toprule
Symbol & Definition & Meaning \\
\midrule
\multicolumn{3}{@{}l}{\emph{The graph and the Fourier basis}}\\
$B$ & $A_G-pA_H$ & Centered adjacency matrix \\
$d_x$ & $\deg_G(x)-2mp$ & Centered degree at vertex $x$ \\
$f_k(x)$ & $n^{-1/2}e^{2\pi ikx/n}$ & Entry of the Fourier vector at frequency $k$ \\
$\vartheta_k(H)$ & $2\sum_{h=1}^m\cos(2\pi kh/n)$ & Eigenvalue of $A_H$ at frequency $k$ \\
$D_k$ & $2mp-p\vartheta_k(H)$ & Gap below $2mp$ at frequency $k$ in $pA_H$ \\
$\beta_n$ & $|\langle u_{1,n},f_0\rangle|$ & Overlap with the unit constant vector \\
\midrule
\multicolumn{3}{@{}l}{\emph{Normalization on the unit circle}}\\
$\nu_n$ & $2mp+1-p$ & Center for $\lambda_1(A_G)$ at and above critical bandwidth \\
$\alpha_n$ & $\sqrt{2mp(1-p)/n}$ & Fluctuation scale at and above critical bandwidth \\
$\widetilde A_n$ & $(A_G-\nu_n I)/\alpha_n$ & Normalized adjacency matrix \\
$(\mathcal J_n f_k)(t)$ & $e^{2\pi ikt}$, \quad $-n/2<k\le n/2$ & Fourier interpolation on the unit circle \\
$\gamma_n$ & $pm^3/(3n^2\alpha_n)$ & Coefficient of $d^2/dt^2$ on the unit circle \\
$\gamma_\rho$ & $p\rho^{5/2}/(3\sqrt{2p(1-p)})$ & Limit of $\gamma_n$ when $m/n^{3/5}\to\rho\in(0,\infty)$ \\
$\mathcal H_\gamma$ & $\gamma\,d^2/dt^2+\sqrt2\,\xi$ & Periodic operator on the unit circle \\
\midrule
\multicolumn{3}{@{}l}{\emph{Change of scale at and below the critical bandwidth}}\\
$\ell_0$ & $\bigl(pm^5/(36(1-p))\bigr)^{1/3}$ & Number of vertices per unit of length \\
$\varepsilon_0$ & $\bigl(48p(1-p)^2/m\bigr)^{1/3}$ & Unit of energy for the adjacency spectrum \\
$L_n$ & $n/\ell_0$ & Circumference in the coordinate $x/\ell_0$ \\
$\mathcal H_L^{\mathrm{per}}$ & $d^2/dy^2+\xi_L$ & Periodic operator on the circle of circumference $L$ \\
\midrule
\multicolumn{3}{@{}l}{\emph{Localized regime} \quad $\log^5 n\ll m\ll n^{3/5}$}\\
$a_n$ & $a(L_n)$ from \eqref{eq:subcritical-exact-centering} & Center for the largest eigenvalues of $\mathcal H_{L_n}^{\mathrm{per}}$ \\
$b_n$ & $\nu_n+\varepsilon_0 a_n$ & Center for the largest adjacency eigenvalues \\
$s_n$ & $\varepsilon_0/(4\sqrt{a_n})$ & Scale of gaps between the largest eigenvalues of $A_G$ \\
$Y_{j,n}$ & $(b_n-\lambda_j(A_G))/s_n$ & Rescaled eigenvalues in increasing order \\
$\ell_n^{\mathrm{loc}}$ & $\ell_0/\sqrt{a_n}$ & Localization length in vertices \\
$x_{j,n}$ & $\min\operatorname*{arg\,max}_{x} |u_{j,n}(x)|$ & Localization center of $u_{j,n}$ \\
\midrule
\multicolumn{3}{@{}l}{\emph{Delocalized regime} \quad $n^{3/5}\ll m\ll n$}\\
$\bar d_n$ & $n^{-1}\sum_{x\in\mathbb Z_n} d_x$ & Centered average degree \\
$U_k$ & $\operatorname{span}_{\mathbb R}\{\operatorname{Re} f_k,\operatorname{Im} f_k\}$ & Real Fourier subspace at frequency $k$ \\
$\mu_{k,n}$ & $\nu_n-D_k$ & Center of the pair at ranks $2k,2k+1$ for fixed $k\ge1$ \\
\bottomrule
\end{tabular*}
\end{table}
\end{document}